\documentclass[reqno,11pt,twoside,english]{amsart}
\usepackage[T1]{fontenc}
\usepackage{lmodern}
\usepackage[latin9]{inputenc}
\usepackage{comment}
\usepackage{graphicx}
\usepackage{titletoc}
\usepackage{amsmath,amsfonts,latexsym,amsthm,amsxtra,amssymb}
\usepackage{amsmath,amsfonts,amssymb,amsthm,epsfig}
\usepackage{graphicx,float}

\usepackage{enumitem}
\AddEnumerateCounter{\chinese}{\chinese}{}
\makeatletter

\numberwithin{equation}{section}

\usepackage{color}

\usepackage[final,colorlinks,linkcolor=blue,anchorcolor=red,citecolor=blue]{hyperref}
\usepackage{graphicx}
\usepackage{xspace}
\usepackage{setspace}
\usepackage[english]{babel}
\usepackage{tikz}
\usetikzlibrary{arrows,patterns}

\newcommand{\mubar}{\overline{\mu}}
\newcommand{\tr}{\operatorname{tr}}

\newcommand{\R}{{\mathbb R}}

\newcommand{\Div}{\operatorname{div}}
\newcommand{\Lip}{\operatorname{Lip}}
\newcommand{\supp}{\operatorname{supp}}

\newcommand{\weakto}{\rightharpoonup}

\newcommand{\wt}{\widetilde}
\newcommand{\f}{\frac}
 
\newcommand{\op}{\operatorname}

\newcommand{\al}{\alpha}

\newcommand{\pa}{\partial}
\newcommand{\va}{\varepsilon}       

\newcommand{\be}{\begin{equation}} 
	\newcommand{\ee}{\end{equation}}
      
\newcommand{\Lda}{\Lambda}  

\newcommand{\A}{\mathbf{A}}

\newcommand{\bA}{\mathbb{A}}

\newcommand\dist{{\mathop\mathrm{\,dist\,}}}
\newcommand\loc{{\mathop\mathrm{\,loc\,}}}

\newcommand\ep{\epsilon}

\newcommand{\tht}{\theta}

\newcommand{\Tan}{\operatorname{Tan}}

\newcommand{\medint}{-\kern -,375cm\int}

\numberwithin{equation}{section}
\newtheorem{theorem}{Theorem}[section]

\newtheorem{corollary}[theorem]{Corollary}

\newtheorem{lemma}[theorem]{Lemma}

\newtheorem{proposition}[theorem]{Proposition}

\newtheorem{definition}[theorem]{Definition}
\newtheorem{remark}[theorem]{Remark}
\newtheorem{example}[theorem]{Example}
 
\def\R{\mathbb R}

\usepackage{hyperref}

\def\Xint#1{\mathchoice
	{\XXint\displaystyle\textstyle{#1}}%
	{\XXint\textstyle\scriptstyle{#1}}%
	{\XXint\scriptstyle\scriptscriptstyle{#1}}%
	{\XXint\scriptscriptstyle\scriptscriptstyle{#1}}%
	\!\int}
\def\XXint#1#2#3{{\setbox0=\hbox{$#1{#2#3}{\int}$}
		\vcenter{\hbox{$#2#3$}}\kern-.5\wd0}}

\def\dashint{\Xint-}

\def\cal{\mathcal}

\def\pa{\partial}

\def\loc{\text{\rm loc}}

\makeatother

\usepackage{babel}
\begin{document}
	
	\title[Quantitative stratifications of stationary measures]{Quantitative stratifications of stationary measures and geometric applications}

	\author[C.-Y. Guo and Z.-M. Sun]{Chang-Yu Guo and Zhao-Min Sun}

	\address[Chang-Yu Guo]{Research Center for Mathematics and Interdisciplinary Sciences, Shandong University 266237,  Qingdao, P. R. China and Department of Physics and Mathematics, University of Eastern Finland, 80101, Joensuu, Finland} \email{changyu.guo@sdu.edu.cn}

	\address[Zhao-Min Sun]{Research Center for Mathematics and Interdisciplinary Sciences, Shandong University 266237,  Qingdao, P. R. China and Frontiers Science Center for Nonlinear Expectations, Ministry of Education, P. R. China}
	\email{sunzhaomin@mail.sdu.edu.cn}

	\subjclass[2020]{Primary: 35J48; 58E20}
	\keywords{singularities, stationary measure, quantitative stratification}
	
	\thanks{Both authors are supported by the Young Scientist Program of the Ministry of Science and Technology of China (No.~2021YFA1002200), the National Science Foundation of China (No.~12671095), the Taishan Scholar Project and  the Jiangsu Provincial Scientific Research Center of Applied Mathematics under Grant No. BK20233002}

	\begin{abstract}
	In this paper, we develop a quantitative stratification theory for the class of positive-semidefinite matrix-valued stationary $p$-measures. We establish sharp Minkowski estimates for the quantitative strata defined by symmetries of the trace measure, and prove rectifiability of both the quantitative and classical trace strata. Under additional compactness and rigidity assumptions, we obtain similar stratification results for the full measure. The proof follows a similar strategy as that used in the celebrated work of Naber-Valtorta [Ann. Math. 2017] for harmonic maps and provide a unified treatment  of stationary integral varifolds considered by Naber-Vatorta [J. Euro. Math. Soc. 2020], minimizing $p$-harmonic maps considered by Naber-Valtorta-Veronell [Comm. Anal. Geom. 2019], stationary connections considered by Wang [J. Reine Angew. Math. 2021], and stationary $Q$-valued harmonic maps considered by Hirsch-Stuvard-Valtorta [Tran. Amer. Math. Soc. 2019], through comparisons between their geometric strata and the associated measure strata. Apart from the above examples, our main result also produces a unified quantitative stratification theory for a large class of new geometric models such as harmonic differential forms and power Yang-Mills fields, stationary point of the Alt-Caffarelli free-boundary functional and of symplectic Dirichlet energy, etc.
	\end{abstract}
	
	\maketitle
	\tableofcontents
	
	%

	\section{Introduction}\label{sec:introduction}

		\subsection{Background and motivation}
		
	The regularity of weak solutions, or alternatively, the size and structure of singular sets, are central objectives in geometric analysis and calculus of variations. For harmonic maps, Schoen and Uhlenbeck \cite{SU1982} made the first  major breakthrough by establishing the following partial regularity theory: an energy-minimizing harmonic map from an $n$-dimensional Riemannian domain is smooth away from a singular set of Hausdorff dimension at most $n-3$. This important result was shortly extended to stationary harmonic maps by Evans \cite{Evans-1991} for spherical target and by Bethuel \cite{Bethuel-93} for general manifold target. Since then, the monotonicity formulas and blow-up arguments, developed for harmonic maps above, have become standard method for many geometric variational problems, leading to a rather similar partial regularity theory. Note, however, that dimension bounds alone do not provide much information about the geometry of singular set. 
	
	In another seminal work of Cheeger and Naber \cite{CN2013}, the authors introduced a new method, called quantitative stratification, and established an almost optimal regularity theory for minimizing harmonic maps and minimal currents. Comparing with the classical approach of Schoen and Uhlenbeck \cite{SU1982}, the quantitative stratification method classifies points according to the number of (approximate) symmetries at a prescribed range of scales. However, this method does not provide the optimal regularity theory for minimizing harmonic maps or minimal currents, nor does it provide the conjectured rectifiability result for the strata of singular sets. 
		
	In a sequential celebrated work \cite{NV2017}, Naber and Valtorta  made a significant refinement of the earlier quantitative stratification approach, by developing new $L^2$-subspace approximation estimates, (rectifiable and Sobolev) Reifenberg theorems and delicate covering arguments, to obtain sharp Minkowski estimates and optimal regularity of stationary and minimizing harmonic maps. Furthermore, they resolved the conjectured recitiability of the strata of harmonic maps. Since then, their powerful method has been successfully extended to stationary varifolds \cite{NV2020}, $p$-harmonic maps \cite{NVV2019,V2021}, approximate harmonic maps \cite{NV2018}, stationary connections \cite{W2021}, biharmonic maps \cite{GJXZ2025,JZ-25-JGA}, Ricci limit space \cite{Cheeger-J-N-2021}, mean curvature flow \cite{Cheeger-H-Naber-2013-GAFA}, harmonic almost complex structures \cite{GLX2025,GLW-2026} and many others \cite{Cheeger-N-V-2015,Edelen-Eng-2019-TAMS,Fu-Wang-Wu-Zhang-2026,Fu-Wang-Zhang-2024,Hirsch-S-Valtorat-2019-TAMS,GJWXZ-2026,WXZ-2026,Wang-Wei-Wu-2026-arXiv}. All these works follow a similar strategy as that of Naber-Valtorta \cite{NV2017}, but have extra technical difficulties arising from the specific geometric feature of models. Thus, it is an interesting natural question \emph{whether one can provide a relatively unified  approach to extend a substantial part of the Naber--Valtorta method to build an abstract volume estimates and rectifiability theory}.

	A natural setting for building an abstract Naber-Valtorta theory would be stationary $p$-measures, initially considered by Moser \cite{M2003}. Let $\Omega\subset\R^n$, $n\geq2$, be open. Denote by $\mathcal U(\Omega)$ the class of symmetric matrix-valued Radon measures $\mu=(\mu_{\alpha\beta})$ satisfying
	\begin{enumerate}
		\item \emph{Positive semidefiniteness:}\label{def: s-measure (1)} for all $\phi\in C_c(\Omega,\R^n)$, it holds
		\[
		\int_\Omega\phi^\alpha\phi^\beta\,d\mu_{\alpha\beta}\geq0;
		\]
		\item \emph{Bounded quadratic form:}\label{def: s-measure (2)} for all $\phi,\psi\in C_c(\Omega,\R^n)$, it holds 
		\[
		\left|\int_\Omega\phi^\alpha\psi^\beta\,d\mu_{\alpha\beta}\right|
		\leq K\left(\int_\Omega\phi^\alpha\phi^\beta\,d\mu_{\alpha\beta}\right)^{1/2}
		\left(\int_\Omega\psi^\alpha\psi^\beta\,d\mu_{\alpha\beta}\right)^{1/2}
		\]
		for a fixed constant $K$.
	\end{enumerate}
	Here repeated Greek indices are summed from $1$ to $n$.   
	\begin{definition}[Stationary $p$-measures]\label{def:stationary p measure}
		A measure $\mu\in\mathcal U(\Omega)$ is called a \emph{stationary $p$-measure}, $p\in [1,n)$, if
		\begin{equation}\label{eq:stationry condition}
			\int_\Omega\left(\Div\phi\,d\bar\mu
			-p\,\frac{\partial\phi^\alpha}{\partial x^\beta}\,d\mu_{\alpha\beta}\right)=0
			\qquad\text{for every }\phi\in C_c^1(\Omega,\R^n),
		\end{equation}
		where we write $\bar\mu=\tr\mu=\sum_{\alpha=1}^n\mu_{\alpha\alpha}$ for the trace of $\mu\in \mathcal{U}(\Omega)$. The class of stationary $p$-measures is denoted by $\mathcal S_p(\Omega)$.
	\end{definition}
		
	In this framework of stationary $p$-measures, we have a positive-semidefinite matrix-valued Radon measure $\mu=(\mu_{\alpha\beta})$, together with its trace $\bar{\mu}$ (which is a scalar measure), connected through the stationary condition \eqref{eq:stationry condition}. For a large class of geometric variational problems, the stationary condition \eqref{eq:stationry condition} comes naturally from inner (domain) variations of the associated energy. Indeed, as we will see in Section \ref{subsec:examples} below, many geometric models, including stationary varifolds, stationary $p$-harmonic maps,  stationary connections, stationary multi-valued harmonic maps, the Alt-Caffarelli free boundary functional, symplectic Dirichlet energy, fractional harmonic maps and son on, give rise to stationary $p$-measures. The starting point for the Naber-Valtorta argument is the monotonicity formula for certain ``normalized energy''. For stationary $p$-measures $\mu\in \mathcal{S}_p(\Omega)$, Moser \cite{M2003} proved the following important monotonicity formula:
	\begin{equation} \label{eq:mono inequality intro}
		\theta_\mu(x,R)-\theta_\mu(x,r)
		=p\int_{B_R(x)\setminus B_r(x)}
		\frac{(y-x)^\alpha(y-x)^\beta}{|y-x|^{n-p+2}}\,d\mu_{\alpha\beta}(y)
		\geq0,
	\end{equation}
	where $\theta_\mu(x,r)=r^{p-n}\bar\mu(B_r(x))$. Thus it is natural to ask the following question. 
	\medskip

	\textbf{Question A.} Can we develop a quantitative stratification theory for stationary $p$-measures, with sharp estimates and rectifiability for each stratum? If so, can we further apply the result to specific geometric models, such as stationary varifolds, stationary $p$-harmonic maps, stationary connections and stationary multi-valued harmonic maps, so that we may recover the corresponding theory via stationary $p$-measures? 
	
	\smallskip 
	
	The main motivation of this paper is to provide affirmative answers to the above question. Note that, for a given stationary $p$-measure $\mu\in \mathcal{S}_p(\Omega)$, there are two main objects: the full matrix-valued measure $\mu$ and its trace scalar measure $\bar{\mu}$. While $\mu$ contains all directional information, its trace $\bar{\mu}$ only contain information about the diagonal part of $\mu$.  This essential difference gives a clear distinction between symmetry of the trace $\bar{\mu}$ and symmetry of the full matrix-valued measure $\mu$. The monotonicity formula \eqref{eq:mono inequality intro} controls a radial contraction of the matrix measure $\mu$. Vanishing of $\theta_\mu(x,R)-\theta_\mu(x,r)$ gives homogeneity of the trace; see Proposition \ref{prop:0-symm}. This suggests that a quantitative stratification theory based on symmetry of the trace measure $\bar{\mu}$ might be possible. On the other hand, Vanishing of $\theta_\mu(x,R)-\theta_\mu(x,r)$ does not, in general, imply homogeneity of every matrix component of $\mu$; see Example~\ref{exam:counter for 0 symmetry rigidity} below. This indicates that to obtain the corresponding conclusions for the full measure $\mu$, additional rigidity properties are needed.
	
	The purpose of this paper is to develop these two complementary theories. For arbitrary stationary $p$-measures, we shall establish sharp Minkowski estimates and rectifiability for the trace strata. For an admissible class satisfying suitable compactness and rigidity assumptions, we obtain the analogous conclusions for strata defined by the full matrix-valued measure. We shall demonstrate in Section \ref{sec:geom app} that the theory we build here gives a unified treatment of stationary integral varifolds \cite{NV2020}, minimizing $p$-harmonic maps \cite{NVV2019,V2021}, stationary connections \cite{W2021} and stationary $Q$-valued harmonic maps \cite{Hirsch-S-Valtorat-2019-TAMS}.

	\subsection{Main results}
	
	We first recall some elementary definitions. For $x\in\Omega$ and $r>0$, the rescaled measure $\mu_{x,r}$ is defined to be 
	\begin{equation}\label{eq:def for rescaling Radon measure}
		\mu_{x,r}(E)=r^{p-n}\mu(x+rE),
		\qquad \text{for all Borel }E\subset\Omega_{x,r}:=r^{-1}(\Omega-x).
	\end{equation}
	Equivalently, we may define it as 
	\begin{equation*}
		\int\varphi\,d\mu_{x,r}
		=r^{p-n}\int\varphi\!\left(\frac{y-x}{r}\right)d\mu(y)
		\qquad\text{for }\varphi\in C_c(\Omega_{x,r}).
	\end{equation*}
	By the monotonicity formula \eqref{eq:mono inequality intro}, the density $\theta_\mu(x,r)=r^{p-n}\bar\mu(B_r(x))$ is nondecreasing in $r$, and blow-ups have locally weakly convergent subsequences. We write $\Tan(\mu,x)$ for the collection of all tangent measures of $\mu$ at $x$, i.e. limits of $\mu_{x,r_i}$ along sequences $r_i\downarrow0$.
	
A measure $\nu$ is \emph{$k$-symmetric}, roughly speaking, if it is homogeneous of degree $n-p$ about the origin and invariant under translations along a $k$-dimensional linear subspace; see Definition \ref{def:symmetric of measures} for precise description. We call a matrix-valued measure $\mu$ \emph{trace $k$-symmetric} when its trace $\bar\mu$ is $k$-symmetric (as a scalar measure); see Definition \ref{def:trace-sym}. As that of harmonic maps \cite{NV2017}, quantitative symmetry is defined by comparison with exactly symmetric measures. More precisely, $\mu$ is \emph{trace $(k,\varepsilon)$-symmetric} on $B_s(x)$ if the trace of $\mu_{x,s}$ is ``$\varepsilon$-close'' on $B_1(0)$ to a $k$-symmetric scalar measure; see Definition \ref{def:quant-sym trace}. Full $(k,\varepsilon)$-symmetry is defined similarly using the matrix-valued measure $\mu$ itself; see Definition \ref{def:quant-symmetry}. 

For $0\leq k\leq n-1$ and $0<r\leq1$, the \emph{quantitative trace stratum} consists of points at which no scale between $r$ and $1$ has $k+1$ approximate symmetries:
\[
S_{\varepsilon,r}^{k,\tr}(\mu)=\bigl\{x:\;\mu\text{ is not trace }(k+1,\varepsilon)\text{-symmetric}\text{on }B_s(x)\text{ for every }s\in[r,1]\bigr\}.
\]
Set
\[
S_\varepsilon^{k,\tr}(\mu)=\bigcap_{0<r\leq1}S_{\varepsilon,r}^{k,\tr}(\mu),
\qquad
S^{k,\tr}(\mu)=\bigcup_{\varepsilon>0}S_\varepsilon^{k,\tr}(\mu).
\]
Replacing trace symmetry by full symmetry, we may similarly define $S_{\varepsilon,r}^k(\mu)$, $S_\varepsilon^k(\mu)$ and $S^k(\mu)$. The trace stratum $\mathcal{S}^{k,\tr}$ can be alternatively characterized as the set of points where no tangent trace measure at that point is $(k+1)$-symmetric; see Lemma \ref{lem:strata-char}. The corresponding characterization holds for the full strata $\mathcal{S}^k(\mu)$ when $\mu\in \textbf{A}_p(\Omega)$; see Lemma \ref{lem:stratum-tangent-symmetry}.

	Write $T_r(E)=\{y\in\R^n:\dist(y,E)<r\}$ for a tubular neighborhood of a set $E$ in $\R^n$ and $\operatorname{Vol}$ for the $n$-dimensional Lebesgue measure. Our first main result of this paper gives optimal volume estimates and rectifiability of quantitative trace strata. 
	
	\begin{theorem}[$\mu\in \cal S_p(\Omega)$]\label{thm:main trace}
		Let $B_{10}(0)\subset\Omega$, $0<\Lambda<\infty$ and let $\mu\in\mathcal S_p(\Omega)$ satisfy $\bar\mu(B_{10}(0))\leq\Lambda$. 
		
		{\upshape(i)}. For every $0\leq k\leq n-1$ and $\varepsilon>0$, there exists $C_\varepsilon=C(n,p,\Lambda,\varepsilon)$ such that for all $0<r\leq1$, it holds
		\begin{equation}\label{eq:tr1.6}
			\operatorname{Vol}\!\left(T_r\!\left(S_{\varepsilon,r}^{k,\tr}(\mu)\cap B_1(0)\right)\right)
			\leq C_\varepsilon r^{n-k}.
		\end{equation}
		Consequently, for all $0<r\leq1$, we have
		\begin{equation}\label{eq:tr1.7}
			\operatorname{Vol}\!\left(T_r\!\left(S_\varepsilon^{k,\tr}(\mu)\cap B_1(0)\right)\right)
			\leq C_\varepsilon r^{n-k}.
		\end{equation}
		
		{\upshape(ii)}. For each $k$, the sets $S_\varepsilon^{k,\tr}(\mu)$ and $S^{k,\tr}(\mu)$ are countably $k$-rectifiable. Moreover,
		\[
		\mathcal H^k\bigl(S_\varepsilon^{k,\tr}(\mu)\cap B_R(x)\bigr)
		\le C_\varepsilon R^k
		\quad \text{for all }x\in B_1(0),\ 0<R\le1.
		\]
		In particular, $S_\varepsilon^{k,\tr}(\mu)\cap B_1(0)$ is upper Ahlfors $k$-regular.
		Moreover, for $\mathcal H^k$-almost every $x\in S^{k,\tr}(\mu)$, there exists a unique $k$-plane $V_x$ such that every tangent measure of $\mu$ at $x$ is trace $k$-symmetric with respect to $V_x$.
	\end{theorem}
	
	Recall that a subset $E\subset \R^n$ is countable $k$-rectifiable,  if, up to a $\mathcal H^k$-null set, $E$ is covered by countably many Lipschitz images of subsets of $\R^k$.   A subset $A\subset \R^n$ is upper Ahlfors $k$-regular, we mean  there is a constant $M>0$ such that
	\[\cal{H}^k(A\cap B_r(x))\le Mr^k\qquad \text{for all }\,x\in A \text{ and } 0<r<\text{diam}(A). \]
	Note that the exponent $n-k$ appearing in \eqref{eq:tr1.6} or \eqref{eq:tr1.7} is optimal, as one can see from the specific geometric models such as stationary varifold, stationary $p$-harmonic maps, stationary connections and stationary multi-valued harmonic maps. In these examples, the sharp volume estimate \eqref{eq:tr1.7} leads to optimal regularity estimates; see e.g.~\cite{NV2020,NVV2019,V2021,W2021,Hirsch-S-Valtorat-2019-TAMS}.

	Theorem \ref{thm:main trace} provides a very general framework of a large class of geometric models. Indeed, all the geometric examples discussed in Section \ref{subsec:examples} can be included (but the fractional models requires a further development of a boundary stationary measure theory).	For simplicity, we state four models below as typical applications of Theorem \ref{thm:main trace}. 
		
		For a stationary $m$-varifold $I$, set $p=n-m$ and let $\mu_I$ be the introduced matrix-valued measure  in \eqref{eq:varifold-model-tensor}, whose trace is $p\|I\|$. Define 
		\[
		S_{\varepsilon,r}^{k,\mathrm w}(I):=S_{\varepsilon,r}^{k,\tr}(\mu_I),
		\quad S_\varepsilon^{k,\mathrm w}(I):=S_\varepsilon^{k,\tr}(\mu_I) 
		\quad\text{and}\quad S^{k,\mathrm w}(I):=S^{k,\tr}(\mu_I).
		\]
	As a direct application of Theorems \ref{thm:main trace}, we obtain the following theorem for general stationary varifolds. 
		\begin{corollary}[Stationary varifolds]\label{cor:general-varifold-trace}
			Let $1\le m<n$, $p=n-m$ and let $I$ be a stationary $m$-varifold on $B_{10}(0)$ with $p\|I\|(B_{10})\le\Lambda$. For $0\le k\le n-1$ and $\varepsilon>0$, there exists $C_\varepsilon=C(n,p,\Lambda,\varepsilon)$ such that for all $0<r\le1$, it holds 
			\[
			\operatorname{Vol}\left(T_r(S_{\varepsilon,r}^{k,\mathrm w}(I)\cap B_1(0))\right)
			\le C_\varepsilon r^{n-k}.
			\]
			The same estimate holds for $S_\varepsilon^{k,\mathrm w}(I)$. Both $S_\varepsilon^{k,\mathrm w}(I)$ and $S^{k,\mathrm w}(I)$ are countably $k$-rectifiable, and for all $x\in B_1(0)$, $\ 0<R\le1$, we have 
			\[
			\mathcal H^k(S_\varepsilon^{k,\mathrm w}(I)\cap B_R(x))\le C_\varepsilon R^k.
			\]
			For $\mathcal H^k$-almost every $x\in S^{k,\mathrm w}(I)$, there exists a unique $k$-plane $V_x$ such that every tangent weight measure at $x$ is $k$-symmetric with respect to $V_x$.
		\end{corollary}

		For a stationary $p$-harmonic map $u$, let $\mu_u$ be given by \eqref{eq:p-harmonic-model-tensor}, with trace $\lambda_u=|Du|^p\,dx$. Define the \emph{energy-measure strata} by
		\[
		S_{\varepsilon,r}^{k,\mathrm E}(u):=S_{\varepsilon,r}^{k,\tr}(\mu_u),
		\quad S_\varepsilon^{k,\mathrm E}(u):=S_\varepsilon^{k,\tr}(\mu_u)
		\quad\text{and}\quad S^{k,\mathrm E}(u):=S^{k,\tr}(\mu_u).
		\]
			As a direct application of Theorems \ref{thm:main trace}, we obtain the following theorem for stationary $p$-harmonic maps. 
		
		\begin{corollary}[Stationary $p$-harmonic maps]\label{cor:general-stationary-map-trace}
			Let $1<p<n$, let $N\subset\R^L$ be a smooth isometrically embedded Riemannian manifold without boundary, and let $u\in W^{1,p}_{\rm loc}(B_{10}(0),N)$ be stationary $p$-harmonic with $\int_{B_{10}}|Du|^pdx\le\Lambda$. For $0\le k\le n-1$ and $\varepsilon>0$, there is $C_\varepsilon=C(n,p,\Lambda,\varepsilon)$ such that for all $0<r\le1$, it holds 
			\[
			\operatorname{Vol}\!\left(T_r(S_{\varepsilon,r}^{k,\mathrm E}(u)\cap B_1(0))\right)
			\le C_\varepsilon r^{n-k}.
			\]
			The same estimate holds for $S_\varepsilon^{k,\mathrm E}(u)$. Both $S_\varepsilon^{k,\mathrm E}(u)$ and $S^{k,\mathrm E}(u)$ are countably $k$-rectifiable and  for all $x\in B_1(0)$, $\ 0<R\le1$, we have 
			\[
			\mathcal H^k(S_\varepsilon^{k,\mathrm E}(u)\cap B_R(x))\le C_\varepsilon R^k.
			\]
			For $\mathcal H^k$-almost every $x\in S^{k,\mathrm E}(u)$, there exists a unique $k$-plane $V_x$ such that every tangent energy measure at $x$ is $k$-symmetric with respect to $V_x$.
		\end{corollary}

As a direct application of Theorems \ref{thm:main trace}, \ref{thm:classical-strata-connections} and \ref{thm:quantitative-connections}, we recover the main results of Wang \cite[Theorems 1.1, 1.2 and 1.3]{W2021} for stationary connections on Euclidean domains. 

\begin{corollary}[Stationary connections]\label{cor:q of s-con}
	Let $n\ge5$ and let $A$ be a stationary connection on $B_{10}(0)$ with $\lambda_A(B_{10})\le\Lambda$. For $0\le k\le n-1$ and $0<\eta<1$, there exists $C_\eta=C(n,\Lambda,\eta)$ such that for all $0<r\le1$, it holds 
	\[
	\operatorname{Vol}\!\left(T_r(S_{\eta,r}^{k,W}(A)\cap B_1(0))\right)
	\le C_\eta r^{n-k}.
	\]
	The same estimate holds for $S_\eta^{k,W}(A)$. Both $S_\eta^{k,W}(A)$ and $S^{k,W}(A)$ are countably $k$-rectifiable and for all $x\in B_1(0)$, $\ 0<R\le1$, we have 
	\[
	\mathcal H^k(S_\eta^{k,W}(A)\cap B_R(x))\le C_\eta R^k.
	\]
	For $\mathcal H^k$-almost every $x\in S^{k,W}(A)$, there exists a unique $k$-plane $V_x$ such that every tangent energy measure at $x$ is $k$-symmetric with respect to $V_x$.
\end{corollary}

As a direct application of Theorems \ref{thm:main trace}, \ref{thm:q-energy-strata} and \ref{thm:q-stationary-comparison}, we recover the main results of Hirsch--Stuvard--Valtorat \cite[Theorem~3.18]{Hirsch-S-Valtorat-2019-TAMS} for stationary $Q$-valued harmonic maps.

\begin{corollary}[Stationary $Q$-valued harmonic maps]\label{coro:q-hsv-estimates}
	Let $u\in W^{1,2}(B_{10},\mathcal A_Q(N))$ be stationary $Q$-valued harmonic with $\lambda_u(B_{10})\le\Lambda$. For every $0\le k\le n-1$ and $\eta>0$, there exists $C=C(n,\Lambda,\eta,N,Q)$ such that for all $0<r\le1$, it holds 
	\begin{equation*}
		\operatorname{Vol}\!\left(T_r(S_{\eta,r}^{k,\mathrm{HSV}}(u)\cap B_1)\right)
		\le Cr^{n-k}.
	\end{equation*}
	The same estimate holds for $S_\eta^{k,\mathrm{HSV}}(u)$. Moreover, $S_\eta^{k,\mathrm{HSV}}(u)$ and $S^{k,\mathrm{HSV}}(u)$ are locally countably $k$-rectifiable and for all $x\in B_1(0)$, $\ 0<R\le1$, we have 
	\[
	\mathcal H^k(S_\eta^{k,\mathrm{HSV}}(u)\cap B_R(x))
	\le CR^k.
	\]
	At $\mathcal H^k$-almost every point of $S^{k,\mathrm{HSV}}(u)$, there exists a unique $k$-plane $V_x$ such that every tangent energy measure of $\mu$ at $x$ is trace $k$-symmetric with respect to $V_x$. 
\end{corollary}
	
As was pointed out earlier, vanishing of $\theta_\mu(x,R)-\theta_\mu(x,r)$ does not, in general, give homogeneity of every matrix component of $\mu$. To obtain quantitative stratification of the full matrix $\mu$, we have to impose additional structure. For this reason, we introduce the following admissible class of stationary $p$-measures.

		\begin{definition}[Admissible class of stationary $p$-measures]\label{def:admissible-class}
			Fix $1\le p<n$. For each open set $\Omega\subset\R^n$, let $\A_p(\Omega)\subset\mathcal S_p(\Omega)$. The assignment $\Omega\mapsto\A_p(\Omega)$ is an \emph{admissible class} if it satisfies the following three conditions.
			\begin{enumerate}
				\item[\textup{(A1)}] \textbf{Local weak closedness.} If $\mu_i\in\A_p(\Omega)$ and $\mu_i\rightharpoonup\mu$ locally weakly as matrix-valued Radon measures, then $\mu\in\A_p(\Omega)$.
				\item[\textup{(A2)}] \textbf{Restriction and rescaling stability.} If $U\Subset\Omega$ is open and $\mu\in\A_p(\Omega)$, then $\mu|_U\in\A_p(U)$. 
                And for $\Omega_{a,r}=r^{-1}(\Omega-a)$, $\mu_{a,r}\in\A_p(\Omega_{a,r})$, 
                where
				\[
			 \mu_{a,r}(E)=r^{p-n}\mu(a+rE)\qquad\text{for all }a\in\R^n,\ r>0.
				\]
				\item[\textup{(A3)}] \textbf{Homogeneity from trace.} If $\mu\in\A_p(B_R(a))$ and $\bar\mu$ is homogeneous of degree $n-p$ at $a$ on $B_R(a)$, then $\mu$ is homogeneous of degree $n-p$ at $a$ on $B_R(a)$. 
			\end{enumerate}
			Admissibility is understood relative to a fixed class $\A_p$.
		\end{definition}
		
		To be more precise, (A3) means
		\[
		\bar\mu\bigl(a+t(E-a)\bigr)=t^{n-p}\bar\mu(E)
		\quad\Longrightarrow\quad
		\mu\bigl(a+t(E-a)\bigr)=t^{n-p}\mu(E),
		\]
		for every $t>0$ and every Borel set $E$ such that both $E$ and $a+t(E-a)$ are relatively compact in $B_R(a)$; see Section \ref{subsec:quantitative-symmetry} below for details.

		Our second main result of this paper gives optimal volume estimates and rectifiability of quantitative full strata for admissible stationary $p$-measures. 	
	\begin{theorem}[$\mu\in\A_p(\Omega)$]\label{thm:main full}
		Let $\A_p$ be an admissible class, $B_{10}(0)\subset\Omega$, $\Lambda>0$ and suppose $\mu\in\A_p(\Omega)$ with $\bar\mu(B_{10}(0))\leq\Lambda$. 
		
		(i). For every $0\leq k\leq n-1$ and $\varepsilon>0$, there exists $C_\varepsilon=C(n,p,\Lambda,\varepsilon,\A_p)$ such that for all $0<r\leq1$, it holds
		\begin{equation*}
			\operatorname{Vol}\!\left(T_r\!\left(S_{\varepsilon,r}^k(\mu)\cap B_1(0)\right)\right)
			\leq C_\varepsilon r^{n-k}.
		\end{equation*}
		Consequently, for all $0<r\leq1$, we have
		\begin{equation*}
			\operatorname{Vol}\!\left(T_r\!\left(S_\varepsilon^k(\mu)\cap B_1(0)\right)\right)
			\leq C_\varepsilon r^{n-k}.
		\end{equation*}
		
		{\upshape(ii)}. For each $k$, the sets $S_\varepsilon^k(\mu)$ and $S^k(\mu)$ are countably $k$-rectifiable. Moreover,
		\[
		\mathcal H^k\bigl(S_\varepsilon^k(\mu)\cap B_R(x)\bigr)
		\le C_\varepsilon R^k
		\quad \text{for all }x\in B_1(0),\ 0<R\le1.
		\]
		In particular, $S_\varepsilon^k(\mu)\cap B_1(0)$ is upper Ahlfors $k$-regular.
		Moreover, for $\mathcal H^k$-almost every $x\in S^{k}(\mu)$, there exists a unique $k$-plane $V_x$ such that every tangent measure of $\mu$ at $x$ is $k$-symmetric with respect to $V_x$.
	\end{theorem}

	As a direct application of Theorems \ref{thm:main full}, \ref{thm:coincidence singular strata varifold} and \ref{thm:equivalence of quantiative strata varifold}, we recover the corresponding main results of Naber--Valtorta \cite[Theorems 1.3 and 1.4]{NV2020} for stationary integral varifolds on Euclidean domains.
	
	\begin{corollary}[Stationary integral varifolds]\label{cor:q of s-varifold}
		Let $1\le m<n$, $p=n-m$ and let $I$ be a stationary integral $m$-varifold on $B_{10}(0)$ with $p\|I\|(B_{10})\le\Lambda$. For $0\le k\le n-1$ and $\varepsilon>0$, there exists $C_\varepsilon=C(n,p,\Lambda,\varepsilon)$ such that  for all $0<r\leq1$, it holds
		\[
		\operatorname{Vol}\!\left(T_r(S_{\varepsilon,r}^k(I)\cap B_1(0))\right)
		\le C_\varepsilon r^{n-k}.
		\]
		The same estimate holds for $S_\varepsilon^k(I)$. The sets $S_\varepsilon^k(I)$ and $S^k(I)$ are countably $k$-rectifiable and  for all $x\in B_1(0)$, $\ 0<R\le1$, we have
		\[
		\mathcal H^k(S_\varepsilon^k(I)\cap B_R(x))\le C_\varepsilon R^k.
		\]
		For $\mathcal H^k$-almost every $x\in S^k(I)$, there exists a unique $k$-plane $V_x$ such that every tangent varifold at $x$ is $k$-symmetric with respect to $V_x$.
	\end{corollary}
	
	 As a direct application of Theorems \ref{thm:main full}, \ref{thm:coincidence singular strata p HM} and \ref{thm:equivalence of quantiative strata p HM}, we obtain the following improved result of \cite[Theorem 1.2]{NVV2019}. Via Lemma \ref{lemma:strong to easy p HM}, it also covers the main result of Vedovato \cite[Theorem 3.7]{V2021}.
	
	\begin{corollary}[Minimizing $p$-harmonic maps]\label{cor:q of s-p-HM}
		Let $1<p<n$, let $N\subset\R^L$ be a smooth closed Riemannian manifold and $u\in W^{1,p}(B_{10}(0),N)$ be locally minimizing harmonic with $\int_{B_{10}}|Du|^pdx\le\Lambda$. For $0\le k\le n-1$ and $\varepsilon>0$, there exists $C_\varepsilon=C(n,p,N,\Lambda,\varepsilon)$ such that  for all $0<r\leq1$, it holds
		\[
		\operatorname{Vol}\!\left(T_r(S_{\varepsilon,r}^k(u)\cap B_1(0))\right)
		\le C_\varepsilon r^{n-k}.
		\]
		The same estimate holds for $S_\varepsilon^k(u)$. Both $S_\varepsilon^k(u)$ and $S^k(u)$ are countably $k$-rectifiable and  for all $x\in B_1(0)$, $\ 0<R\le1$, we have
		\[
		\mathcal H^k(S_\varepsilon^k(u)\cap B_R(x))\le C_\varepsilon R^k.
		\]
		For $\mathcal H^k$-almost every $x\in S^k(u)$, there exists a unique $k$-plane $V_x$ such that every tangent map at $x$ is $k$-symmetric with respect to $V_x$.
	\end{corollary}

	 With a little bit more effort, one can also extend Corollary \ref{coro:q-hsv-estimates} to the class of minimizing $Q$-valued harmonic maps.

		\subsection{Proof strategy: old and new}
			The general strategy follows the quantitative stratification method of Naber and Valtorta \cite{NV2017} and it consists of the following four main steps: \emph{quantitative rigidity and cone splitting}, \emph{an $L^2$-best approximation estimate}, \emph{the discrete and rectifiable Reifenberg theorems} and \emph{an inductive covering argument}. Our contribution is to carry out this strategy in the common setting of stationary $p$-measures. Two new ingredients are central to this measure-theoretical extension.
		
		The major new ingredient is to introduce the \emph{trace symmetry} of a stationary $p$-measure. More precisely, given a (matrix-valued) stationary $p$-measure $\mu$, we impose symmetry on its scalar trace measure $\bar\mu=\tr\mu$. Roughly speaking, the trace $k$-symmetry requires that, for some $k$-plane $V$,
		\[
		\bar\mu(tE)=t^{n-p}\bar\mu(E)
		\quad\text{and}\quad \bar\mu(E+v)=\bar\mu(E)
		\quad\text{for all } t>0,\ v\in V.
		\]
		Quantitative trace symmetry is defined by requiring the rescaled trace $\bar\mu_{x,r}$ to be close, in a suitable metric, to a scalar measure with these symmetries. This provides a common notion for stationary connections, stationary $p$-harmonic maps, stationary varifolds and stationary $Q$-valued harmonic maps, where the usual quantitative symmetry conditions are formulated in apparently different ways: \emph{through density drops at cone tips}, \emph{approximation by symmetric maps}, \emph{approximation by conical varifolds}, or \emph{via mollified energy drops and directional energies}. In each case, up to a fixed normalization, the associated stationary matrix-valued measure has the natural energy  measure as its trace. The comparisons in Section~\ref{sec:geom app} relate the corresponding geometric conditions to the measure symmetries, with the appropriate changes of scales. 
		
		The trace formulation also gives new results for stationary $p$-harmonic maps and stationary varifolds. More precisely, Corollaries~\ref{cor:general-stationary-map-trace} and~\ref{cor:general-varifold-trace} give sharp Minkowski estimates, Hausdorff measure bounds and rectifiability for the energy-measure strata of stationary $p$-harmonic maps, without a minimizing assumption, and for the strata of stationary varifolds, without an integral assumption. Actually, more much new geometric models are covered by this trace theory, for instance \emph{harmonic differential forms and power Yang-Mills fields}, \emph{stationary point of the Alt-Caffarelli free-boundary functional}, \emph{stationary point of symplectic Dirichlet energy} from Section \ref{subsec:examples}. Indeed, combining the method from this paper and \cite{GJWXZ-2026}, one can develop a similar theory for \emph{boundary stationary $p$-measures} so that the fractional models in Section \ref{subsec:examples} are included. Due to the length limitation, we shall not consider this extension in the current work. 
		
		The second ingredient is the development of the analytic estimates for matrix-valued measures. Compared with treating a single geometric model separately, this setting has additional difficulties: weak limits may contain concentration measures, and the geometric structure or strong compactness available in a particular model is no longer available here. Instead, we develop an analytic foundation using positivity and bounded quadratic form of a stationary measure $\mu$. In particular, we have $d\mu_{\alpha\beta}=A_{\alpha\beta}\,d\bar\mu$, $A\ge0$, $\tr A=1$ and 
		\[
		|\mu_{\alpha\beta}|
		\le \tfrac12(\mu_{\alpha\alpha}+\mu_{\beta\beta})
		\le\bar\mu
		\]
		for $\bar\mu$-almost every point. Thus a trace mass bound controls all components of $\mu$, which then yields weak compactness. Passing to limits requires additional care with varying domains, centers, scales and symmetry planes, since weak convergence alone does not imply convergence of variation/mass on every ball. Thus we establish the necessary compactness and continuity statements using compactly supported tests and radii, at which the limiting measure gives no mass to the boundary.
		
		A more fundamental difficulty is that the monotonicity formula only gives trace homogeneity rather than homogeneity of the full measure. Indeed, if $\theta_\mu(0,r)$ is constant for $0<r<R$, positivity and \eqref{eq:mono inequality intro} give
		\[
		y^\alpha y^\beta\,d\mu_{\alpha\beta}=0
		\quad\Longrightarrow\quad
		y^\beta\,d\mu_{\alpha\beta}=0.
		\]
		Testing \eqref{eq:stationry condition} with the vector field $\phi(y)=\varphi(y)y$ consequently yields
		\[
		\int\bigl(y\cdot D\varphi+(n-p)\varphi\bigr)\,d\bar\mu=0
		\qquad\text{for all }\varphi\in C_c^1(B_R),
		\]
		which implies $\bar\mu(tE)=t^{n-p}\bar\mu(E)$; see Proposition~\ref{prop:0-symm}. The corresponding homogeneity of every $\mu_{\alpha\beta}$ can fail, as Example~\ref{exam:counter for 0 symmetry rigidity} shows. This difference explains why trace symmetry is essential for a theory valid for all stationary $p$-measures. 
		
		The key analytic step is then to retain enough directional information in the matrix-valued measure to prove the $L^2$-best approximation estimate. Under the mass bound and symmetry hypotheses of Theorem~\ref{thm: tr L2-app}, for every finite nonnegative measure $\nu$ supported in $B_r(a)$, we can prove
		\[
		\beta_{2,\nu}^k(a,r)^2
		\le C r^{-k}\int_{B_r(a)}W_r^\mu(y)\,d\nu(y),
		\]
		where $W_r^\mu(y)=\frac{\theta_\mu(y,10r)-\theta_\mu(y,r)}{p}$.  The proof combines the covariance eigenvectors of $\nu$ with the Cauchy--Schwarz inequality for the positive matrix measure. Failure of trace $(k+1,\varepsilon)$-symmetry gives a lower bound for its contraction along every $(k+1)$-plane, which turns the density-drop control into a bound for the Jones number. Summing density drops over scales and applying the Naber--Valtorta covering and Reifenberg arguments then gives the sharp exponent $n-k$ and countable $k$-rectifiability. A further tangent-measure argument identifies the common symmetry plane. We also make effort to give a fully detailed exposition of the inductive argument of Naber-Valtorta \cite{NV2017,NV2018}.

	\textbf{Structure.} The paper is structured as follows. Section~\ref{sec:preliminaries} contains the preliminaries on stationary $p$-measures.  Section~\ref{sec:Quantitative analysis} develops  trace rigidity and cone splitting for stationary $p$-measures, while in Section~\ref{sec:admissible-analysis}, we develop the similar theory for admissible stationary $p$-measures. Sections~\ref{sec:reifenberg and l2 for trace}--\ref{sec:proof of main results} establish $L^2$-best approximation, the covering theorem, and the main conclusions. In Section~\ref{sec:geom app}, we discuss four geometric models and establish the quantitative comparison of singular strata.  Appendix~\ref{app:measure-topology} contains proofs of two elementary results.
	\medskip 
	
	\textbf{Statement on use of AI.} This article is the main part of the PhD thesis of the second author, who starts working on this topic since March 2025, and a 72-page draft version (without introduction and preliminaries) was completed in late May 2026 and was shared to a few coauthors. In the draft version, the proof of Theorem 1.2 was essentially completed. From end of August 2026, the authors has used AI-tools, mainly Deepseek, Kimi and Chatgpt, to
 search for geometric models of stationary $p$-measures, to simplify/correct some mathematical arguments, and to correct grammatical errors. In particular, AI tools are not used in the development of mathematical ideas, results, or proofs.

	\section{Preliminaries}\label{sec:preliminaries}
	
	\subsection[Examples of stationary p-measures]{Examples of stationary $p$-measures}
    \label{subsec:examples}
	In this section, we provide a few examples of geometric models, which induce stationary $p$-measures for $1\leq p<n$. All the tensors below are assumed to be symmetric and positive semidefinite.

	\subsubsection{Stationary varifolds}
	Let $I$ be any stationary $m$-varifold in $\Omega$, with $1\le m<n$, and set $p=n-m$. Then $I$ is a Radon measure on $\Omega\times G(n,m)$, with weight measure $\|I\|(E)=I(E\times G(n,m))$. Let $P_S$ and $P_{S^\perp}$ be orthogonal projections. Then the associated stationary $p$-measure is
	\begin{equation}\label{eq:varifold-model-tensor}
		\mu_{\alpha\beta}(E)
		=\int_{E\times G(n,m)}(P_{S^\perp})_{\alpha\beta}\,dI(x,S),
		\qquad \bar\mu=p\|I\|.
	\end{equation}
	Since $v^\alpha v^\beta(P_{S^\perp})_{\alpha\beta}=|P_{S^\perp}v|^2\ge0$, this tensor is positive semidefinite. The first variation formula (see e.g.~\cite[Section~39, equation~(39.2)]{Simon-1983}) gives
	\begin{equation}\label{eq:varifold-model-stationarity}
		\begin{split}
			\int_\Omega\Div X\,d\bar\mu
			-p\int_\Omega\partial_\beta X^\alpha\,d\mu_{\alpha\beta}
			&=p\int_{\Omega\times G(n,m)}(P_S)_{\alpha\beta}
			\partial_\beta X^\alpha\,dI(x,S)\\
			&=p\,\delta I(X)=0.
		\end{split}
	\end{equation}
	For a rectifiable varifold $I=v(M,\theta)$, we have 
	$d\mu=P_{(T_xM)^\perp}\theta\,d\mathcal H^m|_{M}$.

	\subsubsection{Stationary $p$-harmonic maps}
	Let $1<p<n$, let $N\subset\R^L$ be a smooth isometrically embedded Riemannian manifold without boundary and $u\in W^{1,p}_{\mathrm{loc}}(\Omega,N)$ be stationary $p$-harmonic map. Its associated stationary $p$-measure is
	\begin{equation}\label{eq:p-harmonic-model-tensor}
		d\mu_{\alpha\beta}
		=|Du|^{p-2}\langle\partial_\alpha u,\partial_\beta u\rangle\,dx,
		\qquad d\bar\mu=|Du|^p\,dx.
	\end{equation}
	Inner variation (see e.g.~\cite[Section~1.1]{NVV2019}) gives 
	\begin{equation}\label{eq:p-harmonic-model-stationarity}
		\int_\Omega\left(|Du|^p\Div X
		-p|Du|^{p-2}\langle\partial_\alpha u,\partial_\beta u\rangle
		\partial_\beta X^\alpha\right)dx=0,
	\end{equation}
	which is exactly \eqref{eq:stationry condition}.  
	
	\subsubsection{Stationary connections}
	Let $A$ be a stationary connection on a principal bundle over $\Omega$, with compact structure group and curvature $F_A\in L^2_{\mathrm{loc}}$. Set $F_{\alpha\gamma}=F_A(e_\alpha,e_\gamma)$ and 
	\[
	|F_A|^2=\sum_{\alpha,\gamma=1}^n|F_{\alpha\gamma}|^2.
	\]
	The associated stationary $4$-measure is
	\begin{equation}\label{eq:connection-model-tensor}
		d\mu_{\alpha\beta}
		=\sum_{\gamma=1}^n\langle F_{\alpha\gamma},F_{\beta\gamma}\rangle\,dx,
		\qquad d\bar\mu=|F_A|^2\,dx.
	\end{equation}
	The stationarity condition (see e.g.~\cite{W2021}) is
	\begin{equation*}
		\int_\Omega\left(|F_A|^2\Div X
		-4\sum_{\gamma=1}^n\langle F_{\alpha\gamma},F_{\beta\gamma}\rangle
		\partial_\beta X^\alpha\right)dx=0.
	\end{equation*}
	In particular, smooth Yang--Mills connections satisfy this condition as well; see  \cite[Theorem~3.1]{DW2011}.
	
	\subsubsection{Stationary multiple-valued harmonic maps}
	Let $u\in W^{1,2}_{\mathrm{loc}}(\Omega,\mathcal A_Q(\R^L))$ be a stationary $Q$-valued harmonic map, where $\mathcal A_Q(\R^L)$ is the space of unordered $Q$-tuples, counted with multiplicity. For $u=\{u_1,\ldots,u_Q\}$,  the associated stationary $2$-measure is
	\begin{equation*}
		d\mu_{\alpha\beta}
		=\sum_{i=1}^Q\langle\partial_\alpha u_i,\partial_\beta u_i\rangle\,dx,
		\qquad d\bar\mu=\sum_{i=1}^Q|Du_i|^2\,dx.
	\end{equation*}
	The same construction applies to maps into $\mathcal A_Q(N)$ for a compact manifold $N\subset\R^L$. The inner variation (see e.g.~\cite[Proposition~3.1, equation~(3.3)]{DLS2011}) gives
	\begin{equation*}
		\int_\Omega\sum_{i=1}^Q\left(|Du_i|^2\Div X
		-2\langle\partial_\alpha u_i,\partial_\beta u_i\rangle
		\partial_\beta X^\alpha\right)dx=0.
	\end{equation*}

	\subsubsection{Harmonic differential forms and power Yang--Mills fields}
	Let $\omega$ be a smooth differential $\ell$-form satisfying the nonlinear Hodge equations
	\[
	d\omega=0,\qquad d^*(|\omega|^{q-2}\omega)=0,\qquad q>1.
	\]
	Here norms are the standard exterior-algebra norms and $\iota_{e_\alpha}$ denotes the standard contraction. The associated stationary $p$-measure, with $p=\ell q$, is
	\begin{equation}\label{eq:form-model-tensor}
		d\mu_{\alpha\beta}
		=\frac1\ell|\omega|^{q-2}
		\langle\iota_{e_\alpha}\omega,\iota_{e_\beta}\omega\rangle\,dx,
		\qquad d\bar\mu=|\omega|^q\,dx.
	\end{equation}
	The stationary condition (see e.g.~\cite[equation~(2.6) and Lemma~2.3]{DW2011}) reads as
	\begin{equation}\label{eq:form-model-stationarity}
		\int_\Omega\left(|\omega|^q\Div X
		-q|\omega|^{q-2}\langle\iota_{e_\alpha}\omega,\iota_{e_\beta}\omega\rangle
		\partial_\beta X^\alpha\right)dx=0.
	\end{equation}
	For $q=2$, this includes closed and coclosed harmonic $\ell$-forms, with $p=2\ell$. 
	
	For a smooth power Yang--Mills field, take $\omega=F_A$, $\ell=2$, and replace $d,d^*$ by $d_A,d_A^*$. The equations $d_AF_A=0$ and $d_A^*(|F_A|^{q-2}F_A)=0$ give \eqref{eq:form-model-stationarity}, so \eqref{eq:form-model-tensor} defines a stationary $2q$-measure. See \cite[Example~3.1 and Theorem~3.1]{DW2011}. With the exterior-algebra norm used here, the $q=2$ tensor is one half of \eqref{eq:connection-model-tensor}.
	
	\subsubsection{The Alt--Caffarelli free-boundary functional}
	Let $n\geq3$ and $c>0$ be constant. Let $u\geq0$ be a local minimizer, or a stationary point for
	\[
	J_c(u)=\int_\Omega\bigl(|Du|^2+V\bigr)\,dx, 
	\]
	where $V=c^2\chi_{\{u>0\}}$. Then the associated stationary $2$-measure is
	\begin{equation}\label{eq:alt-caffarelli-tensor}
		\begin{split}
			d\mu_{\alpha\beta}
			&=\left(\partial_\alpha u\,\partial_\beta u
			+\frac{V}{n-2}\delta_{\alpha\beta}\right)dx,\\
			d\bar\mu&=\left(|Du|^2+\frac{nV}{n-2}\right)dx.
		\end{split}
	\end{equation}
	Inner variation (see e.g.~\cite{Edelen-Eng-2019-TAMS}) gives
	\begin{equation*}
		\int_\Omega\left[(|Du|^2+V)\Div X
		-2\partial_\alpha u\,\partial_\beta u\,\partial_\beta X^\alpha\right]dx=0.
	\end{equation*}
	Substituting \eqref{eq:alt-caffarelli-tensor} into \eqref{eq:stationry condition} with $p=2$ yields exactly this identity.
	
	\subsubsection{Symplectic Dirichlet energy}
	Let $(N,\omega_N)$ be a symplectic manifold and $u:\Omega\to N$ be stationary for the symplectic Dirichlet energy $\int_\Omega|u^*\omega_N|^2\,dx$. Set $\eta=u^*\omega_N$, with the standard norm on $2$-forms. The associated stationary $4$-measure is
	\begin{equation*}
		d\mu_{\alpha\beta}
		=\frac12\langle\iota_{e_\alpha}\eta,\iota_{e_\beta}\eta\rangle\,dx,
		\qquad d\bar\mu=|\eta|^2\,dx.
	\end{equation*}
	First variation (see e.g.~\cite[Section~1 and Theorem~1.1]{SS2011}) gives
	\begin{equation*}
		\int_\Omega\left(|\eta|^2\Div X
		-2\langle\iota_{e_\alpha}\eta,\iota_{e_\beta}\eta\rangle
		\partial_\beta X^\alpha\right)dx=0.
	\end{equation*}

	\subsubsection{Stationary $1/2$-harmonic maps}
	Let $D\subset\R^n$ be open, $n\geq2$, and let $u:\R^n\to\mathbb S^{L-1}$ be a stationary weak $1/2$-harmonic map in $D$. Its harmonic extension $v$ to
	\[
	H=\R^n\times(0,\infty),\qquad \Gamma=\R^n\times\{0\},
	\]
	gives a boundary stationary $2$-measure
	\begin{equation*}
		d\mu_{\alpha\beta}
		=\langle\partial_\alpha v,\partial_\beta v\rangle\,dx\,dz,
		\qquad d\bar\mu=|Dv|^2\,dx\,dz,
	\end{equation*}
	where $\alpha,\beta\in\{1,\ldots,n+1\}$. Inner variation (see e.g.~\cite[Remark~4.11 and Proposition~4.15]{Millot-Sire-15}) gives
	\begin{equation}\label{eq:half-harmonic-model-stationarity}
		\int_H\Div Y\,d\bar\mu
		-2\int_H\partial_\beta Y^\alpha\,d\mu_{\alpha\beta}=0
	\end{equation}
	for every $Y\in C_c^1(\overline H,\R^{n+1})$ satisfying $Y^{n+1}=0$ on $\Gamma$ and $\supp Y\cap\Gamma\subset D\times\{0\}$. 
	
	\subsubsection{Fractional harmonic maps and weighted boundary measures}
	Let $0<s<1$, set $a=1-2s$, and let $u:\R^n\to\mathbb S^{L-1}$ be a stationary weak $s$-harmonic map in $D\subset\R^n$. Its Caffarelli--Silvestre extension $v$ satisfies $\Div(z^aDv)=0$ in $H$; see \cite[equation~(1.6) and Section~2.4]{CS2007}. The associated weighted boundary tensor and its trace are
	\begin{equation*}
		d\mu^{(s)}_{\alpha\beta}
		=z^a\langle\partial_\alpha v,\partial_\beta v\rangle\,dx\,dz,
		\qquad d\lambda^{(s)}=z^a|Dv|^2\,dx\,dz.
	\end{equation*}
	For the same boundary-tangent test fields $Y$ as stationary 1/2-harmonic maps, Inner variation (see e.g.~\cite[Proposition~2.15, equation~(2.22)]{MPS2021}) gives
	\begin{equation*}
		\int_H\left(\Div Y+a\frac{Y^{n+1}}z\right)d\lambda^{(s)}
		-2\int_H\partial_\beta Y^\alpha\,d\mu^{(s)}_{\alpha\beta}=0;
	\end{equation*}
	Thus the extension gives a weighted boundary $2$-measure. Note that if $s=1/2$, then the weight term vanishes and we recover \eqref{eq:half-harmonic-model-stationarity}.
	
	\subsubsection{Nonlocal minimal interfaces}
	Let $0<\sigma<1$ and suppose $E\subset\R^n$ have locally finite fractional $\sigma$-perimeter. If $E$ is stationary for the perimeter in $D$, then $u=(\chi_E-\chi_{E^c},0):\R^n\to\mathbb S^1$ is stationary and weakly $s$-harmonic for $s=\sigma/2$; see \cite[Remark~1.5]{MPS2021}. If $v$ is its weighted harmonic extension, the associated tensor is
	\begin{equation*}
		d\mu_{\alpha\beta}
		=z^{1-\sigma}\langle\partial_\alpha v,\partial_\beta v\rangle\,dx\,dz,
		\qquad d\bar\mu=z^{1-\sigma}|Dv|^2\,dx\,dz.
	\end{equation*}
	For boundary-tangent fields $Y$ as above, by \cite[Proposition~2.15]{MPS2021} with $s=\sigma/2$, it satisfies
	\begin{equation*}
		\int_H\left(\Div Y+(1-\sigma)\frac{Y^{n+1}}z\right)d\bar\mu
		-2\int_H\partial_\beta Y^\alpha\,d\mu_{\alpha\beta}=0.
	\end{equation*}

	\subsection{Metrics on the space of Radon measures}\label{subsec:metrics}
	In this section, we discuss a standard way to impose a metric on the space of Radon measures, which can be used to characterize local weak convergence. This construction is well-known; see e.g.~\cite[Chapter 14, A metric on measures]{Mattila-1995}.

	Let $\Omega\subset\R^n$ be open. Fix a compact exhaustion $\{K_m\}_{m\geq1}$ such that
	\[
	K_m\subset\operatorname{int}K_{m+1}\Subset\Omega,
	\qquad \bigcup_{m=1}^{\infty}K_m=\Omega,
	\]
	and define
	\[
	\mathcal F_m=\left\{f\in C_c(\Omega):\supp f\subset K_{m+1},
	\|f\|_\infty\leq1,\ \Lip(f)\leq1\right\}.
	\]
	Here the Lipschitz constant is taken with respect to the Euclidean distance. For locally finite signed scalar Radon measures $\lambda,\sigma$, set
	\[
	d_m^{\rm sc}(\lambda,\sigma)
	=\sup_{f\in\mathcal F_m}\left|\int_\Omega f\,d(\lambda-\sigma)\right|
	\]
	and
	\begin{equation}\label{eq:global metric scalar case}
		d_\Omega^{\rm sc}(\lambda,\sigma)
		=\sum_{m=1}^{\infty}2^{-m}\min\{1,d_m^{\rm sc}(\lambda,\sigma)\}.
	\end{equation}
	For symmetric matrix-valued Radon measures $\lambda=(\lambda_{\alpha\beta})$ and $\sigma=(\sigma_{\alpha\beta})$ on $\Omega$, define
	\[
	d_m(\lambda,\sigma)
	=\sum_{\alpha,\beta=1}^n
	d_m^{\rm sc}(\lambda_{\alpha\beta},\sigma_{\alpha\beta})
	\]
	and
	\begin{equation}\label{eq:global-metric}
		d_\Omega(\lambda,\sigma)
		=\sum_{m=1}^{\infty}2^{-m}\min\{1,d_m(\lambda,\sigma)\}.
	\end{equation}
	When $\Omega=\R^n$, we write $d_{\mathrm{loc}}^{\rm sc}=d_{\R^n}^{\rm sc}$ and $d_{\mathrm{loc}}=d_{\R^n}$. Note that local weak convergence of matrix-valued measures always means component-wise convergence.  
	
	The following result is well-known, but for convenience of readers, we include its proof in Appendix~\ref{app:weak-metric-proof}.
	\begin{proposition}\label{prop:global-metric}
		The function $d_\Omega$ is a bounded metric on the space of symmetric positive-semidefinite matrix-valued Radon measures on $\Omega$. For measures $\lambda_i,\sigma_i,\lambda$ in this space, the following hold.
		\begin{enumerate}
			\item $d_\Omega(\lambda_i,\lambda)\to0$ if and only if $\lambda_i\weakto\lambda$ locally weakly on $\Omega$.
			\item If $d_\Omega(\lambda_i,\sigma_i)\to0$ and the components of $\lambda_i$ have locally uniformly bounded total variation, then so are the components of $\sigma_i$.
			\item If $\lambda_i\weakto\lambda$ locally weakly on $\Omega$ and $d_\Omega(\lambda_i,\sigma_i)\to0$, then $\sigma_i\weakto\lambda$ locally weakly on $\Omega$.
		\end{enumerate}
	\end{proposition}
	
	Since every scalar measure $\lambda$ can be regarded as a matrix-valued measure by setting $J\lambda=(e_1\otimes e_1)\lambda$, the following result follows immediately from Proposition \ref{prop:global-metric}.
	\begin{proposition}\label{prop: sc global-metric}
		The function $d_\Omega^{\rm sc}$ is a bounded metric on the space of nonnegative scalar Radon measures on $\Omega$. For measures $\lambda_i,\sigma_i,\lambda$ in this space, the following hold.
		\begin{enumerate}
			\item $d_\Omega^{\rm sc}(\lambda_i,\lambda)\to0$ if and only if $\lambda_i\weakto\lambda$ locally weakly on $\Omega$.
			\item If $d_\Omega^{\rm sc}(\lambda_i,\sigma_i)\to0$ and $\sup_i\lambda_i(K)<\infty$ for every compact $K\Subset\Omega$, then $\sup_i\sigma_i(K)<\infty$ for every compact $K\Subset\Omega$ as well.
			\item If $\lambda_i\weakto\lambda$ locally weakly on $\Omega$ and $d_\Omega^{\rm sc}(\lambda_i,\sigma_i)\to0$, then $\sigma_i\weakto\lambda$ locally weakly on $\Omega$.
		\end{enumerate}
	\end{proposition}
	
	
	Notice that for symmetric positive-semidefinite measures $\mu,\nu$, we have 
	\[
	d_m^{\rm sc}(\bar\mu,\bar\nu)
	\leq\sum_{\alpha=1}^n d_m^{\rm sc}(\mu_{\alpha\alpha},\nu_{\alpha\alpha})
	\leq d_m(\mu,\nu),
	\]
	and hence
	\begin{equation}\label{eq:metric-trace-contraction}
		d_\Omega^{\rm sc}(\bar\mu,\bar\nu)\leq d_\Omega(\mu,\nu).
	\end{equation}
	In particular, we obtain
	\begin{equation}\label{eq:measure convergence imply trace convergence}
		\mu_i\weakto\mu
		\quad\Longrightarrow\quad
		\bar\mu_i\weakto\bar\mu
		\quad\text{and}\quad
		d_\Omega^{\rm sc}(\bar\mu_i,\bar\mu)\longrightarrow0.
	\end{equation}
	Since both metrics characterize local weak convergence, the topology they induced does not depend on the chosen compact exhaustion.

	\subsection{Compactness for rescaling measures}\label{subsec:blowup-compactness}
	
	In this section, we  discuss the compactness properties of rescaling measures. Throughout this section, we assume $1\leq p<n$. 
	
	We first give a simple but useful lemma, which shows that local mass bounds for the trace control the total variation of every matrix component. 
	\begin{lemma}\label{lem:metric-component-bound}
		Let $\nu=(\nu_{\alpha\beta})$ be a symmetric positive-semidefinite matrix-valued Radon measure on $\Omega\subset\R^n$. Then every diagonal component $\nu_{\alpha\alpha}$ of $\nu$ is a nonnegative measure. Moreover, for each $\alpha,\beta\in\{1,\ldots,n\}$, we have
		\begin{equation}\label{eq:metric-component-bound}
			|\nu_{\alpha\beta}|
			\leq\frac12(\nu_{\alpha\alpha}+\nu_{\beta\beta})
			\leq\bar\nu,
		\end{equation}
		where $|\nu_{\alpha\beta}|$ is the total variation of $\nu_{\alpha\beta}$.
	\end{lemma}
	
	\begin{proof}
		Fix $\eta\in C_c(\Omega)$ with $\eta\geq0$. Applying positive semidefiniteness with $\phi=\sqrt\eta\,e_\gamma\in C_c(\Omega,\R^n)$ gives
		\[
		\int_\Omega\eta\,d\nu_{\gamma\gamma}\geq0,
		\]
		which implies that $\nu_{\gamma\gamma}$ is nonnegative. 
		
		If $\alpha=\beta$, then \eqref{eq:metric-component-bound} follow immediately as $|\nu_{\alpha\alpha}|=\nu_{\alpha\alpha}\leq\bar\nu$.
		
		If $\alpha\ne\beta$, then consider first $\phi_+=\sqrt\eta\,(e_\alpha+e_\beta)$, where only the $\alpha$ and $\beta$ components are nonzero and both equal $\sqrt\eta$. Thus positivity and symmetry give
		\[
		\begin{aligned}
			0&\leq\sum_{\gamma,\delta=1}^n
			\int_\Omega\phi_+^\gamma\phi_+^\delta\,d\nu_{\gamma\delta}=\int_\Omega\eta\,d\nu_{\alpha\alpha}
			+\int_\Omega\eta\,d\nu_{\alpha\beta}
			+\int_\Omega\eta\,d\nu_{\beta\alpha}
			+\int_\Omega\eta\,d\nu_{\beta\beta}\\
			&=\int_\Omega\eta\,d(\nu_{\alpha\alpha}+\nu_{\beta\beta}+2\nu_{\alpha\beta}).
		\end{aligned}
		\]
		Consider next $\phi_-=\sqrt\eta\,(e_\alpha-e_\beta)$, where the two nonzero components are $\phi_-^\alpha=\sqrt\eta$ and $\phi_-^\beta=-\sqrt\eta$. Then
		\[
		\begin{aligned}
			0&\leq\sum_{\gamma,\delta=1}^n
			\int_\Omega\phi_-^\gamma\phi_-^\delta\,d\nu_{\gamma\delta}=\int_\Omega\eta\,d\nu_{\alpha\alpha}
			-\int_\Omega\eta\,d\nu_{\alpha\beta}
			-\int_\Omega\eta\,d\nu_{\beta\alpha}
			+\int_\Omega\eta\,d\nu_{\beta\beta}\\
			&=\int_\Omega\eta\,d(\nu_{\alpha\alpha}+\nu_{\beta\beta}-2\nu_{\alpha\beta}).
		\end{aligned}
		\]
		Since $\eta\geq0$ was arbitrary, these two inequalities imply
		\[
		\nu_{\alpha\alpha}+\nu_{\beta\beta}\pm2\nu_{\alpha\beta}\geq0.
		\]
		For $\rho=\frac12(\nu_{\alpha\alpha}+\nu_{\beta\beta})$, the above estimate gives 
		$-\rho\leq\nu_{\alpha\beta}\leq\rho$. In particular,
		$|\nu_{\alpha\beta}(A)|\leq\rho(A)$ for every relatively compact Borel set $A\subset\Omega$. A standard approximation argument then gives \eqref{eq:metric-component-bound}.
		%
	\end{proof}

	As standard application of Lemma \ref{lem:metric-component-bound}, we obtain the following local compactness result. For completeness, we present the simple proof in  Appendix~\ref{app:compactness-proof}.
	
	\begin{lemma}\label{lemma:compactness os statinoary measures}
		Let $\Omega\subset\R^n$ be open and let $\mu_i=(\mu_{i,\alpha\beta})$ be symmetric positive-semidefinite matrix-valued Radon measures on $\Omega$ satisfying
		\[
		\sup_i\bar\mu_i(K)<\infty
		\qquad\text{for every compact }K\Subset\Omega.
		\]
		Then a subsequence $\{\mu_{i_j}\}$ of $\{\mu_i\}$ converges locally weakly to a symmetric positive-semidefinite matrix-valued Radon measure $\mu$ on $\Omega$ and $\bar\mu_{i_j}\weakto\bar\mu$. If $\mu_i\in\mathcal S_p(\Omega)$, then $\mu\in\mathcal S_p(\Omega)$. If, in addition, $\mu_i\in\A_p(\Omega)$ for a fixed admissible class, then $\mu\in\A_p(\Omega)$.
	\end{lemma}
	
	A simple modification of the proof of Lemma \ref{lemma:compactness os statinoary measures} gives the following local compactness result for measures defined on different domains.
	\begin{remark}\label{rem:varying-domain-compactness}
		Let $\Omega,\Omega_i\subset\R^n$ be open and let $\mu_i$ be a symmetric positive-semidefinite matrix-valued Radon measure on $\Omega_i$. Suppose that, for every compact $K\Subset\Omega$, there are $i_K\in\mathbb N$ and $C_K<\infty$ such that
		\[
		K\subset\Omega_i,\qquad \bar\mu_i(K)\leq C_K
		\qquad\text{for all }i\geq i_K.
		\]
		Then there exist a subsequence $\{\mu_{i_j}\}$ and a symmetric positive-semidefinite matrix-valued Radon measure $\mu$ on $\Omega$ such that
		\[
		\mu_{i_j}\weakto\mu,
		\qquad \bar\mu_{i_j}\weakto\bar\mu
		\qquad\text{locally weakly on }\Omega.
		\]
		If in addition $\mu_i\in\mathcal S_p(\Omega_i)$ for every $i$, then $\mu\in\mathcal S_p(\Omega)$.
		
		Indeed, choose the exhaustion $K_m$ and cutoffs $\chi_m$ as in the proof of Lemma~\ref{lemma:compactness os statinoary measures}. For each fixed $m$, the measures $\chi_m\mu_i$  have uniformly bounded (component-wise) total variation for all sufficiently large $i$, by Lemma~\ref{lem:metric-component-bound}. The proof of Lemma~\ref{lemma:compactness os statinoary measures} gives the limit $\mu$ and the associated trace convergence. Since the support of each fixed test function is contained in $\Omega_i$ for large $i$, the quadratic-form bound and stationarity pass to the limit exactly as in the proof of Lemma~\ref{lemma:compactness os statinoary measures}.
	\end{remark}
	
	For $x\in\Omega$ and $r>0$, recall for each $A\subset \Omega_{x,r}=r^{-1}(\Omega-x)$, we have  
	\[
	\mu_{x,r}(A)=r^{p-n}\mu(x+rA),\qquad
	\bar\mu_{x,r}(A)=r^{p-n}\bar\mu(x+rA).
	\]
	Moreover, it holds 
	\begin{equation}\label{eq:trace-rescale}
		\operatorname{tr}(\mu_{x,r})=(\operatorname{tr}\mu)_{x,r}=\bar\mu_{x,r}.
	\end{equation}
	If $\mu\in\mathcal S_p(\Omega)$, then $\mu_{x,r}\in\mathcal S_p(\Omega_{x,r})$. Indeed, symmetry, positivity and the quadratic-form bound are preserved by rescaling. Given $X\in C_c^1(\Omega_{x,r},\R^n)$, set $X_r(z)=X((z-x)/r)$. A change of variables gives
	\[
	\begin{aligned}
		&\int_{\Omega_{x,r}}\operatorname{div}X\,d\bar\mu_{x,r}
		-p\int_{\Omega_{x,r}}\partial_\beta X^\alpha\,d(\mu_{x,r})_{\alpha\beta}\\
		&\qquad=r^{p-n+1}\left[
		\int_\Omega\operatorname{div}X_r\,d\bar\mu
		-p\int_\Omega\partial_\beta X_r^\alpha\,d\mu_{\alpha\beta}\right]=0.
	\end{aligned}
	\]
	
	Next, we recall the monotonicity formula of Moser~\cite{M2003}. Write
	\[
	\theta_\mu(x,r)=r^{p-n}\bar\mu(B_r(x)).
	\]
	
	\begin{proposition}[Monotonicity formula]\label{prop:mono-formula}
		Let $\mu\in\mathcal S_p(\Omega)$. If $\overline{B_s(x_0)}\subset\Omega$ and $0<r<s$, then
		\begin{equation*}
			\theta_\mu(x_0,s)-\theta_\mu(x_0,r)
			=p\int_{B_s(x_0)\setminus B_r(x_0)}
			\frac{(z-x_0)^\alpha(z-x_0)^\beta}{|z-x_0|^{n-p+2}}
			\,d\mu_{\alpha\beta}(z)\geq0.
		\end{equation*}
		In particular, for every $x\in\Omega$, the  limit
		\[
		\theta_\mu(x,0):=\lim_{r\downarrow0}\theta_\mu(x,r)
		\]
		exists and is nonnegative.
	\end{proposition}

	As an immediate consequence of the monotonicity formula and Remark~\ref{rem:varying-domain-compactness} above, we obtain the local compactness of rescaling measures. 
	\begin{lemma}\label{lemma:monotonicity-verification}
		Let $\mu\in\mathcal S_p(\Omega)$, $x\in\Omega$, and $\overline{B_\rho(x)}\subset\Omega$. If $r_i\downarrow0$, then for every $R>0$ and all sufficiently large $i$,
		\begin{equation*}
			\bar\mu_{x,r_i}(B_R(0))
			\leq R^{n-p}\theta_\mu(x,\rho).
		\end{equation*}
		Consequently, a subsequence of $\mu_{x,r_i}$ converges locally weakly on $\R^n$ to some $\mu\in \mathcal S_p(\R^n)$.
	\end{lemma}
	
	\begin{proof}
		For sufficiently large $i$, $Rr_i\leq\rho$ and Proposition~\ref{prop:mono-formula} gives
		\[
		\bar\mu_{x,r_i}(B_R(0))
		=r_i^{p-n}\bar\mu(B_{Rr_i}(x))
		=R^{n-p}\theta_\mu(x,Rr_i)
		\leq R^{n-p}\theta_\mu(x,\rho).
		\]
		Since every compact $K\subset \R^n$ belongs to $\Omega_{x,r_i}$ for all large $i$,  the above estimate provides a uniform mass bound on $\bar\mu_{x,r_i}(K)$. Since each rescaled measure is stationary on the corresponding rescaled domain. Remark~\ref{rem:varying-domain-compactness}  implies that a locally weakly convergent subsequence converges to some $\mu\in \mathcal{S}_p(\R^n)$. The proof is thus complete. 
	\end{proof}
	
	\begin{definition}[Tangent measure]\label{def:tangent measure}
		Let $\mu$ be a scalar or matrix-valued Radon measure on an open set $\Omega\subset\R^n$ and  $x\in\Omega$. A Radon measure $\nu$ on $\R^n$ is called a \emph{tangent measure of $\mu$ at $x$} if there exists a sequence $r_i\downarrow0$ such that
		\[
		\mu_{x,r_i}\weakto\nu
		\qquad\text{locally weakly on }\R^n.
		\]
		We write $\operatorname{Tan}(\mu,x)$ for the collection of all tangent measures of $\mu$ at $x$.
	\end{definition}
	
	By Lemma~\ref{lemma:monotonicity-verification}, for each $x\in\Omega$ and $\mu\in\mathcal S_p(\Omega)$, $\operatorname{Tan}(\mu,x)$ is nonempty.
	
	The following lemma gives a useful characterization of $\Tan(\bar{\mu},x)$.
	\begin{lemma}\label{lem:tangent-lift}
		Let $\mu$ be a symmetric positive-semidefinite matrix-valued Radon measure on $\Omega$ and  $x\in\Omega$. Then
		\[
		\operatorname{Tan}(\bar\mu,x)
		=\bigl\{\operatorname{tr}\nu:\nu\in\operatorname{Tan}(\mu,x)\bigr\}.
		\]
		More precisely, if $r_i\downarrow0$ and $\bar\mu_{x,r_i}\weakto\lambda$, then a subsequence $\mu_{x,r_{i_j}}$ of $\mu_{x,r_i}$ satisfies $\mu_{x,r_{i_j}}\weakto\nu$ with $\operatorname{tr}\nu=\lambda$. If $\mu\in\mathcal S_p(\Omega)$, then every tangent measure $\nu$ of $\mu$ belongs to $\mathcal S_p(\R^n)$.
	\end{lemma}
	
	\begin{proof}
		Set $\tr\Tan(\mu,x)=\bigl\{\operatorname{tr}\nu:\nu\in\operatorname{Tan}(\mu,x)\bigr\}$. We first show $\Tan(\bar\mu,x)\supset \tr\Tan(\mu,x)$. Take any $\tr(\nu)\in \tr\Tan(\mu,x)$. Then for some $r_i\downarrow 0$, $\mu_{x,r_i}\weakto\nu$. It follows from \eqref{eq:trace-rescale} and \eqref{eq:measure convergence imply trace convergence} that
		\[
		\bar\mu_{x,r_i}=\operatorname{tr}(\mu_{x,r_i})
		\weakto\operatorname{tr}\nu.
		\]
		This implies $\tr(\nu)\in \Tan(\bar\mu,x)$. 
		
		Next, we show the reverse inclusion $\Tan(\bar\mu,x)\subset \tr\Tan(\mu,x)$. Take any $\lambda\in \Tan(\bar\mu,x)$. Then for some $r_i\downarrow 0$, $\bar\mu_{x,r_i}\weakto\lambda$. For any compact $K\subset\R^n$, choose $\chi\in C_c(\R^n)$ with $0\leq\chi\leq1$ and $\chi=1$ on $K$. Note that for all sufficiently large $i$, $\supp(\chi)\subset \Omega_{x,r_i}$ and so
		\[
		\bar\mu_{x,r_i}(K)
		\leq\int\chi\,d\bar\mu_{x,r_i}
		\longrightarrow\int\chi\,d\lambda<\infty.
		\]
		Thus the traces have locally uniformly bounded mass. Remark~\ref{rem:varying-domain-compactness} then gives a subsequence $ \mu_{x,r_{i_j}}$ such that
		\[
		\mu_{x,r_{i_j}}\weakto\nu
		\qquad\text{locally weakly on }\R^n.
		\]
		Moreover, $\bar{\mu}_{x,r_{i_j}}$ converges to $\operatorname{tr}\nu$ locally weakly on $\R^n$. By uniqueness, we have $\operatorname{tr}\nu=\lambda$. If $\mu$ is stationary, then Remark~\ref{rem:varying-domain-compactness} gives $\nu\in\mathcal S_p(\R^n)$.
	\end{proof}

	\section[Quantitative analysis of Sp]{Quantitative analysis of $\mathcal{S}_p(\Omega)$}
    \label{sec:Quantitative analysis}
	In this section, we develop the necessary quantitative analysis for stationary measures.

	\subsection{Quantitative symmetry}\label{subsec:quantitative-symmetry}
	
	Given a Radon measure $\mu$ on $Y$ and a homeomorphism $f\colon X\to Y$ between open subsets of $\R^n$, the pullback measure $f^\ast\mu$ on $X$ is defined as
	\begin{equation}\label{eq:def for pullback measure I}
		f^\ast\mu(A):=\mu(f(A)),
	\end{equation}
	for any Borel set $A\subset X$. Equivalently, for any $\varphi\in C_c(X)$, it holds
	\begin{equation}\label{eq:def for pullback measure II}
		\int_{X}\varphi(x)d(f^\ast\mu)(x)=\int_{Y}\varphi(f^{-1}(y))d\mu(y). 
	\end{equation}
	
	For each $y\in \R^n$ and $r>0$, the rescaling map $R_{y,r}\colon \R^n\to \R^n$ is defined as
	\begin{equation}\label{eq:def for scale map}
		R_{y,r}(x):=rx+(1-r)y.
	\end{equation}
	For each $v\in \R^n$, the translation map $T_v\colon \R^n\to\R^n$ is defined as
	\begin{equation}\label{eq:def for translation map}
		T_v(x):=x+v.
	\end{equation}
	Since $R_{y,r}\colon \R^n\to \R^n$ and $T_v\colon \R^n\to \R^n$ are homeomorphisms, \eqref{eq:def for pullback measure I} gives
	\begin{equation}\label{eq:pullback for R yr simple form}
		R^*_{y,r}\mu(A)=\mu(R_{y,r}(A))=\mu(rA+(1-r)y)
	\end{equation}
	and
	\begin{equation}\label{eq:pullback for T v simple form}
		T^*_v\mu(A)=\mu(T_v(A))=\mu(A+v).
	\end{equation}
	Moverover, \eqref{eq:def for pullback measure II} implies that for any Borel set $A\subset \R^n$ and any $\phi\in C_c(A)$, we have
	\begin{equation}\label{eq:pullback for R yr}
		\int_A\phi(x)d(R^*_{y,r}\mu)(x)=\int_{rA+(1-r)y}\phi\left(\frac{z-y}{r}+y\right)d\mu(z)	
	\end{equation}
	and
	\begin{equation*}
		\int_A\phi(x)d(T^*_v\mu)(x)=\int_{A+v}\phi(z-v)d\mu(z).
	\end{equation*}
	
	%
	
	We first introduce the definition of global symmetry.
	\begin{definition}[Global symmetry]\label{def:symmetric of measures}
		Let $\mu$ be a scalar or matrix-valued Radon measure on $\R^n$, $y\in\R^n$ and  $k\in\{0,\ldots,n\}$. We say that $\mu$ is \emph{$k$-symmetric at $y$} if
		\begin{enumerate}
			\item for any $r>0$, $R_{y,r}^*\mu=r^{n-p}\mu$;
			\item there exists a $k$-dimensional subspace $V_k$ of $\R^n$, such that 
			$$T^*_v\mu=\mu\qquad \text{for all } v\in V_k.$$
		\end{enumerate}
		To emphasize the space $V_k$, we also say that \emph{$\mu$ is $k$-symmetric at $y$ with respect to $V_k$}. Moreover, $\mu$ is called \emph{$k$-symmetric} if it is $k$-symmetric at $0$.
	\end{definition}
	
	Next, we introduce the local symmetry. 
	\begin{definition}[Local symmetry]\label{def:symmetric of measures on ball}
		Let $D\subset\R^n$ be convex and open, $\mu$ be a scalar or matrix-valued Radon measure on $D$, $y\in\R^n$ and  $k\in\{0,\ldots,n\}$. We say that $\mu$ is \emph{$k$-symmetric at $y$ on $D$} if
		\begin{enumerate}
			\item for any $r>0$, $R_{y,r}^*\mu\big|_{D\cap R_{y,r}^{-1}(D)}
			=r^{n-p}\mu\big|_{D\cap R_{y,r}^{-1}(D)}$;
			\item there exists a $k$-dimensional subspace $V_k$ of $\R^n$, such that for all $v\in V_k$, it holds,
			$$T_v^*\mu\big|_{D\cap(D-v)}=\mu\big|_{D\cap(D-v)}.$$
	\end{enumerate}
	To emphasize the space $V_k$, we also say that \emph{$\mu$ is $k$-symmetric at $y$ on $D$ with respect to $V_k$}. We say that $\mu$ is \emph{$k$-symmetric on $B_r(x)$} if it is $k$-symmetric at $x$ on $B_r(x)$.
\end{definition}

Equivalently, the local symmetry in Definition \ref{def:symmetric of measures on ball} requires that 
\begin{itemize}
	\item  for all  Borel subsets $A$ and $R_{y,r}(A)$ of $D$, $\mu(R_{y,r}(A))=r^{n-p}\mu(A)$;
	
	\item  for all  Borel subsets $A$ and $A+v$ of $D$, $\mu(A+v)=\mu(A)$. 
\end{itemize}

\begin{definition}[Trace symmetry]\label{def:trace-sym}
	Let $\mu$ be a symmetric positive-semidefinite matrix-valued Radon measure on $\R^n$, $y\in\R^n$ and  $k\in\{0,\ldots,n\}$. We say that $\mu$ is \emph{trace $k$-symmetric at $y$} if $\bar\mu$ is $k$-symmetric at $y$. To emphasize the space $V_k$, we also say that $\bar\mu$ is trace $k$-symmetric at $y$ with respect to $V_k$. Moreover, $\mu$ is called \emph{trace $k$-symmetric} if it is trace $k$-symmetric at $0$.
	
	Fix a convex open set $D\subset \R^n$ and $y\in \R^n$. We say that $\mu$ is \emph{trace $k$-symmetric at $y$ on $D$} if $\bar\mu$ is $k$-symmetric at $y$ on $D$.
	Moreover, $\mu$ is called trace $k$-symmetric on a ball $B_R(x)$ if it is trace $k$-symmetric at $x$ on $B_R(x)$.
	
\end{definition}

The next lemma shows that we may characterize the $k$-symmetry of a Radon measure via that of the associated rescaling Radon measure. 
\begin{lemma}\label{lemma:equivalence of def for k-symmetric Radon measure}
	Let $V\subset\R^n$ be a $k$-dimensional linear subspace for $k\in\{0,\ldots,n\}$ and $y\in\R^n$. A scalar or matrix-valued Radon measure $\mu$ on $\R^n$ is $k$-symmetric at $y$ with respect to $V$ if and only if
	\begin{enumerate}
		\item for any $r>0$, $\mu_{y,r}=\mu_{y,1}$;
		\item for any $v\in V$, $\mu_{v,1}=\mu$.
	\end{enumerate}
	Similarly, $\mu$ is $k$-symmetric at $y$ on a convex open set $D$ with respect to $V$ if and only if 
	\begin{enumerate}
		\item for any $r>0$, $\mu_{y,r}\big|_{E_r}=\mu_{y,1}\big|_{E_r}$, where $E_r=(D-y)\cap r^{-1}(D-y)$;
		\item for any $v\in V$, $\mu_{v,1}\big|_{D\cap(D-v)}=\mu\big|_{D\cap(D-v)}$.
	\end{enumerate} 
\end{lemma}

\begin{proof}
	For any $r>0$ and Borel set $A\subset \R^n$, we have
	\begin{equation}\label{eq:formula for pullback via R yr and mu y,r}
		R_{y,r}^*\mu(A+y)\stackrel{\eqref{eq:pullback for R yr simple form}}{=}\mu(r(A+y-y)+y)\stackrel{\eqref{eq:def for rescaling Radon measure}}{=}r^{n-p}\mu_{y,r}(A).
	\end{equation}
	Thus 
	$$R_{y,r}^*\mu(A+y)=r^{n-p}\mu(A+y) \iff \mu_{y,r}(A)=\mu(A+y)\stackrel{\eqref{eq:def for rescaling Radon measure}}{=}\mu_{y,1}(A).$$ Since $A$ is arbitrary,  the preceding equivalence implies that 
	$$R_{y,r}^*\mu=r^{n-p}\mu \iff \mu_{y,r}=\mu_{y,1}.$$  Since $T_v^*\mu(A)\stackrel{\eqref{eq:pullback for T v simple form}}{=}\mu(A+v)\stackrel{\eqref{eq:def for rescaling Radon measure}}{=}\mu_{v,1}(A)$, we have 
	$$T_v^*\mu=\mu \iff \mu_{v,1}=\mu.$$ 
	This proves the first assertion. 
	
	Next, we show the second assertion. For any $r>0$, $A\subset \R^n$, we have 
	\[
	\begin{aligned}
		R_{y,r}^*\mu\big|_{D\cap R_{y,r}^{-1}D}&(A)=R_{y,r}^*\mu(A\cap D\cap R_{y,r}^{-1}D)\stackrel{\eqref{eq:formula for pullback via R yr and mu y,r}}{=}r^{n-p}\mu_{y,r}\left(A\cap D\cap \frac{D-(1-r)y}{r}-y\right)\\
		&=r^{n-p}\mu_{y,r}\left((A-y)\cap (D-y)\cap \frac{D-y}{r}\right)=r^{n-p}\mu_{y,r}\big|_{E_r}(A-y),\\
		\mu\big|_{D\cap R_{y,r}^{-1}D}(A)&=\mu\left(A\cap D\cap R_{y,r}^{-1}D)=\mu((A-y)\cap (D\cap R_{y,r}^{-1}D)-y)+y\right)\\
		&=\mu_{y,1}\left((A-y)\cap (D-y)\cap \frac{D-y}{r}\right)=\mu_{y,1}\big|_{E_r}(A-y).
	\end{aligned}
	\]
	Since $A$ is arbitrary, it follows from the above that 
	$$R_{y,r}^*\mu\big|_{D\cap R_{y,r}^{-1}D}=r^{n-p}\mu\big|_{D\cap R_{y,r}^{-1}D} \iff \mu_{y,r}\big|_{E_r}=\mu_{y,1}\big|_{E_r}.$$  
	Since $T_v^*\mu=\mu_{v,1}$, we have 
	$$T^*_v(\mu)\big|_{D\cap(D-v)}=\mu\big|_{D\cap(D-v)}\iff (\mu)_{v,1}\big|_{D\cap(D-v)}=\mu\big|_{D\cap(D-v)}.$$
	This completes the proof of second assertion. 
\end{proof}

Next, we shall introduce the definition of quantitative symmetry. Recall the metrics $d_{B_1}$ and $d_{B_1}^{\rm sc}$ from \eqref{eq:global-metric} and \eqref{eq:global metric scalar case}. 

\begin{definition}[Quantitative symmetry]\label{def:quant-symmetry}
	Let $\mu\in\mathcal U(\Omega)$, $B_r(x)\subset\Omega$, $\varepsilon>0$ and  $k\in\{0,\ldots,n\}$. We say that $\mu$ is \emph{$(k,\varepsilon)$-symmetric on $B_r(x)$} if there exists $\widetilde\mu\in\mathcal U(\R^n)$, which is $k$-symmetric on $B_1(0)$, such that
	\[
	d_{B_1}(\mu_{x,r},\widetilde\mu)<\varepsilon.
	\]
	We also say that the ball $B_r(x)$ is $(k,\varepsilon)$-symmetric for $\mu$.
\end{definition}

\begin{definition}[Quantitative trace symmetry]\label{def:quant-sym trace}
	Let $\mu\in\mathcal U(\Omega)$, $B_r(x)\subset\Omega$, $\varepsilon>0$ and  $k\in\{0,\ldots,n\}$. We say that $\mu$ is \emph{trace $(k,\varepsilon)$-symmetric on $B_r(x)$} if there exists a nonnegative scalar Radon measure $\sigma$ on $\R^n$, which is $k$-symmetric on $B_1(0)$, such that
	\[
	d_{B_1}^{\rm sc}(\bar\mu_{x,r},\sigma)<\varepsilon.
	\]
\end{definition}

It is clear from the definitions that if $\mu$ is $(k,\varepsilon)$-symmetric, then it is also trace $(k,\varepsilon)$-symmetric. Indeed, the claim follows by taking $\sigma=\operatorname{tr}\widetilde\mu$ and then using \eqref{eq:trace-rescale} and \eqref{eq:metric-trace-contraction}.

The next lemma provides a useful link between  symmetry/quantitative symmmtry of a Radon measure and its rescaling.  
\begin{lemma}\label{lem: B1 and Bx,r symm equiv}
	Let $\mu$ be a scalar or matrix-valued Radon measure on $\Omega$. Fix $x\in\R^n$, $r>0$ and $k\in\{0,\ldots,n\}$. Then $\mu$ is $k$-symmetric at $y$ on a convex open set $D\subset\Omega$ with respect to $V$ if and only if $\mu_{x,r}$ is $k$-symmetric at $(y-x)/r$ on $r^{-1}(D-x)$ with respect to $V$. In particular, we have
	\begin{enumerate}
		\item If $D=\R^n$, then $\mu$ is $k$-symmetric at $x$ if and only if $\mu_{x,1}$ is $k$-symmetric at $0$.
		\item If $D=B_r(x)$, then $\mu$ is $k$-symmetric on $B_r(x)$ if and only if $\mu_{x,r}$ is $k$-symmetric on $B_1(0)$.
		\item If $\mu\in\mathcal U(\Omega)$, then for every $B_s(a)\subset\Omega_{x,r}$,  $\mu_{x,r}$ is $(k,\varepsilon)$-symmetric on $B_s(a)$ if and only if $\mu$ is $(k,\varepsilon)$-symmetric on $B_{rs}(x+ra)$.
	\end{enumerate}
	In particular, if $B_r(x)\subset\Omega$, then $\mu$ is $(k,\varepsilon)$-symmetric on $B_r(x)$ if and only if $\mu_{x,r}$ is $(k,\varepsilon)$-symmetric on $B_1(0)$.
\end{lemma}

\begin{proof}
	
	Write $\nu=\mu_{x,r}$, $F(z)=x+rz$, $D'=F^{-1}(D)=r^{-1}(D-x)$ and $b=F^{-1}(y)=\frac{y-x}{r}$. Then $D'$ is convex and open and $F$ is a homeomorphism from $D'$ onto $D$. By the definition of rescaling, we have
	\[
	\nu(A)=r^{p-n}\mu(F(A)),\qquad
	\mu(B)=r^{n-p}\nu(F^{-1}(B)).
	\]
	
	For every $t>0$ and $z,v\in\R^n$, direct calculation gives
	\begin{equation}\label{eq:key for FR and RF}
		\begin{aligned}
			F(R_{b,t}(z))
			&=x+r\bigl(b+t(z-b)\bigr)
			=y+t\bigl(F(z)-y\bigr)=R_{y,t}(F(z)),\\
			F(T_v(z))&=x+r(z+v)=F(z)+rv=T_{rv}(F(z)).
		\end{aligned}
	\end{equation}
	Set
	\[
	E_t'=D'\cap R_{b,t}^{-1}(D'),\qquad
	E_t=D\cap R_{y,t}^{-1}(D).
	\]
	Then $F(E_t')=E_t$. 
	Similarly, we have 
	\[
	F\bigl(D'\cap(D'-v)\bigr)=D\cap(D-rv).
	\]
	
	Suppose first that $\mu$ is $k$-symmetric at $y$ on $D$ with subspace $V$. For $t>0$ and  Borel $A\subset E_t'$, we have 
	\[
	\begin{aligned}
		\nu(R_{b,t}(A))
		&=r^{p-n}\mu(F(R_{b,t}(A)))
		\stackrel{\eqref{eq:key for FR and RF}}{=}r^{p-n}\mu(R_{y,t}(F(A)))\\
		&=r^{p-n}t^{n-p}\mu(F(A))=t^{n-p}\nu(A).
	\end{aligned}
	\]
	Consequently, we obtain $R_{b,t}^*\nu|_{E_t'}=t^{n-p}\nu|_{E_t'}$. If $v\in V$ and $A$ is a Borel subset of $D'\cap(D'-v)$, then $rv\in V$ and
	\[
	\nu(A+v)=r^{p-n}\mu(F(A)+rv)
	=r^{p-n}\mu(F(A))=\nu(A).
	\]
	This means precisely that $\nu$ is $k$-symmetric at $b$ on $D'$ with respect to the same plane $V$.
	
	Conversely, suppose that $\nu$ is $k$-symmetric at $b$ on $D'$ with respect to $V$. Given $t>0$ and Borel $B\subset E_t$, set $A=F^{-1}(B)\subset E_t'$. Then
	\[
	\mu(R_{y,t}(B))
	=r^{n-p}\nu(R_{b,t}(A))
	=r^{n-p}t^{n-p}\nu(A)=t^{n-p}\mu(B).
	\]
	Fix any $w\in V$ and Borel $B\subset D\cap(D-w)$. Since $V$ is a linear subspace, $v=w/r\in V$, and $A=F^{-1}(B)$ lies in $D'\cap(D'-v)$. Hence
	\[
	\mu(B+w)=r^{n-p}\nu(A+w/r)
	=r^{n-p}\nu(A)=\mu(B).
	\]
	This means precisely that $\mu$ is $k$-symmetric at $y$ on $D$ with plane $V$.   
	
	Taking $D=\R^n$, $y=x$ and $r=1$ proves \textup{(1)}. Taking $y=x$ and $D=B_r(x)$ proves \textup{(2)}.

	Suppose now that $\mu\in\mathcal U(\Omega)$. Then $\nu\in\mathcal U(\Omega_{x,r})$. Since $F$ maps $B_s(a)$ onto $B_{rs}(x+ra)$, the ball inclusion in \textup{(3)} is equivalent to $B_{rs}(x+ra)\subset\Omega$. Since
	\[
	(\Omega_{x,r})_{a,s}
	=\{z:x+r(a+sz)\in\Omega\}
	=\Omega_{x+ra,rs},
	\]
	for every Borel set $A$, we have 
	\begin{equation}\label{eq:rescaling-composition}
		\begin{aligned}
			(\mu_{x,r})_{a,s}(A)
			&=s^{p-n}\mu_{x,r}(a+sA)=s^{p-n}r^{p-n}\mu(x+r(a+sA))\\
			&=(rs)^{p-n}\mu\bigl(x+ra+rsA\bigr)
			=\mu_{x+ra,rs}(A).
		\end{aligned}
	\end{equation}
	In particular, these measures have identical restrictions to $B_1(0)$.
	
	By Definition~\ref{def:quant-symmetry}, $(k,\varepsilon)$-symmetry of $\nu$ on $B_s(a)$ means that there exists $\widetilde\mu\in\mathcal U(\R^n)$, $k$-symmetric on $B_1(0)$, with
	\[
	d_{B_1}(\nu_{a,s},\widetilde\mu)<\varepsilon.
	\]
	On the other hand, \eqref{eq:rescaling-composition} gives
	\[
	d_{B_1}(\nu_{a,s},\widetilde\mu)
	=d_{B_1}(\mu_{x+ra,rs},\widetilde\mu).
	\]
	But the right quantity above exactly measures the quantitative symmetry of $\mu$ on $B_{rs}(x+ra)$. This proves \textup{(3)}. 
	
	Finally, taking $a=0$ and $s=1$ gives the last assertion. The proof is thus complete. 
\end{proof}

The same conclusion holds for trace symmetry as well. 
\begin{lemma}\label{lem: trace B1 and Bx,r symm equiv}
	All the assertions of Lemma~\ref{lem: B1 and Bx,r symm equiv} hold for trace symmetry when $\mu\in\mathcal U(\Omega)$. In particular, we have 
	\begin{enumerate}
		\item For $\Omega=\R^n$, $\mu$ is trace $k$-symmetric at $x$ if and only if $\mu_{x,1}$ is trace $k$-symmetric at $0$.
		\item For $B_r(x)\subset\Omega$, $\mu$ is trace $k$-symmetric on $B_r(x)$ if and only if $\mu_{x,r}$ is trace $k$-symmetric on $B_1(0)$.
		\item For $B_s(a)\subset\Omega_{x,r}$, $\mu_{x,r}$ is trace $(k,\varepsilon)$-symmetric on $B_s(a)$ if and only if $\mu$ is trace $(k,\varepsilon)$-symmetric on $B_{rs}(x+ra)$.
	\end{enumerate}
\end{lemma}

\begin{proof}
	Set $\lambda=\bar\mu=\operatorname{tr}\mu$ and $\nu=\mu_{x,r}$. Since $\mu\in\mathcal U(\Omega)$, $\lambda$ is a nonnegative scalar Radon measure. 
	
	Let $D\subset\Omega$ be convex and open, set $D'=r^{-1}(D-x)$ and $b=(y-x)/r$, and fix a linear $k$-plane $V$. Definition~\ref{def:trace-sym} and  Lemma~\ref{lem: B1 and Bx,r symm equiv} imply
	\[
	\begin{aligned}
		&\mu\text{ is trace }k\text{-symmetric at }y\text{ on }D\text{ with plane }V\\
		&\quad\Longleftrightarrow\quad
		\lambda\text{ is }k\text{-symmetric at }y\text{ on }D\text{ with plane }V\\
		&\quad\Longleftrightarrow\quad
		\lambda_{x,r}\text{ is }k\text{-symmetric at }b\text{ on }D'\text{ with plane }V\\
		&\quad\Longleftrightarrow\quad
		\nu\text{ is trace }k\text{-symmetric at }b\text{ on }D'\text{ with plane }V.
	\end{aligned}
	\]
	Taking $D=\R^n$, $y=x$, and $r=1$ gives \textup{(1)}. Taking $D=B_r(x)$ and $y=x$ gives \textup{(2)}.
	
	Suppose $B_s(a)\subset\Omega_{x,r}$. As shown in the preceding proof, this is equivalent to $B_{rs}(x+ra)\subset\Omega$ and both normalized measures are defined on $B_1(0)$.  Thus we have 
	\[
	\operatorname{tr}(\nu_{a,s})
	\stackrel{\eqref{eq:trace-rescale}}{=}(\operatorname{tr}\nu)_{a,s}
	=(\lambda_{x,r})_{a,s}
	\stackrel{\eqref{eq:rescaling-composition}}{=}\lambda_{x+ra,rs}
	\stackrel{\eqref{eq:trace-rescale}}{=}\operatorname{tr}(\mu_{x+ra,rs}).
	\]
	Consequently, for every nonnegative scalar Radon measure $\sigma$ on $\R^n$ that is $k$-symmetric on $B_1(0)$, we have 
	\[
	d_{B_1}^{\rm sc}\bigl(\operatorname{tr}(\nu_{a,s}),\sigma\bigr)
	=d_{B_1}^{\rm sc}\bigl(\lambda_{x+ra,rs},\sigma\bigr).
	\]
	This proves \textup{(3)}. Taking $a=0$ and $s=1$ gives the final assertion.
\end{proof}

We shall need an elementary real analysis lemma. The proof is left as an exercise. 
\begin{lemma}\label{lem:varying-tests}
	Let $\Omega,\Omega_i\subset\R^n$ be open, with every compact subset of $\Omega$ contained in $\Omega_i$ for all sufficiently large $i$. Let $\lambda_i$ be signed scalar or matrix-valued Radon measures on $\Omega_i$, and suppose that $\lambda_i\weakto\lambda$ locally weakly on $\Omega$. Let $f_i,f\in C_c(\Omega)$ have supports contained in one compact set $K\Subset\Omega$, and suppose that $\|f_i-f\|_\infty\to0$. Then
	\[
	\int_{\Omega_i} f_i\,d\lambda_i
	\xrightarrow{i\to\infty}\int_\Omega f\,d\lambda.
	\]
\end{lemma}

Next, we prove that symmetry is preserved under natural convergence. 
\begin{lemma}\label{lem:symm compactness}
	Suppose $x_i\to x$ in $\R^n$ and  $V_i\to V$ in the Grassmannian of $k$-dimensional linear subspaces.
	\begin{enumerate}
		\item Suppose that $\mu_i\weakto\mu$ locally weakly as signed scalar or matrix-valued Radon measures on $\R^n$. If $\mu_i$ is $k$-symmetric at $x_i$ with respect to $V_i$, then $\mu$ is $k$-symmetric at $x$ with respect to $V$.
		\item Fix $R>0$,  $a_i\to a$, and set $D_i=B_R(a_i)$ and $D=B_R(a)$. Suppose that $\mu_i$ is defined on $D_i$, that $\mu_i\weakto\mu$ locally weakly on $D$, and that $\mu_i$ is $k$-symmetric at $x_i$ on $D_i$ with respect to $V_i$. Then $\mu$ is $k$-symmetric at $x$ on $D$ with respect to $V$.
	\end{enumerate}
\end{lemma}

\begin{proof}
	\textup{(1)}. Fix $t>0$ and $f\in C_c(\R^n)$. Homogeneity of $\mu_i$ gives
	\begin{equation*}
		\int f\left(x_i+\frac{z-x_i}{t}\right)\,d\mu_i(z)
		=t^{n-p}\int f\,d\mu_i.
	\end{equation*}
	Since $x_i\to x$, $f\left(x_i+\frac{z-x_i}{t}\right)$ converge uniformly to $f\circ R_{x,t}^{-1}$ and have a common compact support. Taking $i\to \infty$, Lemma~\ref{lem:varying-tests} gives
	\[
	\int f\circ R_{x,t}^{-1}\,d\mu
	=t^{n-p}\int f\,d\mu.
	\]
	Thus $R_{x,t}^*\mu=t^{n-p}\mu$ for every $t>0$.
	
	For $v\in V$, let $v_i=\pi_{V_i}v$ be the orthogonal projection of $v$ onto $V_i$. Then $v_i\to v$. Translation invariance of $\mu_i$ implies
	\begin{equation*}
		\int f(z-v_i)\,d\mu_i(z)=\int f(z)\,d\mu_i(z).
	\end{equation*}
	By Lemma~\ref{lem:varying-tests}, $\int f(z-v)\,d\mu(z)=\int f\,d\mu$, or equivalently $T_v^*\mu=\mu$. This proves \textup{(1)}.
	
	\textup{(2)}. Fix $t>0$ and set $E=D\cap R_{x,t}^{-1}(D)$. Let $f\in C_c(E)$ and $K=\supp f$. Both $K$ and $R_{x,t}(K)$ are compact subsets of $D$. Since $a_i\to a$ and $x_i\to x$, for all sufficiently large $i$ the sets $K$ and $R_{x_i,t}(K)$ lie in $D_i$. Thus their union is also contained in one fixed compact subset of $D$. By the local homogeneity of $\mu_i$, we have
	\[
	\int_{D_i} f\circ R_{x_i,t}^{-1}\,d\mu_i
	=t^{n-p}\int_{D_i} f\,d\mu_i.
	\]
	Lemma~\ref{lem:varying-tests} then gives
	\[
	\int_{D} f\circ R_{x,t}^{-1}\,d\mu
	=t^{n-p}\int_{D} f\,d\mu,
	\]
	or equivalently, 
	\[
	R_{x,t}^*\mu\big|_E=t^{n-p}\mu\big|_E.
	\]
	
	Fix $v\in V$, set $v_i=\pi_{V_i}v$, take $f\in C_c(D\cap(D-v))$ and write $K=\supp f$. For all sufficiently large $i$, both $K$ and $K+v_i$ are compact subsets of $D_i$ and thus they lie in a fixed compact subset of $D$. Local translation invariance gives
	\[
	\int_{D_i} f(z-v_i)\,d\mu_i(z)=\int_{D_i}f(z)\,d\mu_i(z).
	\]
	Passing to the limit by Lemma~\ref{lem:varying-tests} as above proves $T_v^*\mu=\mu$ on $D\cap(D-v)$. This establishes \textup{(2)}.
\end{proof}

As an immediate corollary to Lemma \ref{lem:symm compactness}, we have a similar convergence result for trace symmetry. 
\begin{corollary}\label{lem: trace symm compactness}
	In the setting of Lemma~\ref{lem:symm compactness}, suppose the matrix-valued measures $\mu_i$ and $\mu$ are symmetric and positive semidefinite. If $\mu_i$ is trace $k$-symmetric at $x_i$ with respect to $V_i$, globally in \textup{(1)} or on $D_i$ in \textup{(2)}, then $\mu$ is trace $k$-symmetric at $x$ with respect to $V$, globally or on $D$, respectively.
\end{corollary}

We close this section by proving the following continuity result for rescaling.
\begin{lemma}\label{lemma:weak converges of rescaled measure wrt r}
	Let $\Omega,\Omega_i$ and $\mu_i\weakto\mu$ satisfy the domain and convergence assumptions of Lemma~\ref{lem:varying-tests}. Suppose  $x_i\to x\in\Omega$ and $r_i\to r>0$. Then
	\[
	(\mu_i)_{x_i,r_i}\weakto\mu_{x,r}
	\qquad\text{locally weakly on }\Omega_{x,r}=r^{-1}(\Omega-x).
	\]
	If the measures are symmetric and positive semidefinite, then for every relatively compact open set $U\Subset\Omega_{x,r}$, we have 
	\[
	\begin{aligned}
		d_U\bigl((\mu_i)_{x_i,r_i},\mu_{x,r}\bigr)&\longrightarrow0,\\
		d_U^{\rm sc}\bigl((\bar\mu_i)_{x_i,r_i},\bar\mu_{x,r}\bigr)&\longrightarrow0.
	\end{aligned}
	\]
	In particular, if $\Omega_i=\Omega=\R^n$, then these conclusions hold with $d_{\rm loc}$ and $d_{\rm loc}^{\rm sc}$.
\end{lemma}

\begin{proof}
	Fix $\varphi\in C_c(\Omega_{x,r})$ and set $K=\supp\varphi$. Then $x+rK\Subset\Omega$. Since $x_i\to x$ and $r_i\to r>0$, the sets $x_i+r_iK$ lie in one compact subset $L\Subset\Omega$ for all sufficiently large $i$. By the domain assumption, $L\subset\Omega_i$ and so the relevant rescalings are defined on $K$.
	
	Extend $\varphi$ by zero outside $\Omega_{x,r}$ and set
	\[
	f_i(z)=r_i^{p-n}\varphi\left(\frac{z-x_i}{r_i}\right),
	\qquad
	f(z)=r^{p-n}\varphi\left(\frac{z-x}{r}\right).
	\]
	For all sufficiently large $i$, these functions are supported in $L$. Moreover, we have $\|f_i-f\|_\infty\to0$. Lemma~\ref{lem:varying-tests} then gives
	\[
	\int\varphi\,d(\mu_i)_{x_i,r_i}
	=\int f_i\,d\mu_i
	\xrightarrow{i\to\infty}\int f\,d\mu
	=\int\varphi\,d\mu_{x,r}.
	\]
	This proves local weak convergence on $\Omega_{x,r}$. 
	
	In the positive-semidefinite case, the asserted metric convergence on $U$ follows from  Propositions~\ref{prop:global-metric} and \ref{prop: sc global-metric}. 
\end{proof}

\subsection{Quantitative stratification}
Throughout this section, we assume $1\le p<n$ and $B_1(x)\subset\Omega$. Following \cite{NV2017}, we shall stratify points according to the number of symmetries that can occur in their blow-ups.

We first define the quantitative strata for admissible stationary $p$-measures.
\begin{definition}[Quantitative strata]\label{quantitative singular}
	For any $\mu\in\A_p(\Omega)$, $\varepsilon>0$, $R>0$, $k\in\{0,\cdots,n-1\}$, we define the $k$-th quantitative stratum $S^k_{\varepsilon,r}(\mu)\subseteq \Omega$ as
	\begin{align*}
		S^k_{\varepsilon,r}(\mu):=\{x\in \Omega:\mu\text{ is not $(k+1,\varepsilon)$-symmetric on $B_s(x)$ for all $r\leq s \leq 1$}\}.
	\end{align*}
	Define
	\[
	\cal S_{\varepsilon}^{k}(\mu)=\bigcap_{0<r\leq 1}\cal S_{\varepsilon,r}^{k}(\mu),
	\qquad
	\cal S^{k}(\mu)=\bigcup_{\varepsilon>0}\cal S_{\varepsilon}^{k}(\mu).
	\]
\end{definition}

Similarly, we define a new quantitative trace strata for general stationary $p$-measures.
\begin{definition}[Quantitative trace strata]\label{def:strata}
	For $\mu\in \cal S_p(\Omega)$, $\varepsilon>0$, $R>0$, and $k\in\{0,\cdots,n-1\}$, we define the $k$-th quantitative trace singular stratum $S^k_{\varepsilon,r}(\mu)\subseteq \Omega$ as
	\[
	\cal S_{\varepsilon,r}^{k,\mathrm{tr}}(\mu)=
	\bigl\{x\in\Omega:\ \mu\text{ is not trace }(k+1,\varepsilon)\text{-symmetric on }B_s(x)
	\text{ for every }r\le s\le 1\bigr\}.
	\]
	Define
	\[
	\cal S_{\varepsilon}^{k,\mathrm{tr}}(\mu)=\bigcap_{0<r\leq 1}\cal S_{\varepsilon,r}^{k,\mathrm{tr}}(\mu),
	\qquad
	\cal S^{k,\mathrm{tr}}(\mu)=\bigcup_{\varepsilon>0}\cal S_{\varepsilon}^{k,\mathrm{tr}}(\mu).
	\]
\end{definition}
For $\mu\in\cal S_p(\Omega)$, we define the concentration set by
\[
\mathcal S(\mu):=\{x\in\Omega:\theta_\mu(x)>0\},
\]
where $\theta_\mu(x):=\theta_\mu(x,0)=\lim_{r\downarrow0}\theta_\mu(x,r)$ is the density, which exists by Proposition~\ref{prop:mono-formula}.

\begin{remark}\label{rmk:on inclusion about quantitative strata for full and trace}
	For $0\le k'\le k\le n-1$, $0<\eta'\le\eta$, and $0<r'\le r\le1$, we have
	\[
	S^{k'}_{\eta,r'}(\mu)\subseteq S^k_{\eta',r}(\mu),
	\qquad
	\mathcal S^{k',\mathrm{tr}}_{\eta,r'}(\mu)
	\subseteq\mathcal S^{k,\mathrm{tr}}_{\eta',r}(\mu).
	\]
	In particular, this implies 
	\[
	S^0(\mu)\subseteq S^1(\mu)\subseteq\cdots\subseteq S^{n-1}(\mu)=\mathcal S(\mu)
	\quad\text{if }\mu\in\A_p(\Omega),
	\]
	and
	\[
	\mathcal S^{0,\mathrm{tr}}(\mu)\subseteq\mathcal S^{1,\mathrm{tr}}(\mu)
	\subseteq\cdots\subseteq\mathcal S^{n-1,\mathrm{tr}}(\mu)=\mathcal S(\mu)
	\quad\text{if }\mu\in\cal S_p(\Omega).
	\]
	Finally, by \eqref{eq:metric-trace-contraction}, full $(k+1,\varepsilon)$-symmetry of $\mu$ always implies trace $(k+1,\varepsilon)$-symmetry. Consequently, for $\mu\in\A_p(\Omega)$, we obtain 
	\[
	\mathcal S^{k,\mathrm{tr}}_{\varepsilon,r}(\mu)\subseteq S^k_{\varepsilon,r}(\mu),
	\quad
	\mathcal S^{k,\mathrm{tr}}_\varepsilon(\mu)\subseteq S^k_\varepsilon(\mu) \quad \text{and}\quad 
	\mathcal S^{k,\mathrm{tr}}(\mu)\subseteq S^k(\mu).
	\]
\end{remark}

The next lemma shows how symmetry on a neighborhood passes to tangent measures. 
\begin{lemma}\label{lemma:symmetry of tangent measure when measure is symmetric}
	Let $\mu$ be a signed scalar or matrix-valued Radon measure on $\Omega$,  $B_\rho(x)\subset\Omega$ and $V$ a $k$-dimensional linear subspace of $\R^n$. If $\mu$ is $k$-symmetric at $x$ on $B_\rho(x)$ with respect to $V$, then every $\nu\in\operatorname{Tan}(\mu,x)$ is globally $k$-symmetric at the origin with respect to the same plane $V$.
\end{lemma}

\begin{proof}
	Since $\nu\in\operatorname{Tan}(\mu,x)$, there exits $r_i\downarrow0$ such that $\mu_i:=\mu_{x,r_i}\rightharpoonup\nu$ locally on $\R^n$. By Lemma~\ref{lem: B1 and Bx,r symm equiv}, $\mu_i$ is $k$-symmetric at the origin on $B_{\rho/r_i}(0)$ with respect to $V$. Thus for each fixed $R>0$ and all sufficiently large $i$, $\mu_i\big|_{B_R(0)}$ are  $k$-symmetric with respect to $V$. Lemma~\ref{lem:symm compactness}(2) shows that $\nu$ is $k$-symmetric on $B_R(0)$ with respect to $V$. Since $R$ is arbitrary, $\nu$ is globally $k$-symmetric at the origin with respect to $V$. 
\end{proof}

As an immediate application of Lemmas~\ref{lem:tangent-lift} and \ref{lemma:symmetry of tangent measure when measure is symmetric}, we infer that a similar result holds for trace measures as well. 
\begin{lemma}\label{lem:propagate}
	Let $\mu\in\cal U(\Omega)$ and $B_\rho(x)\subset\Omega$. If $\bar\mu$ is $k$-symmetric at $x$ on $B_\rho(x)$ with plane $V$, then $\tr\nu$ is globally $k$-symmetric at the origin with plane $V$ for every $\nu\in\operatorname{Tan}(\mu,x)$.
\end{lemma}


Now, we give a useful characterization of the singular strata for admissible stationary $p$-measures.

\begin{lemma}\label{lem:stratum-tangent-symmetry}
	Let $\mu\in \A_p(\Omega)$.	Then, for every $k\in\{0,\ldots,n-1\}$, we have 
	\[
	\cal S^k(\mu)
	=
	\left\{
	x\in\Omega:
	\text{ no  $\nu\in \Tan(\mu,x)$ is $(k+1)$-symmetric }
	\text{on  $B_1(0)$}
	\right\}.
	\]
\end{lemma}

\begin{proof}
	Set 
	\[
	\Sigma^k(\mu):=\left\{
	x\in\Omega:
	\text{ no  $\nu\in \Tan(\mu,x)$ is $(k+1)$-symmetric }
	\text{on  $B_1(0)$}
	\right\}.
	\]
	
	We first prove that $\cal S^k(\mu)\subseteq\Sigma^k(\mu)$. Suppose $x\notin \Sigma^k(\mu)$. Then there exists some $\nu\in\operatorname{Tan}(\mu,x)$, which is $(k+1)$-symmetric on $B_1(0)$. Choose $r_i\downarrow0$ so that $\mu_{x,r_i}\rightharpoonup\nu$ locally on $\R^n$. Then by Proposition~\ref{prop:global-metric}, we have 
	\[
	d_{B_1}(\mu_{x,r_i},\nu)\xrightarrow{i\to\infty}0.
	\]
	On the other hand, Lemma~\ref{lemma:monotonicity-verification} implies $\nu\in \cal U(\R^n)$ and so it can be used as a comparison measure in Definition~\ref{def:quant-symmetry}. Thus for every $\varepsilon>0$, there exists $i_0$ large, so that for all $i\geq i_0$, $\mu_{x,r_i}$ is  $(k+1,\varepsilon)$-symmetric on $B_1(0)$. Thus $x\notin S^k_\varepsilon(\mu)$ for every $\varepsilon>0$ and hence $x\notin S^k(\mu)$. This establishes the desired inclusion $S^k(\mu)\subseteq\Sigma^k(\mu)$.
	
	Conversely, suppose that $x\notin S^k(\mu)$. Then for each $i$, there exists a scale $r_i\in(0,1]$ with $B_{r_i}(x)\subset\Omega$ and a measure $\widetilde\mu_i\in\cal U(\R^n)$, which is $(k+1)$-symmetric on $B_1(0)$ with respect to $V_i$, such that
	\[
	d_{B_1}(\mu_{x,r_i},\widetilde\mu_i)<\frac1i.
	\]
	By compactness, up to a subsequence if necessary, we may assume 
	\[
	r_i\xrightarrow{i\to\infty} r\in[0,1] \quad \text{and}\quad V_i\xrightarrow{i\to\infty} V\in G(n,k+1).
	\]

	If $r=0$, then by Lemma~\ref{lemma:monotonicity-verification}, after passing to a subsequence with $r_i\downarrow0$, we obtain $\mu_{x,r_i}\rightharpoonup\nu$ locally on $\R^n$ for some $\nu\in\operatorname{Tan}(\mu,x)$. Proposition~\ref{prop:global-metric} implies
	\[
	d_{B_1}(\widetilde\mu_i,\mu_{x,r})
	\le d_{B_1}(\widetilde\mu_i,\mu_{x,r_i})
	+d_{B_1}(\mu_{x,r_i},\mu_{x,r})
	\xrightarrow{i\to\infty}0.
	\]
	Thus $\widetilde\mu_i\rightharpoonup\nu$ locally on $B_1(0)$. By Lemma~\ref{lem:symm compactness}(2), $\nu$ is $(k+1)$-symmetric on $B_1(0)$ with respect to $V$. Hence  $x\notin \Sigma^k(\mu)$.
	
	If $r>0$, then Lemma~\ref{lemma:weak converges of rescaled measure wrt r} yields $\mu_{x,r_i}\rightharpoonup\mu_{x,r}$ locally on $B_1(0)$. It follows from Proposition~\ref{prop:global-metric} and the triangle inequality that
	\[
	d_{B_1}(\widetilde\mu_i,\nu)
	\le d_{B_1}(\widetilde\mu_i,\mu_{x,r_i})
	+d_{B_1}(\mu_{x,r_i},\nu)
	\xrightarrow{i\to\infty}0.
	\]
	Once again, Lemma~\ref{lem:symm compactness}(2) implies that $\mu_{x,r}$ is $(k+1)$-symmetric on $B_1(0)$ with respect to $V$. By Lemma~\ref{lem: B1 and Bx,r symm equiv}, $\mu$ is $(k+1)$-symmetric on $B_r(x)$. It follows from Lemma~\ref{lemma:symmetry of tangent measure when measure is symmetric} that every tangent measure of $\mu$ at $x$ globally $(k+1)$-symmetric.  Hence  $x\notin \Sigma^k(\mu)$.
	
	The proof is thus complete. 
\end{proof}

A similar proof as above gives the corresponding characterization for the trace strata. 
\begin{lemma}\label{lem:strata-char}
	Let $\mu\in\cal S_p(\Omega)$. Then, for every $k\in\{0,\ldots,n-1\}$, we have 
	\[
	\cal S^{k,\mathrm{tr}}(\mu)=
	\{x\in\Omega:\text{ no }\lambda\in\operatorname{Tan}(\bar\mu,x)
	\text{ is }(k+1)\text{-symmetric on }B_1(0)\}.
	\]
\end{lemma}

\begin{proof}
	Set
	\[
	\Sigma^{k,\tr}(\mu):=
	\{x\in\Omega:\text{ no }\lambda\in\operatorname{Tan}(\bar\mu,x)
	\text{ is }(k+1)\text{-symmetric on }B_1(0)\}.
	\]
	
	We first prove $\cal S^{k,\mathrm{tr}}(\mu)\subset \Sigma^{k,\tr}(\mu)$. Suppose $x\notin \Sigma^{k,\tr}(\mu)$. Then there exists some $\lambda\in\operatorname{Tan}(\bar\mu,x)$, which is $(k+1)$-symmetric on $B_1(0)$. Choose $r_i\downarrow0$ such that $\bar\mu_{x,r_i}\rightharpoonup\lambda$ locally on $\R^n$. Then by Proposition~\ref{prop: sc global-metric}, we have 
	\[
	d^{\rm sc}_{B_1}(\bar\mu_{x,r_i},\lambda)\longrightarrow0.
	\]
	Using $\lambda$ as a comparison measure in Definition~\ref{def:quant-sym trace} shows that $x\notin\mathcal S^{k,\mathrm{tr}}_\varepsilon(\mu)$ for every $\varepsilon>0$, and hence $x\notin\mathcal S^{k,\mathrm{tr}}(\mu)$. This establishes the desired inclusion $\cal S^{k,\mathrm{tr}}(\mu)\subset \Sigma^{k,\tr}(\mu)$.
	
	Conversely, suppose $x\notin\mathcal S^{k,\mathrm{tr}}(\mu)$. Then, there are scales $r_i\in(0,1]$ with $B_{r_i}(x)\subset\Omega$ and nonnegative Radon measures $\sigma_i$ on $\R^n$, which are $(k+1)$-symmetric on $B_1(0)$ with respect to $V_i$, such that
	\[
	d^{\rm sc}_{B_1}(\bar\mu_{x,r_i},\sigma_i)<\frac1i.
	\]
	Up to a subsequence, we may assume $r_i\to r\in[0,1]$ and $V_i\to V\in G(n,k+1)$.
	
	If $r=0$, then Lemma~\ref{lemma:monotonicity-verification} gives, after passing to a subsequence with $r_i\downarrow0$, $\mu_{x,r_i}\rightharpoonup\nu$ locally on $\R^n$ for some $\nu\in\operatorname{Tan}(\mu,x)$. Thus $\bar\mu_{x,r_i}\rightharpoonup\tr\nu$ and by Proposition~\ref{prop: sc global-metric}, we have
	\[
	d^{\rm sc}_{B_1}(\sigma_i,\tr\nu)
	\le d^{\rm sc}_{B_1}(\sigma_i,\bar\mu_{x,r_i})
	+d^{\rm sc}_{B_1}(\bar\mu_{x,r_i},\tr\nu)
	\xrightarrow{i\to\infty}0.
	\]
	It follows from Lemma~\ref{lem:symm compactness}(2) that $\tr\nu$ is $(k+1)$-symmetric on $B_1(0)$ with respect to $V$. Hence $x\notin \Sigma^{k,\tr}(\mu)$.
	
	If $r>0$, then Lemma~\ref{lemma:weak converges of rescaled measure wrt r} and Proposition~\ref{prop: sc global-metric} imply
	\[
	d^{\rm sc}_{B_1}(\bar\mu_{x,r_i},\bar\mu_{x,r})\xrightarrow{i\to\infty}0	\quad \text{and}\quad
	d^{\rm sc}_{B_1}(\sigma_i,\bar\mu_{x,r})\xrightarrow{i\to\infty} 0.
	\]
	Once again, Lemma~\ref{lem:symm compactness}(2) implies that $\bar\mu_{x,r}$ is $(k+1)$-symmetric on $B_1(0)$ with respect to $V$. By Lemma~\ref{lem: trace B1 and Bx,r symm equiv}, $\bar\mu$ is $(k+1)$-symmetric on $B_r(x)$. It follows from Lemma~\ref{lem:propagate} that every tangent trace measure of $\mu$ at $x$ is globally $(k+1)$-symmetric.  Hence $x\notin \Sigma^{k,\tr}(\mu)$.
	
	The proof is thus complete. 
	
\end{proof}

By Lemmas~\ref{lem:tangent-lift} and \ref{lem:strata-char}, we infer that $x\in\mathcal S^{k,\mathrm{tr}}(\mu)$ if and only if $\tr\nu$ is not $(k+1)$-symmetric on $B_1(0)$ for every $\nu\in\operatorname{Tan}(\mu,x)$.


\begin{proposition}\label{prop:top}
	For every $\mu\in\cal S_p(\Omega)$, we have 
	\[
	\mathcal S^{n-1,\mathrm{tr}}(\mu)=\mathcal S(\mu).
	\]
	If, in addition, $\mu\in\A_p(\Omega)$, then
	\[
	\mathcal S^{n-1}(\mu)=\mathcal S^{n-1,\mathrm{tr}}(\mu)=\mathcal S(\mu).
	\]
\end{proposition}

\begin{proof}
	First, we show that the zero measure is the only $n$-symmetric scalar measures. Indeed, translation invariance in every direction implies that a locally finite such measure is $c\mathcal L^n$ for some $c\ge0$. Since $\lambda_{0,r}=\lambda_{0,1}$ for every $r>0$, we have for $0<a<b<1$,
	\[                                                                                                	c\omega_n b^n
	=\lambda(B_b(0))
	=\left(\frac ba\right)^{n-p}\lambda(B_a(0))
	=c\omega_n b^{n-p}a^p.
	\]
	Since $p>0$ and $a<b$, we obtain $c=0$.
	
	We next prove $\mathcal S^{n-1,\mathrm{tr}}(\mu)\subset \mathcal S(\mu)$ and $\mathcal S^{n-1}(\mu)\subset \mathcal S(\mu)$ if $\mu\in\A_p(\Omega)$.
	If $x\notin \cal S(\mu)$, then $\theta_\mu(x)=0$ and for every fixed $R>0$, it holds 
	\[
	\bar\mu_{x,r}(B_R(0))
	=R^{n-p}\theta_\mu(x,Rr)\xrightarrow{r\to 0}0.
	\]
	Hence $\bar\mu_{x,r}\rightharpoonup0$ locally on $\R^n$. Lemma~\ref{lem:metric-component-bound} implies $\mu_{x,r}\rightharpoonup0$. Since the zero measure is $n$-symmetric, Lemma~\ref{lem:strata-char} shows $x\notin\mathcal S^{n-1,\mathrm{tr}}(\mu)$. If $\mu\in\A_p(\Omega)$, then Lemma~\ref{lem:stratum-tangent-symmetry} shows $x\notin \mathcal S^{n-1}(\mu)$.
	
	For the reverse inclusion, suppose $x\in \cal S(\mu)$. Then $\theta_\mu(x)>0$. Let $\lambda\in\operatorname{Tan}(\bar\mu,x)$ and select $r_i\downarrow0$ so that $\bar\mu_{x,r_i}\rightharpoonup\lambda$. Choose $0<a<1$ and $\chi\in C_c(B_1(0))$ with $0\le\chi\le1$ and $\chi=1$ on $\overline{B_a(0)}$. By the monotonicity formula, we have 
	\[
	\int\chi\,d\lambda
	=\lim_{i\to\infty}\int\chi\,d\bar\mu_{x,r_i}
	\ge\lim_{i\to\infty}a^{n-p}\theta_\mu(x,ar_i)
	=a^{n-p}\theta_\mu(x)>0.
	\]
	Thus no tangent trace measure $\lambda\in\operatorname{Tan}(\bar\mu,x)$ is $n$-symmetric on $B_1(0)$. Lemma~\ref{lem:strata-char} implies $x\in\mathcal S^{n-1,\mathrm{tr}}(\mu)$. If $\mu\in\A_p(\Omega)$ and a tangent measure $\nu\in \Tan(\mu,x)$ were $n$-symmetric on $B_1(0)$, then $\tr(\nu)$ would be $n$-symmetric on $B_1(0)$, contradicting the preceding conclusion and Lemma~\ref{lem:tangent-lift}. By Lemma~\ref{lem:stratum-tangent-symmetry}, This implies $x\in \mathcal S^{n-1}(\mu)$. The proof is thus complete. 
\end{proof}

\subsection{Quantitative rigidity}

In this section, we first prove trace homogeneity from vanishing density drops, and then deduce quantitative rigidity by compactness.

\begin{proposition}\label{prop:0-symm}
	Let $1\le p<n$ and $\overline{B_t(0)}\subset\Omega$. Suppose $\mu_i\in\mathcal S_p(\Omega)$ converge locally weakly to $\mu$. Moreover, we assume that there exist $s_i\downarrow0$, with $0<s_i<1$, such that
	\[
	\theta_{\mu_i}(0,t)-\theta_{\mu_i}(0,s_it)\xrightarrow{i\to\infty}0.
	\]
	Then $\mu\in\mathcal S_p(\Omega)$ and the following conclusions hold:
	\begin{enumerate}
		\item The radial contractions vanish on $B_t(0)$:
		\[
		x^\alpha x^\beta\,d\mu_{\alpha\beta}=0
		\quad \text{and for all }\alpha=1,\ldots,n,\quad x^\beta\,d\mu_{\alpha\beta}=0.
		\]
		\item The trace has no atom at the origin: $\bar\mu(\{0\})=0$.
		\item The trace is $0$-symmetric on $B_t(0)$: for every $r>0$ and every Borel set $E$ with $E,rE\subset B_t(0)$,
		\[
		\bar\mu(rE)=r^{n-p}\bar\mu(E).
		\]
	\end{enumerate}
	In particular, if $\theta_\mu(0,s)$ is constant for $0<s<t$, then $\bar{\mu}$ is $0$-symmetric on $B_t(0)$.
\end{proposition}

\begin{proof}
	By Lemma~\ref{lemma:compactness os statinoary measures}, $\mu\in \mathcal{S}_p(\Omega)$. Write 
	\[
	D_i:=\theta_{\mu_i}(0,t)-\theta_{\mu_i}(0,s_it).
	\]
	Then by Proposition~\ref{prop:mono-formula}, we have  
	\[
	D_i=p\int_{B_t(0)\setminus B_{s_it}(0)}
	|x|^{-n+p-2}x^\alpha x^\beta\,d\mu_{i,\alpha\beta}(x).
	\]
	Fix a nonnegative $\zeta\in C_c(B_t(0)\setminus\{0\})$. Since $\supp(\zeta)\subset B_t(0)\setminus B_{s_it}(0)$ for all sufficiently large $i$, we have
	\[
	0\le\int\zeta(x)|x|^{-n+p-2}x^\alpha x^\beta\,d\mu_{i,\alpha\beta}(x)
	\le\frac{\|\zeta\|_\infty}{p}D_i\xrightarrow{i\to\infty}0.
	\]
	Passing to the weak limit yields
	\[
	\int \zeta(x)\frac{x^\alpha x^\beta}{|x|^{n-p+2}}
	\,d\mu_{\alpha\beta}=0.
	\]
	Hence 
	\begin{equation}\label{eq:prop 217 measure 1}
		x^\alpha x^\beta\,d\mu_{\alpha\beta}=0
		\qquad\text{on }B_t(0)\setminus\{0\}.
	\end{equation}
	Since the coefficient $x^\alpha x^\beta$ vanishes at $0$, \eqref{eq:prop 217 measure 1} holds on the entire ball $B_t(0)$. By Lemma~\ref{lem:metric-component-bound}, for $\bar\mu$-almost every $x$, we may write
	\[
	d\mu_{\alpha\beta}=A_{\alpha\beta}(x)\,d\bar\mu,
	\quad A(x)=A(x)^{\mathsf T}\ge0
	\quad\text{and}\quad \operatorname{tr}A(x)=1.
	\]
	Equation~\eqref{eq:prop 217 measure 1} implies $x^{\mathsf T}A(x)x=0$ almost everywhere. Since
	\[
	x^{\mathsf T}A(x)x=|A(x)^{1/2}x|^2,
	\]
	we have $A(x)x=0$ and hence for each $\alpha=1,\ldots,n$, it holds 
	\begin{equation}\label{eq:prop 217 measure 2}
		x^\beta\,d\mu_{\alpha\beta}=0
		\qquad\text{on }B_t(0).
	\end{equation}
	This proves (1). 
	
	Fix $0<\rho<t$. For $0<r<\rho$, the monotonicity formula implies 
	\[
	0\le\bar\mu(\{0\})\le\bar\mu(B_r(0))
	=r^{n-p}\theta_\mu(0,r)
	\le r^{n-p}\theta_\mu(0,\rho).
	\]
	Letting $r\downarrow0$ gives $\bar\mu(\{0\})=0$. This proves (2).
	
	For any $\psi\in C_c^1(B_t(0))$, set $X(x)=\psi(x)x$. Then
	\[
	\operatorname{div}X=n\psi+x\cdot\nabla\psi,
	\qquad
	\partial_\beta X^\alpha=\psi\delta_{\alpha\beta}
	+x^\alpha\partial_\beta\psi.
	\]
	Substituting it in \eqref{eq:stationry condition} and using \eqref{eq:prop 217 measure 2}, we obtain 
	\begin{equation}\label{eq:prop 217 4}
		\int x\cdot\nabla\psi\,d\bar\mu
		=-(n-p)\int\psi\,d\bar\mu
		\qquad\text{for every }\psi\in C_c^1(B_t(0)).
	\end{equation}
	
	Fix $r>0$ and $f\in C_c^1(B_t(0)\cap B_{t/r}(0))$. For $s$ between $1$ and $r$, we set
	\[
	H(s):=s^{-(n-p)}\int f(x/s)\,d\bar\mu(x).
	\]
	Then $H$ is differentiable with
	\[
	H'(s)=-s^{-n+p-1}\left[
	(n-p)\int f(x/s)\,d\bar\mu(x)
	+\int\frac{x}{s}\cdot\nabla f(x/s)\,d\bar\mu(x)\right]=0,
	\]
	where in the last equality we applied \eqref{eq:prop 217 4} to $\psi(x)=f(x/s) \in C_c^1(B_t(0))$. Thus 
	\[
	\int f(x/r)\,d\bar\mu(x)=r^{n-p}\int f(x)\,d\bar\mu(x),
	\]
	which implies 
	\[
	(R_{0,r})^*\bar\mu=r^{n-p}\bar\mu
	\qquad\text{on }B_t(0)\cap B_{t/r}(0).
	\]
	This proves (3).
	
	Finally, if $\theta_\mu(0,r)$ is constant for $0<r<t$, then apply the result to the constant sequence $\mu_i=\mu$ shows that $\bar{\mu}$ is $0$-symmetric on $B_t(0)$.
\end{proof}

The next example shows that the trace conclusion for $\bar\mu$ cannot be replaced by homogeneity of the full matrix measure $\mu$.

\begin{example}\label{exam:counter for 0 symmetry rigidity}
	Fix $1\le p<4$. For $x\in\R^4\setminus\{0\}$, write $r=|x|$ and set
	\[
	U(x)=(-x_2,x_1,-x_4,x_3),\qquad
	V(x)=(-x_2,x_1,x_4,-x_3).
	\]
	Define
	\[
	d\mu(x)=M(x)\,dx,\qquad
	M(x):=\frac{U(x)\otimes U(x)+r^2V(x)\otimes V(x)}
	{r^{p+2}(1+r^2)}.
	\]
	Here $(W\otimes W)_{\alpha\beta}=W_\alpha W_\beta$. Note that
	\[
	|U(x)|=|V(x)|=r,\qquad U(x)\cdot x=V(x)\cdot x=0.
	\]
	So
	\[
	\operatorname{tr}M(x)=r^{-p},\qquad M(x)x=0.
	\]
	Since $p<4$, $\mu$ is a symmetric positive-semidefinite matrix-valued Radon measure on $\R^4$. Its trace is homogeneous of degree $4-p$ and $d\bar\mu(x)=|x|^{-p}\,dx$. Moreover, one can show that $\mu\in\mathcal S_p(\R^4)$ for all $1\le p<4$.

	However, the full matrix measure $\mu$ is not homogeneous. Its $(2,4)$-entry is
	\[
	M_{24}(x)=r^{-p-2}x_1x_3\,\frac{1-r^2}{1+r^2}.
	\]
	The density of $\mu_{0,q}$ is given by 
	\[
	q^pM_{24}(qx)=r^{-p-2}x_1x_3\,\frac{1-q^2r^2}{1+q^2r^2}.
	\]
	For $q=1/2$, if $x_1x_3\ne0$, then $M_{24}(x)\neq q^pM_{24}(qx)$. In particular, $\mu_{0,1/2}\ne\mu$ on $B_3(0)$. 
	
	Note that considering the constant sequence $\mu_i=\mu$ implies that the conclusion of Proposition \ref{prop:0-symm} in general does not hold for the full matrix measure $\mu$. 
\end{example}

As an application of Proposition~\ref{prop:0-symm}, we obtain the trace homegeneity of tangent measures $\nu\in \Tan(\mu,x)$. 
\begin{corollary}\label{cor:0-symm of trace tan}
	Let $\mu\in\mathcal S_p(\Omega)$ and $x\in\Omega$. Every $\nu\in\operatorname{Tan}(\mu,x)$ is stationary on $\R^n$ and trace $0$-symmetric at the origin, that is, 
	\[
	(\operatorname{tr}\nu)_{0,q}=\operatorname{tr}\nu
	\qquad\text{for every }q>0.
	\]
	Equivalently, every $\lambda\in\operatorname{Tan}(\bar\mu,x)$ is globally $0$-symmetric.
\end{corollary}

\begin{proof}
	For each $x\in \Omega$ and $\nu\in\operatorname{Tan}(\mu,x)$, we may choose $r_i\downarrow0$ with $\nu_i:=\mu_{x,r_i}\rightharpoonup\nu$ locally on $\R^n$. Remark~\ref{rem:varying-domain-compactness} implies $\nu\in\mathcal S_p(\R^n)$.
	
	Fix $R>0$ and set $s_i=2^{-i}$. For all sufficiently large $i$, $\nu_i$ is stationary on $B_{2R}(0)$ and
	\[
	\theta_{\nu_i}(0,R)-\theta_{\nu_i}(0,s_iR)
	=\theta_\mu(x,Rr_i)-\theta_\mu(x,s_iRr_i)
	\xrightarrow{i\to\infty}\theta_\mu(x,0)-\theta_\mu(x,0)=0.
	\]
	Proposition~\ref{prop:0-symm} then shows that $\operatorname{tr}\nu$ is $0$-symmetric on $B_R(0)$. Since $R$ is arbitrary,  $\operatorname{tr}\nu$ is $0$-symmetric on $\R^n$. The equivalent formulation follows from Lemma~\ref{lem:tangent-lift}.
\end{proof}

As an application of Corollary~\ref{cor:0-symm of trace tan}, we obtain the full homegeneity of tangent measures $\nu\in \Tan(\mu,x)$ for admissible stationary measures $\mu$.  
\begin{proposition}\label{prop:blowup}
	Let $\mu\in\A_p(\Omega)$, $x\in\Omega$ and $\nu\in\operatorname{Tan}(\mu,x)$. Then
	\[
	\nu|_{B_R(0)}\in\A_p(B_R(0))
	\qquad\text{for every }R>0.
	\]
   Moreover, $\nu$ is $0$-symmetric on $\R^n$, that is,
	\[
	\nu_{0,t}=\nu\qquad\text{for every }t>0.
	\]
\end{proposition}

\begin{proof}
	Since $\nu\in\operatorname{Tan}(\mu,x)$, there exists  $r_i\downarrow0$ so that $\mu_{x,r_i}\rightharpoonup\nu$. For every fixed $R>0$ and all sufficiently large $i$, $\overline{B_R(0)}\subset\Omega_{x,r_i}$. Assumption \textup{(A2)} implies $\mu_{x,r_i}|_{B_R(0)}\in \A_p(B_R(0))$ and thus by \textup{(A1)}, $\nu|_{B_R(0)}\in \A_p(B_R(0))$. Corollary~\ref{cor:0-symm of trace tan} shows that $\operatorname{tr}\nu$ is globally homogeneous. It follows from Assumption \textup{(A3)} that $\nu_{0,t}=\nu$ for every $t>0$.
\end{proof}

Next, we prove the quantitative trace rigidity via a standard contradiction-compactness argument. 

\begin{theorem}[Quantitative trace rigidity]\label{thm:tr quantitative rigidity}
	Let $1\le p<n$, $\varepsilon>0$, and $0\le\Lambda<\infty$. There exist
	\[
	\delta_0\leq\delta_0(n,p,\Lambda,\varepsilon)\in(0,1/2),
	\qquad N=N(n,p,\Lambda,\varepsilon)<\infty
	\]
	such that every $\mu\in\mathcal S_p(B_{10}(0))$ with $\bar\mu(B_{10}(0))\le\Lambda$ satisfies the following assertions.
	\begin{enumerate}
		\item\label{trqr1} If $x\in B_2(0)$, $0<r\le1$, $a\geq 1$ with $B_a(x)\subset B_{10}$ and
		\[
		\theta_\mu(x,ar)-\theta_\mu(x,\delta_0r)<\delta_0,
		\]
		then $\mu$ is trace $(0,\varepsilon)$-symmetric on $B_{ar}(x)$.
		\item\label{trqr2} For every $x\in B_1(0)$, there are at most $N$ integers $\alpha\ge0$ for which $\mu$ is not trace $(0,\varepsilon)$-symmetric on $B_{2^{-\alpha}}(x)$.
	\end{enumerate}
\end{theorem}

\begin{proof}
	(1). Suppose the conclusion fails. Then there exist $\delta_i\downarrow0$, $\mu_i\in\mathcal S_p(B_{10}(0))$ with $\bar\mu_i(B_{10}(0))\le\Lambda$, $x_i\in B_2(0)$ and  $0<r_i\le1$ such that
	\begin{equation}\label{eq:trqr1}
		\theta_{\mu_i}(x_i,ar_i)-\theta_{\mu_i}(x_i,\delta_ir_i)<\delta_i,
	\end{equation}
	but $\mu_i$ is not trace $(0,\varepsilon)$-symmetric on $B_{ar_i}(x_i)$. Define $\nu_i:=(\mu_i)_{x_i,ar_i}$. Lemma~\ref{lem: trace B1 and Bx,r symm equiv} shows that $\nu_i$ is not trace $(0,\varepsilon)$-symmetric on $B_1(0)$, while \eqref{eq:trqr1}  reduces to 
	\[
	\theta_{\nu_i}(0,1)-\theta_{\nu_i}(0,\delta_i/a)<\delta_i.
	\]
	
	Since $x_i+ar_iB_1(0)\subset B_{10}(0)$, $\nu_i$ is stationary on $B_1(0)$. It follows from the monotonicity formula that
	\begin{equation*}
		\bar\nu_i(B_1(0))
		=\theta_{\mu_i}(x_i,ar_i)
		\leq \theta_{\mu_i}(x_i,a)
		=a^{p-n}\bar\mu_i(B_a(x_i))\leq a^{p-n}\bar\mu_i(B_{10})\leq \Lambda.
	\end{equation*}
	Then Lemma~\ref{lemma:compactness os statinoary measures} yields a subsequence converging locally weakly on $B_1(0)$ to $\nu\in\mathcal S_p(B_1(0))$. Proposition~\ref{prop:0-symm} implies that $\bar\nu$ is $0$-symmetric on $B_1(0)$.
	
	To obtain a comparison measure on all of $\R^n$, choose $\chi\in C_c(B_1(0))$ with $0\le\chi\le1$ and $\chi=1$ on $B_1(0)$ and extend $\sigma:=\chi\bar\nu$ by zero outside $B_1(0)$. Then $\sigma$ is a nonnegative Radon measure on $\R^n$, equal to $\bar\nu$ on $B_1(0)$, and is $0$-symmetric on $B_1(0)$. By Proposition~\ref{prop: sc global-metric}, we have 
	\[
	d^{\rm sc}_{B_1}(\bar\nu_i,\sigma)
	=d^{\rm sc}_{B_1}(\bar\nu_i,\bar\nu)\xrightarrow{i\to\infty}0.
	\]
	Thus $\nu_i$ is trace $(0,\varepsilon)$-symmetric on $B_1(0)$ for all sufficiently large $i$, which is a contradiction. This proves \textup{(\ref{trqr1})}. 
	
	(2). Fix $x\in B_1(0)$, $m:=\left\lceil\log_2\frac1{\delta_0}\right\rceil$ and for $\alpha\ge0$, set
	\[
	a_\alpha:=\theta_\mu(x,2^{-\alpha}).
	\]
	Then $a_\alpha$ is nonincreasing and satisfies $0\le a_\alpha\le a_0\le\Lambda$. If $\alpha$ is a bad scale so that $\mu$ is not trace $(0,\varepsilon)$-symmetric on $B_{2^{-\alpha}}(x)$, then we infer from \textup{(\ref{trqr1})} with 
    $a=1$ and $r=2^{-\alpha}$ that 
	\[
	\theta_\mu(x,2^{-\alpha})-
	\theta_\mu(x,\delta_0 2^{-\alpha})\ge\delta_0.
	\]
	Since $2^{-m}\le\delta_0$, the monotonicity formula implies
	\[
	a_\alpha-a_{\alpha+m}\ge \theta_\mu(x,2^{-\alpha})-
	\theta_\mu(x,\delta_0 2^{-\alpha})\ge\delta_0.
	\]
	For any integer $L\ge0$, let $\mathcal B_L$ be the set of bad scales in $
	\{0,\ldots,L\}$. Then we may sum all the density drops to obtain
	\[
	\delta_0\#\mathcal B_L
	\le\sum_{\alpha=0}^{L}(a_\alpha-a_{\alpha+m})
	=\sum_{\alpha=0}^{m-1}a_\alpha
	-\sum_{\alpha=L+1}^{L+m}a_\alpha
	\le m\Lambda.
	\]
	This implies that the claim holds with 
	\[
	N=N(\Lambda,\delta_0)=\left\lceil\frac{m\Lambda}{\delta_0}\right\rceil.
	\]
\end{proof}

\subsection{Cone splitting}\label{ch2.4}

We first prove the following cone-splitting statement on a common convex domain. 

\begin{lemma}[Spine lemma]\label{lem:spine}
	Let $D\subset\R^n$ be open convex and $\mu$ a signed scalar or matrix-valued Radon measure on $D$. Suppose that $\mu$ is $0$-symmetric at two distinct points $x_1,x_2\in\R^n$ on $D$. Set $V:=\operatorname{span}\{x_1-x_2\}$ and $L:=x_2+V$. Then $\mu$ is $1$-symmetric at every $y\in L$ on $D$ with respect to $V$. 
\end{lemma}

\begin{proof}
	Clearly, it suffices to consider a signed scalar measure, as the matrix-valued case follows by applying the scalar case componentwise. 
	
	First of all, we claim that for any $a\in\R^n$, $\mu$ is locally homogeneous at $a$ on $D$ if and only if  
	\begin{equation}\label{eq:spine-euler}
		\int_D(z-a)\cdot\nabla\varphi(z)\,d\mu(z)
		=-(n-p)\int_D\varphi\,d\mu
		\qquad\text{for every }\varphi\in C_c^\infty(D).
	\end{equation}
	
	For this, note that if $\mu$ is locally homogeneous at $a$ on $D$, then for $t$ sufficiently close to $1$,  it follows from Definition \ref{def:symmetric of measures on ball} and \eqref{eq:pullback for R yr} that 
	\[
	\int_D\varphi\left(a+\frac{z-a}{t}\right)\,d\mu(z)
	=t^{n-p}\int_D\varphi\,d\mu.
	\]
	Differentiating the above equality at $t=1$ gives \eqref{eq:spine-euler}. 
	
	Conversely, assume \eqref{eq:spine-euler} holds and we shall adapt the argument used in the proof of Proposition \ref{prop:0-symm} to prove that $\mu$ is locally homogeneous at $a$ on $D$. Fix $q>0$ and $f\in C_c^\infty(D\cap R_{a,q}^{-1}(D))$ with $K=\operatorname{supp}f$. Note that by convexity, all sets $R_{a,t}(K)$, with $t$ between $1$ and $q$, lie in (a compact subset of) $D$. Set
	\[
	\psi_t(z):=f\left(a+\frac{z-a}{t}\right),
	\qquad H(t):=t^{-(n-p)}\int_D\psi_t\,d\mu.
	\]
	Then we have 
	\[
	H'(t)=-t^{-n+p-1}\left[
	(n-p)\int_D\psi_t\,d\mu+
	\int_D(z-a)\cdot\nabla\psi_t(z)\,d\mu(z)\right]=0.
	\]
	It follows that $H(q)=H(1)$, which implies $R_{a,q}^*\mu=q^d\mu$ on $D\cap R_{a,q}^{-1}(D)$.
	
	Next, observe that the local translation invariance of $\mu$ with respect to $V$ in Definition \ref{def:symmetric of measures on ball} is equivalent to
	\begin{equation}\label{eq:spine-direction}
		\int_D v\cdot\nabla\varphi\,d\mu=0
		\qquad\text{for every }\varphi\in C_c^\infty(D) \text{ and }v\in V.
	\end{equation}
	
	Indeed, for all vectors $v\in V$ with sufficiently small norm, $tv\in V$ and  we have 
	\[
	\int_D \varphi(z-tv)d\mu(z)=\int_D \varphi(z)d\mu(z).	
	\]
	Differentiating the above equality with respect to $t$ at $t=0$ gives \eqref{eq:spine-direction}. 
	
	For the converse direction, take $f\in C_c^\infty(D\cap(D-v))$ and set
	\[
	F(t):=\int_D f(z-tv)\,d\mu(z),\qquad 0\le t\le1.
	\]
	Then \eqref{eq:spine-direction} implies $F'(t)=0$, and thus $T_v^*\mu=\mu$ on $D\cap(D-v)$. 
	
	Applying \eqref{eq:spine-euler} at $x_1$ and $x_2$, we obtain
	\[
	\int_D(x_1-x_2)\cdot\nabla\varphi\,d\mu=0,
	\]
	which gives the local translation invariance of $\mu$ along $V$ by \eqref{eq:spine-direction}. If $y\in L$, then $y-x_2\in V$ and thus 
	\begin{align*}
		\int_D(z-y)\cdot\nabla\varphi\,d\mu
		&=\int_D(z-x_2)\cdot\nabla\varphi\,d\mu
		-\int_D(y-x_2)\cdot\nabla\varphi\,d\mu\\
		&\stackrel{\eqref{eq:spine-euler}+\eqref{eq:spine-direction}}{=}-(n-p)\int_D\varphi\,d\mu.
	\end{align*}
	By \eqref{eq:spine-euler}, this implies that $\mu$ is  homogeneous at $y$ on $D$ and hence $\mu$ is $1$-symmetry at each $y\in L$ on $D$ with respect to $V$.
\end{proof}

As an immediate consequence of the Spine Lemma, we obtain the following cone splitting result. 
\begin{corollary}\label{cor:spine k}
	Let $D\subset\R^n$ be open convex and $\mu$  a signed scalar or matrix-valued Radon measure on $D$. Suppose that $\mu$ is $k$-symmetric at $x$ on $D$ with respect to a $k$-plane $V$, where $0\le k\le n-1$, and is $0$-symmetric at $y$ on $D$, with $y-x\notin V$. Then $\mu$ is $(k+1)$-symmetric at every point of $x+W$ on $D$ with respect to $W$, where
	\[
	W:=V+\operatorname{span}\{y-x\}.
	\]
	Consequently, if $\mu$ is $0$-symmetric at affinely independent points $y_0,\ldots,y_\ell$ on the same convex domain $D$, then it is $\ell$-symmetric at every point of their affine span on $D$, with symmetry plane $\operatorname{span}\{y_1-y_0,\ldots,y_\ell-y_0\}$.
\end{corollary}

Following Naber--Valtorta \cite{NV2017}, we introduce the following quantitative effective affine spanning. 

\begin{definition}\label{def:independent}
	A collection of points $x_0,\ldots,x_k\in\R^n$ is called \emph{affinely independent} if the vectors $x_1-x_0,\ldots,x_k-x_0$ are linearly independent. Given $\tau>0$, an ordered collection $(x_0,\ldots,x_k)$ is called \emph{$\tau$-independent} if
	\[
	\operatorname{dist}\left(x_j,
	x_0+\operatorname{span}\{x_1-x_0,\ldots,x_{j-1}-x_0\}\right)\ge\tau
	\qquad \text{for all }j=1,\ldots,k.
	\]
	Such a collection is said to \emph{$\tau$-effectively span} the $k$-dimensional affine plane
	\[
	L=x_0+\operatorname{span}\{x_1-x_0,\ldots,x_k-x_0\}.
	\]
	A set $F\subset\R^n$ $\tau$-effectively spans $L$ if there exist points $\{y_i\}_{i=0}^{k}\subset F$, which $\tau$-effectively spans $L$. 
\end{definition}

Next, we prove the following quantitative trace cone splitting result for stationary $p$-measures.
\begin{theorem}[Quantitative trace cone splitting]\label{tr cone-splitting}
	Let $1\le p<n$, $\varepsilon>0$, $\rho\in(0,1)$, and $0\le\Lambda<\infty$. There exists
	\[
	\delta=\delta(n,p,\Lambda,\varepsilon,\rho)\in(0,1/2)
	\]
	with the following property. Let $\mu\in\mathcal S_p(B_{10}(0))$ with $\bar\mu(B_{10}(0))\le\Lambda$, $x\in B_1(0)$, $0<r\le1$, and $k\in\{0,\ldots,n\}$. Suppose there are points $x_0,\ldots,x_k\in B_r(x)$, with $x_0=x$, satisfying
	\begin{enumerate}
		\item $\theta_\mu(x_j,2r)-\theta_\mu(x_j,\delta r)<\delta$ for $j=0,\ldots,k$;
		\item $(x_0,\ldots,x_k)$ $\rho r$-effectively spans a $k$-dimensional affine plane.
	\end{enumerate}
	Then $\mu$ is trace $(k,\varepsilon)$-symmetric on $B_r(x)$.
\end{theorem}

\begin{proof}
	
	Suppose the statement is false for some $k\in\{0,\ldots,n\}$. Then there exist fixed numbers
	$\varepsilon_0>0$ and $\rho>0$, together with a sequence $\delta_i\downarrow0$, $r_i\in(0,1]$ and a sequence of stationary measures $\mu_i\in \cal S_p(B_{10})$ with
	\[
	\bar\mu_i(B_{10}(0))\le \Lambda,
	\]
	and a sequence of points $\{x_j^i\}_{j=0}^k\subset B_{r_i}(x_0^i)$, with $x_0^i=x_i$, $\rho r_i$-effectively span a $k$-dimensional affine plane, satisfying
	\[
	\theta_{\mu_i}(x_j^i,2r_i)-\theta_{\mu_i}(x_j^i,\delta_i r_i)<\delta_i,
	\]
	but $\mu_i$ is not trace 
	$(k,\varepsilon_0)$-symmetric on $B_{r_i}(x_i)$.

	Set
	\[
	\nu_i:=(\mu_i)_{x_i,r_i},
	\qquad y_j^i:=\frac{x_j^i-x_i}{r_i}.
	\]
	Then $y_0^i=0$, $y_j^i\in B_1(0)$ and the normalized points $\{y_j^i\}_{j=0}^k$  $\rho$-effectively spans a $k$-dimensional plane. Moreover, for each $j=0,\ldots,k$, it holds 
	\[
	\theta_{\nu_i}(y_j^i,2)-\theta_{\nu_i}(y_j^i,\delta_i)<\delta_i.
	\]
	Since $\mu_i$ is not trace 
	$(k,\varepsilon_0)$-symmetric on $B_{r_i}(x_i)$, by Lemma~\ref{lem: trace B1 and Bx,r symm equiv}, $\nu_i$ is not trace $(k,\varepsilon)$-symmetric on $B_1(0)$.
	
	Since $x_i+r_iB_6(0)\subset B_7(0)$, $\nu_i$ is stationary on $B_6(0)$. Moreover, by the monotonicity formula, we have
	\begin{equation*}
		\bar\nu_i(B_6(0))
		=6^{n-p}\theta_{\mu_i}(x_i,6r_i)\le6^{n-p}\theta_{\mu_i}(x_i,6)
		=\bar\mu_i(B_6(x_i))\le\Lambda.
	\end{equation*}
	By compactness, Lemma~\ref{lemma:compactness os statinoary measures}, after passing to a subsequence if necessary, we may assume
	\[
	\nu_i\rightharpoonup\nu\in\mathcal S_p(B_6(0)),
	\qquad\bar\nu_i\rightharpoonup\bar\nu
	\qquad\text{locally on }B_6(0).
	\]
	Passing to a further subsequence, we may assume $y_j^i\to y_j\in\overline{B_1(0)}$ for every $j$, with $y_0=0$. Since effective spanning is preserved under the above limits, $\{y_j\}_{j=0}^k$ still $\rho$-effectively spans a $k$-dimensional plane $V:=\operatorname{span}\{y_1,\cdots,y_k\}$.

	Fix $j\in\{0,\ldots,k\}$ and set
	\[
	\eta_{i,j}:=(\nu_i)_{y_j^i,1},
	\qquad \eta_j:=\nu_{y_j,1}.
	\]
	Note that since $|y_j^i|\le1$ and $|y_j|\le1$, all these measures are defined on $B_4(0)$. By Lemma~\ref{lemma:weak converges of rescaled measure wrt r}, $\eta_{i,j}\rightharpoonup\eta_j$ locally on $B_4(0)$. Furthermore, we have 
	\[
	\theta_{\eta_{i,j}}(0,2)-\theta_{\eta_{i,j}}(0,\delta_i)<\delta_i.
	\]
	Applying Proposition~\ref{prop:0-symm} (with $t=2$ and $s_i=\delta_i/2$) implies that $\operatorname{tr}\eta_j$ is $0$-symmetric on $B_2(0)$, or equivalently, $\bar\nu$ is $0$-symmetric at $y_j$ on $B_2(y_j)$.
	
	For each $j$, we note that $B_1(0)\subset B_2(y_j)$ and so $\bar\nu$ is $0$-symmetric at each of $y_0,\ldots,y_k$ with respect to $V$ on the convex domain $D=B_1(0)$. Thus it follows from Corollary~\ref{cor:spine k} that $\bar\nu$ is $k$-symmetric at $y_0=0$ on $B_1(0)$ with respect to $V$.
	Choose $\chi\in C_c(B_6(0))$ with $0\le\chi\le1$ and $\chi=1$ on $B_2(0)$, and extend $\sigma:=\chi\bar\nu$ by zero to $\R^n$. This is a nonnegative Radon measure on $\R^n$  with $\sigma=\bar\nu$ on $B_1(0)$ and is $k$-symmetric on $B_1(0)$. Proposition~\ref{prop: sc global-metric} then gives
	\[
	d^{\rm sc}_{B_1}(\bar\nu_i,\sigma)
	=d^{\rm sc}_{B_1}(\bar\nu_i,\bar\nu)\xrightarrow{i\to\infty}0.
	\]
	This implies, for sufficiently large $i$, $\nu_i$ is trace $(k,\varepsilon)$-symmetric on $B_1(0)$, which is a contradiction.  The proof of theorem is thus complete. 
\end{proof}

\subsection{One-sided Reifenberg approximation}

In this section, we shall prove the following trace one-sided Reifenberg approximation result, which says that the quantitative trace stratum spanned by points with small density drop stays near an affine plane. 

\begin{proposition}[Trace one-sided Reifenberg approximation]\label{prop: tr one-side}
	Let $1\le p<n$, $\varepsilon>0$, $0<\rho\le1/10$, and $0\le\Lambda<\infty$. Then there exists
	\[
	\delta_2\leq\delta_2(n,p,\Lambda,\varepsilon,\rho)\in(0,1)
	\]
	with the following property. Suppose that $\mu\in\mathcal S_p(B_{10}(0))$, $\bar\mu(B_{10}(0))\le\Lambda$, $0<r\le1$, and $0\le k\le n-1$. If
	\[
	F:=\{y\in B_{2r}(0):
	\theta_\mu(y,5r)-\theta_\mu(y,\rho r)<\delta_2\}
	\]
	$\rho r$-effectively spans a $k$-dimensional affine plane $V$, then
	\[
	S^{k,tr}_{\varepsilon,\delta_2r}(\mu)\cap B_r(0)
	\subset B_{2\rho r}(V)\cap B_r(0).
	\]
\end{proposition}

The proof of Proposition \ref{prop: tr one-side} requires a technical lemma, which provides a uniform symmetry scale  from a small contraction with an orthogonal projection.
\begin{lemma}\label{lem: tr one-side need lemma}
	Let $1\le p<n$, $\varepsilon>0$, and $0\le\Lambda<\infty$. Then there exist
	\[
	\delta_3=\delta_3(n,p,\Lambda,\varepsilon)>0,
	\qquad \eta_3=\eta_3(n,p,\Lambda,\varepsilon)\in(0,1/4)
	\]
	such that the following holds for every $0\le k\le n-1$. Let $R>0$, $a\in\R^n$, and $\mu\in\mathcal S_p(B_{2R}(a))$ satisfy
	\[
	R^{p-n}\bar\mu(B_{2R}(a))\le\Lambda.
	\]
	Suppose that a $(k+1)$-dimensional linear subspace $P$, with orthonormal basis $e_1,\ldots,e_{k+1}$ and orthogonal projection $\Pi_P$, satisfies
	\begin{equation*}
		R^{p-n}\int_{B_R(a)}(\Pi_P)_{\alpha\beta}\,d\mu_{\alpha\beta}
		=R^{p-n}\sum_{j=1}^{k+1}
		\int_{B_R(a)}e_j^\alpha e_j^\beta\,d\mu_{\alpha\beta}
		<\delta_3.
	\end{equation*}
	Then, for every $x\in B_{R/2}(a)$, there exists $s\in[\eta_3R,R/4]$ such that $\mu$ is trace $(k+1,\varepsilon)$-symmetric on $B_s(x)$. In particular, if $R\le1$, then
	\[
	S^{k,tr}_{\varepsilon,\eta_3R}(\mu)\cap B_{R/2}(a)=\emptyset.
	\]
\end{lemma}

\begin{proof}
	By a simple rescaling argument, we may assume $a=0$ and $R=1$. Suppose the claim was false. Then there exist $\delta_i\downarrow0$, $\mu_i\in\mathcal S_p(B_2(0))$,  $P_i\in G(n,k+1)$ and points $x_i\in B_{1/2}(0)$ such that
	\[
	\bar\mu_i(B_2(0))\le\Lambda,
	\qquad
	\int_{B_1(0)}(\Pi_{P_i})_{\alpha\beta}\,d(\mu_i)_{\alpha\beta}
	<\delta_i,
	\]
	but $\mu_i$ is not trace $(k+1,\varepsilon)$-symmetric on $B_s(x_i)$ for any $s\in[\delta_i,1/4]$. By Lemma~\ref{lemma:compactness os statinoary measures} and compactness, taking a subsequence if necessary, we may assume that 
	\[
	\mu_i\rightharpoonup\mu\in \mathcal{S}_p(B_2(0))\quad\text{locally on }B_2(0),
	\quad P_i\to P
	\quad \text{and}\quad x_i\to x\in\overline{B_{1/2}(0)}.
	\]
	For $0\le\chi\le1$ with $\chi\in C_c(B_1(0))$, Lemma~\ref{lem:varying-tests} implies 
	\[
	\int\chi(\Pi_P)_{\alpha\beta}\,d\mu_{\alpha\beta}
	=\lim_{i\to\infty}
	\int\chi(\Pi_{P_i})_{\alpha\beta}\,d(\mu_i)_{\alpha\beta}=0.
	\]
	Consequently, the nonnegative measure $(\Pi_P)_{\alpha\beta}\,d\mu_{\alpha\beta}\equiv 0$ on $B_1(0)$.
	
	Next, we proceed as in the proof of Proposition \ref{prop:0-symm} to show the translation invariant of $\bar\mu$. Write $d\mu=A\,d\bar\mu$, where $A$ is symmetric and positive semidefinite and $\operatorname{tr}A=1$ for $\bar\mu$-almost every point. If $e_1,\ldots,e_{k+1}$ is an orthonormal basis of $P$, then
	\[
	0=\operatorname{tr}(\Pi_PA)
	=\sum_{j=1}^{k+1}e_j^TAe_j,
	\quad\bar\mu\text{-almost everywhere on }B_1(0).
	\]
	This implies $Ae_j=0$ for every $j$ and thus $Av=0$ for every $v\in P$. Substituting the vector field $X=\psi v$, where $\psi\in C_c^\infty(B_1(0))$, in \eqref{eq:stationry condition} yields
	\[
	\int\partial_v\psi\,d\bar\mu
	=p\int v^\beta\partial_\alpha\psi\,d\mu_{\alpha\beta}=0.
	\]
	Then we infer from \eqref{eq:spine-direction} that $\bar\mu$ is locally invariant under translations along $P$ on $B_1(0)$.
	
	Take $\lambda\in\operatorname{Tan}(\bar\mu,x)$. Then there exists a sequence $t_j\downarrow0$ with $\bar\mu_{x,t_j}\rightharpoonup\lambda$. Passing to the limit gives
	\[
	\int_{\R^n}\partial_v\varphi\,d\lambda=0
	\qquad \text{for all }\varphi\in C_c^\infty(\R^n).
	\]
	Hence $\lambda$ is globally translation invariant along $P$, and so by Corollary~\ref{cor:0-symm of trace tan},  $\lambda$ globally $0$-symmetric. It is thus a globally $(k+1)$-symmetric nonnegative Radon measure.
	
	Choose a scale $s=t_j<1/4$ small so that
	\[
	d^{\rm sc}_{B_1}(\bar\mu_{x,s},\lambda)<\varepsilon/3.
	\]
	By Lemma~\ref{lemma:weak converges of rescaled measure wrt r} and Proposition~\ref{prop: sc global-metric}, we have
	\[
	d^{\rm sc}_{B_1}((\bar\mu_i)_{x_i,s},\bar\mu_{x,s})\xrightarrow{i\to\infty}0.
	\]
	Thus, for all sufficiently large $i$, we have $\delta_i<s$ and
	\[
	d^{\rm sc}_{B_1}((\bar\mu_i)_{x_i,s},\lambda)\leq 	d^{\rm sc}_{B_1}((\bar\mu_i)_{x_i,s},\bar\mu_{x,s})+d^{\rm sc}_{B_1}(\bar\mu_{x,s},\lambda)<\varepsilon,
	\]
	contracting the choice of $x_i$. The proof is thus complete. 
	
\end{proof}

The following example shows that in general, the condition $v^\beta d\mu_{\alpha\beta}=0$ for all $v\in P$ does not imply translation invariance of the full matrix-valued measure $\mu$ along $P$.

\begin{example}\label{exam:trace-translation-only}
	Let $n\ge3$ and $P=\operatorname{span}\{e_1,\ldots,e_k\}$, where
	\begin{equation*}
		1\le k\le n-2.
	\end{equation*}
	Set $\Pi=\Pi_{P^\perp}$, $a=e_{k+1}$, $b=e_{k+2}$, and
	\begin{equation*}
		B=a\otimes a-b\otimes b.
	\end{equation*}
	Take $h(t)=\sin t$ and constants $c>0$ and $\varepsilon\ne0$ with
	\begin{equation*}
		|\varepsilon|\,\|h\|_{L^\infty(\R)}<c.
	\end{equation*}
	Define
	\begin{equation*}
		d\mu_{\alpha\beta}(x)=M_{\alpha\beta}(x)\,dx,
		\qquad M(x)=c\Pi+\varepsilon h(x_1)B.
	\end{equation*}
	For every $1\le p<n$, $\mu$ is a stationary $p$-measure on $\R^n$. It satisfies
	\[
	\bar\mu=c(n-k)\mathcal L^n
	\quad \text{and}\quad  v^\beta\,d\mu_{\alpha\beta}=0\quad \text{for all }v\in P,
	\]
	but $\mu$ is not locally translation invariant along $P$ on any nonempty open set.
\end{example}

\begin{proof}
	The matrix $M$ is symmetric, and for every $\xi\in\R^n$,
	\[
	\xi^TM(x)\xi
	\ge\bigl(c-|\varepsilon|\|h\|_\infty\bigr)|\Pi\xi|^2\ge0.
	\]
	Thus $\mu$ is a positive-semidefinite matrix-valued Radon measure. Its quadratic form satisfies the Cauchy--Schwarz inequality with constant $1$. Since $\operatorname{tr}B=0$ and both $\Pi$ and $B$ annihilate $P$, the trace and kernel identities follow. Moreover, since $e_1\in P$, we have 
	\[
	\partial_\beta M_{\alpha\beta}
	=\varepsilon h'(x_1)B_{\alpha1}=0.
	\]
	Furthermore, integration by parts gives the stationarity identity
	\begin{equation*}
		\int_{\R^n}\operatorname{div}X\,d\bar\mu
		-p\int_{\R^n}\partial_\beta X^\alpha\,d\mu_{\alpha\beta}=0
		\quad\text{for all } X\in C_c^1(\R^n,\R^n).
	\end{equation*}
	On the other hand, since $\sin x_1$ is nonconstant on every open interval, in any nonempty open set, we may choose $x$ and a sufficiently small $t$ with $x,x+te_1$ in that set and $M(x+te_1)\ne M(x)$. Thus $\mu$ is not translation invariant on a neighborhood of $x$. 
\end{proof}

\begin{proof}[Proof of Proposition~\ref{prop: tr one-side}]
	Set $\nu=\mu_{0,r}$. Then $\nu$ is stationary on $B_8(0)$ and the monotonicity formula implies
	\[
	\bar\nu(B_8(0))
	=8^{n-p}\theta_\mu(0,8r)
	\le8^{n-p}\theta_\mu(0,8)
	=\bar\mu(B_8(0))\le\Lambda.
	\]
	Note that the set $r^{-1}F$ $\rho$-effectively spans $r^{-1}V$ and its points have density drop less than $\delta_2$ between radii $\rho$ and $5$. 
	
	Our aim is to show that every $x\in B_1(0)\setminus B_{2\rho}(r^{-1}V)$, $\nu$ is trace $(k+1,\varepsilon)$-symmetric on $B_t(x)$ with $\delta_2\le t\le1$. 
	
	To this end, choose a $\rho$-independent frame $y_0,\ldots,y_k\in r^{-1}F$ and write
	\[
	L:=r^{-1}V=y_0+W,
	\qquad W:=\operatorname{span}\{y_1-y_0,\ldots,y_k-y_0\}.
	\]
	Fix $x\in B_1(0)\setminus B_{2\rho}(L)$. For $0<s<\rho/8$, we have $B_{2s}(x)\subset B_5(y_j)\setminus B_\rho(y_j)$ for every $j\leq k$. 	Set $d\nu=A\,d\bar\nu$ and for a vector field $v$, write $Q_z(v):=v^TA(z)v$. Then $Q_z(v)\ge0$, $Q_z(v)\le|v|^2$, and
	\[
	Q_z(u+v)\le2Q_z(u)+2Q_z(v).
	\]
	By the monotonicity formula, we have
	\[
	\int_{B_{2s}(x)}Q_z(z-y_j)\,d\bar\nu(z)
	\le C(n,p)\bigl[\theta_\nu(y_j,5)-\theta_\nu(y_j,\rho)\bigr]
	\le C(n,p)\delta_2.
	\]
	Applying the quadratic inequality to $y_j-y_0=(z-y_0)-(z-y_j)$, we obtain 
	\[
	\int_{B_{2s}(x)}Q_z(y_j-y_0)d\bar{\nu}(z)	\lesssim \int_{B_{2s}(x)}Q_z(z-y_j)d\bar{\nu}(z)+\int_{B_{2s}(x)}Q_z(z-y_0)d\bar{\nu}(z)
	\leq c(n,p)\delta_2.
	\]
	Since $\{y_j\}_{j=0}^k$ is $\rho$-independent, we have 
	\begin{equation}\label{eq: tr(3.4)}
		s^{-(n-p)}\int_{B_{2s}(x)}(\Pi_W)_{\alpha\beta}\,d\nu_{\alpha\beta}
		\le C(n,p,\rho)s^{-(n-p)}\delta_2.
	\end{equation}

	Let $\pi_L$ denote affine orthogonal projection onto $L$ and for $z\in B_{2s}(x)$, set
	\[
	h(z):=\frac{z-\pi_Lz}{|z-\pi_Lz|}.
	\]
	For each $z\in B_{2s}(x)$, $|z-\pi_Lz|\ge\rho$, $|z-y_0|\le4$ and
	\[
	z-\pi_Lz=(z-y_0)-\Pi_W(z-y_0).
	\]
	It follows from the above estimates and \eqref{eq: tr(3.4)} that
	\[
	\int_{B_{2s}(x)}Q_z(h(z))\,d\bar\nu(z)
	\le C(n,p,\rho)\delta_2.
	\]
	Note also that $|h(z)-h(x)|\le C\rho^{-1}|z-x|$. Since $4s<1$, by the monotonicity formula, for $0<t\le4s$,
	we have
	\[
	t^{-(n-p)}\bar\nu(B_t(x))\le\theta_\nu(x,1)
	=\bar\nu(B_1(x))\le\Lambda.
	\]
	It follows that
	\begin{align*}
		&\quad (2s)^{-(n-p)}\int_{B_{2s}(x)}Q_z(h(x))\,d\bar\nu(z)\\
		&\le2(2s)^{-(n-p)}\int_{B_{2s}(x)}Q_z(h(x)-h(z))\,d\bar\nu(z)
		+2(2s)^{-(n-p)}\int_{B_{2s}(x)}Q_z(h(z))\,d\bar\nu(z)\\
		&\le C(n,p,\rho)\bigl(s^2\Lambda+s^{-(n-p)}\delta_2\bigr).
	\end{align*}
	Applying the previous estimate, together with \eqref{eq: tr(3.4)}, implies that for the $(k+1)$-dimensional subspace $P:=W\oplus\R h(x)$, we have 
	\[
	(2s)^{-(n-p)}\int_{B_{2s}(x)}(\Pi_P)_{\alpha\beta}\,d\nu_{\alpha\beta}
	\le C(n,p,\rho)\bigl(s^2\Lambda+s^{-(n-p)}\delta_2\bigr).
	\]

	Note that
	\[
	(2s)^{-(n-p)}\bar\nu(B_{4s}(x))\le2^{n-p}\Lambda.
	\]
	Apply Lemma~\ref{lem: tr one-side need lemma} with $\Lambda_*:=2^{n-p}\Lambda$ and denote the corresponding constants by $\delta_3$ and $\eta_3$. First, choose $s_0\in(0,\rho/8)$ small enough so that
	\[
	C(n,p,\rho)s_0^2\Lambda<\delta_3/2.
	\]
	Then choose $\delta_2>0$ so small that
	\[
	C(n,p,\rho)s_0^{-(n-p)}\delta_2<\delta_3/2,
	\qquad \delta_2\le2\eta_3s_0.
	\]
	Then Lemma~\ref{lem: tr one-side need lemma} (with $a=x$ and $R=2s_0$) implies that $\bar\nu$ is  trace $(k+1,\varepsilon)$-symmetric on $B_t(x)$ with
	\[
	\delta_2\le2\eta_3s_0\le t\le s_0/2<1.
	\]
	This completes the proof.
\end{proof}

For our later covering argument, we need 
the auxiliary result, which
shows that if the set of points with almost maximal density effectively spans an affine $k$-plane, then all points on that $k$-plane have almost  maximal density as well. 

\begin{lemma}\label{lem: no energy drop}
	Let $1\le p<n$, $0\le\Lambda<\infty$, $0<\rho\le1/10$, $0<\tau\le1$ and $\eta>0$. Then there exists
	\[
	\delta_4=\delta_4(n,p,\Lambda,\rho,\tau,\eta)\in(0,1)
	\]
	with the following property. Suppose $\mu\in\mathcal S_p(B_{10}(0))$ with $\bar\mu(B_{10}(0))\le\Lambda$ and $0<r\le1$. Set
	\[
	E:=\sup_{y\in B_{2r}(0)}\theta_\mu(y,5r).
	\]
	If
	\[
	F:=\{y\in B_{2r}(0):\theta_\mu(y,\delta_4r)>E-\delta_4\}
	\]
	$\rho r$-effectively spans a $k$-dimensional affine plane $L\subset\R^n$, where $0\le k\le n$, then for all $\tau\le t\le1$, it holds 
	\[
	\theta_\mu(x,tr)\ge E-\eta
	\quad \text{for all }x\in L\cap B_{2r}(0).
	\]
\end{lemma}

\begin{proof}
	If the conclusion fails, then we rescale each member of a contradicting sequence by its radius $r_i$. Set $\nu=\mu_{0,r}$, as in the proof of Proposition~\ref{prop: tr one-side}, the measures $\nu_i$ are stationary on $B_8(0)$ and satisfy $\bar\nu_i(B_8(0))\le\Lambda$. Passing to a subsequence, there are $\delta_i\downarrow0$, $\rho$-independent frames $y_i^0,\ldots,y_i^k\in B_2(0)$ spanning affine planes $L_i$, $x_i\in L_i\cap B_2(0)$, and $t_i\in[\tau,1]$ such that, with
	\[
	E_i:=\sup_{y\in B_2(0)}\theta_{\nu_i}(y,5),
	\]
	we have
	\begin{equation}\label{eq:bad}
		\theta_{\nu_i}(y_i^j,\delta_i)>E_i-\delta_i\quad 
		\forall j=0,\ldots,k \text{ and } \theta_{\nu_i}(x_i,t_i)<E_i-\eta.
	\end{equation}
	Since $0\le E_i\le5^{p-n}\Lambda$, Lemma~\ref{lemma:compactness os statinoary measures} implies, up to a further subsequence if necessary,
	\[
	\nu_i\rightharpoonup\nu\in \mathcal{S}_p(B_8(0))\ \text{locally on }B_8(0),
	\quad E_i\to E_\infty,
	\quad y_i^j\to y^j,
	\quad x_i\to x.
	\]
	Since the effective independence is preserved under the above convergence, $y^0,\ldots,y^k\in \bar{B_2}$ span a $k$-plane $L$ and $x\in L\cap\overline{B_2(0)}$. 
	
	Fix $j$ and $s\in(0,5)$ with $\bar\nu(\partial B_s(y^j))=0$. Since $y_i^j\to y^j$ and $\bar{\nu}_i\weakto \bar{\nu}$, we infer from $\bar\nu(\partial B_s(y^j))=0$ that
	\[
	\bar\nu_i(B_s(y_i^j))\xrightarrow{i\to\infty}\bar\nu(B_s(y^j))
	\quad \text{and}\quad 
	\theta_{\nu_i}(y_i^j,s)\xrightarrow{i\to\infty}\theta_\nu(y^j,s).
	\]

	For large $i$, we have $\delta_i<s<5$ and so it follows from the monotonicity formula that 
	\[
	E_i-\delta_i
	<\theta_{\nu_i}(y_i^j,\delta_i)
	\le\theta_{\nu_i}(y_i^j,s)
	\le\theta_{\nu_i}(y_i^j,5)\le E_i.
	\]
	Thus $\theta_\nu(y^j,s)=E_\infty$ for every such radius $s$. Since there are at most countably many exceptional radii, by the monotonicity inequality, $\theta_\nu(y^j,s)=E_\infty$ holds for every $s\in(0,5)$. Proposition~\ref{prop:0-symm} implies that $\bar\nu$ is $0$-symmetric at $y^j$ on $B_5(y^j)$.
	
	Note that as $|y^j|\le2$, the convex domain $D:=B_3(0)\subset B_5(y^j)$ for every $j$. Thus we obtain from Corollary~\ref{cor:spine k} that $\bar\nu$ is locally translation invariant along
	\[
	W:=\operatorname{span}\{y^1-y^0,\ldots,y^k-y^0\}
	\]
	on $D$. For any $z\in (y_0+W)\cap\overline{B_2(0)}$ and $0<s<1$, both $\overline{B_s(z)}$ and $\overline{B_s(y^0)}$ lie in $D$ and $z-y^0\in W$. Hence
	\begin{equation}\label{eq:spine-density}
		\theta_\nu(z,s)=\theta_\nu(y^0,s)=E_\infty.
	\end{equation}

	Choose $s\in(0,\tau)$ with $\bar\nu(\partial B_s(x))=0$. Then $s<t_i$ for every $i$ and \eqref{eq:bad} implies
	\[
	\theta_{\nu_i}(x_i,s)\le\theta_{\nu_i}(x_i,t_i)<E_i-\eta.
	\]
	Passing to the limit implies $\theta_\nu(x,s)\le E_\infty-\eta$, contradicting \eqref{eq:spine-density}.
\end{proof}

For the proof of our later covering argument, we require an auxiliary result.
\begin{lemma}\label{lem:projection density}
	Fix $0<\rho<1/100$, $0<\tau<1$, $\eta>0$, $\Lambda>0$, there exist
	$\sigma=\sigma(n,p,\Lambda,\rho,\tau,\eta)$ and
	$\delta=\delta(n,p,\Lambda,\rho,\tau,\eta,\sigma)$  such that if
	$0<s\le R$, $B_{2s}(a)\subset B_{2R}(x_0)$ and
	$F_\delta(a,s)$ \(\frac{\rho}{10} s\)-effectively spans a $k$-plane $L$, then for any $x\in B_s$ with $\dist(x,L)\le2\sigma s$, where $\rho s\le b\le s$, 
	we have
	\begin{equation}\label{eq:new-transfer}
		\theta_\mu(x,tb)>E-\eta\qquad \text{for all }\tau\le t\le 1.
	\end{equation}
\end{lemma}

\begin{proof}
	Set \(E(a,s)=\sup_{y\in B_{2s}(a)}\theta_\mu(y,5s)\).
	For any $y\in F_\delta(a,s)$, by the monotonicity formula, we have 
	\[
	E\geq E(a,s)\geq \tht_\mu(y,5s)\geq \tht_\mu(y,\delta s)>E-\delta.
	\]
	Since 
	\[
	\{y\in B_{2s}(a):\tht_\mu(y,\delta s)>E(a,s)-\delta\}\supset F_\delta(a,s),
	\]
	the first set  $\frac{\rho s}{10}$-effectively spans $L$.
	Then applying Lemma \ref{lem: no energy drop} with $\delta\leq \delta_4$, for any $P\in L\cap B_{2s}(a)$ and $\tau\rho/2 \le t'\le 1$, we have 
	\[
	\theta_\mu(P,t's)>E(a,s)-\frac\eta 4>E-\delta-\frac\eta 4.
	\]
	For any $x\in B_s(a)$ with $\dist(x,L)\leq 2\sigma s$, set $P=\Pi_L(x)$. Then $|P-x|\le 2\sigma s$, $P\in L\cap B_{2s}(a)$. Since $B_{tb-|P-x|}(P)\subset B_{tb}(x)$ and 
	\[
	\tau\rho s/2\leq tb-|P-x|\leq s,
	\]
	we have 
	\[
	\begin{aligned}
		\theta_\mu(x,tb)
		& = (tb)^{p-n}\bar\mu\left(B_{tb}(x)\right) \geq (tb)^{p-n}\bar\mu\left(B_{tb-|P-x|}(P)\right)\\
		& = \left(\frac{tb}{tb-|P-x|}\right)^{p-n}\tht_\mu\left(P,tb-|P-x|\right)\\
		& > \left(1-\frac{2\sigma s}{\tau\rho s}\right)^{n-p}\left(E-\delta-\frac{\eta}{4}\right).
	\end{aligned}
	\]
	Choosing $\delta<\frac{\eta}{4}$ and $\sigma$ small enough such that
	\[
	E\left(1-\left(1-\frac{2\sigma}{\tau\rho}\right)^{n-p}\right)
	<\frac{\eta}{2},
	\]
	then we obtain
	\[
	\begin{aligned}
		\theta_\mu(x,tb)
		&>E-\frac{\eta}{2}-\left(1-\frac{2\sigma}{\tau\rho}\right)^{n-p}\left(\delta+\frac{\eta}{4}\right)\\
		&>E-\frac{\eta}{2}-\delta-\frac{\eta}{4}>E-\eta.
	\end{aligned}
	\]
	This proves \eqref{eq:new-transfer}.
\end{proof}

\section{Quantitative analysis of $\A_p$}\label{sec:admissible-analysis}
Throughout this section, we assume $1\le p<n$ and $\A_p$ is a fixed admissible class. 

\subsection{Rigidity}

For admissible stationary $p$-measures in $\A_p$, we prove the full homogeneity from vanishing density drop; comparing it with Proposition~\ref{prop:0-symm}.
\begin{lemma}\label{lem:admissible-sequential}
	Suppose $\mu_i\in\A_p(B_R(a))$ converge locally weakly to $\mu$, $s_i\downarrow0$ and
	\begin{equation*}
		\theta_{\mu_i}(a,R)-\theta_{\mu_i}(a,s_iR)\xrightarrow{i\to\infty}0.
	\end{equation*}
	Then $\mu\in\A_p(B_R(a))$ and $\mu$ is $0$-symmetric at $a$ on $B_R(a)$.
\end{lemma}

\begin{proof}
	By translation, we may assume $a=0$. That $\mu\in\A_p(B_R(0))$ follows directly from \textup{(A1)}. Next, we prove the 0-symmetry of $\mu$ on $B_R(0)$.
	
	For each $0<t<R$ and all sufficiently large $i$, the monotonicity formula implies
	\[
	0\le\theta_{\mu_i}(0,t)-\theta_{\mu_i}(0,s_iR)
	\le\theta_{\mu_i}(0,R)-\theta_{\mu_i}(0,s_iR)\longrightarrow0.
	\]
	Proposition~\ref{prop:0-symm}, with outer radius $t$ and inner radius $s_iR/t$, yields that $\bar\mu$ is homogeneous on $B_t(0)$. Since $t<R$ is arbitrary, $\bar\mu$ is homogeneous on $B_R(0)$. It follows from \textup{(A3)} that $\mu$ is homogeneous on $B_R(0)$. 
	
\end{proof}

For admissible stationary measures, the next result shows that full matrix symmetry and trace symmetry are equivalent. 
\begin{proposition}\label{prop:admissible-exact-lift}
	Let $\mu\in\A_p(B_R(a))$ and $V$ be a linear $k$-plane with $0\le k\le n$. Then $\mu$ is $k$-symmetric at $a$ on $B_R(a)$ with respect to $V$ if and only if $\bar\mu$ is $k$-symmetric at $a$ on $B_R(a)$ with respect to $V$. If $\mu|_{B_R(0)}\in\A_p(B_R(0))$ for every $R>0$, then the same conclusion holds globally.
\end{proposition}

\begin{proof}
	The forward implication is clear by definition. For the converse, by translation, we may assume $a=0$. By \textup{(A3)}, $\mu$ is homogeneous at $0$ on $B_R(0)$. 
	
	Fix a unit vector $v\in V$, $0<\rho<R$, $0<t<\frac{R-\rho}{2}$ and write $b=tv$, $s=\frac{R+\rho}{2}$. 	Then $B_\rho(0)\subset B_s(b)\Subset B_R(0)$. By the homogeneity and translation invariance of $\bar\mu$, we have
	\[
	\int\bigl(x\cdot\nabla\varphi+(n-p)\varphi\bigr)\,d\bar\mu\stackrel{\eqref{eq:spine-euler}}{=}0
	\quad \text{and}\quad \int\partial_{tv}\varphi\,d\bar\mu\stackrel{\eqref{eq:spine-direction}}{=}0
	\qquad \forall \varphi\in C_c^1(B_R(0)).
	\]
	Thus 
	\[
	\int\bigl((x-b)\cdot\nabla\varphi+(n-p)\varphi\bigr)\,d\bar\mu=0,
	\]
	which implies that $\bar\mu$ is homogeneous at $b$ on $B_s(b)$ by \eqref{eq:spine-euler}. By \textup{(A3)}, $\mu$ is homogeneous at $b$ on $B_s(b)$ as well.
	
	For $\varphi\in C_c^1(B_\rho(0))$, we obtain from the homogeneity of $\mu$ on $B_{\rho}(0)$ and on $B_s(b)$ that
	\[
	\int\bigl(x\cdot\nabla\varphi+(n-p)\varphi\bigr)\,d\mu_{\alpha\beta}\stackrel{\eqref{eq:spine-euler}}{=}0
	\quad \text{and}\quad 
	\int\bigl((x-tv)\cdot\nabla\varphi+(n-p)\varphi\bigr)\,d\mu_{\alpha\beta}\stackrel{\eqref{eq:spine-euler}}{=}0.
	\]
	Taking difference above gives $\int\partial_v\varphi\,d\mu_{\alpha\beta}=0$. Letting $\rho\uparrow R$ and applying Lemma~\ref{lem:spine} proves the local translation invariance of $\mu$ along $v$. This implies that $\mu$ is $k$-symmetric at $a$ on $B_R(a)$ with respect to $V$. 
\end{proof}

As an immediate corollary, we obtain the following translation rigidity for admissible stationary measures. 
\begin{corollary}\label{cor:admissible-cone-translation}
	Let $\mu\in\A_p(B_R(a))$ be $0$-symmetric at $a$ and $P$ be a linear $k$-plane. If
	\begin{equation}\label{eq:contraction}
		v^\beta\,d\mu_{\alpha\beta}=0
		\quad\text{on }B_R(a)\quad\text{for every }v\in P,
	\end{equation}
	then $\mu$ is  translation invariant along $P$ and hence is $k$-symmetric with respect to $P$.
\end{corollary}

\begin{proof}
	For each $\varphi\in C_c^1(B_R(a))$, consider the vector field $X=\varphi v$. Testing \eqref{eq:stationry condition} with $X$ and using symmetry of the tensor and \eqref{eq:contraction}, we obtain 
	\[
	\int\partial_v\varphi\,d\bar\mu=0
	\qquad \text{for all } v\in P.
	\]
	This implies $\bar\mu$ is translation invariant along $P$. The claim follows from Proposition~\ref{prop:admissible-exact-lift}.
\end{proof}

\subsection{Comparison of quantitative symmetries and strata}

For admissible stationary measures, the next result shows that the quantitative full matrix symmetry and quantitative trace symmetry are equivalent. 
\begin{lemma}\label{lem:admissible-quant-comparison}
	For $b>1$, $\Lambda\ge0$, and $\varepsilon>0$, there exists
	\[
	\delta=\delta(n,p,b,\Lambda,\varepsilon,\A_p)\in(0,\varepsilon)
	\]
	such that, for every $0\le k\le n$ and $\mu\in\A_p(B_b(0))$ with $\bar\mu(B_b)\le\Lambda$, if $\mu$ is trace $(k,\delta)$-symmetric on $B_1$, then it is $(k,\varepsilon)$-symmetric on $B_1$.
\end{lemma}

\begin{proof}
	If the claim fails, then there are $\delta_i\downarrow0$ and  $\mu_i\in\A_p(B_b(0))$, $(k,\delta_i)$-symmetric on $B_1$ with $\bar\mu_i(B_b)\le\Lambda$, but $\mu_i$ is not $(k,\varepsilon)$-symmetric on $B_1$. Passing to a subsequence if necessary, we may assume by local compactness and \textup{(A1)} that
	\[
	\mu_i\rightharpoonup\mu\in\A_p(B_b)\quad\text{locally on }B_b.
	\]
	Choose scalar $k$-symmetric comparison measures $\lambda_i$ on $B_1$ with symmetry planes $V_i\in G(n,k)$ such that $d_{B_1}^{\rm sc}(\bar\mu_i,\lambda_i)<\delta_i$. Passing to a subsequence if necessary, we may assume $V_i\to V$. Then $\lambda_i\rightharpoonup\bar\mu$ locally on $B_1$. Lemma~\ref{lem:symm compactness} implies that $\bar\mu$ is $k$-symmetric on $B_1$ with respect to $V$.
	
	By \textup{(A2)}, $\mu|_{B_1}\in\A_p(B_1)$. Proposition~\ref{prop:admissible-exact-lift} implies that $\mu$ is $k$-symmetric on $B_1$. Choose $\chi\in C_c(B_b)$ with $0\le\chi\le1$ and $\chi=1$ on a neighborhood of $\overline{B_1}$. Extending $\chi\mu$ by zero gives a global comparison measure $\sigma$ which is $k$-symmetric on $B_1$. Since
	\[
	d_{B_1}(\mu_i,\sigma)=d_{B_1}(\mu_i,\mu)\xrightarrow{i\to \infty}0,
	\]
	we have for large $i$, $\mu_i$ are $(k,\varepsilon)$-symmetric, which is a contradiction.
\end{proof}

As an immediate corollary to Lemma \ref{lem:admissible-quant-comparison}, we obtain that for admissible stationary measures, the quantitative strata and quantitative trace strata are essentially equivalent. 
\begin{proposition}\label{prop:admissible-strata-comparison}
	Let $B_{10}(0)\subset\Omega$, $\mu\in\A_p(\Omega)$ with $\bar\mu(B_{10})\le\Lambda$. For each $\varepsilon>0$, there exists $\delta=\delta(n,p,\Lambda,\varepsilon,\A_p)>0$ such that for $0<r\le1$, we have
	\begin{equation}\label{eq:admissible-strata-inclusions}
		S_{\varepsilon,r}^{k}(\mu)\cap B_3
		\subset S_{\delta,r}^{k,\tr}(\mu)\cap B_3
		\quad \text{and}\quad 		S_\varepsilon^{k}(\mu)\cap B_3
		\subset S_\delta^{k,\tr}(\mu)\cap B_3.
	\end{equation}
	Moreover, the following identity holds on $\Omega$: 
	\begin{equation}\label{eq:admissible-classical-equality}
		S^k(\mu)=S^{k,\tr}(\mu).
	\end{equation}
\end{proposition}

\begin{proof}
	For $x\in B_3$ and $0<s\le1$, \textup{(A2)} gives $\mu_{x,s}|_{B_2}\in\A_p(B_2)$. By the monotonicity formula, we have 
	\[
	\operatorname{tr}(\mu_{x,s})(B_2)
	=2^{n-p}\theta_\mu(x,2s)
	\le2^{n-p}\theta_\mu(x,5)
	\le(2/5)^{n-p}\Lambda.
	\]
	Thus Lemma~\ref{lem:admissible-quant-comparison} implies the first inclusion in \eqref{eq:admissible-strata-inclusions} and thus also the second inclusion by taking intersecting over $r$. Equation \eqref{eq:admissible-classical-equality} follows from Proposition~\ref{prop:admissible-exact-lift}, Lemmas~\ref{lem:strata-char} and~\ref{lem:stratum-tangent-symmetry}.
\end{proof}

\section{Reifenberg theorems and \texorpdfstring{$L^2$}{L2}-best approximation}
\label{sec:reifenberg and l2 for trace}

In this section, we shall recall the quantitative Reifenberg theorems obtained in \cite{NV2017}, which will be used in the covering arguments. Then we will establish $L^2$-best approximation theorems, which provides estimates of Jone's numbers by density drops. Throughout this section, we assume $1\le p<n$. 

\subsection{Jones numbers and quantitative Reifenberg theorems}
We first recall the definition of Jone's number $\beta_2$, which quantifies how close the support of a measure $\nu$ is to a $k$-dimensional affine subspace.
\begin{definition}\label{jone number}
	Let $\nu$ be a nonnegative Borel measure on $\R^n$ and $0\le k\le n-1$. For $x\in\R^n$ and $r>0$, the $k$-dimensional Jone's number is defined as 
	\[
	\beta_{2,\nu}^k(x,r)^2
	:=r^{-k-2}\inf_L\int_{B_r(x)}\operatorname{dist}(y,L)^2\,d\nu(y),
	\]
	where the infimum is over all affine $k$-planes $L\subset\R^n$. 
\end{definition}

Observe that Jone's numbers are monotone with respect to measure: if $\nu'\le\nu$, then $\beta_{2,\nu'}^k\le\beta_{2,\nu}^k$. Moreover, we have $(\beta_{2,c\nu}^k)^2=c(\beta_{2,\nu}^k)^2$ for $c>0$. Set
\[
\nu^{a,R}(E):=R^{-k}\nu(a+RE).
\]
By changing variables and scaling, we obtain   
\begin{equation}\label{eq:jones-scaling}
	\beta_{2,\nu^{a,R}}^k(z,s)^2
	=\beta_{2,\nu}^k(a+Rz,Rs)^2.
\end{equation}

We shall need the following versions of quantitative Reifenberg theorems from \cite{NV2017}. The first one is the discrete Reifenberg theorem from \cite[Theorem 3.4]{NV2017}.

\begin{theorem}[Discrete Reifenberg]\label{thm: disc reifenberg}
	There exist constants $\delta_6=\delta_6(n)>0$ and $C_R=C_R(n)$ with the following property. Let $R>0$, $a\in\R^n$, and $0\le k\le n-1$. Suppose that $\{B_{r_i}(x_i)\}_i$ is a family of pairwise disjoint balls contained in $B_{2R}(a)$, with $x_i\in B_R(a)$. Set
	\[
	\nu:=\sum_i\omega_k r_i^k\delta_{x_i},
	\qquad \omega_0:=1.
	\]
	If, for every $z\in B_R(a)$ and $0<s<R/10$, it holds 
	\begin{equation*}
		\int_{B_s(z)}\int_0^s\beta_{2,\nu}^k(y,t)^2\,\frac{dt}{t}\,d\nu(y)
		<\delta_6^2s^k,
	\end{equation*}
	then we have the uniform estimate
	\[
	\sum_i r_i^k\le C_R R^k.
	\]
\end{theorem}

\begin{proof}
	This is essential proved in \cite[Theorem 3.4]{NV2017}. The only difference is that here we require an extra upper bound on $s$, namely $s<R/10$. On the other hand, it is easy to see that balls with radius comparable to $R$ already satisfies the uniform estimate by disjointness. We include the simple proof below for completeness. 
	
	Set $\ell=R/100$. As the balls $\{B_{r_i}(x_i)\}_i$ are pairwise disjoint, we have
	\[
	\sum_{r_i\ge\ell}r_i^k
	\le\ell^{k-n}\sum_i r_i^n
	\le\ell^{k-n}(2R)^n\le C(n)R^k.
	\]
	Cover $B_R(a)$ by $N(n)$ balls $B_\ell(a_j)$. For each $j$, let $\nu_j$ consist of the atoms of $\nu$ with $x_i\in B_\ell(a_j)$ and $r_i<\ell$. The associated balls are disjoint and contained in $B_{2\ell}(a_j)$.
	
	Consider any $B_s(z)\subset B_{2\ell}(a_j)$ with $\nu_j(B_s(z))>0$ and choose an atom $y\in B_s(z)$ of $\nu_j$. Then $y\in B_R(a)$, $s\le2\ell<R/5$ and $B_s(z)\subset B_{2s}(y)$. Hence
	\[
	\int_{B_s(z)}\int_0^s\beta_{2,\nu_j}^k(w,t)^2\,\frac{dt}{t}\,d\nu_j(w)
	\le \int_{B_{2s}(y)}\int_0^{2s}\beta_{2,\nu}^k(w,t)^2\,\frac{dt}{t}\,d\nu(w)
	<2^k\delta_6^2s^k.
	\]
	Choose $\delta_6$ small enough that $2^k\delta_6^2$ is less than $\delta$ from \cite[Theorem 3.4]{NV2017}. Applying \cite[Theorem 3.4]{NV2017} on $B_{2\ell}(a_j)$ and using \eqref{eq:jones-scaling}, we obtain
	\[
	\sum_{\substack{x_i\in B_\ell(a_j)\\r_i<\ell}}r_i^k\le C(n)\ell^k.
	\]
	Summing over $j$ and adding the estimate for $r_i\ge\ell$, we obtain
	\[
	\sum_i r_i^k\le C_R R^k.
	\]
	The proof is thus complete. 
\end{proof}

We also need the following rectifiable Reifenberg theorem from \cite[Theorem 3.3]{NV2017}.
\begin{theorem}[Rectifiable Reifenberg]\label{thm: rectifiable reifenberg}
	There exist constants $\delta_7=\delta_7(n)>0$ and $C=C(n)$ with the following property. Let $R>0$, $a\in\R^n$, $0\le k\le n-1$ and  $S\subset B_{2R}(a)$ be $\mathcal H^k$-measurable. Suppose for every ball $B_s(z)\subset B_{2R}(a)$, there holds
	\begin{equation*}
		\int_{B_s(z)}\int_0^s\beta_{2,\mathcal H^k|_S}^k(y,t)^2\,\frac{dt}{t}\,d\nu(y)
		<\delta_7^2s^k.
	\end{equation*}
	Then $T:=S\cap B_R(a)$ is countably $k$-rectifiable and $\mathcal H^k(T\cap B_s(z))\le Cs^k$ for each $z\in T$ and $0<s\le R$.
\end{theorem}

\subsection{$L^2$-best approximation from trace symmetry}

For $\mu\in\mathcal S_p(\Omega)$ with $\overline{B_{10r}(y)}\subset\Omega$, we write
\begin{equation}\label{eq:L2-density-drop}
	\begin{split}
		W_r^\mu(y):=W_r(y)
		&:=\int_{B_{10r}(y)\setminus B_r(y)}
		\frac{(z-y)^\alpha(z-y)^\beta}{|z-y|^{n-p+2}}\,d\mu_{\alpha\beta}(z)\\
		&=\frac{\theta_\mu(y,10r)-\theta_\mu(y,r)}{p}\ge0.
	\end{split}
\end{equation}

We shall prove the following trace $L^2$-best approximation theorem. 
\begin{theorem}\label{thm: tr L2-app}
	Given $\Lambda\ge0$ and $\varepsilon>0$, there exist 
	\[
	\delta_8=\delta_8(n,p,\Lambda,\varepsilon)>0,
	\qquad C=C(n,p,\Lambda,\varepsilon)
	\]
	with the following property. Let $\mu\in\mathcal S_p(\Omega)$ and suppose that 
	\[
	\overline{B_{11r}(a)}\subset\Omega,
	\qquad r^{p-n}\bar\mu(B_{10r}(a))\le\Lambda.
	\]
	If $\mu$ is trace $(0,\delta_8)$-symmetric on $B_{9r}(a)$ but  not trace $(k+1,\varepsilon)$-symmetric, then for any finite nonnegative measure $\nu$ supported in $B_r(a)$, we have 
	\[
	\beta_{2,\nu}^k(a,r)^2
	\le Cr^{-k}\int_{B_r(a)}W_r^\mu(y)\,d\nu(y).
	\]
\end{theorem}

Suppose $\mu\in\mathcal S_p(B_{10}(0))$ with $\bar\mu(B_{10}(0))\le\Lambda$. For $a\in B_1(0)$ and $0<r\le1/2$, we have $\overline{B_{11r}(a)}\subset B_10(0)\subset\Omega$. Moreover, by monotonicity formula, we have
\[
r^{-(n-p)}\bar\mu(B_{10r}(a))
=10^{n-p}\theta_\mu(a,10r)
\le10^{n-p}\theta_\mu(a,5)
\le2^{n-p}\Lambda.
\]
Thus we may apply Theorem \ref{thm: tr L2-app} with $\Lambda$ replaced by $2^d\Lambda$ to obtain constants $\delta_8$ and $C$, depending uniformly on $n,p,\Lambda,\varepsilon$.

In order to prove this theorem, we may assume that $\nu$ is a probability measure supported on $B_1(0)$. Let $x_{cm}$ be the mass center of $\nu$ in  $B_1(0)$, i.e.,  
$
x_{cm}\equiv\int xd\nu(x).
$
Here and later the integral domain is  $B_1(0)$ and is omitted for brevity. The second moment $Q=Q(\nu)$ of $\nu$ is the symmetric bilinear form  defined by
\begin{equation*}
	Q(v,w):=\int[(x-x_{cm})\cdot v][(x-x_{cm})\cdot w]d\nu(x),\qquad \text{for all }\ v,w\in \R^m.
\end{equation*}
Describe the eigenvalues of $Q(\nu)$ by variational method, we have 
\begin{equation*}
	\lambda_1=\lambda_1(\nu):=\max_{|v|^2=1}\int|(x-x_{cm})\cdot v|^2d\nu(x).
\end{equation*}
Denote $v_1=v_1(\nu)$ to be the associated eigenvector achieving such maximum. By induction we have 
\begin{equation*}
	\lambda_{k+1}=\lambda_{k+1}(\nu):=\max\left\{\int|(x-x_{cm})\cdot v|^2d\mu(x):{|v|^2=1} ,\ v\cdot v_i=0,\ \text{for all }i\leq k\right\},
\end{equation*}
with $v_{k+1}=v_{k+1}(\nu)$ is any unit vector achieving such maximum.

Then we have $\lambda_1(\nu)\geq \cdots\geq \lambda_m(\nu)$ and
\begin{equation}\label{eq:4.4}
	Q(v_k)=\lambda_kv_k=\int[(x-x_{cm})\cdot v_k][(x-x_{cm}) ]d\nu(x).
\end{equation}
Note that by definition of $v_k$, it is not difficult to show that $V_k=x_{cm}+\mbox{span}\{v_1,\cdots,v_k\}$is the $k$-dimensional affine subspace achieving the minimum in the definition of $\beta_2$; see \cite[Remark 49]{NV2018}. Moverover,
\begin{equation*}
	\beta_{2,\nu}^k(0,1)^2=\int d^2(x,V_k)d\nu(x)=\lambda_{k+1}(\nu)+\cdots+\lambda_n(\nu).
\end{equation*}
In fact, the second equality follows from $d^2(x,V_k)=\sum_{i=k+1}^{n}((x-x_{cm})\cdot v_i)^2$ and the definition of $\lambda_k$. 

The following proposition gives the relationship of $\lambda_k,v_k$ and $W_1$.

\begin{proposition}\label{prop:L2 need1}
	Let $\mu\in\mathcal S_p(B_{11}(0))$ and  $\nu$ be a probability measure supported in $B_1(0)$, with $\lambda_k, v_k$ be defined as above. Then there exists $C(n,p)>0$ such that for any $1\leq k\leq n$, we have 
	\[
	\lambda_k\int_{A_{3,4}}v_k^\alpha v_k^\beta\,d\mu_{\alpha\beta}
	\le C(n,p)\int_{B_1}W_1^\mu(x)\,d\nu(x),
	\]
	where $A_{3,4}:=B_4(0)\setminus\overline{B_3(0)}.$
\end{proposition}

\begin{proof}
	Assume first that $\lambda_k>0$, otherwise there is nothing to prove. By translating if necessary, we may assume the center $x_{cm}$ of $\nu$ satisfies $x_{cm}=0$. Observe that \eqref{eq:4.4} implies for any $\alpha=1,\cdots,n$, 
	$$\lambda_kv_k^\alpha=\int(x\cdot v_k)x^\alpha d\nu(x).$$
	Multiplying $v_k^\beta$ on both sides and using $\int x^{\alpha}d\nu(x)=0$, yield for any $\beta=1,\cdots,n$
	\begin{equation*}
		\lambda_kv_k^\alpha v_k^\beta=\int(x\cdot v_k)x^\alpha v_k^\beta d\nu(x)
		=\int(x\cdot v_k)(x-z)^\alpha v_k^\beta d\nu(x).
	\end{equation*}
	Integrating against $d\mu_{\alpha\beta}(z)$ over $A_{3,4}$ leads to
	$$\int_{A_{3,4}}\lambda_k v^\al_k v_k^\beta d\mu_{\al\beta}(z)=\int_{A_{3,4}}\int(x\cdot v_k)(x^\alpha-z^\alpha) v_k^\beta d\nu(x)d\mu_{\al\beta}(z).$$
	Applying the Cauchy--Schwarz inequality in the variable $x$ and using
	\[
	\int (x\cdot v_k)^2d\nu(x)=\lambda_k,
	\]
	we obtain from the previous equation that
	\[
	\Bigl(\int_{A_{3,4}}\lambda_k v_k^{\alpha}v_k^{\beta}
	\,d\mu_{\alpha\beta}\Bigr)^2\le	\lambda_k
	\int\Bigl(\int_{A_{3,4}}(x^{\alpha}-z^{\alpha})v_k^{\beta}\,d\mu_{\alpha\beta}
	\Bigr)^2d\nu(x).
	\]
	Using the positivity of the matrix-valued measure $\mu_{\alpha\beta}$, we further obtain
	\[
	\Bigl(\int_{A_{3,4}}\lambda_k v_k^{\alpha}v_k^{\beta}
	\,d\mu_{\alpha\beta}\Bigr)^2\le	\lambda_k
	\int\Bigl(\int_{A_{3,4}}(x^{\alpha}-z^{\alpha})(x^{\beta}-z^{\beta})\,d\mu_{\alpha\beta}
	\Bigr)d\nu(x)	\Bigl(\int_{A_{3,4}} v_k^{\alpha}v_k^{\beta}\,d\mu_{\alpha\beta}\Bigr).
	\]
	Cancelling the common nonnegative factor and dividing by $\lambda_k>0$ gives
	\[
	\int_{A_{3,4}}\lambda_k v_k^{\alpha}v_k^{\beta}
	\,d\mu_{\alpha\beta}
	\le
	\int
	\int_{A_{3,4}}
	(x^{\alpha}-z^{\alpha})(x^{\beta}-z^{\beta})
	\,d\mu_{\alpha\beta}(z)
	\,d\nu(x).
	\]
	Since $x\in B_1(0)$ and $z\in A_{3,4}$, we have $A_{3,4}\subset A_{1,10}(x)$. Hence
	\[
	\int_{A_{3,4}}
	(x^{\alpha}-z^{\alpha})(x^{\beta}-z^{\beta})
	\,d\mu_{\alpha\beta}(z)
	\le
	C(n,p)W_1^\mu(x).
	\]
	Integrating with respect to $\nu$ gives
	\[
	\int_{A_{3,4}}\lambda_k v_k^{\alpha}v_k^{\beta}
	\,d\mu_{\alpha\beta}
	\le
	C(n,p)
	\int_{B_1}W_1^\mu(x)
	\,d\nu(x).
	\]
	This completes the proof.
\end{proof}

We need one more auxiliary result for the proof of Theorem \ref{thm: tr L2-app}.
\begin{lemma}\label{lem:tr L2 need2}
	Given $\Lambda\ge0$ and $\varepsilon>0$, there exists $\delta_9=\delta_9(n,p,\Lambda,\varepsilon)>0$ with the following property. Let $0\le k\le n-1$ and $\mu\in\mathcal S_p(B_{10}(0))$ with $\bar\mu(B_{10}(0))\le\Lambda$. If $\mu$ is trace $(0,\delta_9)$-symmetric on $B_9(0)$ but not trace $(k+1,\varepsilon)$-symmetric, then for every $(k+1)$-dimensional linear subspace $P$, it holds
	\begin{equation*}
		\int_{A_{3,4}}\Pi_P^{\alpha\beta}\,d\mu_{\alpha\beta}
		=\sum_{j=1}^{k+1}\int_{A_{3,4}}e_j^\alpha e_j^\beta\,d\mu_{\alpha\beta}
		>\delta_9,
	\end{equation*}
	where $e_1,\ldots,e_{k+1}$ is any orthonormal basis of $P$.
\end{lemma}

\begin{proof}
	Suppose the assertion fails. Then there exist $k\in\{0,\cdots,n-1\}$, $\varepsilon>0$,  $\delta_i\downarrow0$,  $\mu_i\in\mathcal S_p(B_{10}(0))$ with $\bar\mu_i(B_{10})\le\Lambda$, and $(k+1)$-planes $P_i$ such that $\mu_i$ is trace $(0,\delta_i)$-symmetric on $B_9$, but not trace $(k+1,\varepsilon)$-symmetric, and
	\[
	\int_{A_{3,4}}\Pi_{P_i}^{\alpha\beta}\,d(\mu_i)_{\alpha\beta}\le\delta_i.
	\]
	By Lemma~\ref{lemma:compactness os statinoary measures} and compactness of the Grassmannian, pass to a subsequence if necessary, we may assume
	\[
	\mu_i\rightharpoonup\mu\in\mathcal S_p(B_{10}(0))\quad\text{locally on }B_{10}(0)
	\quad\text{and}\quad P_i\longrightarrow P.
	\]

	Choose nonnegative Radon measures $\sigma_i$ on $\R^n$, $0$-symmetric on $B_1$, such that
	\[
	d^{\rm sc}_{B_1}\bigl((\bar\mu_i)_{0,9},\sigma_i\bigr)<\delta_i.
	\]
	Lemma~\ref{lemma:weak converges of rescaled measure wrt r} and Proposition~\ref{prop: sc global-metric} imply $\sigma_i\rightharpoonup\bar\mu_{0,9}$ locally on $B_1$. Then it follows from Lemma~\ref{lem:symm compactness} and Lemma~\ref{lem: trace B1 and Bx,r symm equiv} that $\bar\mu$ is $0$-symmetric on $B_9$.
	
	For $0\le\varphi\in C_c(A_{3,4})$, by positivity, we have
	\[
	0\le\int\varphi\Pi_{P_i}^{\alpha\beta}\,d(\mu_i)_{\alpha\beta}
	\le\|\varphi\|_\infty\delta_i.
	\]
	Then Lemma~\ref{lem:varying-tests} implies $\Pi_P^{\alpha\beta}\,d\mu_{\alpha\beta}=0$. it follows from the proof in Proposition \ref{prop:0-symm} and Lemma \ref{lem: tr one-side need lemma} that for any $v\in P$ and $\varphi\in C_c^1(A_{3,4})$,
	\begin{equation}\label{eq: l2-v'}
		v^\beta\,d\mu_{\alpha\beta}=0\ \text{on }A_{3,4},
		\quad \text{and}\quad 
		\int_{A_{3,4}}\partial_v\varphi\,d\bar\mu=0.
	\end{equation}

	Since $\bar\mu$ is $0$-symmetric on $B_{9}$, for any $0<t\leq 9/4$, then $tA_{3,4}\subset B_{9}$, let $\varphi \in C_c^1(tA_{3,4})$, denote $\phi(y):=\varphi(ty)\in C_c^1(A_{3,4})$, we have 
	\begin{align*}
		0\stackrel{\eqref{eq: l2-v'}}{=}\int_{A_{3,4}} \pa_v\varphi(ty)\,d\mubar(y)
		\stackrel{\text{0-sym}}{=}t^{p-n+1}\int_{tA_{3,4}}\pa_v\varphi(z)\,d\mubar(z).
	\end{align*}
	Then, $\pa_v\mubar=0$ on $tA_{3,4}$. With 
	$$B_{9}\setminus \{0\}=\bigcup_{0<t\leq\frac{9}{4}} tA_{3,4},$$ 
	we conclude that
	\[
	\partial_v\bar\mu=0\qquad\text{in }B_{9}\setminus\{0\},
	\]
	which means $\bar\mu$ is invariant in the directions of $P$ on $B_{9}\setminus \{0\}$. 
	
	Since $p<n$ and $\mubar$ is $0$-symmetry, for $0<s<1$, we have 
	\[
	\bar\mu(\{0\})=\lim_{s\downarrow0}\bar\mu(B_s(0))
	=\lim_{s\downarrow0}s^{\,n-p}\bar\mu(B_1(0))=0.
	\] 
	The equality case in Proposition~\ref{prop:0-symm} yields
	\[
	z^\beta\,d\mu_{\alpha\beta}(z)=0
	\qquad\text{on }B_9.
	\]
	Choose a radial function $\chi\in C_c^\infty(B_2)$, with $0\le\chi\le1$ and $\chi=1$ on $B_1$, and set $\chi_h(z)=\chi(z/h)$. For $\varphi\in C_c^1(B_9)$ and sufficiently small $h>0$, applying \eqref{eq: l2-v'} to $(1-\chi_h)\varphi$ and testing \eqref{eq:stationry condition} with $X=\chi_h\varphi v$  lead to 
	\begin{equation*}
		\int\partial_v\varphi\,d\bar\mu
		=\int\partial_v(\chi_h\varphi)\,d\bar\mu
		=p\int v^\alpha\partial_\beta(\chi_h\varphi)\,d\mu_{\alpha\beta}
		=p\int\chi_h v^\alpha\partial_\beta\varphi\,d\mu_{\alpha\beta}.
	\end{equation*}
	The term containing $\nabla\chi_h$ vanishes as the gradient is radial with support away from $0$. The last integral is bounded  by
	\[
	p|v|\|\nabla\varphi\|_\infty\bar\mu(B_{2h})\xrightarrow{h\to 0}0.
	\]
	Thus for every $v\in P$, it holds
	$$\int\partial_v\varphi\,d\bar\mu=0\quad \text{on  }B_9.$$ By \eqref{eq:spine-direction}, this implies that $\bar\mu$ is locally translation invariant along $P$ on $B_9$. Therefore, $\mu$ is trace $(k+1)$-symmetry on $B_9$.
	
	Finally, choose $\eta\in C_c(B_{10})$ with $0\le\eta\le1$ and $\eta=1$ on $B_9$, and extend $\eta\bar\mu$ by zero to $\R^n$. The measure $\sigma:=(\eta\bar\mu)_{0,9}$ is a global nonnegative Radon measure that is $(k+1)$-symmetric on $B_1$. Moreover, we have 
	\[
	d^{\rm sc}_{B_1}\bigl((\bar\mu_i)_{0,9},\sigma\bigr)\longrightarrow0.
	\]
	Hence $\mu_i$ is trace $(k+1,\varepsilon)$-symmetric on $B_9$ for large $i$, which clearly is a contradiction. The proof is thus complete. 
\end{proof}

Now, we are ready to prove Theorem~\ref{thm: tr L2-app}. 
\begin{proof}[Proof of Theorem~\ref{thm: tr L2-app}]
	If $m:=\nu(B_r(a))=0$, then there is nothing to prove. Otherwise, we set
	\[
	\widehat\mu:=\mu_{a,r},
	\qquad \widehat\nu(E):=m^{-1}\nu(a+rE).
	\]
	Then $\widehat\nu$ is a probability measure supported in $B_1$, and $\widehat\mu$ is stationary on a neighborhood of $\overline{B_{11}}$ with $\operatorname{tr}\widehat\mu(B_{10})\le\Lambda$. Let $\delta_9=\delta_8$ be the number defined as in Lemma \ref{lem:tr L2 need2}.  By Lemma~\ref{lem: trace B1 and Bx,r symm equiv}, $\widehat\mu$ is trace $(0,\delta_8)$-symmetric on $B_9$, but not trace $(k+1,\varepsilon)$-symmetric. 
	
	Let $\lambda_j=\lambda_j(\widehat\nu)$ and $v_j=v_j(\widehat\nu)$ be given as before Proposition \ref{prop:L2 need1}. Set $$P=\operatorname{span}\{v_1,\ldots,v_{k+1}\}.$$ 
	Since the eigenvalues are nonincreasing, we have
	\begin{equation}\label{pl}
		\beta_{2,\widehat\nu}^k(0,1)^2
		=\sum_{j=k+1}^n\lambda_j\le(n-k)\lambda_{k+1}.
	\end{equation}
	Then it follows from Proposition~\ref{prop:L2 need1} and Lemma~\ref{lem:tr L2 need2} that 
	\begin{align*}
		\delta_9\lambda_{k+1}
		&\le\lambda_{k+1}\int_{A_{3,4}}\Pi_P^{\alpha\beta}\,d\widehat\mu_{\alpha\beta}\le\sum_{j=1}^{k+1}\lambda_j
		\int_{A_{3,4}}v_j^\alpha v_j^\beta\,d\widehat\mu_{\alpha\beta}\\
		&\le C(n,p)(k+1)\int_{B_1}W_1^{\widehat\mu}(y)\,d\widehat\nu(y).
	\end{align*}
	Combining this with \eqref{pl} proves the estimate for $r=1$. Note that
	\begin{equation*}
		\beta_{2,\nu}^k(a,r)^2=mr^{-k}\beta_{2,\widehat\nu}^k(0,1)^2,
		\qquad W_1^{\widehat\mu}(y)=W_r^\mu(a+ry).
	\end{equation*}
	Thus we obtain 
	\begin{equation*}
		\beta_{2,\nu}^k(a,r)^2
		\le Cmr^{-k}\int_{B_1}W_1^{\widehat\mu}\,d\widehat\nu
		=Cr^{-k}\int_{B_r(a)}W_r^\mu\,d\nu.\qedhere
	\end{equation*}
\end{proof}

\subsection{$L^2$-best approximation for admissible classes}\label{sec:admissible-l2}
The $L^2$-best approximation for admissible classes follows from the trace case by comparing quantitative symmetries. 

\begin{theorem}\label{thm: L2-app}
	Given $\Lambda\ge0$ and $\varepsilon>0$, there exist 
	\[
	\delta_8=\delta_8(n,p,\Lambda,\varepsilon,\A_p)>0,
	\qquad C=C(n,p,\Lambda,\varepsilon,\A_p)
	\]
	with the following property. Let $\mu\in\A_p(\Omega)$ and suppose that
	\[
	\overline{B_{11r}(a)}\subset\Omega,
	\qquad r^{p-n}\bar\mu(B_{10r}(a))\le\Lambda.
	\]
	If $\mu$ is $(0,\delta_8)$-symmetric on $B_{9r}(a)$, but is not $(k+1,\varepsilon)$-symmetric, then for any finite nonnegative measure $\nu$ supported in $B_r(a)$, we have 
	\[
	\beta_{2,\nu}^k(a,r)^2
	\le Cr^{-k}\int_{B_r(a)}W_r^\mu(y)\,d\nu(y).
	\]
\end{theorem}

\begin{proof}
	Write $\widehat\mu=\mu_{a,9r}$. Then $\widehat\mu|_{B_{10/9}}\in \A_p(B_{10/9})$ and satisfies
	\[
	\operatorname{tr}\widehat\mu(B_{10/9})
	=(9r)^{-(n-p)}\bar\mu(B_{10r}(a))\le9^{-(n-p)}\Lambda.
	\]
	Lemma~\ref{lem:admissible-quant-comparison} with $b=10/9$ and $\varepsilon$ implies there exists $\eta>0$ such that if $\mu$ is trace $(k+1,\eta)$-symmetric on $B_{9r}(a)$, then it is also $(k+1,\varepsilon)$-symmetric on $B_{9r}(a)$. Thus $\mu$ cannot be trace $(k+1,\eta)$-symmetric on $B_{9r}(a)$. On the other hand, by \eqref{eq:metric-trace-contraction}, $\mu$ is trace $(0,\delta_8)$-symmetric on $B_{9r}(a)$. Applying Theorem~\ref{thm: tr L2-app} with $\eta$ and $\Lambda$ gives the required constants $\delta_8$ and $C$ such that
	\[
	\beta_{2,\nu}^k(a,r)^2
	\le Cr^{-k}\int_{B_r(a)}W_r^\mu(y)\,d\nu(y).
	\] 
\end{proof}


\section{The inductive covering lemma}\label{sec:covering}

In this section, following the covering strategy of \cite[Section 6.2]{NV2018}, we establish the main covering lemmas using the Reifenbergtype theorems presented in the previous section. This covering lemma will play an important role in the proofs of main theorems.

\begin{lemma}[Main covering lemma for $\mathcal{S}_p$]\label{lemma:tr maincover simplified}
	Let $1\le p<n$, $\Lambda\ge0$ and $\varepsilon>0$. There exist constants $\delta=\delta(n,p,\Lambda,\varepsilon)\in(0,1)$ and $C=C(n,p,\Lambda,\varepsilon)$ such that the following holds for every $ k\in\{0,1,...,n-1\} $. If $\mu\in\mathcal S_p(B_{10}(0))$, $\bar\mu(B_{10})\le\Lambda$, $x_0\in B_2(0)$, and $0<r<R\le1$, then there exits a finite set $\mathcal C\subset S_{\varepsilon,\delta r}^{k,tr}(\mu)\cap B_R(x_0) $ such that
	\[
	S^{k,tr}_{\varepsilon,\delta r}(\mu)\cap B_R(x_0)
	\subset\bigcup_{x\in\mathcal C}B_r(x)\qquad \text{and}\qquad  (\#\mathcal C)r^k\le CR^k.
	\]
\end{lemma}

\begin{lemma}[Main covering lemma for $\A_p$]\label{lemma:maincover simplified}
	Fix an admissible class $\A_p$. Then there exist constants $\delta=\delta(n,p,\Lambda,\varepsilon,\A_p)\in(0,1)$ and $C=C(n,p,\Lambda,\varepsilon,\A_p)$ such that the following holds for every $ k\in\{0,1,...,n-1\} $.  If  $\mu\in\A_p(B_{10}(0))$, $\bar\mu(B_{10})\le\Lambda$, $x_0\in B_2(0)$, and $0<r<R\le1$, then there exits a finite set $\mathcal C\subset S_{\varepsilon,\delta r}^{k}(\mu)\cap B_R(x_0) $ such that
	\[
	S^k_{\varepsilon,\delta r}(\mu)\cap B_R(x_0)
	\subset\bigcup_{x\in\mathcal C}B_r(x)\qquad \text{and}\qquad (\#\mathcal C)r^k\le CR^k.
	\]
\end{lemma}

For the proofs of the main covering lemmas, we need a technical lemma, which provides a covering with uniform energy drops. 

\begin{lemma}\label{lemma:Cover2}
	There exist $ \delta=\delta( \varepsilon,\Lambda,n,p )>0 $, $\lambda=\lambda(\delta,n)\in (0,1]$
	and $C_{\op{I}}=C_{\op{I}}(n)$ such that the following holds. Let $ \varepsilon>0 $, $ k\in\{0,1,...,n-1\} $, $ 0<r<R\leq 1/100$, and $ x_0\in B_2 $. Assume that $\mu\in\cal S_p(B_{10})$ satisfies $\bar\mu(B_{10})\leq\Lambda$. Then there exists a finite set $\mathcal{C}\subset S_{\varepsilon,\delta r}^{k,tr}(\mu)\cap B_R(x_0) $ such that
	$$
	S_{\varepsilon,\delta r}^{k,tr}(\mu)\cap B_R(x_0)\subset\bigcup_{x\in\mathcal C}B_{r_x}(x)\quad 
	\text{with } r\leq r_x\leq R\quad 
	\text{and}\quad \sum_{x\in\mathcal{C}}r_x^k\leq C_{\op{I}}R^k.
	$$
	Moreover, for each $ x\in\mathcal{C}$, $ B_{2r_x}(x)\subset B_{2R}(x_0)$, and one of the following two conditions is satisfied: 
	\begin{enumerate}[label=$(\theenumi)$]
		
		\item $ r_x=r$;

		\item we have uniform energy drop property in $B_{2r_{x}}(x)$: 
		$$
		\sup_{y\in B_{2r_x}(x)}\theta_\mu(y,\lambda r_x)\leq E-\delta,
		$$
		where 
		\begin{equation}\label{eq:def E R}
			E=E(x_0,R):=\sup_{y\in B_{2R}(x_0)}\theta_\mu(y,5R).
		\end{equation}
		In particular, set $\hat r_x=\frac{\lambda r_x}{5}$. Then for any $a\in B_{r_x}(x)$, we have 
		\begin{equation}\notag
			E(a,\hat r_x):=\sup_{z\in B_{2\hat r_x}(a)} \tht_{\mu}(z,5\hat r_x)\leq E-\delta.
		\end{equation}
	\end{enumerate}

\end{lemma}

Intuitively, this lemma is a weaker form of Lemma \ref{lemma:maincover simplified}. To modify this weaker covering, we do not need to change those balls with radius $ r $ and will apply the lemma inductively to those balls $ B_{r_x}(x) $ with $ r_x>r $.

The proof of Lemma \ref{lemma:Cover2} relies on the following lemma, which provides a covering so that points with almost maximal density are concentrated around a a lower-dimensional $(k-1)$-plane. 
\begin{lemma}\label{lemma:cover1}
	There exist $\delta=\delta(\varepsilon,\Lambda,n,p,\rho)>0 $  and $ C_{\op{II}}=C_{\op{II}}(n) $ such that the following holds. Let $ \varepsilon>0 $, $ k\in\{0,1,...,n-1\} $, $ 0<\rho<\f{1}{100} $, $ 0<r<R\leq 1/100$, and $ x_0\in B_2 $. Assume that $\mu\in\cal S_p(B_{10})$ satisfies $\bar\mu(B_{10})\leq\Lambda$. Then there exists a finite set $ \mathcal C \subset S_{\varepsilon,\delta r}^{k,tr}(\mu)\cap B_R(x_0) $ such that
	\begin{equation}
		S_{\varepsilon,\delta r}^{k,tr}(\mu)\cap B_R(x_0)\subset\bigcup_{x\in\mathcal C}B_{r_x}(x),
		\quad \text{with }r\leq r_x\leq R
		\quad \text{and}\quad 	\sum_{x\in\mathcal C}r_x^k\leq C_{\op{II}}R^k.\label{eq:estiCov}
	\end{equation}
	Moreover, for each $ x\in\mathcal C $, $ B_{2r_x}(x)\subset B_{2R}(x_0) $, and one of the following two conditions is satisfied:
	\begin{enumerate}[label=$(\theenumi)$]
		\item $ r_x=r $.
		\item There exists $ L(x,r_x)\in \bA(n,k-1) $ such that
		$$ 
		\{y\in B_{2r_x}(x):\theta_{\mu}(y,\delta r_x)>E-\delta\}\subset B_{\f{\rho r_x}{5}}(L(x,r_x))\cap B_{2r_x}(x),
		$$
		where $ E=E(x_0,R) $ is defined as in \eqref{eq:def E R}.
	\end{enumerate}
	
\end{lemma}

\subsection{Proof of Lemmas~\ref{lemma:tr maincover simplified} and~\ref{lemma:maincover simplified}}

\begin{proof}[Proof of Lemma \ref{lemma:tr maincover simplified}]
	Let $ E $ be given by \eqref{eq:def E R}. For any $y\in B_{2R}(x_0)$, the monotonicity formula gives
	\[
	\theta_{\mu}(y,5R)\le \tht_{\mu}(y,7)= 7^{p-n}\mubar(B_7(y))\leq c(n,p)\mubar(B_{10})
	\]
	and so 
	\begin{equation}
		0\leq E\leq C(\Lda,n,p).\label{ECldanp}
	\end{equation}
	For sufficiently small $ \delta=\delta(\varepsilon,\Lda,n,p)>0 $, we will inductively construct a covering of $ S_{\varepsilon,\delta r}^{k,tr}(u)\cap B_R(x_0) $, denoted by $ \{B_{r_x}(x)\}_{x\in\mathcal C_i} $ with $ i\in\mathbb Z_+ $ such that
	$$
	S_{\varepsilon,\delta r}^{k,tr}(\mu)\cap B_R(x_0)\subset\bigcup_{x\in\mathcal C_i}B_{r_x}(x)=\bigcup_{x\in\mathcal C_i^{(1)}}B_{r_x}(x)\cup\bigcup_{x\in\mathcal C_i^{(2)}}B_{r_x}(x),
	$$
	and the following properties hold.
	\begin{enumerate}[label=$(\theenumi)$]
		\item If $ x\in\mathcal C_i^{(1)} $, then $ r_x=r $.
		\item If $ x\in\mathcal C_i^{(2)} $, then $ r_x>r $, and we have energy drop in $B_{r_{x}}(x)$:
		\begin{equation}\label{eq:Ci2cover}
			\sup_{y\in B_{2r_x}(x)}\theta_\mu(y,\lambda r_x)\leq E-i\delta.
		\end{equation}
		Moreover, set $\hat r_x=\frac{\lambda r_x}{5}$, for any $a\in B_{r_x}(x)$,
		\begin{equation}\label{eq:guoduqiu}
			E(a,\hat r_x)\leq E-i\delta.
		\end{equation}
		
		\item The following estimate holds: 
		\begin{equation}\label{eq:Ciestim}
			\sum_{x\in\mathcal C_i}r_x^k\leq (1+C_{\op{I}}(n))^iR^k.
		\end{equation}
	\end{enumerate}
	
	Assume that we have already constructed such coverings. For $ i=\lfloor\delta^{-1}E\rfloor+1 $, we deduce from $ \eqref{eq:Ci2cover} $ that $ \mathcal C_i^{(2)}=\emptyset $. Thus $ \mathcal C_i=\mathcal C_i^{(1)} $ and we have 
	$$
	S_{\varepsilon,\delta r}^{k,tr}(\mu)\cap B_R(x_0)\subset\bigcup_{x\in\mathcal C_i^{(1)}}B_r(x).
	$$
	It follows from \eqref{ECldanp} and \eqref{eq:Ciestim} that
	$$
	(\#\mathcal C_i)r^k\leq (1+C_{\op{I}}(n))^{\lfloor\delta^{-1}E\rfloor+1}R^k\leq C(\varepsilon,\Lda,n,p)R^k.
	$$
	This cover $ \{B_r(x)\}_{x\in\mathcal C_i} $ satisfies all the properties in Lemma \ref{lemma:tr maincover simplified}. 
	
	Next, we construct the claimed cover by induction. For $ i=1 $, it follows directly by applying Lemma \ref{lemma:Cover2} to $ B_R(x_0) $. Assume that such cover exists for some $ i\in\mathbb Z_+ $ and then we proceed to construct the cover for $ i+1 $. 
	
	For any $ x\in\mathcal C_i^{(2)} $, with $\hat r_x=\frac{\lambda r_x}{5}$, we consider two cases.
	\smallskip 
	
	\textbf{Case 1:} $\hat r_x\leq r$. 
	\smallskip 
	
	Thus, $r_x\le \frac{5r}{\lambda}$. Cover $B_{r_x}(x)$ by $r$-balls $\{B_r(y)\}_{y\in \cal C^{(1)}_{x,i,g}}$, then
	\[
	\sharp \{\cal C^{(1)}_{x,i,g}\}=C(n)(\frac{r_x}{r})^n\le C(n)\lambda^{-n},
	\]
	and 
	\begin{equation}\label{eq:goodguodu}
		\sum_{y\in \cal C^{(1)}_{x,i,g}}r^k
        \leq \sharp \{\cal C^{(1)}_{x,i,g}\}r_x^k\leq c(n)\lambda^{-n} r_x^k.
	\end{equation}
	\smallskip 
	
	\textbf{Case 2:} $\hat r_x> r$. 
	\smallskip 
	
	Select $\{a_j\}\subset S_{\varepsilon,\delta r}^k(\mu)\cap B_{r_x}(x)$ with $\{B_{\hat r_x}(a_j)\}$ being a cover of $S_{\varepsilon,\delta r}^{k,tr}(\mu)\cap B_{r_x}(x)$. Then 
	$$\sharp \{a_j\}\leq C(n)(\frac{r_x}{\hat r_x})^n\leq C(n)\lambda ^{-n},$$
	also, by \eqref{eq:guoduqiu}, for any $j$, $E(a_j,\hat{r}_x)\leq E-i\delta$. For any $a_j$, we apply Lemma \ref{lemma:Cover2} to obtain a covering $ \{B_{r_y}(y)\}_{y\in\mathcal C_{x,i,a_j}} $ of $ S_{\varepsilon,\delta r}^{k,tr}(\mu)\cap B_{\hat r_x}(a_j) $  such that 
	$$
	S_{\varepsilon,\delta r}^{k,tr}(u)\cap B_{\hat r_x}(a_j)\subset\bigcup_{y\in C_{x,i,a_j}}B_{r_y}(y)
    =\bigcup_{y\in C_{x,i,a_j}^{(1)}}B_{r_y}(y)\cup\bigcup_{y\in C_{x,i,a_j}^{(2)}}B_{r_y}(y),
	$$
	thus 
	$$
    S_{\varepsilon,\delta r}^{k,tr}(\mu)\cap B_{r_x}(x)\subset\bigcup_j\bigcup_{y\in C_{x,i,a_j}}B_{r_y}(y)
    =\bigcup_j\big(\bigcup_{y\in C_{x,i,a_j}^{(1)}}B_{r_y}(y)\cup\bigcup_{y\in C_{x,i,a_j}^{(2)}}B_{r_y}(y)\big),$$
	and the following properties hold.
	\begin{itemize}
		\item For any $ y\in\mathcal C_{x,i,a_j} $, $ B_{2r_y}(y)\subset B_{2r_x}(x) $.
		\item If $ y\in\mathcal C_{x,i,a_j}^{(1)}$, then $ r_y=r $.
		\item If $ y\in\mathcal C_{x,i,a_j}^{(2)}$, then it follows from $B_{2r_y}(y)\subset B_{2\hat r_x}(a_j)$ and $r_y\leq \hat r_x$ that  
		$$
		\sup_{z\in B_{2r_y}(y)}\theta_{\mu}(z,\lambda r_y)
		\leq E(a_j,\hat r_x)-\delta
		\stackrel{\eqref{eq:guoduqiu}}{\leq} E-(i+1)\delta.
		$$
		\item We have the estimate
		\begin{equation}
			\sum_{y\in\mathcal C_{x,i,a_j}}r_y^k\leq C_{\op{I}}(n)r_x^k.\label{eq:CxiCx2}
		\end{equation}
	\end{itemize}

	Define $ \{\mathcal C_{i+1}^{(j)}\}_{j=1,2} $ as
	$$
	\mathcal C_{i+1}^{(1)}=\mathcal C_i^{(1)} \cup\bigcup_{x\in \mathcal C_i^{(2)}}\big(\cal C_{x,i,g}^{(1)}\cup\bigcup_{j}\mathcal C_{x,i,a_j}^{(1)}\big),
	\quad\mathcal C_{i+1}^{(2)}=\bigcup_{x\in \mathcal C_i^{(2)}}\bigcup_j\mathcal C_{x,i,a_j}^{(2)},
	\quad\mathcal C_{i+1}=\mathcal C_{i+1}^{(1)}\cup\mathcal C_{i+1}^{(2)}.
	$$
	It follows from this definition that
	\[
	\begin{aligned}
		\sum_{x\in\mathcal C_{i+1}}r_x^k
		&\leq
		\sum_{x\in\mathcal C_i^{(1)}}r_x^k
		+\sum_{x\in\mathcal C_i^{(2)}}\big(\sum_{x\in\mathcal C_{x,i,g}^{(1)}} r^k+\sum_j\sum_{y\in\mathcal C_{x,i,a_j}}r_y^k\big)
		\stackrel{\eqref{eq:goodguodu}\eqref{eq:CxiCx2}}{\leq}\sum_{x\in\mathcal C_i^{(1)}}r_x^k
		+\sum_{x\in\mathcal C_i^{(2)}}C_{\op{I}}(n)r_x^k\\
		&\leq 
		(1+C_{\op{I}}(n))\sum_{x\in\mathcal C_i}r_x^k
		\stackrel{\eqref{eq:Ciestim}}{\leq} (1+C_{\op{I}}(n))^{i+1}R^k.
	\end{aligned}
	\]
	This completes the proof.
\end{proof}

\begin{proof}[Proof of Lemma~\ref{lemma:maincover simplified}]
	Given $\varepsilon$, we first choose $\eta$ to be the constant $\delta$ from Proposition~\ref{prop:admissible-strata-comparison} and then apply Lemma~\ref{lemma:tr maincover simplified} with $\varepsilon=\eta$ to obtain constants $\delta_{\rm tr}$ and $C_{\rm tr}$. Set $\delta=\delta_{\rm tr}/2$. Since $x_0\in B_2$ and $R\le1$, $B_R(x_0)\subset B_3$ and by Proposition~\ref{prop:admissible-strata-comparison},  we have 
	\[
	S^k_{\varepsilon,\delta r}(\mu)\cap B_R(x_0)
	\subset S^{k,\tr}_{\eta,\delta_{\rm tr}(r/2)}(\mu)\cap B_R(x_0).
	\]
	Apply the trace covering lemma with covering radius $r/2$. It gives at most $C_{\rm tr}(2R/r)^k$ balls $B_{r/2}(y_j)$ covering the right-hand set. Discard each ball that does not meet the left-hand set. In every remaining ball choose a point $x_j$ of the left-hand set. Then
	\[
	B_{r/2}(y_j)\subset B_r(x_j),
	\qquad (\#\{x_j\})r^k\le2^kC_{\rm tr}R^k.
	\]
\end{proof}

\subsection{Proof of Lemma \ref{lemma:Cover2}}

In this section, we will use an induction argument to refine the covering in Lemma \ref{lemma:cover1} so as to deduce the desired covering in Lemma \ref{lemma:Cover2}. The proof is divided into two main steps. We will use superscripts
$f,b$ to denote final and bad balls respectively. We will also call
the properties (1)(2) in Lemma \ref{lemma:Cover2} as stopping options in our induction argument
below. Note that even though we have the energy drop property, we
can not apply this lemma on $B_{2r_{x}}(x)$ directly due to the different
scale.

For national simplicity, for $ B_{2s}(x)\subset B_{2R}(x_0) $, $ 0<\rho<\f{1}{100} $, and $ \delta>0 $, we define
\begin{equation}\label{eq:def of F x s}
	\begin{aligned}
		F_{\delta}(x,s)&:=\left\{y\in B_{2s}(x):\theta_{\mu}(y,\delta s)>E-\delta\right\}.
	\end{aligned}
\end{equation}

Up to a translation, we may assume that $ x_0=0 $. Letting $ 0<\rho=\rho(n)<\f{1}{100} $ be determined later, we can choose $ \ell\in\mathbb Z_+ $ such that 
\begin{equation*}
	\rho^{\ell}R<r\leq \rho^{\ell-1}R.
\end{equation*}
Set $\lambda=\lambda(n,\delta)=\frac{\delta}{\rho}$. We shall first choose $\rho=\rho(n)$ small and then choose $\delta=\delta(\varepsilon,\Lambda,n,p,\rho)$ so that $\lambda\in (0,1]$.	Write $\mathcal S=S_{\varepsilon,\delta r}^{k,tr}(\mu)$ and we will construct inductively that for each $ i\in\{1,2,...,\ell\} $, there exists a covering $ \{B_{r_x}(x)\}_{x\in\mathcal C^i}$ of $ S_{\varepsilon,\delta r}^{k,tr}(\mu)\cap B_R $,  $\mathcal C^i=\mathcal C^{(i,r)}\cup\mathcal C^{(i,f)}\cup\mathcal C^{(i,b)}$, so that  
\begin{equation}\label{eq:structure of cover}
	{\cal S}\cap B_{R}(0)\subset\bigcup_{x\in{\cal C}^{(i,r)}}B_{r}(x)\cup\bigcup_{x\in{\cal C}^{(i,f)}}B_{r_{x}}(x)\cup\bigcup_{x\in{\cal C}^{(i,b)}}B_{r_{x}}(x).
\end{equation}
Moreover, the following properties hold:
\begin{enumerate}[label=$(\theenumi)$]
	\item For each $x\in{\cal C}^{(i,r)}$, $r_{x}=r$;
	
	\item  For each $x\in{\cal C}^{(i,f)}$, the energy drop condition holds in $B_{2r_{x}}(x)$:
	for all $z\in B_{2r_{x}}(x)$, $\theta_{\mu}(z,\lambda r_{x})\leq E-\delta$;
	these balls will be called final balls;
	
	\item  For each $x\in{\cal C}^{(i,b)}$, we have $r<r_{x}\leq\rho^{i}R$.
	On these ``bad'' balls none of the above two stopping options is
	verified. 
	
	\item  For some constant $C_{2}(n)$, there hold
	\begin{equation}\label{eq: cover2 desired}
		\sum_{y\in{\cal C}^{(i,r)}\cup{\cal C}^{(i,f)}}r_{y}^{k}\le C_{2}(n)\left(\sum_{j=1}^{i}2^{-j}\right)R^k,\quad\sum_{y\in{\cal C}^{(i,b)}}r_{y}^{k}\le2^{-i}R^k.
	\end{equation}
	
\end{enumerate}

\medskip 
\textbf{Step 1. Construction of the covering for $i=1$} 
\medskip 

By Lemma \ref{lemma:cover1},
we have a covering of ${\cal S}\cap B_{R}(0)$ given by
\[
{\cal S}\cap B_{R}(0)\subset\bigcup_{x\in{\cal C}_{r}^{0}}B_{r}(x)\cup\bigcup_{x\in{\cal C}_{+}^{0}}B_{r_{x}}(x)
\]
with $r_{x}\ge r$ and
\begin{equation*}
	\sum_{x\in{\cal C}_{r}^{0}\cup{\cal C}_{+}^{0}}r_{x}^{k}\le C_{\op{II}}(n)R^k,
\end{equation*}
where we have set
\[
{\cal C}_{r}^{0}=\{x\in{\cal C}:r_{x}=r\}\quad\text{and}\quad{\cal C}_{+}^{0}=\{x\in{\cal C}:r_{x}>r\},
\]
and for each $x\in{\cal C}_{+}^{0}$, there exists $ L(x,r_x)\in \bA(n,k-1)$ such that 
\begin{equation}\label{eq:cover 2 star}
	F_x=F_{\delta}(x,r_x)\subset B_{\f{\rho r_x}{5}}(L(x,r_x))\cap B_{2r_x}(x).
\end{equation}
${\cal C}_{r}^{0}$ will be kept as part of the final covering. 

Consider now $x\in{\cal C}_{+}^{0}$. 

If $\rho r_{x}=r$, then we just cover ${\cal S}\cap B_{r_{x}}(x)$
by $C(n)\rho^{-n}$ balls $\{B_{r_{y}}(y)\}_{y\in{\cal C}_{x}^{(1,r)}}$
with $r_{y}=\rho r_{x}=r$ and $B_{\rho r_{x}/2}(y)$ pairwise disjoint.
Then we have
\[
\sum_{y\in{\cal C}_{x}^{(1,r)}}r_{y}^{k}=\sum_{y\in{\cal C}_{x}^{(1,r)}}(\rho r_{x})^{k}\le C(n)\rho^{k-n}r_{x}^{k}=C_{r}(n,\rho)r_{x}^{k}.
\]
Set
\[
{\cal C}^{(1,r)}={\cal C}_{r}^{0}\cup\bigcup_{x\in{\cal C}_{+}^{0},\rho r_{x}=r}{\cal C}_{x}^{(1,r)}.
\]
It follows from Lemma \ref{lemma:cover1} that
\begin{equation}\label{eq:cover 2 1r estimate}
	\sum_{y\in{\cal C}^{(1,r)}}r_{y}^{k}=\left(\sum_{x\in{\cal C}_{r}^{0}}+\sum_{x\in{\cal C}_{+}^{0}}\sum_{y\in{\cal C}_{x}^{(1,r)}}\right)r_y^{k}\le\sum_{x\in{\cal C}_{r}^{0}}r^{k}+C_{r}(n,\rho)\sum_{x\in{\cal C}_{+}^{0}}r_{x}^{k}\le C_{\op {II}}(n)C_{r}(n,\rho)R^k.
\end{equation}

If $\rho r_{x}>r$, then we consider two cases. 
\smallskip 

\textbf{Case 1:} $F_{x}=\emptyset$. 
\smallskip 

In this case, we simply cover ${\cal S}\cap B_{r_{x}}(x)$
by balls $\{B_{r_{y}}(y)\}_{y\in{\cal C}_{x}^{(1,f)}}$ centered in
${\cal S}\cap B_{r_{x}}(x)$ with $r_{y}=\rho r_{x}$, such that $\{B_{\rho r_{x}/2}(y)\}$
are pairwise disjoint. Since $F_{x}=\emptyset$, for any $y\in B_{2r_x}(x)$, $\theta_\mu(y,\delta r_x)\leq E-\delta$.  Since for any $y\in B_{r_x}(x)$, $B_{2r_y}(y)\subset B_{r_x+2r_y}(x)\subset B_{2r_x}(x)$, for any $z\in B_{2r_y}(y)$, we have 
$$\sup_{z\in B_{2r_y(y)}}\theta_{\mu}(z,\lambda r_y)\leq \sup_{z\in B_{2r_x}(x)}\theta_{\mu}(z,\delta r_x)\leq E-\delta.$$
Hence, the energy drop condition is satisfied, and the number $\sharp\left\{ {\cal C}_{x}^{(1,f)}\right\} $
of the covering is bounded by a constant $C(n)\rho^{-n}$, so that
\begin{equation}\label{eq:cover 2 1f estimate}
	\sum_{y\in{\cal C}_{x}^{(1,f)}}r_{y}^{k}=\sum_{y\in{\cal C}_{x}^{(1,f)}}(\rho r_{x})^{k}\le C(n)\rho^{k-n}r_{x}^{k}=C_{f}(n,\rho)r_{x}^{k}.
\end{equation}
Note that actually we have $C_{f}(n,\rho)=C_{r}(n,\rho)$. 
\smallskip 

\textbf{Case 2:} $F_{x}\neq\emptyset$. 
\smallskip 

In this case, we call $B_{r_{x}}(x)$ a bad ball and shall recover $B_{r_{x}}(x)$. Notice that by \eqref{eq:cover 2 star}, it holds
$$F_{x}\subset B_{\rho r_{x}/5}(L(x,r_x))\cap B_{2r_{x}}(x).$$ Thus the part away from $B_{\rho r_{x}}(F_{x})$ is good and we may select a cover
\[
{\cal S}\cap B_{r_{x}}(x)\Big\backslash B_{3\rho r_{x}}(F_{x})
\subset\bigcup_{y\in{\cal C}_{x}^{(1,f)}}B_{r_{y}}(y)\quad\text{with }r_{y}=\rho r_{x},
\]
with $\{B_{\rho r_{x}/2}(y)\}_{{\cal C}_{x}^{(1,f)}}$ being pairwise
disjoint. 
For all $y\in{\cal C}_{x}^{(1,f)}$, $B_{2r_y}(y)\subset B_{2r_x}(x)\setminus F_x$, by monotonicity of energy, we have the energy drop property in $B_{2r_y}(y)$:
$$\sup_{z\in B_{2r_y}(y)}\theta_{\mu}(z,\lambda r_{y})
\leq \sup_{z\in B_{2r_x}(x)\setminus F_x}\theta_{\mu}(z,\delta r_{x})
\leq E-\delta.$$ 
Thus these balls will be part of the ``final'' balls in the next
step. Moreover, we have the trivial estimate via a simple volume comparison
argument:
\[
\sum_{y\in{\cal C}_{x}^{(1,f)}}(\rho r_{x})^{k}=(\rho r_{x})^{k}\sharp\left\{ {\cal C}_{x}^{(1,f)}\right\} \le C(n)\rho^{k-n}r_{x}^{k}=C_{f}(n,\rho)r_{x}^{k}.
\]
Then we collect all the ${\cal C}_{x}^{(1,f)}$ from the above to
obtain final balls of the first generation:
\[
{\cal C}^{(1,f)}=\bigcup_{x\in{\cal C}_{+}^{0},\rho r_{x}>r}{\cal C}_{x}^{(1,f)}.
\]
It follows from Lemma \ref{lemma:cover1} that
\begin{equation}\label{eq:cover 2 1f estimate case 2}
	\sum_{y\in{\cal C}^{(1,f)}}r_{y}^{k}=\sum_{x\in{\cal C}_{+}^{0}}\sum_{y\in{\cal C}_{x}^{(1,f)}}(\rho r_{x})^{k}\le C_{f}(n,\rho)\sum_{x\in{\cal C}_{+}^{0}}r_{x}^{k}\le C_{\op{II}}(n)C_{f}(n,\rho)R^k.
\end{equation}

For the remaining part, we again cover it by
\[
{\cal S}\cap B_{r_{x}}(x)\cap B_{3\rho r_{x}}(F_{x})
\subset\bigcup_{y\in\mathcal  C_x^{(1,b)}}B_{r_{y}}(y)
\quad\text{with }r_{y}=\rho r_{x},
\]
with $\{B_{\rho r_{x}/2}(y)\}_{\mathcal  C_x^{(1,b)}}$ being pairwise
disjoint. 
Since $F_{x}\subset B_{\rho r_{x}/5}(L(x,r))\cap B_{2r_{x}}(x)$, a simple volume comparison
argument gives 
\[
\sharp\{{\cal C}_{x}^{(1,b)}\}\le C(n)\rho^{1-k}.
\]
This means that there are relatively very few bad balls. Hence
\begin{equation*}
	\sum_{y\in{\cal C}_{x}^{(1,b)}}(\rho r_{x})^{k}=(\rho r_{x})^{k}\sharp\left\{ \text{\ensuremath{{\cal C}_{x}^{(1,b)}}}\right\} \le C(n)\rho r_{x}^{k}=C_{b}(n)\rho r_{x}^{k}.
\end{equation*}
Thus we define
\[
{\cal C}^{(1,b)}=\bigcup_{x\in{\cal C}_{+}^{0},\rho r_{x}>r}{\cal C}_{x}^{(1,b)}.
\]

Now we have the following properties for balls in ${\cal C}^{(1,b)}$
and ${\cal C}^{(1,r)}\cup{\cal C}^{(1,f)}$ as follows. Using the
content estimate in Lemma \ref{lemma:cover1}, we obtain
\begin{equation}\label{eq:cover2 1b estimate}
	\sum_{y\in{\cal C}^{(1,b)}}(\rho r_{x})^{k}\le\sum_{x\in{\cal C}_{+}^{0}}\sum_{y\in\mathcal  C_x^{(1,b)}}(\rho r_{x})^{k}\le C_{b}(n)\rho\sum_{x\in{\cal C}_{+}^{0}}r_{x}^{k}\le C_{\op{II}}(n)C_{b}(n)\rho R^k.
\end{equation}
Choose
\begin{equation}\label{eq:choice of rho}
	0<\rho<\min\left\{ 100^{-1},\frac{1}{2C_{\op{II}}C_{b}(n)}\right\} 
\end{equation}
and 
\[
C_{2}=C_{2}(n)=2C_{\op{II}}(n)\left(C_{r}(n,\rho)+C_{f}(n,\rho)\right),
\]
then it follows from the previous estimate that
\[
\sum_{y\in{\cal C}^{(1,b)}}(\rho r_{x})^{k}<1/2 R^k
\]
and from \eqref{eq:cover 2 1r estimate}, \eqref{eq:cover 2 1f estimate} and \eqref{eq:cover 2 1f estimate case 2} that
\[
\begin{aligned}\sum_{y\in{\cal C}^{(1,r)}\cup{\cal C}^{(1,f)}}r_{y}^{k} & \le(C_{f}(n,\rho)+C_{r}(n,\rho))\sum_{x\in{\cal C}}r_{x}^{k}\le\frac{1}{2}C_{2}(n)R^k.\end{aligned}
\]

Note that for all $y\in{\cal C}^{(1,b)}$, $r<r_{y}\le\rho R$. This completes the proof for $i=1$. 
\medskip 

\textbf{Step 2. Induction step from \texorpdfstring{$ i $}{} to \texorpdfstring{$ i+1 $}{} for \texorpdfstring{$ i\in\{1,2,...,\ell-1\} $}{}} 
\medskip 

Suppose now we constructed a cover for $i\ge1$ as in \eqref{eq:structure of cover} with all the listed properties. We need to construct the covering for $i+1$ and verify the same properties. 

It is clear that we only need to recover these bad balls. Suppose now $x\in{\cal C}^{(i,b)}$, i.e., $B_{r_{x}}(x)$ is a bad
ball. 
\smallskip 

\textbf{Case 1: $\rho r_{x}=r$.} 
\smallskip 

Then we cover it simply by balls
of radius $\rho r_{x}$ as in Step 1, and get a covering of balls
whose centers are in ${\cal C}_{x}^{(i+1,r)}$, together with the estimate
\begin{equation}\label{eq:cover2 i+1r estimate x}
\sum_{y\in{\cal C}_{x}^{(i+1,r)}.}(\rho r_{x})^{k}\le C(n)\rho^{k-n}r_{x}^{k}=C_{r}(n,\rho)r_{x}^{k}.
\end{equation}
\smallskip

\textbf{Case 2: $\rho r_{x}>r$.} 
\smallskip

In this case we apply Lemma \ref{lemma:cover1} (with $B_R(x_0)=B_{r_x}(x)$)
to get a cover $\{B_{r_{y}}(y)\}_{y\in{\cal C}^{x}}$ such that
\[
{\cal S}\cap B_{r_{x}}(x)\subset\bigcup_{y\in{\cal C}_{r}^{x}}B_{r}(y)\cup\bigcup_{y\in{\cal C}_{+}^{x}}B_{r_{y}}(y)\qquad\text{with }r_{y}\ge r
\]
and
\begin{equation}\label{eq:cover 2 Delta}
\sum_{y\in{\cal C}^x_{r}\cup{\cal C}^x_{+}}r_{y}^{k}\le C_{\op{II}}(n)r_{x}^{k}.
\end{equation}
Moreover, for each $y\in{\cal C}_{+}^{x}$, there exists $L(y,r_y) \in \bA(n,k-1) $ such that 
\[
F_{y}=F_{\delta}(y,r_y)\subset  B_{\rho r_{y}/5}(L(y,r_y))\cap B_{2r_{y}}(y).
\]
Of course we will reserve ${\cal C}_{r}^{x}$ as part of ${\cal C}^{(i+1,r)}$.
Thus below we assume that $y\in{\cal C}_{+}^{x}$. 
\smallskip 

\textbf{Case 2.1: $\rho r_{y}=r$.}
\smallskip 

As that of Case 1, we get a simple cover of $C(n)\rho^{-n}$ $r$-balls $\{B_{r}(z)\}_{z\in{\cal C}_{y}^{(i+1,r)}}$ of $B_{r_{y}}(y)$ together with $r_z=\rho r_y=r$ and the estimate
\begin{equation}\label{eq:cover 2 i+1r estimate y}
\sum_{z\in \cal C_y^{(i+1,r)}}r_z^k\leq C_r(n,\rho)r_y^k.
\end{equation} 
Then we define
\[
{\cal C}^{(i+1,r)}={\cal C}^{(i,r)}\cup\bigcup_{x\in{\cal C}^{(i,b)},\rho r_{x}=r}{\cal C}_{x}^{(i+1,r)}\cup\bigcup_{x\in{\cal C}^{(i,b)},\rho r_{x}>r}\left({\cal C}_{r}^{x}\cup\bigcup_{y\in{\cal C}_{+}^{x},\rho r_{y}=r}{\cal C}_{y}^{(i+1,r)}\right).
\]
This shows that how much ${\cal C}^{(i+1,r)}$ is larger than that of ${\cal C}^{(i,r)}$.
We have
\begin{equation}\label{eq:cover 2 Delta 1}
\begin{aligned}
	&\quad\sum_{x\in{\cal C}^{(i+1,r)}}r_{z}^{k} \\ &=\sum_{x\in{\cal C}^{(i,r)}}r_{z}^{k}+\sum_{x\in{\cal C}^{(i,b)},\rho r_{x}=r}\sum_{y\in{\cal C}_{x}^{(i+1,r)}}r_{y}^{k}
	\quad+\sum_{x\in{\cal C}^{(i,b)},\rho r_{x}>r}\left(\sum_{y\in{\cal C}_{r}^{x}}r_{y}^{k}+\sum_{y\in{\cal C}_{+}^{x}}\sum_{z\in{\cal C}_{y}^{(i+1,r)}}r_{z}^{k}\right)\\
	&\le \sum_{x\in{\cal C}^{(i,r)}}r_{x}^{k}+\sum_{x\in\mathcal C^{(i,b)},\rho r_x=r} C_r(n,\rho)r_x^k+ \sum_{x\in{\cal C}^{(i,b)},\rho r_x>r}\left(\sum_{y\in \mathcal C_r^x}r_{y}^{k}+\sum_{y\in{\cal C}_{+}^{x}}C_r(n,\rho)r_{y}^{k}\right)\\
	&= \sum_{x\in{\cal C}^{(i,r)}}r_{x}^{k}+C_{r}(n,\rho)C_{\op{II}}(n)\sum_{x\in{\cal C}^{(i,b)}}r_{x}^{k}
	\le \sum_{x\in{\cal C}^{(i,r)}}r_{x}^{k}+2^{-i}C_{r}(n,\rho)C_{\op{II}}(n)R^k,
\end{aligned}
\end{equation}
where in the last second line we used \eqref{eq:cover2 i+1r estimate x} and \eqref{eq:cover 2 i+1r estimate y} and in the last inequality we used \eqref{eq: cover2 desired}. 
\smallskip 

\textbf{Case 2.2: $\rho r_{y}>r$.} 
\smallskip 

If $F_{y}=\emptyset$, then we cover $B_{r_{y}}(y)$ by
$$
S\cap B_{r_{y}}(y)\subset\bigcup_{z\in{\cal C}_{y}^{(i+1,f)}}B_{r_{z}}(z)\quad\text{with }r_{z}=\rho r_{y}.
$$

If $F_y\not=\emptyset$, then we cover $B_{r_{y}}(y)$ by
\[
\begin{aligned}
& {\cal S}\cap B_{r_{y}}(y)\Big\backslash B_{3\rho r_{y}}(F_{y})
\subset\bigcup_{z\in{\cal C}_{y}^{(i+1,f)}}B_{r_{z}}(z),\\
& {\cal S}\cap B_{r_{y}}(y)\cap B_{3\rho r_{y}}(F_{y})
\subset\bigcup_{z\in{\cal C}_{y}^{(i+1,b)}}B_{r_{z}}(z).
\end{aligned}
\quad\text{with }r_{z}=\rho r_{y}.
\]
Here for $z\in{\cal C}_{y}^{(i+1,f)}$, we have the energy drop condition in $B_{r_{z}}(z)$:
\[
\sup_{w\in \cap B_{2r_{z}}(z)}\theta_{\mu}(w,\lambda r_{z})\leq  \sup_{w\in  B_{2r_{y}}(y)\setminus F_y}\theta_{\mu}(w,\delta r_{y})\leq E-\delta.
\] 
Moreover, by the same argument as in \eqref{eq:cover 2 1f estimate},  \eqref{eq:cover 2 1f estimate case 2} and \eqref{eq:cover2 1b estimate}, we have 
\begin{equation}\label{eq:cover i+1fb estimate}
\sum_{z\in{\cal C}_{y}^{(i+1,f)}}r_{z}^{k}\le C_{f}(n,\rho)r_{y}^{k},\qquad\sum_{z\in{\cal C}_{y}^{(i+1,b)}}r_{z}^{k}\le C_{b}(n)\rho r_{y}^{k}.
\end{equation}
Note that in this case no $r$-balls occur anymore. Thus by letting
\[
{\cal C}^{(i+1,f)}={\cal C}^{(i,f)}\cup\bigcup_{x\in{\cal C}^{(i,b)}}\bigcup_{y\in{\cal C}_{+}^{x}}{\cal C}_{y}^{(i+1,f)},\quad{\cal C}^{(i+1,b)}=\bigcup_{x\in{\cal C}^{(i,b)}}\bigcup_{y\in{\cal C}_{+}^{x}}{\cal C}_{y}^{(i+1,b)},
\]
we obtain 
\begin{equation}\label{eq:cover2 Delta 2}
\begin{aligned}\sum_{x\in{\cal C}^{(i+1,f)}}r_{x}^{k} & =\sum_{x\in{\cal C}^{(i,f)}}r_{x}^{k}+\sum_{x\in{\cal C}^{(i,b)}}\sum_{y\in{\cal C}_{+}^{x}}\sum_{z\in{\cal C}_{y}^{(i+1,f)}}r_{z}^{k}\\
	& \stackrel{\eqref{eq:cover i+1fb estimate}}{\le}\sum_{x\in{\cal C}^{(i,f)}}r_{x}^{k}+C_{f}(n,\rho)\sum_{x\in{\cal C}^{(i,b)}}\sum_{y\in{\cal C}_{+}^{x}}r_{y}^{k}\\
	& \stackrel{\eqref{eq:cover 2 Delta}}{\leq} \sum_{x\in{\cal C}^{(i,f)}}r_{x}^{k}+C_{f}(n,\rho)C_{\op{II}}(n)\sum_{x\in{\cal C}^{(i,b)}}r_{x}^{k}\\
	& \stackrel{\eqref{eq: cover2 desired}}{\le}\sum_{x\in{\cal C}^{(i,f)}}r_{x}^{k}+2^{-i}C_{f}(n,\rho)C_{\op{II}}(n)R^k.
\end{aligned}
\end{equation}
Recall that $C_{2}(n)=2\left(C_{r}(n,\rho)+C_{f}(n,\rho)\right)C_{\op{II}}(n)$.
Hence by the inductive assumption, \eqref{eq:cover 2 Delta 1} and \eqref{eq:cover2 Delta 2}, we obtain
\[
\left(\sum_{z\in{\cal C}^{(i+1,r)}}+\sum_{z\in{\cal C}^{(i+1,f)}}\right)r_{z}^{k}\le\left(\sum_{z\in{\cal C}^{(i,r)}}+\sum_{z\in{\cal C}^{(i,f)}}\right)r_{z}^{k}+2^{-i-1}C_{2}(n)R^k\le C_{2}(n)\sum_{j=1}^{i+1}2^{-j}R^k,
\]
and also by the choice of $\rho$ in \eqref{eq:choice of rho}, we obtain
\[
\begin{aligned}\sum_{z\in{\cal C}^{(i+1,b)}}r_{z}^{k}= & \sum_{x\in{\cal C}^{(i,b)}}\sum_{y\in{\cal C}_{+}^{x}}\sum_{z\in{\cal C}_{y}^{(i+1,b)}}r_{z}^{k}\stackrel{\eqref{eq:cover i+1fb estimate}}{\le}\sum_{x\in{\cal C}^{(i,b)}}\sum_{y\in{\cal C}_{+}^{x}}C_{b}(n)\rho r_{y}^{k}\\
& \stackrel{\eqref{eq:cover 2 Delta}}{\le}\sum_{x\in{\cal C}^{(i,b)}}C_{b}(n)\rho C_{\op{II}}(n)r_{x}^{k}\leq 2^{-1}\sum_{x\in{\cal C}^{(i,b)}}r_{x}^{k}\stackrel{\eqref{eq: cover2 desired}}{\le}2^{-i-1}R^k.
\end{aligned}
\]
This proves \eqref{eq: cover2 desired} for $i+1$. 

Finally, note that for every $z\in{\cal C}^{(i+1,b)}$,
we have $r_{z}=\rho r_{y}\le\rho r_{x}$ for some $x\in{\cal C}^{(i,b)}$,
and hence $r_{z}\le\rho^{i+1}R$ (since $r_{x}\le\rho^{i}R$ by inductive
assumption). The proof of Step 2 is complete. 
\medskip 

\textbf{Step 3. Final conclusion} 
\medskip 

If $i=\ell$, then by property (3), $\cal{C}^{(\ell,b)}=\emptyset$ and so $\cal{C}^{\ell}=\cal{C}^{(\ell,r)}\cup \cal{C}^{(\ell,f)}$ is the desired covering. 

With (2), for any $a\in B_{r_x}(x)$, since $2\hat r_x=\frac{ 2\lambda r_x}{5}\le r_x$, we have 
$B_{2\hat r_x}(a)\subset B_{2\hat r_x+r_x}(x)\subset B_{2r_x}(x),$
thus for any $z\in B_{2\hat r_x}(a)$
$$\tht_\mu(z,5\hat r_x)= \tht_\mu(z,\lambda r_x)\leq E-\delta.$$
This completes the proof  of Lemma \ref{lemma:Cover2}.

\subsection{Proof of Lemma \ref{lemma:cover1}}

\begin{proof}[Proof of Lemma \ref{lemma:cover1}]
Up to a translation, we can assume that $ x_0=0 $. By simply covering arguments, we also assume that $ 0<r<\f{R}{100} $ and $ 0<R<\f{1}{100} $. For fixed $ \varepsilon>0,0<\rho<\f{1}{100} $, there exists $ \ell\in\mathbb Z_+ $ such that 
\begin{equation*}
	\rho^{\ell}R\leq r<\rho^{\ell-1}R.
\end{equation*}

We first fix the order on the choice of constants. 
Choose $\eta>0$ sufficiently small for the application of Theorem \ref{thm: tr L2-app}, and the discrete Reifenberg theorem in Step 3. After $\eta$ has been fixed, choose $\sigma>0$ smaller than the thresholds in Lemma \ref{lem:projection density}. Finally choose $\delta>0$ smaller than the thresholds in Proposition \ref{prop: tr one-side}, Lemma \ref{lem: no energy drop}, and Lemma \ref{lem:projection density}.

Consider the ball $ B_R $ and the set $ F_{\delta}(0,R) $ defined in \eqref{eq:def of F x s}. If there exists $ L(0,R)\in \bA(n,k-1) $ such that 
$$
F_{\delta}(0,R)\subset B_{\f{\rho R}{5}}(L(0,R))\cap B_{2R},
$$
then we simply define the covering by $ \{B_R\} $ and it satisfies all the properties in Lemma \ref{lemma:cover1}. Thus, we may assume that $ F_{\delta}(0,R) $ $ \f{\rho R}{10} $-effectively spans some $ L'(0,R)\in \bA(n,k) $.

In the proof below, we shall construct inductively a covering with $ i\in\{1,2,...,\ell\} $ for $ S_{\varepsilon,\delta r}^{k,tr}(\mu)\cap B_R $ of the form
\begin{equation}\label{eq:CoverS}
	S:=S_{\varepsilon,\delta r}^{k,tr}(\mu)\cap B_R\subset\bigcup_{x\in\mathcal C^i_b}B_{r_x}(x)\cup\bigcup_{x\in\mathcal C^i_g}B_{r_x}(x),
\end{equation}
where $ \mathcal C^i_b $ is the collection of centers of \emph{bad ball}s and $ \mathcal C^i_g $ is the collection of centers of \emph{good ball}s. Set $ \mathcal C^i=\mathcal C^i_b\cup\mathcal C^i_g $. Then, for any $ i\in\{1,2,...,\ell\} $, the covering given by \eqref{eq:CoverS} satisfies the following properties:
\begin{enumerate}[label=(\Alph*)]
	\item \label{p1}If $ x\in\mathcal C^i_b $, then $ r_x\geq\rho^iR $, and there exists $ L(x,r_x)\in \bA(n,k-1) $ such that 
	$$
	F_{\delta}(x,r_x)\subset B_{\f{\rho r_x}{5}}(L(x,r_x))\cap B_{2r_x}(x),
	$$
	where $ \delta=\delta(\varepsilon,\Lda,n,p,\rho)>0 $ is to be determined later.
	
	\item \label{p2}If $ x\in\mathcal C^i_g $ and $ i\in\{1,2,...,\ell-1\} $, then $ r_x=\rho^iR $, and $ F_{\delta}(x,r_x) $ $ \f{\rho r_x}{10} $-effectively spans some $ L'(x,r_x)\in \bA(n,k) $. If $ x\in\mathcal C^\ell_g $, then let $ r_x=r $.
	
	\item \label{p3}The balls in the collection $ \{B_{\f{r_x}{5}}(x)\}_{x\in\mathcal C^i} $ are pairwise disjoint. For any $ x\in\mathcal C^i $, we have $ B_{2r_x}(x)\subset B_{2R}(x_0)$.

    \item \label{p5}$\mathcal C^i\subset S
    $ and for any $ x\in\mathcal C^i $ and $ s\in[r_x,R] $, $\mu$ is not $(k+1,\varepsilon)$-symmetric on $B_s(x)$.

	\item \label{p4}For any $ x\in\mathcal C^i $, we have
	$$\theta_{\mu}(x,tr_x)>E-\eta\qquad \text{for any }t\in [\tau,1],$$
	where $ \eta=\eta(\varepsilon,\Lda,n,p,\rho)>0 $ is to be determined later.

	\item \label{p6}If $ i=\ell $, then
	\begin{equation}\label{eq:Reifenberg est l}
		\sum_{x\in\mathcal C^{\ell}}r_x^k\leq C_{\op{II}}(n)R^k.
	\end{equation}
\end{enumerate}

Note that if we have already obtain the above covering, then $ \{B_{r_x}(x)\}_{x\in\mathcal C} $ with $\mathcal C=\mathcal C^{\ell}$ satisfies all the requirements in Lemma \ref{lemma:cover1}. In our proof given below, we shall inductively construct such a covering with properties \ref{p1}-\ref{p4} in Step 1 and Step 2, and prove the Reifenberg estimate \eqref{eq:Reifenberg est l} in Step 3.
\medskip 

\textbf{Step 1.  Construction of the covering for $i=1$.} 
\medskip 

By the assumption on the ball $ B_R $, $ F_{\delta}(0,R) $ $ \f{\rho R}{10} $-effectively spans $ L'(0,R)\in \bA(n,k) $. Choosing $\delta=\delta(\varepsilon,\Lda,n,p,\rho)\in (0,\sigma)$ sufficiently small, by the monotonicity formula, we have 
$$ F_{\delta}(0,R)\subset \{y\in B_{2R}:~\theta_\mu(y,5R)-\theta_{\mu}(y,\sigma R)<\delta\}.$$ 
It follows from Proposition \ref{prop: tr one-side} with parameter $\sigma$ that
$$
 S_{\varepsilon,\delta r}^{k,tr}(\mu)\cap B_R
\subset S_{\varepsilon,\delta R}^{k,tr}(\mu)\cap B_R\subset B_{2\sigma R}(L'(0,R))\cap B_R.
$$
Choose a maximal set $\mathcal C^1$ of points in
\[
S_{\varepsilon,\delta r}^{k,tr}(\mu)\cap B_R
\]
whose mutual distances are at least $2\rho R/5$. The previous inclusion and the maximality give a covering by the balls $B_{\rho R}(x)$ so that $B_{\rho R/5}(x)$ are pairwise disjoint. Set $r_x=\rho R$.

Since $ F_{\delta}(0,R) $ $ \f{\rho R}{10} $-effectively spans $ L'(0,R) $, and 
\[
\dist(x,L')<2\sigma R
\]
it follows from Lemma \ref{lem:projection density}
with $a=0$, $s=R$, and $b=r_x$ that
\begin{equation}\label{eq:energy drop in rhoR}
 \theta_\mu(x,t r_x)>E-\eta\qquad
 \text{for any }x\in\mathcal C^1,\ t\in [\tau,1].
\end{equation}

Considering the balls in $ \{B_{r_x}(x)\}_{x\in\mathcal C^1}=\{B_{\rho R}(x)\}_{x\in\mathcal C^1} $, we divide them into collections of \emph{bad} and \emph{good} balls, i.e. $ \mathcal C^1=\mathcal C^1_b\cup\mathcal C^1_g $ such that 
\begin{itemize}
	\item If $ x\in\mathcal C^1_b $, then there exists a $ L(x,\rho R)\in \bA(n,k-1) $ such that 
	$$
	F_{\delta}(x,\rho R)\subset B_{\f{\rho^2R}{5}}(L(x,\rho R))\cap B_{\rho R}(x).
	$$
	\item If $ x\in\mathcal C^1_g $, then $ F_{\delta}(x,\rho R) $ $ \f{\rho^2R}{10} $-effectively spans some $ L'(x,\rho R)\in \bA(n,k) $.
\end{itemize}
By the construction of $ \mathcal C^1_b $ and $ \mathcal C^1_g $, and the assumption that $ 0<\rho<\f{1}{100} $, for $ i=1 $, properties \ref{p1}-\ref{p5} hold. Moreover, \ref{p4} follows from \eqref{eq:energy drop in rhoR}.

\medskip 

\textbf{Step 2. Induction step from \texorpdfstring{$ i $}{} to \texorpdfstring{$ i+1 $}{} for \texorpdfstring{$ i\in\{1,2,...,\ell-1\} $}{}} 
\medskip 

Now, we assume that the properties \ref{p1}-\ref{p4} are valid for $ i\in\{1,2,...,\ell-1\} $, and we want to show that they are valid for $ i+1 $. It is clear that we only need to recover the balls with centers in $ \mathcal C^i_g $ and do not change those bad balls. 

Set 
\[
A_i:=S\backslash \left(\bigcup_{x\in\mathcal C^i_b}B_{r_x}(x)\right).
\]
Then for any $y\in A_i$, there exists $ x\in\mathcal C^i_g $ with $ r_x=\rho^iR $ and $ B_{\rho^i R}(x) $ is a good ball such that $y\in B_{r_x}(x)$.
By the induction assumption, $ F_{\delta}(x,r_x) $ $ \f{\rho^{i+1}R}{10} $-effectively spans some $ L'(x,r_x)\in \bA (n,k) $. Observe that if $ \delta\leq \sigma$, then for every $y\in F_{\delta}(x,r_x)$, we have
\[
\theta_\mu(y,5r_x)-\theta_{\mu}(y,\sigma r_x)\leq E-\theta_{\mu}(y,\delta r_x)<\delta.
\]
Thus we may apply Proposition \ref{prop: tr one-side} with parameter $\sigma$ to obtain
\begin{equation}
    S\cap B_{r_x}(x)
    \subset
    B_{2\sigma r_x}(L'(x,\rho^iR))\cap B_{r_x}(x).\label{eq:SvaR5}
\end{equation}
And thus for any $y\in S\cap B_{r_x}(x)$,
\begin{equation}\label{eq:dist y}
	\op{dist}(y,L'(x,r_x))<2\sigma r_x.
\end{equation}
Let $ \mathcal C_{A_i}\subset A_i $ be a maximal subset of points such that 
$$ 
\operatorname{dist}(y,z)\geq\f{2\rho^{i+1}R}{5},\quad\text{for any }y,z\in\mathcal C_{A_i}.
$$
For any $y\in \mathcal{C}_{A_i}$, set $r_y=\rho^{i+1}R$. It follows from this property and the definition of $ A_i $ that balls in the collection 
$$
\{B_{\f{r_y}{5}}(y)\}_{y\in\mathcal C_{A_i}}\cup\{B_{\f{r_y}{5}}(y)\}_{y\in\mathcal C^i_b} 
$$
are pairwise disjoint and 
$$
A_i\subset \bigcup_{y\in\mathcal C_{A_i}}B_{\rho^{i+1}R}(y).
$$
With \eqref{eq:SvaR5} and \eqref{eq:dist y}, Lemma \ref{lem:projection density} can be applied to $B_{r_x}(x)$ with $b=r_y$, thus
\[
\theta_\mu(y,tr_y)>E-\eta
\quad\text{for any }y\in \mathcal C_{A_i},\ t\in[\tau,1],
\]
thus \ref{p4} holds.

Now we classify the centers of balls in $ \mathcal C_{A_i} $ into $ \wt{\mathcal C}^{i+1}_b $ and $ \wt{\mathcal C}^{i+1}_g $ such that 
\begin{itemize}
	\item If $ y\in\wt{\mathcal C}^{i+1}_b $, then there exists $ L(y,\rho^{i+1}R)\in \bA(n,k-1) $ such that 
	$$
	F_{\delta}(y,\rho^{i+1}R)\subset B_{\f{\rho^{i+2}R}{5}}(L(y,\rho^{i+1}R))\cap B_{\rho^{i+1}R}(y).
	$$
	\item If $ y\in\wt{\mathcal C}^{i+1}_{g} $, then $ F_{\delta}(y,\rho^{i+1}R) $ $ \f{\rho^{i+2}R}{10} $-effectively spans $ L'(y,\rho^{i+1}R)\in \bA(n,k) $.
\end{itemize}
For any $ y\in\wt{\mathcal C}^{i+1}_b\cup\wt{\mathcal C}^{i+1}_g $,
define
$$
\mathcal C_b^{i+1}=\mathcal C_b^i\cup\wt{\mathcal C}^{i+1}_b\quad\text{and}\quad\mathcal C^{i+1}_g=\wt{\mathcal C}^{i+1}_g.
$$
Note that if $ y\in\mathcal C_{A_i} $, then $ B_{2r_y}(y)\subset B_{2R}(x_0) $. Consequently, properties \ref{p1}-\ref{p4} are satisfied for $ i+1 $.

\medskip 

\textbf{Step 3. Proof of the Reifenberg estimates \eqref{eq:estiCov}} 
\medskip 

In this step, write $\mathcal C= \mathcal C^{\ell} $ and define a measure
$$
\nu:=\omega_k\sum_{y\in\mathcal C}r_y^k\delta_y.
$$
and  for all $t\in(0,R]$ measures 
$$
\nu_t:=\omega_k\sum_{y\in\mathcal C_t}r_y^k\delta_y,\qquad \text{with}\quad \mathcal C_t=\{y\in\mathcal C:r_y\leq t\}.
$$


Set $r_j=2^jr$ and let $N\in\mathbb{N}$ be such that $2^{N-1}r<R\leq 2^Nr $. We will inductively show that there exists $ C_{1}(n)>0 $ such that for $ j\in\{0,1,2,...,N\} $ and all $ x\in B_R $, there holds
\begin{equation}\label{eq:content estimate 1}
\nu_{r_j}(B_{r_j}(x)):=\left(\omega_k\sum_{y\in\mathcal C,r_y\leq r_j}r_y^k\delta_y\right)\left(B_{r_j}(x)\right)\leq C_{1}(n)r_j^k.
\end{equation}

By \ref{p3}, the collection of balls $ \{B_{\f{r_y}{5}}(y)\}_{y\in\mathcal C} $ are pairwise disjoint. This implies that there exists $ C_{1}(n)>0 $ such that for any $x\in B_R$,  we have
$$
\nu_r(B_r(x))\leq C_{1}(n)r^k,
$$
which gives \eqref{eq:content estimate 1} for $ j=0 $.

Now we assume that \eqref{eq:content estimate 1} holds for any $ i\in\{1,2,...,j\} $ with $ j\in\{1,2,...,N-1\} $ and we shall show that it holds for $ j+1 $ as well. To this end, we first prove the following weaker rough estimate:
\begin{equation}\label{eq:rough upper bound for measure}
\nu_{{r_{j+1}}}(B_{r_{j+1}}(x))\leq C_1(n)C(n)r_{j+1}^k.
\end{equation}

Indeed, write
$$
\nu_{r_{j+1}}=\nu_{r_j}+\widetilde{\nu}_{r_{j+1}}:=\sum_{x\in\mathcal C_{{r_j}}}\omega_kr_x^k\delta_x+\sum_{x\in\mathcal C,r_x\in({r_j},{r_{j+1}}]}\omega_kr_x^k\delta_x.
$$
Take a covering of $B_{r_{j+1}}(x)$ by $M$ balls $\{B_{{r_j}}(y_i)\}$, $M\leq c(n)$, such that $\{B_{{r_j}/5}(y_i)\}$ are disjoint. Then we have
$$
\nu_{{r_j}}(B_{r_{j+1}}(x))\leq\sum_{i=1}^{M}\nu_{{r_j}}(B_{{r_j}}(y_i))\leq c(n)C_1(n)r_j^k.
$$
By definition of $\widetilde{\nu}_{r_{j+1}}$ and pairwise disjointness of $\{B_{r_j/5}(y_j)\}$, we have
\[
\widetilde{\nu}_{r_{j+1}}(B_{r_{j+1}}(x))\leq c(n)r_{j+1}^k.
\]
Thus for all $x\in B_R(0)$, \eqref{eq:rough upper bound for measure} holds.


Next, we shall use the Reifenberg Theorem \ref{thm: disc reifenberg} to update this rough estimate \eqref{eq:rough upper bound for measure} to the finer one \eqref{eq:content estimate 1} with $r_{j+1}$ instead of $r_j$. More precisely, for a fixed ball $B_{r_{j+1}}(x_0)\subset B_R(0)$, we shall prove that for some $C_1(n)>0$, it holds 
\begin{equation*}
\nu_{r_{j+1}}(B_{r_{j+1}}(x_0))\leq C_1(n)r_{j+1}^k.
\end{equation*}

For this aim,  set
$$
{\nu_{j+1}}:=\nu_{r_{j+1}}\llcorner _{B_{{r_{j+1}}}(x_0)},
$$
and we first claim that there exists a constant $C_0=C_0(\epsilon,g,\Lambda,n,\rho)>0$ such that for all $z\in \supp(\nu_{j+1})$
\begin{equation}\label{eq: cover lemma I Jones number claim}
\beta^k_{2,{\nu_{j+1}}}(z,s)^2\leq C_0s^{-k}\int_{B_s(z)}\hat{W}_s(x)d{\nu_{j+1}}(x),
\end{equation}
where $$
\hat{W}_s(x):=\begin{cases}
W_s(x), & \text{ if }s>r_x/5\\
0, & \text{ if }0<s\le r_x/5.
\end{cases}
$$
In fact we only need to consider those points $x\in \supp \nu_{j+1}$.

For $z\in\supp\nu_{j+1}$ and $s\leq r_z/5$, pairwise disjointness gives
\[
|y-z|\geq\frac{r_y+r_z}{5}>\frac{r_z}{5}\geq s
\quad\text{for every other center }y.
\]
Hence $B_s(z)\cap\supp\nu_{j+1}=\{z\}$ and
\[
\beta^k_{2,\nu_{j+1}}(z,s)=0.
\]

When $z\in\supp\nu_{j+1}$ and $s\in [r_{z}/5,R/10]$,  by \ref{p4} and the monotonicity formula, we have 
$$\theta_{\mu}(z,10s)-\theta_{\mu}(z,5\eta s)< E-(E-\eta)=\eta.$$
Theorem \ref{thm:tr quantitative rigidity} implies that there exists $\delta_0>0$ such that if $\eta\leq\delta_0$, then $\mu$ is trace $(0,\delta)$-symmetric on $B_{9s}(z)$, where $\delta\le \delta_8$. By \ref{p5}, $\mu$ is not trace $(k+1,\ep)$-symmetric on  $B_{9s}(z)$. Then we have \eqref{eq: cover lemma I Jones number claim} holds for $0<s\leq R/10$ by applying Theorem \ref{thm: tr L2-app}.

For any $ s\in(0,r_{j+1}) $ and $ z\in B_R $, we observe that 
\begin{equation}\label{eq:estimate on mus}
\nu_s(B_s(z))\leq C(n)C_{1}(n)s^k.
\end{equation}
Indeed, by \eqref{eq:content estimate 1} with $ j=0 $, \eqref{eq:estimate on mus} holds for all $ s\leq r $. Consider $ s\in(r,r_{j+1}) $ and choose $ N'\in\{1,2,...,j\} $ such that $ 2^{N'}r\leq s<2^{N'+1}r $. Then apply the induction assumption and the rough bound \eqref{eq:rough upper bound for measure} to obtain 
$$
\nu_s(B_s(z))\leq \nu_{2^{N'+1}r}(B_{2^{N'+1}r}(z))\leq C(n)C_{1}(n)s^k,
$$
which implies \eqref{eq:estimate on mus}. Next, we claim that for any $ r_z/5< s\leq r_{j+1}/5 $ and $ z\in \supp(\nu_{j+1}) $,
\begin{equation}\label{eq:estimate on mur j1}
\nu_{j+1}(B_{s}(z))\leq C(n)C_{1}(n)5^ks^k.
\end{equation}
Indeed, if $y\in B_s(z)\cap \supp(\nu_{j+1})$, then $\frac{r_y}{5}\leq |y-z|< s$ when $y\neq z$ and $r_y=r_z<5s$ when $y=z$. So $y\in \mathcal C_{5s}$, which implies $B_s(z)\cap \supp(\nu_{j+1})\subset \mathcal C_{5s}$. Thus we have
\[
\nu_{j+1}(B_s(z))\leq \nu_{5s}(B_s(z))\leq \nu_{5s}(B_{5s}(z))\leq C(n)C_1(n)5^ks^k,
\]
which implies \eqref{eq:estimate on mur j1}. 


Now, integrating on $B_t(y)$ in \eqref{eq: cover lemma I Jones number claim}, we obtain 
\begin{equation*}
\begin{aligned}
	&\quad\int_{B_t(y)}\left(\int_0^t\beta^k_{2,\nu_{j+1}}(z,s)^2\,\frac{ds}{s}\right)\,d\nu_{j+1}(z)=  \int_0^t\,\frac{ds}{s}\int_{B_t(y)}\beta^k_{2,\nu_{j+1}}(z,s)^2\,d\nu_{j+1}(z)\\
	&\leq  C_0\int_0^t\frac{ds}{s}\int_{B_t(y)}s^{-k}\left(\int_{B_s(z)}\hat{W}_s(x)d{\nu_{j+1}}(x)\right)\,d\nu_{j+1}(z)\\
	&\leq  C_0\int_0^t\,\frac{ds}{s^{k+1}}\int_{B_t(y)}\left(\int_{B_{2t}(y)}\chi_{B_s(z)}(x)\hat{W}_s(x)\,d\nu_{j+1}(x)\right)\,d\nu_{j+1}(z)\\
	&=  C_0\int_0^t\,\frac{ds}{s^{k+1}}\int_{B_{2t}(y)}\nu_{j+1}(B_s(z))\hat{W}_s(x)\,d\nu_{j+1}(x)\\
	&\leq  C_0C(n)C_1(n)\int_0^t\,\frac{ds}{s}\int_{B_{2t}(y)}\hat{W}_s(x)\,d\nu_{j+1}(x)\\
	&= C_0C(n)C_1(n)\int_{B_{2t}(y)}\int_0^t\hat{W}_s(x)\,\frac{ds}{s}\,d\nu_{j+1}(x)\\
	&\le C_0C(n)C_1^2(n)C\eta t^k.
\end{aligned}
\end{equation*}
Here in the third inequality we used \eqref{eq:estimate on mur j1} and in the last inequality, by \ref{p4}, we have  
$$
\begin{aligned}
\int_0^t\hat{W}_s(x)\frac{ds}{s}
&=\int_{r_x/5}^t{W}_s(x)\frac{ds}{s}
\leq \int_{r_x/5}^{\frac{R}{10}}{W}_s(x)\frac{ds}{s}\\
&\leq C\big(\theta_{\mu}(x,R)-\theta_{\mu}(x,\frac{r_x}{5}) \big)\leq  C\eta
\end{aligned}
$$for $x\in\supp(\nu_{j+1})$ and $0<t\leq r_{j+1}\leq R/10$. 

Now, it is clear that we may select $\eta=\eta(\varepsilon,\Lambda,n,p,\rho)>0$ sufficiently small such that $C_0C(n)C_1(n)C\eta<\delta_6$, where $\delta_6$ is given by Theorem \ref{thm: disc reifenberg}. Then it follows from Theorem \ref{thm: disc reifenberg} that 
\[
\nu_{r_{j+1}}(B_{r_{j+1}}(x))\leq C_R(n)r_{j+1}^k.
\]
Thus our desired estimate \eqref{eq:content estimate 1} follows from above by selecting $C_{1}(n)\geq C_R(n)$. This completes the induction step.

Finally,  a simple covering argument, together with \eqref{eq:content estimate 1}, gives \eqref{eq:Reifenberg est l}.

\end{proof}



\section{Proofs of the main theorems}\label{sec:proof of main results}

In this section, we shall prove our main results, Theorems~\ref{thm:main trace} and~\ref{thm:main full}, using the main covering lemmas proved in the previous section. 
\subsection{Volume estimates of the strata}\label{sec:main-volume}

\begin{proof}[Proof of Theorem~\ref{thm:main trace} \textup{(i)}]
Fix $0\le k\le n-1$ and $\varepsilon>0$, and let $\delta\in(0,1)$ and $C$ be the constants in Lemma~\ref{lemma:tr maincover simplified}. If $0<r<\delta$, then set $a=r/\delta<1$. Applying Lemma~\ref{lemma:tr maincover simplified}, with radius $a$ and $R=1$, gives a finite set $\mathcal C$ such that
\[
S_{\varepsilon,r}^{k,\tr}(\mu)\cap B_1(0)
\subset\bigcup_{x\in\mathcal C}B_a(x),
\qquad (\#\mathcal C)a^k\le C.
\]
Since $r\le a$, we have the direct inclusion
\[
T_r\bigl(S_{\varepsilon,r}^{k,\tr}(\mu)\cap B_1(0)\bigr)
\subset\bigcup_{x\in\mathcal C}B_{a+r}(x)
\subset\bigcup_{x\in\mathcal C}B_{2a}(x).
\]
Consequently, we obtain
\[
\operatorname{Vol}\!\left(T_r\!\left(S_{\varepsilon,r}^{k,\tr}(\mu)\cap B_1(0)\right)\right)
\le 2^n\omega_n(\#\mathcal C)a^n
\le C(n)C\delta^{k-n}r^{n-k}.
\]

For $\delta\le r\le1$, note that the same tubular neighborhood lies in $B_2(0)$. So 
\[
\mbox{Vol}\Big(T_r\Big(S^{k,tr}_{\epsilon,r}(\mu)\cap B_1(0)\Big)\Big)\leq \mbox{Vol}(B_2(0))\leq 2^n\omega_n\delta^{k-n}r^{n-k}. 
\]
This proves \eqref{eq:tr1.6}. Since $S_\varepsilon^{k,\tr}(\mu)\subset S_{\varepsilon,r}^{k,\tr}(\mu)$, this gives \eqref{eq:tr1.7} as well.

\end{proof}

\subsection{Rectifiability of the strata}\label{sec:main-rectifiability}

\begin{proof}[Proof of Theorem~\ref{thm:main trace} \textup{(ii)}]
For the local Hausdorff measure estimate, fix $x\in B_1(0)$ and $0<R\le1$. For every $0<t<R$, Lemma~\ref{lemma:tr maincover simplified} provides a covering of the set 
\[
S_\varepsilon^{k,\tr}(\mu)\cap B_R(x)
\subset S_{\varepsilon,\delta t}^{k,\tr}(\mu)\cap B_R(x)
\]
by  $C(R/t)^k$ balls of radius $t$, which implies 
\begin{equation}\label{jkj}
	\mathcal H^k\bigl(S_\varepsilon^{k,\tr}(\mu)\cap B_R(x)\bigr)
	\le C_\varepsilon R^k.
\end{equation}

Next,  we prove the rectifiability of $S^{k,tr}(\mu)$. To this end, for each $\varepsilon>0$, we write
\[
E_{\varepsilon}:=S_\varepsilon^{k,\tr}(\mu)\cap B_1(0).
\]
Then by \eqref{jkj}, $\mathcal H^k(E_{\varepsilon})\le C_\varepsilon$. If $k=0$, $E_{\varepsilon}$ is finite and hence $0$-rectifiable. Thus we may assume $k\ge1$ below.

For $x\in E_{\varepsilon}$, $0<t\le1$, we set
\[
g(x,t):=\theta_\mu(x,t)-\theta_\mu(x,0).
\]
Then $g$ is nondecreasing in $t$ and $g(x,t)\to0$ as $t\downarrow0$. Set $M=2^{n-p}\Lambda$ and let $\delta_8,C_L$ be constants from Theorem~\ref{thm: tr L2-app} corresponding to $M$ and $\varepsilon$. Let $\delta_0$ be the constant in Theorem~\ref{thm:tr quantitative rigidity} corresponding to $\Lambda$ and $\delta_8$. Choose $0<\eta<\delta_0$, to be determined later, and define
\begin{equation}\label{eq:rectifiable-density-pieces}
	t_j:=2^{-j}/100,
	\quad F_j:=\{x\in E_{\varepsilon}:g(x,10t_j)\le\eta\}
	\quad \text{and}\quad \nu_j:=\mathcal H^k\llcorner F_j.
\end{equation}
Then $F_j\subset F_{j+1}$ and $E_{\varepsilon}=\bigcup_{j\ge1}F_j$.

For $z\in F_j$ and $0<s\le t_j$, the monotonicity of $g$ implies 
\[
\theta_\mu(z,9s)-\theta_\mu(z,9\delta_0s)
\le g(z,10t_j)\le\eta<\delta_0.
\]
Theorem~\ref{thm:tr quantitative rigidity}, applied at scale $9s\le1$, implies that $\mu$ is trace $(0,\delta_8)$-symmetric on $B_{9s}(z)$. Since $z\in E_{\varepsilon}$, $\mu$ is not trace $(k+1,\varepsilon)$-symmetric on $B_{9s}(z)$. Note that $\overline{B_{11s}(z)}\subset B_{10}(0)$ and that
\[
s^{-(n-p)}\bar\mu(B_{10s}(z))
=10^{n-p}\theta_\mu(z,10s)
\le10^{n-p}\theta_\mu(z,5)\le M.
\]
Thus we may apply Theorem~\ref{thm: tr L2-app} to $\nu_j|_{B_s(z)}$ and obtain for all $z\in F_j$ and $0<s\le t_j$ that 
\begin{equation}\label{eq:rectifiable-beta-bound}
	\beta_{2,\nu_j}^k(z,s)^2
	\le C_Ls^{-k}\int_{B_s(z)}W_s(y)\,d\nu_j(y).
\end{equation}

For $0<a<r\le t_j$, by the density drop identity \eqref{eq:L2-density-drop}, we have 
\[
\begin{aligned}
	\int_a^r W_s(y)\,\frac{ds}{s}
	&=\frac1p\left(
	\int_r^{10r}\theta_\mu(y,u)\,\frac{du}{u}
	-\int_a^{10a}\theta_\mu(y,u)\,\frac{du}{u}\right)\\
	&\le\frac{\log10}{p}
	\bigl[\theta_\mu(y,10r)-\theta_\mu(y,a)\bigr].
\end{aligned}
\]
Letting $a\downarrow0$, we obtain for all $y\in F_j$ and $0<r\le t_j$ that 
\begin{equation*}
	\int_0^r W_s(y)\,\frac{ds}{s}
	\le\frac{\log10}{p}g(y,10r)
	\le\frac{\log10}{p}\eta.
\end{equation*}
Fix any $b\in\R^n$ and $0<r\le t_j$. By \eqref{eq:rectifiable-beta-bound}, and \eqref{jkj}, we have 
\begin{align*}
	&\int_{B_r(b)}\int_0^r\beta_{2,\nu_j}^k(z,s)^2
	\,\frac{ds}{s}\,d\nu_j(z)\\
	&\quad\le C_L\int_0^r s^{-k}
	\int_{B_{r+s}(b)}W_s(y)
	\nu_j\bigl(B_s(y)\cap B_r(b)\bigr)\,d\nu_j(y)\,\frac{ds}{s}\\
	&\quad\le C_LC_\varepsilon
	\int_{B_{2r}(b)}\int_0^r W_s(y)\,\frac{ds}{s}\,d\nu_j(y)\\
	&\quad\le\frac{\log10}{p}C_LC_\varepsilon\eta\,\nu_j(B_{2r}(b))
	\le C(n,p)C_LC_\varepsilon^2\eta r^k.
\end{align*}

Choose $\eta$ so small that
\begin{equation*}
	C(n,p)C_LC_\varepsilon^2\eta<\delta_7^2
	\quad \text{and}\quad \eta<\delta_0,
\end{equation*}
where $\delta_7$ is from Theorem~\ref{thm: rectifiable reifenberg}. Restricting $\nu_j$ to $F_j\cap B_{t_j}(b)$ and then applying Theorem~\ref{thm: rectifiable reifenberg} with $R=t_j/2$ implies that $F_j\cap B_{t_j/2}(b)$ is countably $k$-rectifiable. Covering $B_1(0)$ by finitely many $B_{t_j}(b)$ proves rectifiability of $F_j$ and the increasing union in \eqref{eq:rectifiable-density-pieces} proves rectifiability of $E_{\varepsilon}$.

Since
\[
S^{k,\tr}(\mu)\cap B_1(0)
=\bigcup_{m\ge1}\bigl(S_{1/m}^{k,\tr}(\mu)\cap B_1(0)\bigr),
\]
this proves rectifiability of $S^{k,\tr}(\mu)\cap B_1(0)$.
\end{proof}

\subsection{Common symmetry plane}\label{sec:common-symmetry-plane}

In this section, we prove the final assertions concerning the symmetry planes. The following lemma identifies the approximate tangent plane of a rectifiable set as a symmetry plane for every tangent measure. 

\begin{lemma}\label{lem:rectifiable-common-plane}
Let $\mu\in\mathcal S_p(B_{10}(0))$ with $\bar\mu(B_{10}(0))<\infty$ and $E\subset B_1(0)$ be  $\mathcal H^k$-measurable and countably $k$-rectifiable with $\mathcal H^k(E)<\infty$. Then for $\mathcal H^k$-almost every $x\in E$ and every $\nu\in\operatorname{Tan}(\mu,x)$, we have
\begin{equation}\label{eq:common-plane-contractions}
	y^\beta\,d\nu_{\alpha\beta}(y)=0
	\quad \text{and}\quad 
	v^\beta\,d\nu_{\alpha\beta}(y)=0
	\quad\text{for all }v\in V_x,
\end{equation}
where $V_x=T_xE$ is the the approximate tangent plane of $E$ at $x$. 	Consequently, $\operatorname{tr}\nu$ is homogeneous of degree $n-p$ and invariant under translations along $V_x$. If, in addition, $\mu\in\mathcal A_p$, then $\nu$  is $k$-symmetric with respect to $V_x$.
\end{lemma}

\begin{proof}
For $z\in E$ and $0<s\leq1$, set 
\[
g(z,s)=\theta_\mu(z,s)-\theta_\mu(z,0).
\]
By the monotonicity formula, $g(z,s)\geq0$ and $g(z,s)\to0$ as $s\downarrow0$.

By Egoroff's theorem, there exist measurable sets $F_\ell\subset E$ with $\mathcal H^k(E\setminus F_\ell)<2^{-\ell}$ such that
\[
\omega_\ell(s):=\sup_{z\in F_\ell}g(z,s)\xrightarrow{s\to0}0.
\]
Note that the union of $F_\ell$ covers $E$ up to an $\mathcal H^k$-null set.

For almost every $x\in F_\ell$, the approximate tangent planes of $F_\ell$ and $E$ agree and we denote it by $V$. Then it follows from the tangent-measure property of rectifiable sets (see e.g.~\cite[Definition~11.2, Remark~11.5, and Theorem~11.6]{Simon-1983}) that
\begin{equation*}
	r^{-k}(D_{x,r})_\#(\mathcal H^k|_{F_\ell})
	\rightharpoonup\mathcal H^k|_V
	\quad\text{locally as }r\downarrow0,
	\qquad D_{x,r}(z)=\frac{z-x}{r}.
\end{equation*}
Since $F_\ell\subset E$, $T_xF_\ell=T_xE$ for almost every $x\in F_\ell$. Denote the exceptional sets by $N_{\ell}$ and write $N=\bigcup_{\ell}N_{\ell}$. Then $N$ is null with respect to $\mathcal{H}^k$. 

Fix $x\in F_\ell\backslash N_{\ell}$ and an arbitrary sequence $r_i\downarrow0$ with
\[
\mu_i:=\mu_{x,r_i}\rightharpoonup\nu
\quad\text{locally on }\R^n.
\]
Remark~\ref{rem:varying-domain-compactness} implies $\nu\in \mathcal{S}_p(\R^n)$.

For each $v\in V$, there exists $z_i\in F_\ell$ such that
\begin{equation*}
	v_i:=\frac{z_i-x}{r_i}\longrightarrow v.
\end{equation*}
Fix a nonnegative $\psi\in C_c(\R^n)$, and choose $R>0$ so that $\operatorname{supp}\psi\subset B_R(v_i)$ for all sufficiently large $i$. Set $d=n-p$, the monotonicity formula, with its inner radius tending to zero, implies
\begin{equation*}
	\begin{aligned}
		0&\leq\int\psi(y)(y-v_i)^\alpha(y-v_i)^\beta\,d\mu_{i,\alpha\beta}(y)\leq\frac{\|\psi\|_\infty R^{d+2}}{p}
		\bigl[\theta_{\mu_i}(v_i,R)-\theta_{\mu_i}(v_i,0)\bigr]\\
		&=\frac{\|\psi\|_\infty R^{d+2}}{p}
		\bigl[\theta_\mu(z_i,Rr_i)-\theta_\mu(z_i,0)\bigr]
		\leq\frac{\|\psi\|_\infty R^{d+2}}{p}\,\omega_\ell(Rr_i)
		\xrightarrow{i\to \infty}0,
	\end{aligned}
\end{equation*}
where in the second inequality, we first integrate over $B_R(v_i)\setminus B_\rho(v_i)$ and use $|y-v_i|^{d+2}\leq R^{d+2}$, and then let $\rho\downarrow0$. 

By Lemma~\ref{lem:varying-tests}, passing to the limit, we obtain
\[
(y-v)^\alpha(y-v)^\beta\,d\nu_{\alpha\beta}(y)=0
\quad\text{on }\R^n.
\]
Write $d\nu_{\alpha\beta}=A_{\alpha\beta}\,d\lambda$, where $\lambda=\operatorname{tr}\nu$, $A\geq0$, and $\operatorname{tr}A=1$ for $\lambda$-almost every point. Then it follows from the positivity that
\[
(y-v)^{\mathsf T}A(y)(y-v)=0
\quad\Longrightarrow\quad A(y)(y-v)=0.
\]
Hence $(y-v)^\beta d\nu_{\alpha\beta}=0$ and thus also \eqref{eq:common-plane-contractions}.

Testing \eqref{eq:stationry condition} with $X(y)=\varphi(y)y$, where $\varphi\in C_c^1(\R^n)$ and using \eqref{eq:common-plane-contractions}, we obtain
\begin{equation*}
	\int\bigl((n-p)\varphi+y\cdot\nabla\varphi\bigr)\,d\lambda=0.
\end{equation*}
By \eqref{eq:spine-euler}, this means that $\lambda$ is homogeneous at the origin of degree $n-p$.

For $v\in V$, testing \eqref{eq:stationry condition} with $X=\varphi v$ and using \eqref{eq:common-plane-contractions}, we obtain 
\[
\int v\cdot\nabla\varphi\,d\lambda=0.
\]
By \eqref{eq:spine-direction}, this means that $\lambda$ is translation invariant along $V$. Thus the trace of every tangent measure is globally $k$-symmetric with respect to $V$.

Suppose $\mu\in\mathcal A_p$. The preceding argument shows that  $\operatorname{tr}\nu$ is global $k$-symmetric  with respect to $V$. It follows then from Proposition~\ref{prop:admissible-exact-lift} that $\nu$ is global $k$-symmetric  with respect to $V$ as well. 

The proof is thus complete. 
\end{proof}

\begin{proof}[Proof of Theorem~\ref{thm:main trace} final assertion]
Fix $\varepsilon>0$. Then by the previous proof, $E=S_\varepsilon^{k,\tr}(\mu)\cap B_1(0)$ is countably $k$-rectifiable and has finite $\mathcal H^k$-measure. Lemma~\ref{lem:rectifiable-common-plane} shows that, for almost every $x\in E$, the trace of every tangent measure is $k$-symmetric with respect to the same plane $V_x=T_xE$. 

To prove uniqueness, fix a point $x\in E$ and any $\lambda\in \Tan(\bar\mu,x)$. Since $x\in S^{k,\tr}(\mu)$, Lemma~\ref{lem:strata-char} implies $\lambda$ is not $(k+1)$-symmetric on $B_1(0)$. If $\lambda$ were invariant along a $k$-plane $W\ne V_x$, then it would be invariant along $V_x+W$, as
\[
(T_{v+w})_\#\lambda=(T_v)_\#(T_w)_\#\lambda=\lambda
\qquad \text{for all }v\in V_x,\ w\in W.
\]
Since $\dim(V_x+W)\ge k+1$, this would imply $\lambda$ is $(k+1)$-symmetric, which is a contradiction. Thus $V_x$ is the unique maximal linear symmetric space of each such trace measure. 

\end{proof}

\begin{proof}[Proof of Corollaries~\ref{cor:general-varifold-trace} and~\ref{cor:general-stationary-map-trace}]
By the first-variation identities \eqref{eq:varifold-model-stationarity} and \eqref{eq:p-harmonic-model-stationarity},  $\mu_I\in\mathcal S_{n-m}$ and $\mu_u\in\mathcal S_p$, with traces are $p\|I\|$ and $|Du|^p\,dx$, respectively. The strata are given by
\[
S_{\varepsilon,r}^{k,\mathrm w}(I)=S_{\varepsilon,r}^{k,\tr}(\mu_I),
\qquad
S_{\varepsilon,r}^{k,\mathrm E}(u)=S_{\varepsilon,r}^{k,\tr}(\mu_u).
\]
Thus Theorem~\ref{thm:main trace}  gives the volume estimates, local Hausdorff measure bounds and rectifiability assertions.

For the final assertion, it suffices to note that by Lemma~\ref{lem:tangent-lift}, we have
\[
\begin{aligned}
	\Tan(\bar\mu_I,x)&=p\,\Tan(\|I\|,x),\\
	\Tan(\bar\mu_u,x)&=\Tan(|Du|^p\,dx,x).
\end{aligned}
\]
The conclusion follows from the final assertion of Theorem~\ref{thm:main trace}. 
\end{proof}

\subsection{Proof of Theorem~\ref{thm:main full}}

\begin{proof}[Proof of Theorem~\ref{thm:main full}]
Fix $\varepsilon>0$ and let $\delta$ be given by Proposition~\ref{prop:admissible-strata-comparison}. By inclusion \eqref{eq:admissible-strata-inclusions} and Theorem~\ref{thm:main trace}, we have 
\[
\operatorname{Vol}\!\left(T_r(S_{\varepsilon,r}^{k}(\mu)\cap B_1)\right)
\le\operatorname{Vol}\!\left(T_r(S_{\delta,r}^{k,\tr}(\mu)\cap B_1)\right)
\le C(n,p,\Lambda,\delta)r^{n-k}.
\]
The same argument applies to $S_\varepsilon^k(\mu)$. Since $B_R(x)\subset B_2$ for $x\in B_1$ and $R\le1$, it follows again from \eqref{eq:admissible-strata-inclusions} and Theorem~\ref{thm:main trace} that 
\begin{equation*}
	\mathcal H^k(S_\varepsilon^k(\mu)\cap B_R(x))
	\le\mathcal H^k(S_\delta^{k,\tr}(\mu)\cap B_R(x))
	\le C(n,p,\Lambda,\delta)R^k.
\end{equation*}

By \eqref{eq:admissible-classical-equality}, $S^k(\mu)=S^{k,\tr}(\mu)$. Thus Theorem~\ref{thm:main trace} implies $S^k(\mu)$ is countably $k$-rectifiable. As $S_\varepsilon^k(\mu)\subset S^k(\mu)$, each  $S_\varepsilon^k(\mu)$ is countably $k$-rectifiable as well.

At almost every $x\in S^k(\mu)=S^{k,\tr}(\mu)$, the final assertion in Theorem~\ref{thm:main trace} implies there exists a unique $k$-plane $V_x$ so that each $\nu\in \Tan(\mu,x)$ is trace $k$-symmetric with respect to $V_x$. It follows from Proposition~\ref{prop:admissible-exact-lift} that $\nu$ $k$-symmetric with respect to the same $V_x$ as well. This proves the final assertion and thus completes the proof of theorem.
\end{proof}

\section{Geometric applications}\label{sec:geom app}

\subsection{Stationary integral varifolds}\label{sec:varifold-applications}

\subsubsection{Basic properties and blow-up analysis}
Fix integers $1\le m<n$ and set $p=n-m$. Let $G(n,m)$ be the Grassmannian of unoriented $m$-planes and write $G_m(\Omega)=\Omega\times G(n,m)$.

\begin{definition}[Integral varifold]\label{def:integral varifold}
An integral $m$-varifold $I$ in $\Omega$ is a Radon measure on $G_m(\Omega)$ of the form
\[
\int\psi(x,S)\,dI(x,S)
=\int_M\psi(x,T_xM)\theta(x)\,d\mathcal H^m(x),
\qquad \psi\in C_c(G_m(\Omega)),
\]
where $M$ is countably $m$-rectifiable and $\theta:M\to\mathbb N$ is locally integrable. Its weight is $\|I\|=\theta\mathcal H^m|_M$.
\end{definition}

Next, we recall the first variation and compactness theory for stationary varifolds; see e.g. \cite[Section~39,  Theorem~42.7 and Remark~42.8]{Simon-1983}. Writing $P_S$ for orthogonal projection onto $S$, stationary condition gives
\begin{equation*}
\delta I(X):=\int_{G_m(\Omega)}P_S:DX(x)\,dI(x,S)=0
\quad \text{for all }X\in C_c^1(\Omega,\R^n).
\end{equation*}
In particular, a sequence of stationary integral varifolds with locally bounded masses has a locally convergent subsequence, whose limit is stationary and integral.

The associated tensor is
\begin{equation*}
\int f\,d(\mu_I)_{\alpha\beta}
:=\int_{G_m(\Omega)}f(x)(P_{S^\perp})_{\alpha\beta}\,dI(x,S),
\qquad f\in C_c(\Omega).
\end{equation*}
It is positive semidefinite and
\begin{equation*}
\bar\mu_I=p\|I\|.
\end{equation*}
Consequently, we have
\[
\int\Div X\,d\bar\mu_I-p\int\partial_\beta X^\alpha\,d(\mu_I)_{\alpha\beta}
=p\int P_S:DX\,dI=0.
\]
Thus $\mu_I\in\mathcal S_p(\Omega)$.

If $I_i\rightharpoonup I$ locally as varifolds, testing with $f(x)$ and with $f(x)(P_{S^\perp})_{\alpha\beta}$ gives
\begin{equation}\label{eq:varifold-measure-continuity}
\|I_i\|\rightharpoonup\|I\|,
\qquad \mu_{I_i}\rightharpoonup\mu_I.
\end{equation}

By the celebrated compactness theorem of Allard, if $\{I_j\}_j$ is a sequence of stationary integral $m$-varifold on $\Omega$ with uniformly bounded mass, i.e. $\bar\mu_{I_j}(\Omega)\leq \Lambda$. Then up to a further sebsequence, $I_j$ converges in the sense of varifolds to some stationary integral $m$-varifold $I$ with $\bar\mu_I(\Omega)\leq \Lambda$.

Set $D_{x,r}(y)=(y-x)/r$. Then $I_{x,r}=(D_{x,r})_\#I$,
\begin{equation*}
\mu_{I_{x,r}}=(\mu_I)_{x,r}
\quad\text{and}\quad \|I_{x,r}\|=(\|I\|)_{x,r}.
\end{equation*}
Note that the rescaling here has degree $m=n-p$.

Following Naber-Valtorta \cite[Definition~1.1]{NV2020}, we introduce the following definition of symmetry for integral varifolds. 
\begin{definition}[Symmetry of a varifold]\label{def:symmetry of varifold}
An integral $m$-varifold $I$ on $\R^n$ is $k$-symmetric with respect to a linear $k$-plane $V$ if
\begin{itemize}
	\item $(D_{0,r})_\#I=I$ for all $r>0$;
	\item $(T_v)_\#I=I$ for all $v\in V$.
\end{itemize}

An integral $m$-varifold $I$ is called \emph{$k$-symmetric on $D=B_R(x)$ with respect to a linear $k$-plane $V$} if it is invariant under dilations centered at $x$ and translations in $V$. More precisely, for $t>0$ and $v\in V$, let $R_{x,t}$ and $T_v$ be given by \eqref{eq:def for scale map} and \eqref{eq:def for translation map}. 
Similar to Definition \ref{def:symmetric of measures on ball}, $I$ is $k$-symmetric on $B_R(x)$ with respect to $V$ if
\begin{itemize}
	\item $(R_{x,t})_\#\bigl(I|_{G_m(E_t)}\bigr)
	=I|_{G_m\bigl(R_{x,t}(E_t)\bigr)}$ for every $t>0$, where $ E_t=D\cap R_{x,t}^{-1}(D)$;
	
	\item $(T_v)_\#\bigl(I|_{G_m(E_v)}\bigr)
	=I|_{G_m(E_v+v)}$  for every $v\in V$, where $E_v=D\cap(D-v)$.
\end{itemize}
\end{definition}

The following result gives an useful characterization of symmetry.
\begin{proposition}\label{prop:exactsym}
Let $I$ be an integral $m$-varifold, globally on $\R^n$ or locally on $B_R(0)$. For a linear $k$-plane $V$, the following are equivalent: 
\begin{itemize}
	\item[i)] $I$ is $k$-symmetric with respect to $V$;
	\item[ii)] $\mu_I$ is $k$-symmetric with respect to $V$;
	\item[iii)] $\bar\mu_I$ is $k$-symmetric with respect to $V$.
\end{itemize}
\end{proposition}

\begin{proof}
For $f(y)=ay+b$, $a>0$ and $\psi\in C_c(G_m(f(\Omega)))$, we have
\[
\int\psi\,d(f_\#I)=a^m\int\psi(ay+b,S)\,dI(y,S),
\]
and
\[
\|f_\#I\|=a^m f_\#\|I\|,\qquad
\mu_{f_\#I}=a^m f_\#\mu_I.
\]
Since $D_{0,r}(y)=y/r$, we obtain from the above equations that 
\[
(D_{0,r})_\#I=I
\Longrightarrow r^{-m}(D_{0,r})_\#\mu_I=\mu_I\Longrightarrow r^{-m}(D_{0,r})_\#\bar\mu_I=\bar\mu_I,
\]
and similarly for all $v\in V$
\[
(T_{v})_\#I=I
\Longrightarrow (T_{v})_\#\mu_I=\mu_I\Longrightarrow (T_{v})_\#\bar\mu_I=\bar\mu_I.
\]
This shows $(i)$ $\Longrightarrow$ $(ii)$ and $(iii)$.

That $(ii)$ $\Longrightarrow$ $(iii)$ is clear and we next show $(iii)$ $\Longrightarrow$ $(i)$.
Write $\lambda=\|I\|$. Then we have
\[
I(\psi)=\int\psi(y,\operatorname{Tan}^m(\lambda,y))\,d\lambda(y),
\]
where $\operatorname{Tan}^m(\lambda,y)=T_yM$ for $\lambda$-almost every $y$. This implies
\[
\|I_1\|=\|I_2\|\quad\Longrightarrow\quad I_1=I_2.
\]
If $\bar\mu_I=p\lambda$ is $k$-symmetric with respect to $V$, then
\[
\|(D_{0,r})_\#I\|=r^{-m}(D_{0,r})_\#\lambda=\lambda	\quad\text{and for all $v\in V$,}\  \|(T_v)_\#I\|=(T_v)_\#\lambda=\lambda.
\]
It follows from the previous implication that $(D_{0,r})_\#I=I$ and $(T_v)_\#I=I$ for all $v\in V$. This proves $(i)$. 
\end{proof}

It is useful to observe that a locally $k$-symmetric integral varifold $I$ on $B_R$ can be extended globally as follows. For $L>0$, choose $s>0$ with $sL<R$ and set
\[
\widehat I|_{G_m(B_L)}
:=(D_{0,s})_\#I|_{G_m(B_L)},\qquad
\widehat I(\psi)=s^{-m}\int\psi(y/s,S)\,dI(y,S).
\]
If $tL<R$, then the local homogeneity of $I$ implies 
\[
s^{-m}\int\psi(y/s,S)\,dI
=t^{-m}\int\psi(y/t,S)\,dI.
\]
Thus $\widehat I$ is well-defined at overlaps. For each  $v\in V$ and compactly supported $\psi$, we may choose $s$ small so that both $s\supp_x\psi$ and $s(\supp_x\psi+v)$ belong to $B_R$. Since $I$ is translation invariant along $sv$ on $B_R$, $\widehat{I}$ is translation invariant along $v$. The homogeneity of $\widehat{I}$ is clear. Thus $\widehat{I}$ is globally $k$-symmetric. 

Note that, for $X\in C_c^1(\R^n,\R^n)$ and sufficiently small $s$, we have
\[
\delta\widehat I(X)=s^{1-m}\delta I(X\circ D_{0,s})=0.
\]
Thus $\widehat{I}$ is an integral varifold.

The next result shows that stationary integral varifolds form an admissible class. 
\begin{proposition}\label{prop:varifold-admissible}
The assignment
\[
\A_p^{\rm var}(\Omega)
:=\{\mu_I:I\text{ is a stationary integral }(n-p)\text{-varifold in }\Omega\}
\]
is an admissible class.
\end{proposition}

\begin{proof}
For \textup{(A1)}, assume $\mu_{I_i}\rightharpoonup\mu$ locally. Given $K\Subset\Omega$, choose $0\le\chi\in C_c(\Omega)$ with $\chi=1$ on $K$. Then
\[
p\|I_i\|(K)\le\int\chi\,d\bar\mu_{I_i}
\longrightarrow\int\chi\,d\bar\mu<\infty.
\]
Allard compactness and a diagonal extraction give an integral varifold $I$ with $I_i\rightharpoonup I$ locally. For every compactly supported $C^1$ field $X$ and continuous $f$,
\[
\begin{aligned}
	\delta I(X)&=\lim_i\int P_S:DX\,dI_i=0,\\
	\int f\,d\mu_{\alpha\beta}
	&=\lim_i\int f(P_{S^\perp})_{\alpha\beta}\,dI_i
	=\int f\,d(\mu_I)_{\alpha\beta}.
\end{aligned}
\]
Hence $\mu=\mu_I\in\A_p^{\rm var}(\Omega)$.

For \textup{(A2)}, if $U\Subset\Omega$ and $X\in C_c^1(U,\R^n)$, its zero extension $\widetilde X$ gives
\[
\delta(I|_{G_m(U)})(X)=\delta I(\widetilde X)=0,
\qquad \mu_{I|_{G_m(U)}}=\mu_I|_U.
\]
For $f(y)=ay+b$, the chain rule implies
\[
\delta(f_\#I)(X)=a^m\int P_S:DX(f(y))\,dI
=a^{m-1}\delta I(X\circ f)=0.
\]
This proves (A2).

For \textup{(A3)}, homogeneity of the trace on $B_R(a)$ gives, for every admissible Borel $E$ and $t>0$,
\[
\|I\|(a+t(E-a))=p^{-1}\bar\mu_I(a+t(E-a))
=t^m\|I\|(E).
\]
Proposition~\ref{prop:exactsym}, centered at $a$, now gives
\[
\mu_I(a+t(E-a))=t^m\mu_I(E).
\]
These are exactly the three conditions in Definition~\ref{def:admissible-class}.
\end{proof}

\begin{definition}[Tangent varifold]\label{def:tangent varifold}
A tangent varifold of $I$ at $x$ is a locally weak varifold limit of $I_{x,r_i}$ along some sequence $r_i\downarrow0$. We use $\Tan(I,x)$ to denote the collection of all tangent varifold of $I$ at $x$. 
\end{definition}

\begin{lemma}\label{lem:tangentcorr}
For a stationary integral varifold $I$ and $x\in\Omega$,
\[
\operatorname{Tan}(\mu_I,x)=\{\mu_J:J\in\operatorname{Tan}(I,x)\}
\quad \text{and}\quad 
\operatorname{Tan}(\bar\mu_I,x)=\{p\|J\|:J\in\operatorname{Tan}(I,x)\}.
\]
Every tangent varifold is a stationary integral varifold on $\R^n$, which is homogeneous at the origin.
\end{lemma}

\begin{proof}
Fix $x\in\Omega$, we first show that if $J\in \Tan(I,x)$, then $\mu_J\in \Tan(\mu_I,x)$ and $p\|J\|\in \Tan(\bar\mu_{I},x)$. To this end, select $r_i\downarrow0$ and $\rho_0>0$ with $\overline{B_{\rho_0}(x)}\subset\Omega$. For fixed $R>0$ and all large $i$, by the monotonicity formula, we have 
\[
p\|I_{x,r_i}\|(B_R)
=R^m\theta_{\mu_I}(x,Rr_i)
\le R^m\theta_{\mu_I}(x,\rho_0).
\]
Then, by the Allard compactness, together with a standard diagonal argument, we may assume $I_{x,r_i}$ converges to an integral varifold $J$ on $\R^n$. For $f\in C_c(\R^n)$, we then have 
\[
\begin{aligned}
	\int f\,d((\mu_I)_{x,r_i})_{\alpha\beta}
	&=\int f(y)(P_{S^\perp})_{\alpha\beta}\,dI_{x,r_i}(y,S)\\
	&\xrightarrow{i\to\infty}\int f(y)(P_{S^\perp})_{\alpha\beta}\,dJ(y,S)
	=\int f\,d(\mu_J)_{\alpha\beta},\\
	\int f\,d(\bar\mu_I)_{x,r_i}
	&=p\int f(y)\,dI_{x,r_i}(y,S)\xrightarrow{i\to\infty} p\int f\,d\|J\|.
\end{aligned}
\]
Thus $(\mu_I)_{x,r_i}\weakto \mu_J$ and $(\bar\mu_I)_{x,r_i}\weakto p\|J\|$, which proves the claimed implication.

Conversely, we shall prove that each $\nu\in \Tan(\mu_I,x)$, $\sigma\in \Tan(\bar\mu_{I},x)$ are of the form $\nu=\mu_J$, $\sigma=p\|J\|$ for some $J\in \Tan(I,x)$.  Suppose either $(\mu_I)_{x,r_i}\rightharpoonup\nu$ or $(\bar\mu_I)_{x,r_i}\rightharpoonup\sigma$. For each compact set $K\subset \R^n$, note that
\[
p\,\|{I_{x,r_i}}\|(K)
=\overline{\mu_{I_{x,r_i}}}(K)
=\overline{(\mu_I)}_{x,r_i}(K).
\]
Thus $\overline{(\mu_I)}_{x,r_i}$ is uniformly bounded on compact subsets of $\R^n$. Since the rescaled domains exhaust $\R^n$, each $I_{x,r_i}$ is stationary on every fixed compact subset for all sufficiently large $i$.  By the Allard compactness, after passing to a subsequence, we may assume $I_{x,r_i}$ converges to an integral varifold $J$ on $\R^n$. It follows from \eqref{eq:varifold-measure-continuity} and uniqueness of weak limit that 
\[
\nu=\mu_J\quad\hbox{or}\quad\sigma=p\|J\|.
\]

Finally, for each tangent varifold $J\in \Tan(I,x)$, we have $\bar\mu_J=p\|J\|\in\Tan(\bar\mu_I,x)$ and thus Corollary~\ref{cor:0-symm of trace tan} implies
\[
(\bar\mu_J)_{0,t}=\bar\mu_J\quad \text{for all }t>0.
\]
Then by Proposition~\ref{prop:exactsym}, we have $(D_{0,t})_\#J=J$ for all $t>0$.
\end{proof}

\subsubsection{Quantitative symmetry and strata}
Fix compact sets $K_j\Subset\operatorname{int}K_{j+1}$ exhausting $B_1(0)$, as in Section~\ref{subsec:metrics}. On $\R^n\times G(n,m)$, we use the product metric, with $\|P_S-P_T\|$ as the Grassmannian distance. Then set
\[
\begin{aligned}
\mathcal F_j^{\rm var}
&:=\{f:\operatorname{supp}f\subset K_{j+1}\times G(n,m),
\|f\|_\infty\le1,\ \operatorname{Lip}f\le1\},\\
d_j^{\rm var}(I,J)&:=\sup_{f\in\mathcal F_j^{\rm var}}
\left|\int f\,d(I-J)\right|\quad \text{and}\quad d_{B_1}^{\rm var}(I,J):=\sum_{j\ge1}2^{-j}\min\{1,d_j^{\rm var}(I,J)\}.
\end{aligned}
\]
By the proof of Proposition~\ref{prop: sc global-metric},  we have 
\[
d_{B_1}^{\rm var}(I_i,I)\to0
\quad\Longleftrightarrow\quad
I_i\rightharpoonup I
\text{ locally on } B_1.
\]

\begin{definition}\label{def:quantitative varifold symmetry}
Let $0\le k\le n$, $\varepsilon>0$, and $B_r(x)$ lie in the domain of $I$. We say that $I$ is \emph{$(k,\varepsilon)$-symmetric on $B_r(x)$} if there exists an integral $m$-varifold $J$ on $\R^n$, which is  $k$-symmetric with respect to some $k$-plane $V$, such that
\[
d_{B_1}^{\rm var}(I_{x,r},J)<\varepsilon.
\]
\end{definition}

For $\varepsilon>0$ and $k\in\{0,1,\cdots,n-1\}$, we define the $k$-th quantitative singular stratum $S_{\varepsilon,r}^k(I)$ as 
$$S^k_{\varepsilon,r}(I)\equiv\left\{x\in \Omega: I \text{ is not } (k+1,\ep)\text{-symmetric on }B_s(x) \text{ for any } r\le s\leq 1\right\}.$$
Furthermore, we set
$$
S^k_\varepsilon(I):=\bigcap_{r>0}S^k_{\varepsilon,r}(I)
\quad\text{ and }\quad 
S^k(I)=\bigcup_{\varepsilon>0}S^k_\varepsilon(I).
$$

Using Lemma \ref{lem:tangentcorr} and Proposition~\ref{prop:exactsym}, we immediate obtain the following coincidence of the classical strata. 
\begin{theorem}\label{thm:coincidence singular strata varifold}
For a stationary integral varifold $I$ and $0\le k\le n-1$, we have 
\[
S^k(I)=S^k(\mu_I)=S^{k,\tr}(\mu_I).
\]
More precisely, for each $x$, $0\leq \ell\leq n$ and $V\in G(n,\ell)$, the following are equivalent:
\begin{enumerate}
	\item some $J\in\Tan(I,x)$ is $\ell$-symmetric with respect to $V$;
	\item some $\nu\in\Tan(\mu_I,x)$ is $\ell$-symmetric  with respect to $V$;
	\item some $\sigma\in\Tan(\bar\mu_I,x)$ is $\ell$-symmetric  with respect to $V$.
\end{enumerate}
\end{theorem}

\begin{proof}
Fix $x\in\operatorname{supp}\|I\|$, $0\le\ell\le n$, and a linear plane $V\in G(n,\ell)$. Write $m=n-p$.

Suppose $J\in\Tan(I,x)$ is $\ell$-symmetric with respect to $V$. Choose $r_i\downarrow0$ such that
\[
I_{x,r_i}\rightharpoonup J\qquad\text{locally as varifolds on }\R^n.
\]
Then Lemma \ref{lem:tangentcorr} implies 
\[
\mu_J\in\Tan(\mu_I,x),\qquad
\bar\mu_J=p\|J\|\in\Tan(\bar\mu_I,x).
\]
It follows from Proposition~\ref{prop:exactsym} that both $\mu_J$ and $\bar\mu_J$ are $\ell$-symmetric with respect to $V$. This proves $(1)\Rightarrow (2)+(3)$.

Next, suppose $\nu\in\Tan(\mu_I,x)$ is $\ell$-symmetric with respect to $V$. Choose $r_i\downarrow0$ such that 
\[
(\mu_I)_{x,r_i}=\mu_{I_{x,r_i}}\rightharpoonup\nu
\qquad\text{locally on }\R^n.
\]
Lemma \ref{lem:tangentcorr} implies $\nu=\mu_J$ for some stationary integral varifold $J\in \Tan(I,x)$. It follows from Proposition~\ref{prop:exactsym} that $J$ is $\ell$-symmetric with respect to $V$. This proves $(2)\Rightarrow (1)$.

Finally, suppose $\sigma\in\Tan(\bar\mu_I,x)$ is $\ell$-symmetric with respect to $V$. Choose $r_i\downarrow0$ such that
\[
(\bar\mu_I)_{x,r_i}=p\|I_{x,r_i}\|\rightharpoonup\sigma.
\]
Lemma \ref{lem:tangentcorr} implies $\sigma=\bar\mu_J$ for some stationary integral varifold $J\in \Tan(I,x)$. It follows from Proposition~\ref{prop:exactsym} that $J$ is $\ell$-symmetric with respect to $V$. This proves $(3)\Rightarrow (1)$.

Set $\ell=k+1$. It follows from the definition of strata and the above equivalence that 
\[
S^k(I)=S^k(\mu_I)=S^{k,\tr}(\mu_I).
\]
The proof is thus complete. 
\end{proof}

Finally, we prove the following equivalence of quantitative strata for stationary integral varifolds. 
\begin{theorem}\label{thm:equivalence of quantiative strata varifold}
Let $0\le\ell\le n$, $\varepsilon>0$, and $\Lambda<\infty$. There exists $\delta=\delta(n,p,\Lambda,\varepsilon)>0$ with the following property. Suppose $I$ is a stationary integral varifold, $\overline{B_{2r}(x)}\subset\Omega$ and
\[
r^{-m}\bar\mu_I(B_{2r}(x))\le\Lambda.
\]
\begin{enumerate}
	\item If $I$ is $(\ell,\delta)$-symmetric on $B_r(x)$, then both $\mu_I$ and $\|I\|$ are $(\ell,\varepsilon)$-symmetric on $B_r(x)$.
	\item If either $\mu_I$ or $\|I\|$ is $(\ell,\delta)$-symmetric on $B_r(x)$, then $I$ is $(\ell,\varepsilon)$-symmetric on $B_r(x)$.
\end{enumerate}
\end{theorem}

\begin{proof}
By translating and rescaling, we may assume $I$ is defined on $B_2$ and $p\|I\|(B_2)\le\Lambda$. 

(1). Set
\[
d_{\rm prod}\bigl((y,S),(z,T)\bigr)
=\left(|y-z|^2+\|P_S-P_T\|^2\right)^{1/2},
\]
where the projection norm is the operator norm. Fix $j\ge1$ and $f\in\mathcal F_j$, so that
\[
\|f\|_\infty\le1,\qquad \operatorname{Lip}f\le1,
\qquad \operatorname{supp}f\subset K_{j+1}.
\]
For $1\le\alpha,\beta\le n$, set
\[
g_{\alpha\beta}(y,S)=f(y)(P_{S^\perp})_{\alpha\beta}.
\]
Since $\|P_{S^\perp}\|\le1$, we have $\|g_{\alpha\beta}\|_\infty\le1$, $\operatorname{supp}g_{\alpha\beta}\subset K_{j+1}\times G(n,m)$. Moreover, since $P_{S^\perp}-P_{T^\perp}=P_T-P_S$, we have
\[
\begin{aligned}
	|g_{\alpha\beta}(y,S)-g_{\alpha\beta}(z,T)|
	&\le |f(y)-f(z)|\,|(P_{S^\perp})_{\alpha\beta}|+|f(z)|\,|(P_{S^\perp}-P_{T^\perp})_{\alpha\beta}|\\
	&\le |y-z|+\|P_S-P_T\|\le 2d_{\rm prod}\bigl((y,S),(z,T)\bigr).
\end{aligned}
\]
Thus $\operatorname{Lip}g_{\alpha\beta}\le2$ and
$g_{\alpha\beta}/2\in\mathcal F_j^{\rm var}$. It follows that
\[
\left|\int f\,d(\mu_I-\mu_J)_{\alpha\beta}\right|=2\left|\int\frac{g_{\alpha\beta}}2\,d(I-J)\right|\le2d_j^{\rm var}(I,J).
\]
Taking supremum over $f\in\mathcal F_j$ and then summing over the matrix entries yields
\[
d_j(\mu_I,\mu_J)
=\sum_{\alpha,\beta=1}^n
d_j^{\rm sc}\bigl((\mu_I)_{\alpha\beta},(\mu_J)_{\alpha\beta}\bigr)\le\sum_{\alpha,\beta=1}^n2d_j^{\rm var}(I,J)
=2n^2d_j^{\rm var}(I,J).
\]
Consequently, we have
\[
\begin{aligned}
	d_{B_1}(\mu_I,\mu_J)
	&=\sum_{j\ge1}2^{-j}\min\{1,d_j(\mu_I,\mu_J)\}\le\sum_{j\ge1}2^{-j}\min\{1,2n^2d_j^{\rm var}(I,J)\}\\
	&\le2n^2\sum_{j\ge1}2^{-j}\min\{1,d_j^{\rm var}(I,J)\}=2n^2d_{B_1}^{\rm var}(I,J)
\end{aligned}
\]
and 
\[
d_{B_1}^{\rm sc}(\bar\mu_I,\bar\mu_J)
\le d_{B_1}(\mu_I,\mu_J)
\le2n^2d_{B_1}^{\rm var}(I,J).
\]
Choose $\delta\le\varepsilon/(2n^2)$. Then it follows from Proposition~\ref{prop:exactsym} that 
\[
d_{B_1}^{\rm var}(I,J)<\delta
\quad\Longrightarrow\quad
d_{B_1}^{\rm sc}(\bar\mu_I,\bar\mu_J)
\le d_{B_1}(\mu_I,\mu_J)<\varepsilon.
\]
This implies that both $\mu_I$ and $\|I\|$ are $(\ell,\varepsilon)$-symmetric on $B_1$.

(2). It suffices to assume $\|I\|$ is $(\ell,\delta)$-symmetric on $B_1$. If the conclusion fails, then we may choose $I_i$ on $B_2$ and  $\sigma_i$, symmetric with respect to $V_i\in G(n,\ell)$, such that
\[
p\|I_i\|(B_2)\le\Lambda,\quad
d_{B_1}^{\rm sc}(\bar\mu_{I_i},\sigma_i)<i^{-1}\text{ and }
\inf_{J\ \ell\text{-symmetric}}d_{B_1}^{\rm var}(I_i,J)\ge\varepsilon.
\]
By compactness, up to a subsequence, we may assume 
\[
I_i\rightharpoonup I\text{ on }B_2,\quad
\bar\mu_{I_i}\rightharpoonup\bar\mu_I,\quad
P_{V_i}\to P_V,
\]
with $I$ is a stationary integral varifold. Then we have 
\[
d_{B_1}^{\rm sc}(\sigma_i,\bar\mu_I)
\le i^{-1}+d_{B_1}^{\rm sc}(\bar\mu_{I_i},\bar\mu_I)\xrightarrow{i\to\infty}0.
\]
By Lemma~\ref{lem:symm compactness}, $\bar\mu_I$ is locally $\ell$-symmetric with respect to $V$. It follws from Proposition~\ref{prop:exactsym} and the extension construction that there exists a globally $\ell$-symmetric integral varifold $J$ with $J=I$ on $B_1$ such that
\[
\varepsilon\le d_{B_1}^{\rm var}(I_i,J)
=d_{B_1}^{\rm var}(I_i,I)\xrightarrow{i\to\infty}0.
\]
This is a contradiction and thus the proof is complete. 
\end{proof}

\subsection{Minimizing \texorpdfstring{$p$}{p}-harmonic maps}\label{sec:map-applications}
\subsubsection{Basic properties and blow-up analysis}
Fix $1<p<n$ and let $N\subset\R^L$ be a smooth closed Riemannian manifold isometrically embedded in $\R^L$. 

\begin{definition}\label{def:locally minimizing map}
A map $u\in W^{1,p}_{\rm loc}(\Omega,N)$ is called a \emph{(locally) minimizing $p$-harmonic map}  if, for every open set $U\Subset\Omega$ and every $v\in W^{1,p}_{\rm loc}(\Omega,N)$ with $u=v$ outside a compact subset of $U$, it holds 
\[
\int_U|Du|^pdx\le\int_U|Dv|^pdx.
\]
\end{definition}

Given a minimizing $p$-harmonic map $u\in W^{1,p}_{\rm loc}(\Omega,N)$, we define the associated energy measure $\mu_u$  and trace measure $\lambda_u$ as 
\begin{equation*}
d(\mu_u)_{\alpha\beta}
=|Du|^{p-2}\langle\partial_\alpha u,\partial_\beta u\rangle\,dx
\quad \text{and}\quad  d\lambda_u:=d\bar\mu_u=|Du|^p\,dx.
\end{equation*}

For compactly supported vector fields $\xi,\zeta$, we have
\[
\begin{aligned}
\int\xi^\alpha\xi^\beta\,d(\mu_u)_{\alpha\beta}
&=\int |Du|^{p-2}|Du\xi|^2\ge0,\\
\left|\int\xi^\alpha\zeta^\beta\,d(\mu_u)_{\alpha\beta}\right|^2
&\le\left(\int |Du|^{p-2}|Du\xi|^2\right)
\left(\int |Du|^{p-2}|Du\zeta|^2\right).
\end{aligned}
\]
These, together with \eqref{eq:p-harmonic-model-stationarity}, implies $\mu_u\in\mathcal S_p(\Omega)$.

We use the strong compactness theorem for locally minimizing $p$-harmonic maps due to Luckhaus: If $\{u_i\}\subset W^{1,p}_{\rm loc}(\Omega,N)$ is a sequence of locally minimizing $p$-harmonic mappings with locally uniformly bounded $p$-energy, then up to a subsequence, $u_i$ converges strongly in $W^{1,p}_{\rm loc}$  to a locally minimizing $p$-harmonic map $u\in W^{1,p}_{\rm loc}(\Omega,N)$. Indeed, if $\{u_i\}\subset W^{1,p}_{\rm loc}(\Omega,N)$ is a sequence of locally minimizing $p$-harmonic mappings converging weakly to some $u\in W^{1,p}_{\rm loc}(\Omega,N)$, then the convergence is actually strong and $u$ is locally minimizing $p$-harmonic.

The proof of the following simple lemma is left as an exercise. 
\begin{lemma}\label{lem:strong}
If $u_i\to u$ strongly in $W^{1,p}_{\rm loc}(\Omega,\R^L)$, then the densities of $\mu_{u_i}$ and $\lambda_{u_i}$ converge to those of $\mu_u$ and $\lambda_u$ in $L^1_{\rm loc}$. In particular, $\mu_{u_i}\weakto \mu_u$ and $\lambda_{u_i}\weakto \lambda_u$ locally.
\end{lemma}


For $u_{x,r}(y)=u(x+ry)$, we note that
\begin{equation}\label{eq:commute p hm}
\begin{aligned}
	d(\mu_{u_{x,r}})_{\alpha\beta}(y)
	&=r^p|Du(x+ry)|^{p-2}
	\langle\partial_\alpha u(x+ry),\partial_\beta u(x+ry)\rangle\,dy,\\
	\mu_{u_{x,r}}&=(\mu_u)_{x,r},
	\qquad \lambda_{u_{x,r}}=(\lambda_u)_{x,r}.
\end{aligned}
\end{equation}
Thus $\theta_u(x,r):=r^{p-n}\int_{B_r(x)}|Du|^p=\theta_{\mu_u}(x,r)$. Moreover, the monotonicity formula (see Proposition~\ref{prop:mono-formula}) gives
\begin{equation}\label{eq:mono}
\theta_u(x,R)-\theta_u(x,r)
=p\int_{B_R(x)\setminus B_r(x)}
|y-x|^{p-n}|Du|^{p-2}|\partial_{r_x}u|^2\,dy,
\end{equation}
where $\partial_{r_x}u=Du\cdot(y-x)/|y-x|$.

Following \cite[Definition~1.15]{NVV2019}, we introduce the following notion of symmetry.
\begin{definition}[Symmetry of a map]\label{def:mapsym}
A map $h\in W^{1,p}_{\rm loc}(\R^n,N)$ is $k$-symmetric with respect to a linear $k$-plane $V$ if
\begin{itemize}
	\item $h(ty)=h(y)$ for almost every $y\in\R^n$ and every $t>0$;
	\item $h(y+v)=h(y)$ for almost every $y\in\R^n$ and every $v\in V$.
\end{itemize}
Let $D=B_R(x)$, $h\in W^{1,p}_{\rm loc}(D,N)$ and let $R_{x,t}, T_v, E_t$ and $E_v$ be given as in Definition~\ref{def:symmetry of varifold}. Then $h$ is \emph{$k$-symmetric on $B_R(x)$ with respect to $V$} if
\begin{itemize}
	\item $h(R_{x,t}(y))=h(y)$ for every $t>0$ and a.e. $y\in E_t$;
	
	\item $h(y+v)=h(y)$  for every $v\in V$ and a.e. $y\in E_v$.
\end{itemize}
\end{definition}

\begin{lemma}\label{lemma:map symmetry give measure symmetry}
Let $h\in W^{1,p}_{\rm loc}(D,N)$, with either $D=\R^n$ or $D=B_R(x)$. If $h$ is $k$-symmetric with respect to $V$, then both $\mu_h$ and $\lambda_h=\bar\mu_h$ are $k$-symmetric with respect to $V$, with homogeneity degree $n-p$.
\end{lemma}

\begin{proof}
It suffices to consider $D=B_R(x)$. Let $E_t$ and $E_v$ be given as in Definition~\ref{def:mapsym}. By chain rule, we have
\[
tDh(R_{x,t}(y))=Dh(y)\quad\text {on }E_t
\quad\text{and}\quad Dh(y+v)=Dh(y)\quad\text{ on }E_v.
\]
Write $Q(Z)=|Z|^{p-2}Z^{\mathsf T}Z$, with $Q(0)=0$. Then 
\[
Q(Dh(R_{x,t}(y)))=t^{-p}Q(Dh(y))
\quad\text{and}\quad Q(Dh(y+v))=Q(Dh(y)).
\]
Thus, for all Borel sets $A\Subset E_t$ and $B\Subset E_v$, we have
\[
\begin{aligned}
	\mu_h(R_{x,t}(A))
	&=t^n\int_A Q(Dh(R_{x,t}(y)))\,dy=t^{n-p}\mu_h(A),\\
	\mu_h(B+v)&=\int_B Q(Dh(y+v))\,dy=\mu_h(B).
\end{aligned}
\]
This shows that $\mu_h$ is $k$-symmetric with respect to $V$ and has homogeneity degree $n-p$.
Taking traces implies the similar conclusion for $\lambda_h$.
\end{proof}

The following result gives an useful characterization of symmetry.
\begin{proposition}\label{prop:equiv}
Let $h\in W^{1,p}_{\rm loc}(D,N)$ be a stationary $p$-harmonic map, with either $D=\R^n$ or $D=B_R(x)$. Fix a linear $k$-plane $V$. Then the following are equivalent:
\begin{itemize}
	\item[i)] $h$ is $k$-symmetric with respect to $V$;
	\item[ii)] $\mu_h$ is $k$-symmetric with respect to $V$;
	\item[iii)] $\lambda_h=\bar\mu_h$ is $k$-symmetric with respect to $V$.
\end{itemize}
\end{proposition}

\begin{proof}
Lemma~\ref{lemma:map symmetry give measure symmetry} proves $(i)\Rightarrow(ii)$ and  $(ii)\Rightarrow(iii)$ is clear. It remains to prove $(iii)\Rightarrow(i)$. By translation, we may assume $D=B_R(0)$.

Since $\lambda_h$ is homogeneous at 0, the density function $\theta_h(0,r)$ independent of $r\in(0,R)$. Hence, for $0<r<s<R$, the monotonicity formula gives
\[
0=\theta_h(0,s)-\theta_h(0,r)
=p\int_{B_s\setminus B_r}|y|^{p-n-2}|Dh|^{p-2}|Dh(y)y|^2\,dy.
\]
It follows
\[
Dh(y)y=0\qquad\text{for a.e. }y\in B_R.
\]
Thus $h$ is homogeneous on $B_R$.

To prove translation invariance, fix a unit vector $v\in V$, $0<\rho<R$, and $0<a<(R-\rho)/2$. By Lemma~\ref{lem:spine}, for $\phi\in C_c^1(B_R)$, we have
\[
\int y\cdot D\phi\,d\lambda_h=-(n-p)\int\phi\,d\lambda_h,
\qquad\int v\cdot D\phi\,d\lambda_h=0.
\]
Thus 
\[
\int(y-av)\cdot D\phi\,d\lambda_h=-(n-p)\int\phi\,d\lambda_h.
\]
It follows from \eqref{eq:spine-euler} that $\lambda_h$ is homogeneous at $av$ on $B_{R-a}(av)$. In particular,
\[
\theta_h(av,s)=\theta_h(av,r)\qquad \text{for all }0<r<s<R-a.
\]
The preceding argument for homogeneity (applied at $av$) implies
\[
Dh(y)(y-av)=0\quad\text{a.e. on }B_{R-a}(av)\supset B_\rho(0).
\]
It follows
\[
a\,Dh(y)v=Dh(y)y-Dh(y)(y-av)=0\quad\text{a.e. on }B_\rho.
\]
This implies $Dh(y)v=0$ for all $v\in V$ and a.e. $y\in B_R$. Consequently, $h$ is $k$-symmetric with respect to $V$.
\end{proof}

As in Section~\ref{sec:varifold-applications}, we show that a locally symmetric map admits a global symmetric extension, which preserves the minimizing $p$-harmonicity. 

Indeed, let $h$ be $k$-symmetric on $B_R$. Choose $1\le t_j\uparrow\infty$ and for $y\in B_{t_jR}$, define
\[
\widehat h(y)=h(y/t_j).
\]
For $y\in B_{\min\{t_i,t_j\}R}$, local homogeneity gives
\[
h(y/t_j)=h\bigl((t_i/t_j)(y/t_i)\bigr)=h(y/t_i).
\]
This implies that $\widehat h\in W^{1,p}_{\rm loc}(\R^n,N)$ is well-defined. Moreover, we have
$\widehat h(y)=h(y)$ on $B_R$ and $D\widehat h(y)=t_j^{-1}Dh(y/t_j)$ on $B_{t_jR}$. For $s<t_jR$, it holds 
\[
\int_{B_s}|D\widehat h|^pdx
=t_j^{n-p}\int_{B_{s/t_j}}|Dh|^pdx<\infty.
\]
Given $t>0$, $v\in V$, we may choose $j$ so that $y/t_j$, $ty/t_j$ and $(y+v)/t_j$ all belong to $B_R$. Then $\widehat{h}$ is global $k$-symmetric with respect to $V$ as
\[
\widehat h(ty)=h(ty/t_j)=h(y/t_j)=\widehat h(y)\quad\text{and}\quad
\widehat h(y+v)=h(y/t_j+v/t_j)=\widehat h(y).
\]

If $h$ is a minimizing $p$-harmonic map and $w=\widehat h$ outside a compact subset of $U\Subset B_{t_jR}$, then for the map $\widetilde w(z)=w(t_jz)$, we have 
\[
\int_U|D\widehat h|^pdx
=t_j^{n-p}\int_{U/t_j}|Dh|^pdx
\le t_j^{n-p}\int_{U/t_j}|D\widetilde w|^pdx
=\int_U|Dw|^pdx.
\]
This implies that the global extension preserves local minimizing $p$-harmonicity.

The next result shows that minimizing $p$-harmonic maps form an admissible class.
\begin{proposition}\label{prop:map-admissible}
For fixed $N$ and $1<p<n$, the assignment
\[
\A_p^N(\Omega)
:=\{\mu_u:u\in W^{1,p}_{\rm loc}(\Omega,N)
\text{ is  minimizing $p$-harmonic}\}
\]
is an admissible class.
\end{proposition}

\begin{proof}
For \textup{(A1)}, suppose $\mu_{u_i}\rightharpoonup\mu$ locally. Given $U\Subset\Omega$, choose $0\le\chi\in C_c(\Omega)$ with $\chi=1$ on $\overline U$. Then
\[
\int_U|Du_i|^p\le\int\chi\,d\bar\mu_{u_i}
\longrightarrow\int\chi\,d\bar\mu<\infty.
\]
By the strong compactness of minimizing $p$-harmonic maps, up to a subsequence, we have a locally minimizing $p$-harmonic map $u$ with $u_i\to u$ in $W^{1,p}_{\rm loc}(\Omega)$. Then Lemma~\ref{lem:strong} implies $
\mu_{u_i}\rightharpoonup\mu_u$. Uniqueness of weak limits then gives $\mu=\mu_u$.

For \textup{(A2)}, the restriction is clear. Given $w$ and $u_{a,r}$ in $U\Subset\Omega_{a,r}$, with $w=u_{a,r}$ outside a compact subset of $U$, we define $\widetilde w(z)=w((z-a)/r)$ on $a+rU$. Then
\[
\int_U|Du_{a,r}|^p
=r^{p-n}\int_{a+rU}|Du|^p
\le r^{p-n}\int_{a+rU}|D\widetilde w|^p
=\int_U|Dw|^p.
\]
Together with \eqref{eq:commute p hm}, this proves the rescaling stability.

For \textup{(A3)}, if $\bar\mu_u$ is homogeneous about $a$, then Proposition~\ref{prop:equiv} implies
\[
u(a+t(y-a))=u(y),\qquad
tDu(a+t(y-a))=Du(y).
\]
It follows
\[
\mu_u(a+t(E-a))=t^{n-p}\mu_u(E)
\]
for every $t,E$, as required.
\end{proof}

\begin{definition}[Tangent map]\label{def:tangent map}
A  map $h\in W^{1,p}_{\rm loc}(\R^n,N)$ is called a tangent map of a minimizing $p$-harmonic map $u\in W^{1,p}_{\rm loc}(\Omega,N)$ at $x\in\Omega$ if there exists $r_i\downarrow0$ such that
\[
u_{x,r_i}\rightharpoonup h\qquad\text{weakly in }W^{1,p}_{\rm loc}(\R^n,\R^L).
\]
We write $\Tan(u,x)$ for the collection of all tangent maps of $u$ at $x$.
\end{definition}

\begin{proposition}\label{prop:tancorr}
Let $u\in W^{1,p}_{\rm loc}(\Omega,N)$ be a minimizing $p$-harmonic map and $x\in\Omega$. Then
\[
\Tan(\mu_u,x)=\{\mu_h:h\in\Tan(u,x)\} \quad\text{and}\quad 
\Tan(\lambda_u,x)=\{\lambda_h:h\in\Tan(u,x)\}.
\]
Every tangent map is a minimizing $p$-harmonic map and is homogeneous on $\R^n$. 
\end{proposition}

\begin{proof}
Fix $x\in\Omega$, we first show that if $h\in\Tan(u,x)$, then $\mu_h\in \Tan(\mu_u,x)$ and $\lambda_h\in \Tan(\lambda_u,x)$. To this end, select $r_i\downarrow 0$ so that $u_{x,r_i}\rightharpoonup h$. By strong compactness of minimizing $p$-harmonic maps, we know $u_{x,r_i}\to h$ strongly on all $U\Subset\R^n$, where $h$ is minimizing $p$-harmonic. Then Lemma~\ref{lem:strong} implies
\[
(\mu_u)_{x,r_i}=\mu_{u_{x,r_i}}\rightharpoonup\mu_h \quad\text{and}\quad 
(\lambda_u)_{x,r_i}=\lambda_{u_{x,r_i}}\rightharpoonup\lambda_h.
\]
Hence $\mu_h\in\Tan(\mu_u,x)$ and $\lambda_h\in\Tan(\lambda_u,x)$.

Conversely, we shall prove that each $\nu\in \Tan(\mu_u,x)$, $\sigma\in \Tan(\lambda_{u},x)$ are of the form $\nu=\mu_h$, $\sigma=\lambda_h$ for some $h\in \Tan(u,x)$. Suppose either $(\mu_u)_{x,r_i}\rightharpoonup\nu$ or $(\lambda_u)_{x,r_i}\rightharpoonup\sigma$. 
Fix $\rho_0>0$ with $\overline{B_{\rho_0}(x)}\subset\Omega$. For any $r_i\downarrow0$, fixed $R>0$, and sufficiently large $i$, by the monotonicity formula, we have 
\[
\int_{B_R}|Du_{x,r_i}|^pdx
=R^{n-p}\theta_u(x,Rr_i)
\le R^{n-p}\theta_u(x,\rho_0).
\]
The strong compactness of minimizing $p$-harmonic maps, together with a standard diagonal argument, shows that up to a subsequence, we have 
\[
u_{x,r_i}\xrightarrow{i\to\infty} h\quad\text{strongly in }W^{1,p}_{\rm loc}(\R^n).
\]
Thus $h\in\Tan(u,x)$ is a minimizing $p$-harmonic map on $\R^n$. It follows from Lemma~\ref{lem:strong} and uniqueness of weak limits that
\[
\nu=\mu_h\qquad\text{or}\qquad\sigma=\lambda_h.
\]
This proves both tangent correspondences.

Finally, by the strong convergence of $u_{x,r_i}\to h$, we have
\[
R^{p-n}\int_{B_R}|Dh|^pdx
=\lim_i R^{p-n}\int_{B_R}|Du_{x,r_i}|^pdx
=\lim_i\theta_u(x,Rr_i)=\theta_u(x,0).
\]
A similar argument as in the proof of Proposition~\ref{prop:equiv} using \eqref{eq:mono} implies $Dh(y)y=0$ almost everywhere. This proves the homogeneity of $h$ on $\R^n$. 
\end{proof}

\subsubsection{Quantitative symmetry and strata}
Following \cite{NVV2019}, we introduce the following definition of quantitative symmetry.
\begin{definition}\label{def:epsilon-r symmetric for p HM nv}
Let $0\le k\le n$, $\varepsilon>0$, and $B_r(x)\subset\Omega$. We say that $u\in W^{1,p}_{\rm loc}(\Omega,N)$ is \emph{$(k,\varepsilon)$-symmetric on $B_r(x)$} if there exists $h\in W^{1,p}_{\rm loc}(\R^n,N)$, which is $k$-symmetric with respect to some $V\in G(n,k)$, such that
\begin{equation*}
	\dashint_{B_1}d_N(u_{x,r}(y),h(y))^p\,dy<\varepsilon.
\end{equation*}
\end{definition}

For a map $u\in W^{1,p}_{\rm loc}(\Omega,N)$, $0<r\leq 1$, $\varepsilon>0$ and $k\in\{0,1,\cdots,n-1\}$, we define the $k$-th quantitative singular stratum $S_{\varepsilon,r}^k(u)\subset \Omega$ as 
$$S^k_{\varepsilon,r}(u)\equiv\left\{x\in \Omega: u \text{ is not } (k+1,\varepsilon)\text{-symmetric on }B_s(x) \text{ for any } r\le s\leq 1\right\}.$$
Furthermore, we set
$$
S^k_\varepsilon(u):=\bigcap_{r>0}S^k_{\varepsilon,r}(u)
\quad\text{ and }\quad 
S^k(u)=\bigcup_{\varepsilon>0}S^k_\varepsilon(u).
$$
It is well-known that 
\[
S^{k}(u)
=\{x\in\Omega:\text{no }h\in\Tan(u,x)\text{ is }(k+1)\text{-symmetric}\}.
\]

Using Propositions~\ref{prop:equiv} and~\ref{prop:tancorr}, we immediately obtain the following coincidence of the classical strata. 
\begin{theorem}\label{thm:coincidence singular strata p HM}
For a minimizing $p$-harmonic map $u\in W^{1,p}_{\rm loc}(\Omega,N)$, $1<p<n$ and $0\le k\le n-1$, we have
\[
S^k(u)=S^k(\mu_u)=S^{k,\tr}(\mu_u).
\]
More precisely, for each $x\in\Omega$, $0\le\ell\le n$ and $V\in G(n,\ell)$, the following are equivalent:
\begin{enumerate}
	\item some $h\in\Tan(u,x)$ is $\ell$-symmetric with respect to $V$;
	\item some $\nu\in\Tan(\mu_u,x)$ is $\ell$-symmetric with respect to $V$;
	\item some $\sigma\in\Tan(\lambda_u,x)$ is $\ell$-symmetric with respect to $V$.
\end{enumerate}
\end{theorem}

\begin{proof}
Fix $x\in\Omega$, $0\le\ell\le n$ and $V\in G(n,\ell)$. Suppose first that $h\in\Tan(u,x)$ is $\ell$-symmetric with respect to $V$. Choose $r_i\downarrow0$ such that $u_{x,r_i}\rightharpoonup h$. By the strong compactness of minimizing $p$-harmonic maps and Proposition~\ref{prop:tancorr}, we have 
\[
u_{x,r_i}\to h\quad\text{strongly in }W^{1,p}_{\rm loc},
\quad
\mu_h\in\Tan(\mu_u,x)\quad\text{and}\quad\lambda_h\in\Tan(\lambda_u,x).
\]
Then it follows from Proposition~\ref{prop:equiv} that both $\mu_h$ and $\lambda_h$ are $\ell$-symmetric with respect to $V$. Thus $(1)\Rightarrow(2)+(3)$.

Next, suppose $\nu\in\Tan(\mu_u,x)$ is $\ell$-symmetric with respect to $V$. Choose $r_i\downarrow 0$ such that $(\mu_u)_{x,r_i}\rightharpoonup\nu$. Proposition~\ref{prop:tancorr} implies that $\nu=\mu_h$ for some tangent map $h\in\Tan(u,x)$. It follows from Proposition~\ref{prop:equiv} that $h$ is $\ell$-symmetric with respect to $V$. This proves $(2)\Rightarrow(1)$.

Finally, suppose $\sigma\in\Tan(\lambda_u,x)$ is $\ell$-symmetric with respect to $V$. Choose $r_i\downarrow 0$ such that $(\lambda_u)_{x,r_i}\rightharpoonup\sigma$. Proposition~\ref{prop:tancorr} implies that $\sigma=\lambda_h$ for some tangent map $h\in\Tan(u,x)$. It follows again from Proposition~\ref{prop:equiv} that $h$ $\ell$-symmetric with respect to $V$, This proves $(3)\Rightarrow(1)$.

Set $\ell=k+1$. It follows from the definition of strata and the above equivalence that 
\[
S^k(u)=S^k(\mu_u)=S^{k,\tr}(\mu_u).
\]
The proof is thus complete. 
\end{proof}

Finally, we prove the following equivalence of quantitative strata for minimizing $p$-harmonic maps. 
\begin{theorem}\label{thm:equivalence of quantiative strata p HM}
Let $0\le\ell\le n$, $\varepsilon>0$, and $\Lambda<\infty$. There exists $\delta=\delta(n,p,N,\Lambda,\varepsilon)>0$ with the following property. Suppose $u\in W^{1,p}_{\rm loc}(\Omega,N)$ is minimizing $p$-harmonic with $\overline{B_{2r}(x)}\subset\Omega$, and
\[
r^{p-n}\lambda_u(B_{2r}(x))
=r^{p-n}\int_{B_{2r}(x)}|Du|^pdy\le\Lambda.
\]
\begin{enumerate}
	\item If $u$ is $(\ell,\delta)$-symmetric on $B_r(x)$, then both $\mu_u$ and $\lambda_u$ are $(\ell,\varepsilon)$-symmetric on $B_r(x)$.
	\item If either $\mu_u$ or $\lambda_u$ is $(\ell,\delta)$-symmetric on $B_r(x)$, then $u$ is $(\ell,\varepsilon)$-symmetric on $B_r(x)$.
\end{enumerate}
\end{theorem}

\begin{proof}
By translation and rescaling, we may assume $x=0$, $r=1$, and $\int_{B_2}|Du|^pdy\le\Lambda$.

(1). Suppose the assertion fails. Then there exist minimizing $p$-harmonic maps $u_i$ on $B_2$ and $h_i$ globally $\ell$-symmetric with respect to $V_i\in G(n,\ell)$ such that
\[
\int_{B_2}|Du_i|^pdy\le\Lambda,
\qquad\dashint_{B_1}d_N(u_i,h_i)^pdy<i^{-1},
\]
but either $\mu_{u_i}$ or $\lambda_{u_i}$ is not $(\ell,\varepsilon)$-symmetric on $B_1$. By strong compactness of minimizing $p$-harmonic maps and compactness of $G(n,\ell)$, up to a subsequence, we may assume
\[
u_i\to u\quad\text{strongly in }W^{1,p}_{\rm loc}(B_2),
\qquad V_i\to V,
\]
where $u$ is minimizing $p$-harmonic. Lemma~\ref{lem:strong} implies
\[
d_{B_1}(\mu_{u_i},\mu_u)
+d_{B_1}^{\rm sc}(\lambda_{u_i},\lambda_u)\xrightarrow{i\to\infty}0.
\]
It follows
\[
\dashint_{B_1}d_N(u_i,u)^pdy\longrightarrow0
\quad\text{and}\quad \|h_i-u\|_{L^p(B_1,\R^L)}\longrightarrow0.
\]
Consequently, $u$ is $\ell$-symmetric on $B_1$ with respect to $V$. The global extension yields a globally $\ell$-symmetric minimizing $p$-harmonic map $h$ with $h=u$ on $B_1$. Moreover, we have
\[
d_{B_1}(\mu_{u_i},\mu_h)=d_{B_1}(\mu_{u_i},\mu_u)\to0 \quad \text{and}\quad 
d_{B_1}^{\rm sc}(\lambda_{u_i},\lambda_h)
=d_{B_1}^{\rm sc}(\lambda_{u_i},\lambda_u)\to0.
\]
This implies for large $i$, both $\mu_{u_i}$ and $\lambda_{u_i}$ are $(\ell,\varepsilon)$-symmetric on $B_1$, which is a contradiction. 

(2). It suffices to assume $\lambda_u$ is $(\ell,\delta)$-symmetric on $B_1$. If the conclusion fails, then there exist minimizing $p$-harmonic maps $u_i$ and measures $\sigma_i$, $\ell$-symmetric with planes $V_i$, and
\[
\int_{B_2}|Du_i|^pdy\le\Lambda
\quad\text{and}\quad d_{B_1}^{\rm sc}(\lambda_{u_i},\sigma_i)<i^{-1},
\]
such that for all globally $\ell$-symmetric map $h$, it holds
\[
\dashint_{B_1}d_N(u_i,h)^pdy\ge\varepsilon.
\]
As in (1), by strong compactness, up to a subsequence, we may assume $u_i\to u$ strongly locally on $B_2$ and $V_i\to V$. Then we  have 
\[
d_{B_1}^{\rm sc}(\sigma_i,\lambda_u)
\le i^{-1}+d_{B_1}^{\rm sc}(\lambda_{u_i},\lambda_u)\xrightarrow{i\to\infty}0.
\]
By Lemma~\ref{lem:symm compactness}, $\lambda_u$ is locally $\ell$-symmetric with respect to $V$. It follows from Proposition~\ref{prop:equiv} and the extension construction that there exists a globally $\ell$-symmetric map $h$  with $h=u$ on $B_1$ such that
\[
\varepsilon\le\dashint_{B_1}d_N(u_i,h)^p
=\dashint_{B_1}d_N(u_i,u)^p\xrightarrow{i\to\infty}0.
\]
This is a contradiction and thus the proof is complete. 
\end{proof}

\subsubsection{Strata of Vedovato}
For a linear $\ell$-plane $V$ with orthonormal basis $v_1,\ldots,v_\ell$, set
\[
|D_Vu|:=\left(\sum_{a=1}^\ell|\partial_{v_a}u|^2\right)^{1/2}.
\]
Following \cite[Definition~3.1]{V2021}, we say that $u$ is $(\ell,\eta)$-invariant on $B_r(x)$ if
\begin{equation*}
r^{p-n}\int_{B_r(x)}|D_Vu|^pdy<\eta
\end{equation*}
for some $V\in G(n,\ell)$. 
For $0\le k\le n-1$, define
\[
S^{k,0}_{\eta,r}(u)
=\{x\in\Omega:\text{$u$ is not $(k+1,\eta)$-invariant on $B_s(x)$ for all $r\leq s\leq 1$}\}.
\]
and set $S_\eta^{k,0}(u):=\bigcap_{0<r\le1}S_{\eta,r}^{k,0}(u)$.

\begin{lemma}\label{lemma:strong to easy p HM}
Let $0\le k\le n-1$ and $u:B_{10}(0)\to N$ be a minimizing $p$-harmonic map with $\int_{B_{10}}|Du|^pdx\le\Lambda$. For every $\eta>0$, there exists $\varepsilon=\varepsilon(n,p,N,\Lambda,\eta)>0$ such that, for $0<r\le1$, it holds
\[
S_{\eta,r}^{k,0}(u)\cap B_1
\subset S_{\varepsilon,r}^{k,\tr}(\mu_u)\cap B_1
\subset S_{\varepsilon,r}^k(\mu_u)\cap B_1.
\]
\end{lemma}

\begin{proof}
It suffices to prove the first inclusion. 

Fix $x\in B_1$ and $0<s\le1$ and set $w=u_{x,s}$. Then $w(y)=u(x+sy)$ and $w$ is minimizing $p$-harmonic on $B_2$. Moreover, since $2s\le2<5$, the monotonicity formula implies
\[
\begin{aligned}
	\int_{B_2}|Dw|^p\,dy
	&=s^{p-n}\int_{B_{2s}(x)}|Du|^p\,dz
	=2^{n-p}\theta_u(x,2s)
	\le2^{n-p}\theta_u(x,5)\\
	&=\left(\frac25\right)^{n-p}\int_{B_5(x)}|Du|^p\,dz
	\le\left(\frac25\right)^{n-p}\Lambda=:M_0.
\end{aligned}
\]
Note that
\[
\mu_w=(\mu_u)_{x,s},\quad
\lambda_w=(\lambda_u)_{x,s}\quad \text{and}\quad 
\int_{B_1}|D_Vw|^p\,dy
=s^{p-n}\int_{B_s(x)}|D_Vu|^p\,dz.
\]

Fix $1\le\ell\le n$. We claim that there exists
$\delta_\ell=\delta_\ell(n,p,N,M_0,\eta)>0$ such that every minimizing $p$-harmonic map $w$ on $B_2$ satisfies
\[
\left.
\begin{array}{c}
	\displaystyle\int_{B_2}|Dw|^p\le M_0,\\
	\mu_w\text{ is trace }(\ell,\delta_\ell)\text{-symmetric on }B_1
\end{array}
\right\}
\quad\Longrightarrow\quad
\exists V\in G(n,\ell):\ \int_{B_1}|D_Vw|^p<\eta.
\]

Suppose the claim fails. Then for each $i$, we may choose a minimizing $p$-harmonic map $w_i$ on $B_2$ and a nonnegative measure $\sigma_i$, $\ell$-symmetric on $B_1$ with respect to $V_i$, such that
\[
\int_{B_2}|Dw_i|^pdy\le M_0,
\qquad d_{B_1}^{\rm sc}(\lambda_{w_i},\sigma_i)<i^{-1},
\]
but for every $W\in G(n,\ell)$, we have 
\[
\int_{B_1}|D_Ww_i|^p\ge\eta.
\]
By strong compactness of minimizing $p$-harmonic maps and compactness of $G(n,\ell)$, up to a subsequence, we may assume 
\[
w_i\longrightarrow w\quad\text{strongly in }W^{1,p}(B_{3/2},\R^L),
\qquad V_i\longrightarrow V\in G(n,\ell),
\]
where $w$ is minimizing $p$-harmonic on $B_{3/2}$. 
Thus $\lambda_{w_i}\rightharpoonup\lambda_w$ locally on $B_1$ and 
\[
d_{B_1}^{\rm sc}(\sigma_i,\lambda_w)
\le d_{B_1}^{\rm sc}(\sigma_i,\lambda_{w_i})
+d_{B_1}^{\rm sc}(\lambda_{w_i},\lambda_w)
\le i^{-1}+d_{B_1}^{\rm sc}(\lambda_{w_i},\lambda_w)
\longrightarrow0.
\]
Consequently $\sigma_i\rightharpoonup\lambda_w$ locally on $B_1$. Applying Lemma~\ref{lem:symm compactness}(2) to $\sigma_i$ and $V_i$ shows that $\lambda_w$ is $\ell$-symmetric on $B_1$ with respect to $V$.

It follows from Proposition~\ref{prop:equiv} that $w(y+te_a)=w(y)$ for every $t$ and each vector $e_a$ in an orthonormal basis $e_1,\ldots,e_\ell$ of $V$. This implies $D_Vw=0$ on $B_1$ and so
\[
|D_Vw_i|
=|D_Vw_i-D_Vw|
\le|Dw_i-Dw|
\quad\text{ on }B_1.
\]
It follows 
\[
\eta\le\int_{B_1}|D_Vw_i|^pdy
\le\int_{B_1}|Dw_i-Dw|^pdy\xrightarrow{i\to\infty}0,
\]
which is clearly a contradiction. This proves the claim. 

Choose
\[
\varepsilon:=\min_{1\le\ell\le n}\delta_\ell>0.
\]
Let $0<r\le1$, and suppose $x\not\in S_{\varepsilon,r}^{k,\tr}(\mu_u)\cap B_1$. By definition, there exists $s\in[r,1]$ such that $\mu_u$ is trace $(k+1,\varepsilon)$-symmetric on $B_s(x)$. The preceding argument implies that $\mu_w$ is trace $(k+1,\varepsilon)$-symmetric on $B_1$ for $w=u_{x,s}$ and with $\ell=k+1$, we have
\[
s^{p-n}\int_{B_s(x)}|D_Vu|^p\,dz
=\int_{B_1}|D_Vw|^p\,dy<\eta.
\]
Thus $u$ is $(k+1,\eta)$-invariant on $B_s(x)$ for all $s\in[r,1]$. Consequently, $x\notin S_{\eta,r}^{k,0}(u)$. This proves the desired inclusion 
\[
S_{\eta,r}^{k,0}(u)\cap B_1
\subset S_{\varepsilon,r}^{k,\tr}(\mu_u)\cap B_1.
\]

\end{proof}

Theorem~\ref{thm:main trace} thus gives the volume estimates for $S_{\eta,r}^{k,0}(u)$ and rectifiability of $S_\eta^{k,0}(u)$. 

\begin{remark}
Note that the following reverse statement of Lemma \ref{lemma:strong to easy p HM} fails in general: For each $\ep>0$, there exists $\eta=\eta(\ep,n,p,\Lambda,N)>0$ such that for any $0<r\leq 1$,
\begin{equation}\label{eq:false inclusion p HM}
	S^k_{\va,r}(\mu)\cap B_1(0)\subset S^{k,0}_{\eta,r}(u)\cap B_1(0).
\end{equation}
Indeed, take any minimizing $p$-harmonic map $w$ defined on $\R^{n-k-1}$, which is non-constant and smooth near the origin. Then we define
\[
u(y,z):=w(z)\qquad \text{for }y\in \R^{k+1} \text{ and }z\in \R^{n-k-1}.
\]
Let $V=\R^{k+1}\times \{0\}$. Then $\nabla_Vu=0$ and so 
\[
s^{p-n}\int_{B_s(x)}|\nabla_Vu|^pdy=0\quad \text{for all }s>0.
\]
This implies that $u$ is $(k+1,\eta)$-invariant for all $\eta>0$. In particular, we have
$$0\not\in \cal S_{\eta,1}^{k,0}(u)\qquad \text{for all }\eta>0.$$

On the other hand, the associated measure $\mu=\mu_u$ is defined as 
\[
d(\mu)_{\alpha\beta}=|\nabla u|^{p-2}\bigg\langle \frac{\partial u}{\partial x^{\alpha}},\frac{\partial u}{\partial x^{\beta}}\bigg\rangle dx.
\]
Since $w$ is smooth and non-constant at the origin, $d\mu$ is not invariant under rescaling and so $\mu$ is not $(k+1)$-symmetric. Let $\mathcal{P}^k$ be the space of all $(k+1)$-symmetric stationary measures on $B_1$ and set
\[
\ep_0:=\inf_{\nu\in \cal P^k}d_{\rm B_1}(\mu,\nu)>0.
\]
Then for each $0<\varepsilon<\ep_0$, $\mu$ is not $(k+1,\varepsilon)$-symmetric on $B_1$, which implies
\[
0\in \cal S_{\varepsilon,1}^k(\mu).
\]
This means that \eqref{eq:false inclusion p HM} does not hold in general. 
\end{remark}

\subsection{Stationary connections}\label{sec:connection-applications}
\subsubsection{Basic properties and blow-up analysis}
Fix $n\ge5$. Let $G$ be a compact Lie group with an $\operatorname{Ad}$-invariant inner product on its Lie algebra $\mathfrak g$ and $P\to\Omega\subset\R^n$ be a principal $G$-bundle. We shall consider connections $A$ with curvature $F_A\in L^2_{\mathrm{loc}}$, where 
\[
F_{\alpha\gamma}=F_A(e_\alpha,e_\gamma),
\qquad |F_A|^2:=\sum_{\alpha,\gamma=1}^n|F_{\alpha\gamma}|^2.
\]

\begin{definition}[Stationary connection]\label{def:stationary connection}
A connection $A$ with $F_A\in L^2_{\rm loc}(\Omega,\operatorname{ad}P\otimes\Lambda^2T^*\Omega)$ is \emph{stationary} if, for every $X\in C_c^1(\Omega,\R^n)$, it holds 
\begin{equation}\label{eq:wang-coordinate}
	\int_\Omega\left(|F_A|^2\Div X
	-4\sum_{\gamma=1}^n\langle F_{\alpha\gamma},F_{\beta\gamma}\rangle
	\partial_\beta X^\alpha\right)\,dx=0.
\end{equation}
Here and below, repeated indices $\alpha,\beta$ are summed from $1$ to $n$.
\end{definition}
This is the Euclidean stationarity identity used in \cite[Definition~1.1]{W2021}; smooth Yang--Mills connections satisfy it.

For a connections $A$ with curvature $F_A\in L^2_{\mathrm{loc}}$, we define an associated matrix-valued measure and scalar trace measure as 
\begin{equation*}
d(\mu_A)_{\alpha\beta}
:=\sum_{\gamma=1}^n\langle F_{\alpha\gamma},F_{\beta\gamma}\rangle\,dx
\quad\text{and}\quad d\lambda_A:=d\bar\mu_A=|F_A|^2\,dx.
\end{equation*}
For $v\in\R^n$, we write $\iota_vF_A=F_A(v,\cdot)$. Then we have 
\[
v^\alpha v^\beta d(\mu_A)_{\alpha\beta}
=\sum_{\gamma=1}^n\left|\sum_{\alpha=1}^n v^\alpha F_{\alpha\gamma}\right|^2\,dx
=|\iota_vF_A|^2\,dx\ge0.
\]
Thus $\mu_A$ is symmetric positive semidefinite and satisfies 
\[
|(\mu_A)_{\alpha\beta}|
\le\tfrac12\bigl((\mu_A)_{\alpha\alpha}+(\mu_A)_{\beta\beta}\bigr)
\le\lambda_A.
\]
Moreover, \eqref{eq:wang-coordinate} reduces to
\[
\int\Div X\,d\bar\mu_A
-4\int\partial_\beta X^\alpha\,d(\mu_A)_{\alpha\beta}=0.
\]
Thus $\mu_A\in\mathcal S_4(\Omega)$. 

If $A_i$ are stationary and
\[
\sup_i\lambda_{A_i}(K)<\infty\qquad\text{for every }K\Subset\Omega,
\]
then Lemma~\ref{lemma:compactness os statinoary measures} and a standard diagonal argument imply 
\[
\mu_{A_i}\rightharpoonup\nu\in\mathcal S_4(\Omega)
\quad\text{and}\quad \lambda_{A_i}\rightharpoonup\operatorname{tr}\nu
\quad\text{locally on }\Omega.
\]

For $\Phi_{x,r}(y)=x+ry$, let $A_{x,r}=\Phi_{x,r}^*A$ be the pullback connection defined on the pullback bundle over $\Omega_{x,r}=r^{-1}(\Omega-x)$. In a local trivialization, we have
\[
(A_{x,r})_\alpha(y)=rA_\alpha(x+ry),
\qquad (F_{A_{x,r}})_{\alpha\beta}(y)=r^2F_{\alpha\beta}(x+ry).
\]
Hence, for every relatively compact Borel set $E\subset\Omega_{x,r}$, it holds
\[
(\mu_{A_{x,r}})_{\alpha\beta}(E)
=r^4\int_E\sum_\gamma
\langle F_{\alpha\gamma}(x+ry),F_{\beta\gamma}(x+ry)\rangle\,dy
=r^{4-n}(\mu_A)_{\alpha\beta}(x+rE).
\]
Thus we have
\begin{equation*}
\mu_{A_{x,r}}=(\mu_A)_{x,r},
\quad\lambda_{A_{x,r}}=(\lambda_A)_{x,r}
\quad\text{and}\quad \theta_A(x,r):=r^{4-n}\lambda_A(B_r(x)).
\end{equation*}
It is also clear that stationarity is preserved under rescaling. 

For $\partial_{r_x}(y)=(y-x)/|y-x|$, we have 
\[
\frac{(y-x)^\alpha(y-x)^\beta}{|y-x|^2}\,
d(\mu_A)_{\alpha\beta}(y)
=|\iota_{\partial_{r_x}}F_A|^2\,dy.
\]
Thus Proposition~\ref{prop:mono-formula} implies for all $0<r<R$, it holds 
\begin{equation}\label{eq:monotonicity}
\theta_A(x,R)-\theta_A(x,r)
=4\int_{B_R(x)\setminus B_r(x)}
|y-x|^{4-n}|\iota_{\partial_{r_x}}F_A|^2\,dy.
\end{equation}
In particular, $\theta_A(x,r)$ is nondecreasing and $\theta_A(x,0):=\lim_{r\downarrow0}\theta_A(x,r)$ exists.

\begin{definition}[Tangent energy measure]\label{def:tangent energy connection}
A \emph{tangent energy measure} of $A$ at $x\in\Omega$ is a nonnegative Radon measure $\sigma$ on $\R^n$ for which some $r_i\downarrow0$ satisfies
\[
(\lambda_A)_{x,r_i}=\lambda_{A_{x,r_i}}\rightharpoonup\sigma
\qquad\text{locally weakly on }\R^n.
\]
We write $\Tan(\lambda_A,x)$ for the collection of all tangent energy measure of $A$ at $x$. 
\end{definition}

Similarly, we write $\Tan(\mu_A,x)$ for the collection of all tangent full measures of $\mu_A$ at $x$; see Definition \ref{def:tangent measure}. 

\begin{lemma}\label{lem:tangent}
For every $x\in\Omega$, we have 
\[
\Tan(\lambda_A,x)
=\{\operatorname{tr}\nu:\nu\in\Tan(\mu_A,x)\}.
\]
Every $\nu\in\Tan(\mu_A,x)$ belongs to $\mathcal S_4(\R^n)$. Every tangent energy measure $\sigma\in \Tan(\lambda_A,x)$ is globally homogeneous at $0$ with homogeneity degree $n-4$ and satisfies
\[
\sigma(B_R)=\theta_A(x,0)R^{n-4},
\quad\sigma(\partial B_R)=0
\quad\text{and}\quad\sigma(\{0\})=0.
\]
\end{lemma}

\begin{proof}
Since $\mu_A\in\mathcal S_4(\Omega)$ and $\lambda_A=\operatorname{tr}\mu_A$, the first two assertions follow from Lemma~\ref{lem:tangent-lift}.

Let $\sigma\in\Tan(\lambda_A,x)$. It follows from Corollary~\ref{cor:0-symm of trace tan} that $\sigma$ is globally homogeneous at the origin with degree $n-4$. It remains to establish the final equality. Write $\Theta=\theta_A(x,0)$ and choose $r_i\downarrow0$ such that
\[
\lambda_i:=(\lambda_A)_{x,r_i}\rightharpoonup\sigma
\qquad\text{locally weakly on }\R^n.
\]
For every $R>0$ with $\sigma(\partial B_R)=0$, by the above weak convergence, we have 
\[
R^{4-n}\sigma(B_R)
=\lim_{i\to\infty}R^{4-n}\lambda_i(B_R)
=\lim_{i\to\infty}\theta_A(x,Rr_i)
=\Theta.
\]
Since there are only countably many $R$ with $\sigma(\partial B_R)>0$, a standard approximation argument implies
\[
\sigma(B_R)=\Theta R^{n-4}
=\theta_A(x,0)R^{n-4}\qquad \text{for all }R>0.
\]
Consequently, for every $R>0$, we have 
\[
\begin{aligned}
	\sigma(\partial B_R)
	&\le\lim_{h\downarrow0}\bigl(\sigma(B_{R+h})-\sigma(B_R)\bigr)
	=\lim_{h\downarrow0}\Theta\bigl((R+h)^{n-4}-R^{n-4}\bigr)=0,\\
	\sigma(\{0\})
	&\le\inf_{R>0}\sigma(B_R)
	=\inf_{R>0}\Theta R^{n-4}=0.
\end{aligned}
\]
The proof is thus complete. 
\end{proof}

\subsubsection{Symmetry and cone tips}
Recall the definition of $k$-symmetry of $\mu_A$ from Definitions~\ref{def:symmetric of measures}--\ref{def:symmetric of measures on ball} with $p=4$, and $k$-symmetry of $\lambda_A=\operatorname{tr}\mu_A$ from Definition~\ref{def:trace-sym}. Fix a ball $D=B_R(x)$ and a linear $k$-plane $V$. For $t>0$ and $v\in V$, write
\[
\begin{aligned}
R_{x,t}(y)&=x+t(y-x),& E_t&=D\cap R_{x,t}^{-1}(D),\\
T_v(y)&=y+v,& E_v&=D\cap(D-v).
\end{aligned}
\]

The following characterization is an application of Proposition~\ref{prop:0-symm} and the Euler and translation characterizations \eqref{eq:spine-euler}--\eqref{eq:spine-direction} proved in Lemma~\ref{lem:spine}. We give the local argument and identify the corresponding curvature contractions for connections.
\begin{proposition}\label{prop:exact-comparison}
Let $\nu\in\mathcal S_4(D)$ and $\sigma=\operatorname{tr}\nu$, where either $D=B_R(x)$ or $D=\R^n$ with $x=0$. For a linear $k$-plane $V$, the following are equivalent:
\begin{enumerate}
	\item $\sigma$ is $k$-symmetric on $D$ with respect to $V$;
	\item for every $z\in(x+V)\cap D$, the function $s\mapsto s^{4-n}\sigma(B_s(z))$ is constant for $0<s<\operatorname{dist}(z,\partial D)$;
	\item on $D$, for every $\alpha$ and every $v\in V$:
	\[
	(y-x)^\beta\,d\nu_{\alpha\beta}(y)=0
	\quad\text{and}\quad  v^\beta\,d\nu_{\alpha\beta}=0.
	\]
\end{enumerate}
For $\nu=\mu_A$, condition (3) is equivalent to
\[
\iota_{y-x}F_A(y)=0
\quad\text{and}\quad \iota_vF_A(y)=0\quad \text{ for all }v\in V.
\]
\end{proposition}

\begin{proof}
It suffices to consider the case $D=B_R(x)$, as the other case follows from this by exhausting $\R^n$ using these balls.

\emph{$(1)\Rightarrow(2)$.} By \eqref{eq:spine-euler} and \eqref{eq:spine-direction}, for every $\phi\in C_c^\infty(D)$ and $v\in V$, we have
\[
\int_D(y-x)\cdot D\phi\,d\sigma=-(n-4)\int_D\phi\,d\sigma
\quad\text{and}\quad  \int_D v\cdot D\phi\,d\sigma=0.
\]
For $z=x+v\in D$, we then have
\[
\int_D(y-z)\cdot D\phi\,d\sigma=-(n-4)\int_D\phi\,d\sigma.
\]
It follows again from \eqref{eq:spine-euler} that $\sigma$ is homogeneous at $z$ on $D$. In particular, for $0<a,b<\operatorname{dist}(z,\partial D)$, we have
\[
\sigma(B_b(z))=(b/a)^{n-4}\sigma(B_a(z)).
\]
This proves (2).

\emph{$(2)\Rightarrow(3)$.} Since $s\mapsto s^{4-n}\sigma(B_s(z))$ is constant for $0<s<\operatorname{dist}(z,\partial D)$, we may apply Proposition~\ref{prop:0-symm}(1) to the constant sequence $\nu_i=\nu$ on each ball $B_t(x)$ to obtain 
\[
(y-x)^\beta\,d\nu_{\alpha\beta}=0
\qquad\text{on }D,\quad \alpha=1,\ldots,n.
\]
Fix a unit vector $v\in V$ and $0<\rho<R$. Choose $0<a<(R-\rho)/2$, and set $z=x+av$ and $b=(R+\rho)/2$. Then
$B_\rho(x)\subset B_b(z)$, $\overline{B_b(z)}\subset D$ and $z\in(x+V)\cap D$.
Applying Proposition~\ref{prop:0-symm}(1) at $z$, once again to the constant sequence, we obtain 
\[
(y-x-av)^\beta\,d\nu_{\alpha\beta}=0
\qquad\text{on }B_b(z).
\]
It follow from the above two identities that $a v^\beta\,d\nu_{\alpha\beta}=0$ on $B_\rho(x)$. Sending $\rho\uparrow R$ proves (3). 

\emph{$(3)\Rightarrow(1)$.} Test \eqref{eq:stationry condition} with $X(y)=\phi(y)(y-x)$ and $X=\phi v$, respectively. It follows from (3) that for every $\phi\in C_c^\infty(D)$ and $v\in V$, we have
\[
\int_D\bigl((n-4)\phi+(y-x)\cdot D\phi\bigr)\,d\sigma=0\quad\text{and}\quad  \int_D v\cdot D\phi\,d\sigma=0,
\]
which are exactly \eqref{eq:spine-euler} and \eqref{eq:spine-direction} with $p=4$. Thus $\sigma$ is  $k$-symmetric on $D$ with respect to $V$. This proves (1). 

Finally, for $\nu=\mu_A$ and any vector field $w$, we note that
\[
w^\alpha w^\beta\,d(\mu_A)_{\alpha\beta}=|\iota_wF_A|^2\,dy.
\]
This shows $w^\beta d(\mu_A)_{\alpha\beta}=0\Longrightarrow \iota_wF_A=0$. 

Conversely, if $\iota_wF_A=0$, then we have
\[
w^\beta d(\mu_A)_{\alpha\beta}
=\sum_\gamma\langle F_{\alpha\gamma},F_A(w,e_\gamma)\rangle\,dy=0.
\]
Applying this with $w=y-x$ and with a basis of $V$ proves the final assertion                                                                                                                                                                                                                  .
\end{proof}

Following \cite[Definitions~2.6 and 2.7]{W2021}, we now introduce the cone-tip symmetry. For the trace $\sigma$ of a stationary $4$-measure, we write $\theta_\sigma(z,s)=s^{4-n}\sigma(B_s(z))$. In particular, $\theta_{\lambda_A}=\theta_A$.
\begin{definition}[Cone tips and symmetry]\label{def:cone-tip}\label{def:symmetry of connection} A point $z$ with  $\overline{B_{2r}(z)}\subset \Omega$ is called a \emph{strict $r$-cone tip} of $\sigma$ if
\[
\theta_\sigma(z,s)=\theta_\sigma(z,t)
\qquad\text{for every }0<s<t\le2r.
\]
For $0<\eta<1$, it is called an \emph{$(\eta,r)$-cone tip} if
\[
0\le\theta_\sigma(z,2r)-\theta_\sigma(z,2\eta r)\le\eta.
\]
The measure $\sigma$ is \emph{$k$-symmetric in Wang's sense on $B_r(x)$} if there exists an affine $k$-plane $L$ such that
\[
L\cap B_{r/10}(x)\ne\emptyset
\quad\text{and every }z\in L\cap B_r(x)\text{ is a strict $r$-cone tip}.
\]
For a connection $A$, we apply the above definitions to $\sigma=\lambda_A$.
\end{definition}
Notice that $L$ in Definition~\ref{def:cone-tip} may be away from $x$, whereas $k$-symmetry on $B_r(x)$ in Definition~\ref{def:symmetric of measures on ball} is centered at $x$ and uses the affine plane $x+V$.

For a connection $A$, \eqref{eq:monotonicity} implies
\[
\theta_A(z,2r)-\theta_A(z,2\eta r)
=4\int_{B_{2r}(z)\setminus B_{2\eta r}(z)}
|y-z|^{4-n}|\iota_{\partial_{r_z}}F_A|^2\,dy.
\]
In particular, $z$ is a strict $r$-cone tip if and only if $\iota_{y-z}F_A(y)=0$ a.e. on $B_{2r}(z)$.  

For $0\le k\le n-1$, we define the strata by
\[
\begin{aligned}
S^{k,W}(A)&:=\{x\in\Omega:\text{no }\sigma\in\Tan(\lambda_A,x)
\text{ is }(k+1)\text{-symmetric}\},\\
S^{k,\mu}(\mu_A)&:=\{x\in\Omega:\text{no }\nu\in\Tan(\mu_A,x)
\text{ is  }(k+1)\text{-symmetric}\}.
\end{aligned}
\]
\begin{remark}\label{rmk:on strata of Wang and trace strata}
Note that by Lemma~\ref{lem:tangent}, every tangent energy measure $\sigma\in\Tan(\lambda_A,x)$ is globally homogeneous. Thus $S^{k,W}(A)$ coincides with Wang's stratum in \cite[Definitions~2.4]{W2021}. 
\end{remark}

We have the following characterization of strata for a stationary connection.
\begin{theorem}\label{thm:classical-strata-connections}
Let $A$ be a stationary connection on $\Omega\subset \R^n$. For each $x\in\Omega$, $0\le\ell\le n$, and $V\in G(n,\ell)$, the following are equivalent:
\begin{enumerate}
	\item some $\sigma\in\Tan(\lambda_A,x)$ is globally $\ell$-symmetric with respect to $V$;
	\item some $\nu\in\Tan(\mu_A,x)$ is globally trace $\ell$-symmetric with respect to $V$;
	\item some $\sigma\in\Tan(\lambda_A,x)$ has $s^{4-n}\sigma(B_s(z))$ independent of $s>0$ for every $z\in V$.
\end{enumerate}
Consequently, for $0\le k\le n-1$, we have
\begin{equation*}
	S^{k,W}(A)=S^{k,\tr}(\mu_A)\subseteq S^{k,\mu}(\mu_A).
\end{equation*}
\end{theorem}

\begin{proof}
\emph{$(1)\Rightarrow(2)$.} Suppose $\sigma\in\Tan(\lambda_A,x)$ is globally $\ell$-symmetric with respect to $V$.
Then Lemma~\ref{lem:tangent} implies $\sigma=\operatorname{tr}\nu$ for some $\nu\in\Tan(\mu_A,x)$. This proves (2).

\emph{$(2)\Rightarrow(1)$.} This is clear by taking trace. 

\emph{$(1)\Leftrightarrow(3)$.} This follows from Proposition~\ref{prop:exact-comparison}.

\end{proof}

\subsubsection{Quantitative symmetry and strata}
Fix an effective-spanning constant $0<\tau=\tau(n)<1/4$ as in Definition~\ref{def:independent}. Following \cite[Definition 2.7]{W2021}, we introduce the quantitative symmetry. 
\begin{definition}[Quantitative symmetry]\label{def:qwang}
Let $0\le\ell\le n$, $0<\eta<1$ and $B_r(x)\subset\Omega$. A stationary connection $A$ is  \emph{$(\ell,\eta)$-$W$ symmetric  on $B_r(x)$} if there exist an affine $\ell$-plane $L$ and points $z_0,\ldots,z_\ell\in L\cap B_{r/2}(x)$ such that
\begin{enumerate}
	\item $L\cap B_{r/10}(x)\ne\emptyset$;
	\item for $1\le j\le\ell$,
	$\operatorname{dist}\bigl(z_j,z_0+\operatorname{span}\{z_1-z_0,\ldots,z_{j-1}-z_0\}\bigr)\ge\tau r$;
	
	\item each $\overline{B_{2r}(z_j)}\subset\Omega$ and for all $0\le j\le\ell$
	\[
	0\le\theta_A(z_j,2r)-\theta_A(z_j,2\eta r)\le\eta
	\]
\end{enumerate}
The same definition applies to the trace $\sigma$ of any stationary 4-measures.
\end{definition}

The definition is invariant under translation and rescaling: with $\widetilde z_j=(z_j-x)/r$,
\[
\theta_{A_{x,r}}(\widetilde z_j,s)=\theta_A(z_j,rs)
\quad\text{and}\quad 
\operatorname{dist}(\widetilde z_j,\widetilde L_{j-1})
=r^{-1}\operatorname{dist}(z_j,L_{j-1}).
\]
Here $L_{j-1}$ is the affine span in (2) and $\widetilde L_{j-1}=r^{-1}(L_{j-1}-x)$.

Define
\[
S_{\eta,r}^{k,W}(A)
:=\left\{x\in\Omega: A\text{ is not }(k+1,\eta)\text{-$W$ symmetric on }B_s(x)
\text{ for every }s\in[r,1]\right\},
\]
and set
\[
S_\eta^{k,W}(A):=\bigcap_{0<r\le1}S_{\eta,r}^{k,W}(A).
\]

\begin{lemma}\label{lem:exact-to-wang}
Suppose $\nu_i\in\mathcal S_4(B_{10})$, $\sigma_i=\operatorname{tr}\nu_i$, $\sup_i\sigma_i(B_{10})<\infty$, and $\sigma_i\rightharpoonup\sigma$ locally. If $\sigma$ is $\ell$-symmetric on $B_4(0)$ with respect to $V$, then for every $0<\eta<1$, $\sigma_i$ is $(\ell,\eta)$-$W$ symmetric on $B_1$ for all sufficiently large $i$.
\end{lemma}

\begin{proof}
Choose an orthonormal basis $e_1,\ldots,e_\ell$ of $V$. Set
$z_0=0$ and $z_j=e_j/3$ for $1\le j\le\ell$. Then $z_j\in V\cap B_{1/2}$, $V\cap B_{1/10}\neq  \emptyset$, and
\[
\operatorname{dist}\bigl(z_j,z_0+\operatorname{span}\{z_1-z_0,\ldots,z_{j-1}-z_0\}\bigr)
=\tfrac13>\tau.
\]
Since $|z_j|\le1/3$ and $\sigma$ is $\ell$-symmetric on $B_4(0)$, there exists $c_j\ge0$ such that
\[
\sigma(B_s(z_j))=c_js^{n-4}\qquad\text{for all }0<s<3.
\]
For any such $s$, we have 
\[
\sigma(\partial B_s(z_j))
\le\lim_{h\downarrow0}\bigl(\sigma(B_{s+h}(z_j))-\sigma(B_s(z_j))\bigr)
=\lim_{h\downarrow0}c_j\bigl((s+h)^{n-4}-s^{n-4}\bigr)=0.
\]
Since $\sigma_i\rightharpoonup\sigma$, we infer
\[
\theta_{\sigma_i}(z_j,2)-\theta_{\sigma_i}(z_j,2\eta)
=2^{4-n}\sigma_i(B_2(z_j))-(2\eta)^{4-n}\sigma_i(B_{2\eta}(z_j))\xrightarrow{i\to\infty} c_j-c_j=0.
\]
This implies  $\sigma_i$ is $(\ell,\eta)$-$W$ symmetric on $B_1$ for all sufficiently large $i$.
\end{proof}

We have the following quantitative comparison results for stationary connections.
\begin{theorem}\label{thm:quantitative-connections}
For $0<\eta<1$ and $\Lambda<\infty$, there exists $\delta=\delta(n,\Lambda,\eta)>0$ with the following property. Let $A$ be a stationary connection, $0\le\ell\le n$, $\overline{B_{10r}(x)}\subset\Omega$ and
\[
r^{4-n}\lambda_A(B_{10r}(x))\le\Lambda.
\]
\begin{enumerate}
	\item If $\mu_A$ is trace $(\ell,\delta)$-symmetric on $B_{4r}(x)$, then $A$ is $(\ell,\eta)$-$W$ symmetric on $B_r(x)$.
	\item If $\mu_A$ is  $(\ell,\delta)$-symmetric on $B_{4r}(x)$, then $A$ is $(\ell,\eta)$-$W$ symmetric on $B_r(x)$.
\end{enumerate}
Consequently, if $\lambda_A(B_{10})\le\Lambda$, then there exists $\delta=\delta(n,\Lambda,\eta)>0$ so that, for every $0\le k\le n-1$ and $0<r\le1/4$, we have 
\begin{equation}\label{eq:q-inclusions}
	S_{\eta,r}^{k,W}(A)\cap B_2
	\subseteq S_{\delta,4r}^{k,\tr}(\mu_A)\cap B_2
	\subseteq S_{\delta,4r}^{k,\mu}(\mu_A)\cap B_2
\end{equation}
and
\[
S_\eta^{k,W}(A)\cap B_2
\subseteq S_\delta^{k,\tr}(\mu_A)\cap B_2.
\]
\end{theorem}

\begin{proof}
By translation and rescaling, we may assume $x=0$ and $r=1$. If the assertion fails for some fixed $\ell$, then there exist stationary connections $A_i$ on $B_{10}$, $\delta_i\downarrow 0$ and $\widetilde\sigma_i$, $(\ell,\delta_i)$-symmetric on $B_1$ with respect to $V_i$, such that
\[
\lambda_{A_i}(B_{10})\le\Lambda,
\qquad d_{B_1}^{\rm sc}\bigl((\lambda_{A_i})_{0,4},\widetilde\sigma_i\bigr)<\delta_i,
\]
while $A_i$ are not $(\ell,\eta)$-$W$ symmetric on $B_1$. By compactness, up to a subsequence, we may assume
\[
\mu_{A_i}\rightharpoonup\nu\in\mathcal S_4(B_{10}),
\quad\lambda_{A_i}\rightharpoonup\sigma:=\operatorname{tr}\nu,
\quad\text{and}\quad V_i\to V.
\]
It follows that
\[
d_{B_1}^{\rm sc}(\widetilde\sigma_i,\sigma_{0,4})
\le d_{B_1}^{\rm sc}\bigl(\widetilde\sigma_i,(\lambda_{A_i})_{0,4}\bigr)
+d_{B_1}^{\rm sc}\bigl((\lambda_{A_i})_{0,4},\sigma_{0,4}\bigr)\xrightarrow{i\to\infty}0.
\]
By Lemma~\ref{lem:symm compactness}, $\sigma_{0,4}$ is $\ell$-symmetric on $B_1$ with respect to $V$ and thus  $\sigma$ is $\ell$-symmetric on $B_4$. It follows from Lemma~\ref{lem:exact-to-wang} that $\lambda_{A_i}$ is $(\ell,\eta)$-symmetric on $B_1$ for large $i$, which is a contradiction. This proves (1) and thus also (2) by taking trace.

Next, we turn to prove \eqref{eq:q-inclusions}. Suppose $x\in B_2$ but $x\notin S_{\delta,4r}^{k,\tr}(\mu_A)$. Then there exists $s\in[4r,1]$ such that $\mu_A$ is trace $(k+1,\delta)$-symmetric on $B_s(x)$. Set $\rho=s/4$. Then
\[
r\le\rho\le\tfrac14,
\quad\overline{B_{10\rho}(x)}\subset B_{10}(0)
\quad\text{and}\quad 10\rho\le\tfrac52<5.
\]
By the monotonicity formula, we have
\[
\rho^{4-n}\lambda_A(B_{10\rho}(x))
=10^{n-4}\theta_A(x,10\rho)
\le10^{n-4}\theta_A(x,5)
=2^{n-4}\lambda_A(B_5(x))\le2^{n-4}\Lambda.
\]
Since $4\rho=s$, assertion (1) implies $A$ is $(k+1,\eta)$-$W$ symmetric on $B_\rho(x)$, with $\rho\in[r,1]$. Thus $x\notin S_{\eta,r}^{k,W}(A)$. This proves \eqref{eq:q-inclusions}.

The final inclusion follows \eqref{eq:q-inclusions} as 
\[
\bigcap_{0<r\le1/4}S_{\eta,r}^{k,W}(A)=S_\eta^{k,W}(A)
\quad\text{and}\quad 
\bigcap_{0<r\le1/4}S_{\delta,4r}^{k,\tr}(\mu_A)=S_\delta^{k,\tr}(\mu_A).
\]
\end{proof}

\subsection{Stationary $Q$-valued harmonic maps}\label{sec:q-valued-applications}
\subsubsection{Basic properties and blow-up analysis}
Fix $n\ge3$, a smooth closed Riemannian manifold $N\subset\R^L$ and an integer $Q\ge1$. Following \cite[Section 1.1]{Hirsch-S-Valtorat-2019-TAMS}, the space $\mathcal A_Q(N)$ consists of unordered $Q$-tuples in $N$, counted with multiplicity, with distance
\[
\mathcal G\!\left(\sum_{i=1}^Q[\![p_i]\!],\sum_{i=1}^Q[\![q_i]\!]\right)^2
=\min_{\pi\in\mathfrak S_Q}\sum_{i=1}^Q|p_i-q_{\pi(i)}|^2.
\]

\begin{definition}[Stationary multiple-valued harmonic map]\label{def:q-stationary}
A map $u\in W^{1,2}_{\rm loc}(\Omega,\mathcal A_Q(N))$ is  \emph{stationary $Q$-valued harmonic} or simply \emph{Stationary $Q$-harmonic} if  for every $X\in C_c^1(\Omega,\R^n)$,
\begin{equation}\label{eq:q-domain-stationarity}
	\int_\Omega\left(|Du|^2\Div X
	-2\sum_{i=1}^Q\langle\partial_\alpha u_i,\partial_\beta u_i\rangle
	\partial_\beta X^\alpha\right)dx=0,
\end{equation}
and, for every $Y\in C_c^1(\Omega\times\R^L,\R^L)$ with $Y(x,p)\in T_pN$ for $p\in N$,
\begin{equation}\label{eq:q-target-variation}
\int_\Omega\sum_{\alpha=1}^n\sum_{i=1}^Q
\left\langle\partial_\alpha u_i,
\partial_{x^\alpha}Y(x,u_i)+D_pY(x,u_i)\partial_\alpha u_i\right\rangle dx=0.
\end{equation}
\end{definition}

Recall that in the classical case when $Q=1$, a map $u\in W^{1,2}_{\loc}(\Omega,N)$ satisfying \eqref{eq:q-target-variation} is called a weakly harmonic map and is called a stationary harmonic map if it additionally satisfies \eqref{eq:q-domain-stationarity}. 

Given a stationary $Q$-valued harmonic map $u$, we define the associated matrix-valued measure $\mu_u$ and its trace $\lambda_u$ as
\begin{equation*}
d(\mu_u)_{\alpha\beta}
=\sum_{i=1}^Q\langle\partial_\alpha u_i,\partial_\beta u_i\rangle\,dx
\quad\text{and}\quad d\lambda_u=|Du|^2\,dx=\sum_{i=1}^Q|Du_i|^2\,dx.
\end{equation*}
For a vector field $\xi$ and an $\ell$-plane $V$ with orthonormal basis $v_1,\ldots,v_\ell$, we have
\[
0\le\xi^\alpha\xi^\beta\,d(\mu_u)_{\alpha\beta}
=\sum_i|Du_i\xi|^2\,dx\le|\xi|^2\,d\lambda_u,
\]
and $P_V:d\mu_u=|D_Vu|^2\,dx$, $|D_Vu|^2:=\sum_{a=1}^{\ell}\sum_i|Du_i v_a|^2$.
Thus $\mu_u$ is symmetric and positive semidefinite with $\tr\mu_u=\lambda_u$. Moreover, \eqref{eq:q-domain-stationarity} reduces to
\[
\int\Div X\,d\lambda_u
-2\int\partial_\beta X^\alpha\,d(\mu_u)_{\alpha\beta}=0.
\]
This proves $\mu_u\in\mathcal S_2(\Omega)$.

For $u_{x,r}(y)=u(x+ry)$, we note that 
\begin{equation}\label{eq:q-app-rescaling}
	\mu_{u_{x,r}}=(\mu_u)_{x,r},\quad 
	\lambda_{u_{x,r}}=(\lambda_u)_{x,r} \text{ and }
	\int_{B_s(z)}|D_Vu_{x,r}|^2
	=r^{2-n}\int_{B_{rs}(x+rz)}|D_Vu|^2.
\end{equation}
Thus stationarity is preserved under rescaling. Set
\[
\theta_u(x,r):=r^{2-n}\lambda_u(B_r(x)).
\]
Then we have 
$$\theta_{u_{x,r}}(z,s)=\theta_u(x+rz,rs).$$ 
It follows from Proposition~\ref{prop:mono-formula} (with $p=2$) that 
\begin{equation*}
\theta_u(x,R)-\theta_u(x,r)
=2\int_{B_R(x)\setminus B_r(x)}|y-x|^{2-n}
\sum_i|Du_i(y)\partial_{r_x}|^2\,dy\ge0,
\end{equation*}
where $\partial_{r_x}(y)=\frac{y-x}{|y-x|}$ and $0<r<R<\dist(x,\partial\Omega)$. In particular, whenever $\overline{B_\rho(x)}\subset\Omega$
\[
\Theta_u(x):=\lim_{r\downarrow0}\theta_u(x,r)
\quad\text{exists and}\quad
0\le\Theta_u(x)\le\theta_u(x,\rho)<\infty.
\]

If $u_j$ are $Q$-valued stationary harmonic and $\sup_j\lambda_{u_j}(K)<\infty$ for every $K\Subset\Omega$, then Lemma~\ref{lemma:compactness os statinoary measures} implies, after passing to a subsequence, we may assume
\[
\mu_{u_j}\rightharpoonup\nu\in\mathcal S_2(\Omega)\quad\text{and}\quad \lambda_{u_j}\rightharpoonup\operatorname{tr}\nu.
\]

\begin{definition}[Tangent energy measure]\label{def:q-tangent-energy}
A nonnegative Radon measure $\sigma$ on $\R^n$ is called a \emph{tangent energy measure} of $u$ at $x\in\Omega$ if there exists $r_j\downarrow0$ such that
\[
(\lambda_u)_{x,r_j}=\lambda_{u_{x,r_j}}\rightharpoonup\sigma
\qquad\text{locally weakly on }\R^n.
\]
We write $\Tan(\lambda_u,x)$ for the collection of all tangent energy measures of $u$ at $x$. 
\end{definition}

Similarly, we denote by $\Tan(\mu_u,x)$ the collection of all \emph{matrix-valued tangent measures} of $u$ at $x$ in the sense of Definition~\ref{def:tangent measure}.

\begin{lemma}\label{lem:q-tangent-energy}
For every $x\in\Omega$, we have 
\[
\Tan(\lambda_u,x)
=\{\operatorname{tr}\nu:\nu\in\Tan(\mu_u,x)\}.
\]
Every $\nu\in\Tan(\mu_u,x)$ belongs to $\mathcal S_2(\R^n)$. Every $\sigma\in\Tan(\lambda_u,x)$ is globally homogeneous of degree $n-2$ and satisfies
\[
\sigma(B_R)=\Theta_u(x)R^{n-2},
\quad \sigma(\partial B_R)=0
\quad\text{and}\quad \sigma(\{0\})=0.
\]
\end{lemma}

\begin{proof}
Since $\mu_u\in\mathcal S_2$,  the first two assertions follows from Lemmas~\ref{lemma:monotonicity-verification} and~\ref{lem:tangent-lift}.

Let $\sigma\in\Tan(\lambda_u,x)$. It follows from Corollary~\ref{cor:0-symm of trace tan} that $\sigma$ is globally homogeneous at the origin with degree $n-2$. It remains to establish the final equality. Choose $r_i\downarrow0$ such that
\[
\lambda_i:=(\lambda_u)_{x,r_i}\rightharpoonup\sigma
\qquad\text{locally weakly on }\R^n.
\]
For every $R>0$ with $\sigma(\partial B_R)=0$, by the above weak convergence, we have 
\[
R^{2-n}\sigma(B_R)
=\lim_{i\to\infty}R^{2-n}\lambda_i(B_R)
=\lim_{i\to\infty}\theta_u(x,Rr_i)
=\Theta_u(x).
\]
Since there are only countably many $R$ with $\sigma(\partial B_R)>0$, a standard approximation argument implies
\[
\sigma(B_R)=\Theta_u(x) R^{n-2}
\qquad \text{for all }R>0.
\]
Consequently, for every $R>0$, we have 
\[
\begin{aligned}
	\sigma(\partial B_R)
	&\le\lim_{h\downarrow0}\bigl(\sigma(B_{R+h})-\sigma(B_R)\bigr)
	=\lim_{h\downarrow0}\Theta_u(x)\bigl((R+h)^{n-2}-R^{n-2}\bigr)=0,\\
	\sigma(\{0\})
	&\le\inf_{R>0}\sigma(B_R)
	=\inf_{R>0}\Theta_u(x) R^{n-2}=0.
\end{aligned}
\]
The proof is thus complete. 
\end{proof}

\subsubsection{Symmetry and strata}
Recall the definition of $k$-symmetry of $\mu_u$ from Definitions~\ref{def:symmetric of measures}--\ref{def:symmetric of measures on ball} with $p=2$, and $k$-symmetry of $\lambda_u=\operatorname{tr}\mu_u$ from Definition~\ref{def:trace-sym}. 


\begin{proposition}\label{lem:q-trace-kernel}
Let $\nu\in\mathcal S_2(D)$, $\sigma=\tr\nu$ and $V\in G(n,\ell)$, where either $D=B_R(x)$ or $D=\R^n$ with $x=0$. The following are equivalent:
\begin{enumerate}
	\item $\sigma$ is $\ell$-symmetric on $D$ with respect to $V$;
	\item for every $z\in(x+V)\cap D$, the function $s\mapsto s^{2-n}\sigma(B_s(z))$ is constant for $0<s<\dist(z,\partial D)$;
	\item on $D$, for every $\alpha$ and $v\in V$,
	\[
	(y-x)^\beta\,d\nu_{\alpha\beta}(y)=0
	\quad\text{and}\quad v^\beta\,d\nu_{\alpha\beta}=0.
	\]
\end{enumerate}
For $\nu=\mu_u$, condition (3) is equivalent to
\[
Du_i(y)(y-x)=0\quad\text{and}\quad Du_i(y)v=0\quad \text{for all }v\in V \text{ and } i\in \{1,\cdots,Q\}.
\]
\end{proposition}

\begin{proof}
The proof of three equivalences follows by the exact same argument as Proposition~\ref{prop:exact-comparison}, with $4$ replaced by $2$. Thus we only prove the final assertion. 

For any vector field $w$, we note that
\[
	w^\alpha w^\beta\,d(\mu_u)_{\alpha\beta}
	=\sum_i|Du_iw|^2\,dy\quad\text{and}\quad
	w^\beta\,d(\mu_u)_{\alpha\beta}
	=\sum_i\langle\partial_\alpha u_i,Du_iw\rangle\,dy.
\]
Thus $\mu_uw=0$ if and only if $Du_iw=0$ for every $i$ almost everywhere. Apply this with $w=y-x$ and with a basis of $V$ proves the final assertion.
\end{proof}

For $0\le k\le n-1$, define the $k$-th stratum by
\[
S^{k,E}(u):=\{x\in\Omega:
\text{no }\sigma\in\Tan(\lambda_u,x)
\text{ is globally }(k+1)\text{-symmetric}\}.
\]

\begin{theorem}\label{thm:q-energy-strata}
For a stationary $Q$-valued harmonic map $u$, we have 
\[
S^{k,E}(u)=S^{k,\tr}(\mu_u)\subseteq S^k(\mu_u).
\]
\end{theorem}

\begin{proof}
The first equality follows from Lemmas~\ref{lem:q-tangent-energy} and~\ref{lem:strata-char}. The second inclusion follows from taking traces, as in Remark~\ref{rmk:on inclusion about quantitative strata for full and trace}. 
\end{proof}

\subsubsection{Quantitative HSV symmetry and strata}

Following \cite[Definition~3.2]{Hirsch-S-Valtorat-2019-TAMS}, we introduce the 
definition of quantitative symmetry.
\begin{definition}[Quantitative symmetry]\label{def:q-quantitative-symmetry}
Let $0\le\ell\le n$, $\eta>0$, and $\overline{B_{2r}(x)}\subset\Omega$. A map $u$ is called \emph{$(\ell,\eta)$-HSV symmetric} on the ball $B_r(x)$ if there exists $V\in G(n,\ell)$ such that
\begin{equation}\label{eq:q-hsv-symmetry}
	\theta_u(x,2r)-\theta_u(x,r)<\eta
	\quad\text{and}\quad r^{2-n}\int_{B_r(x)}|D_Vu|^2\le\eta.
\end{equation}
\end{definition}
By \eqref{eq:q-app-rescaling}, \eqref{eq:q-hsv-symmetry}  is equivalent to
\[
\theta_{u_{x,r}}(0,2)-\theta_{u_{x,r}}(0,1)<\eta\quad\text{and}\quad\int_{B_1}|D_Vu_{x,r}|^2\le\eta.
\]

For $0\le k\le n-1$ and $0<r\le1$, we define
\[
S_{\eta,r}^{k,\mathrm{HSV}}(u):=
\left\{x\in\Omega:
	B_s(x)\text{ is not }(k+1,\eta)\text{-HSV symmetric for }u
	\text{ for every }s\in[r,1)
\right\}.
\]
Set
\[
S_\eta^{k,\mathrm{HSV}}(u):=\bigcap_{0<r\le1}S_{\eta,r}^{k,\mathrm{HSV}}(u)\quad\text{and}\quad
S^{k,\mathrm{HSV}}(u):=\bigcup_{\eta>0}S_\eta^{k,\mathrm{HSV}}(u).
\]

The proof of following result is similar to that used in Lemma \ref{lem:exact-to-wang} and is thus omitted. 
\begin{lemma}\label{lem:q-exact-to-hsv}
Let $u_j$ be stationary $Q$-valued harmonic on $B_2$. Suppose
$\mu_{u_j}\rightharpoonup\nu\in\mathcal S_2(B_2)$ and $\lambda_{u_j}\rightharpoonup\lambda=\tr\nu$ locally on $B_2$. If $\lambda$ is $\ell$-symmetric on $B_1$ with respect to $V$, then for any $\eta>0$, $u_j$ is  $(\ell,\eta)$-HSV symmetric on $B_{\frac14}$ with respect to $V$ for all sufficiently large $j$.
\end{lemma}


We have the following quantitative comparison results for stationary $Q$-valued harmonic maps.
\begin{theorem}\label{thm:q-stationary-comparison}
For any $\eta>0$, there exists $\delta=\delta(n,\Lambda,\eta)>0$ with the following property. Let $u$ be stationary $Q$-valued harmonic on $B_{10}$ with $\lambda_u(B_{10})\le\Lambda$ and $0\le\ell\le n$. 
\begin{enumerate}
	\item If $x\in B_2$, $0<s\le1$, and $\mu_u$ is trace $(\ell,\delta)$-symmetric on $B_s(x)$, then $u$ is  $(\ell,\eta)$-HSV symmetric on $B_{s/4}(x)$;
	\item For $0\le k\le n-1$ and $0<r\le1/4$, we have
	\begin{equation}\label{eq:q-hsv-inclusion}
		S_{\eta,r}^{k,\mathrm{HSV}}(u)\cap B_2
		\subseteq S_{\delta,4r}^{k,\tr}(\mu_u)\cap B_2
		\subseteq S_{\delta,4r}^k(\mu_u)\cap B_2
	\end{equation}
	and
	\[
	S_\eta^{k,\mathrm{HSV}}(u)\cap B_2
	\subseteq S_\delta^{k,\tr}(\mu_u)\cap B_2
	\subseteq S^{k,E}(u)\cap B_2.
	\]
\end{enumerate}
\end{theorem}

\begin{proof}
For $x\in B_2$ and $0<s\le1$, by the monotonicity formula, we have
\[
\int_{B_2}|Du_{x,s}|^2
=s^{2-n}\lambda_u(B_{2s}(x))
=2^{n-2}\theta_u(x,2s)
\le2^{n-2}\theta_u(x,5)
\le(2/5)^{n-2}\Lambda.
\]
The same bound holds for every normalized map $w=u_{x,s}$.

If (1) failed for some fixed $\ell$, then there exist normalized stationary $Q$-valued harmonic maps $w_j$ on $B_2$ with $\int_{B_2}|Dw_j|^2\le M_0=(2/5)^{n-2}\Lambda$, $\delta_j\downarrow 0$ and $\sigma_j$, $\ell$-symmetric on $B_1$ with respect to $V_j$, such that $d_{B_1}^{\rm sc}(\lambda_{w_j},\sigma_j)<\delta_j$, but
\[
w_j\text{ is not }(\ell,\eta)\text{-HSV symmetric on }B_{1/4}.
\]
By compactness, up to a subsequence, we may assume 
\[
\mu_{w_j}\rightharpoonup\nu\in\mathcal S_2(B_2),
\quad\lambda_{w_j}\rightharpoonup\lambda:=\tr\nu
\quad\text{and}\quad V_j\to V.
\]
It follows
\[
d_{B_1}^{\rm sc}(\sigma_j,\lambda)
\le \delta_j+d_{B_1}^{\rm sc}(\lambda_{w_j},\lambda)\xrightarrow{j\to\infty}0.
\]
Lemma~\ref{lem:symm compactness}(2) shows that $\lambda$ is $\ell$-symmetric on $B_1$ with respect to $V$. It follows from Lemma~\ref{lem:q-exact-to-hsv} that $w_j$ is $(\ell,\eta)$-HSV symmetric on $B_{1/4}$ for all sufficiently large $j$, which is a contradiction. This proves (1). 

Next, we prove \eqref{eq:q-hsv-inclusion}. If $x\in B_2\backslash S_{\delta,4r}^{k,\tr}(\mu_u)$, then there exists $s\in[4r,1]$ such that $\mu_u$ is a trace $(k+1,\delta)$-symmetric on $B_s(x)$. Assertion (1) implies $u$ is $(k+1,\eta)$-HSV symmetric on $B_{s/4}(x)$. Since $s/4\in[r,1/4]\subset[r,1)$,  $x\notin S_{\eta,r}^{k,\mathrm{HSV}}(u)$. This proves the first inclusion. Taking trace proves the second inclusion. Intersecting (2) over $0<r\le1/4$ gives the final relation.
\end{proof}

\appendix
\section{Proofs of auxiliary results}\label{app:measure-topology}

\subsection{Proof of Proposition~\ref{prop:global-metric}}\label{app:weak-metric-proof}
\begin{proof}[Proof of Proposition~\ref{prop:global-metric}]
For each $m$, $d_m$ is a finite metric. Since for each $s,t\geq0$, 
\[
\min\{1,s+t\}\leq\min\{1,s\}+\min\{1,t\},
\]
$d_\Omega$ is metric with $d_\Omega\leq\sum\limits_{m\geq1}2^{-m}=1$.
If $d_\Omega(\lambda,\sigma)=0$, then $d_m(\lambda,\sigma)=0$ for every $m$. Given $\varphi\in C_c^\infty(\Omega)$, choose $m$ with $\supp\varphi\subset K_{m+1}$ and set
\[
C_\varphi=\max\{1,\|\varphi\|_\infty,\Lip(\varphi)\}.
\]
Then $\varphi/C_\varphi\in\mathcal F_m$ and so for every $\alpha,\beta$, it holds 
\[
\left|\int_\Omega\varphi\,d(\lambda_{\alpha\beta}-\sigma_{\alpha\beta})\right|
\leq C_\varphi d_m(\lambda,\sigma)=0.
\]
Hence $\lambda=\sigma$.

Observe that
\begin{equation}\label{eq:metric-local-tests}
	d_\Omega(\lambda_i,\sigma_i)\xrightarrow{i\to\infty}0
	\quad\Longleftrightarrow\quad
	d_m(\lambda_i,\sigma_i)\xrightarrow{i\to\infty}0
	\quad\text{for every fixed }m.
\end{equation}

By Lemma~\ref{lem:metric-component-bound}, uniform bounds for the trace on compact sets are equivalent to uniform local total-variation bounds for all components.
Choose $\chi_m\in C_c^\infty(\Omega)$ such that
\[
0\leq\chi_m\leq1,\qquad
\chi_m=1\ \text{on }K_m,\qquad
\supp\chi_m\subset\operatorname{int}K_{m+1},
\]
and set $C_m=\max\{1,\Lip(\chi_m)\}$. Since $\chi_m/C_m\in\mathcal F_m$,  we have 
\begin{equation}\label{eq:metric-mass-transfer}
	\begin{split}
		\bar\sigma(K_m)
		&\leq\int_\Omega\chi_m\,d\bar\sigma\leq\int_\Omega\chi_m\,d\bar\lambda
		+\left|\int_\Omega\chi_m\,d(\bar\sigma-\bar\lambda)\right|\\
		&\leq\bar\lambda(K_{m+1})+C_m d_m(\lambda,\sigma).
	\end{split}
\end{equation}
Since every compact subset of $\Omega$ lies in some $K_m$, assertion \textup{(ii)} follows  from \eqref{eq:metric-local-tests}, \eqref{eq:metric-mass-transfer} and Lemma~\ref{lem:metric-component-bound}.

Suppose $\lambda_i\weakto\lambda$ locally weakly. Then $\bar{\lambda}_i\weakto \bar{\lambda}$ locally weakly. Moreover, we have 
\[
\sup_i\bar\lambda_i(K_{m+1})
\leq\sup_i\int_\Omega\chi_{m+1}\,d\bar\lambda_i<\infty.
\]
It follows from Lemma~\ref{lem:metric-component-bound} that
\[
M_m:=\sup_i\sum_{\alpha,\beta=1}^n
\bigl(|\lambda_{i,\alpha\beta}|+|\lambda_{\alpha\beta}|\bigr)(K_{m+1})<\infty.
\]
This implies the restrictions of $\mathcal F_m$ to $K_{m+1}$ are uniformly bounded and equicontinuous. Arzel\`a--Ascoli implies that they are totally bounded in the uniform norm. Fix $\eta>0$. For each $f\in\mathcal F_m$, choose $f_j$ with $\|f-f_j\|_\infty<\eta$. Then
\[
\begin{split}
	d_m(\lambda_i,\lambda)
	&\leq\sum_{\alpha,\beta=1}^n\max_{1\leq j\leq N}
	\left|\int_\Omega f_j\,d(\lambda_{i,\alpha\beta}-\lambda_{\alpha\beta})\right|
	+\eta M_m.
\end{split}
\]
Hence
$\limsup_{i\to\infty}d_m(\lambda_i,\lambda)\leq\eta M_m$.
Letting $\eta\downarrow0$ gives $d_m(\lambda_i,\lambda)\to0$ and so $d_\Omega(\lambda_i,\lambda)\to0$ by \eqref{eq:metric-local-tests}.

Suppose $d_\Omega(\lambda_i,\lambda)\to0$. Applying \textup{(ii)} with the constant sequence $\lambda$ shows that the components of $\lambda_i$ have locally uniformly bounded total variation.
Fix $\varphi\in C_c(\Omega)$ and choose $m$ with $\supp\varphi\subset\operatorname{int}K_m$. For each $\eta>0$, choose a function $g\in C_c^\infty(\operatorname{int}K_{m+1})$ with $\|\varphi-g\|_\infty<\eta$.
Set $C_g=\max\{1,\|g\|_\infty,\Lip(g)\}$. Then  $g/C_g\in\mathcal F_m$. Set
\[
M_{m,\alpha\beta}
=\sup_i\bigl(|\lambda_{i,\alpha\beta}|+|\lambda_{\alpha\beta}|\bigr)(K_{m+1})<\infty.
\]
Then
\[
\begin{split}
	\left|\int_\Omega\varphi\,d(\lambda_{i,\alpha\beta}-\lambda_{\alpha\beta})\right|
	&\leq\eta M_{m,\alpha\beta}
	+C_g d_m(\lambda_i,\lambda).
\end{split}
\]
Let $i\to\infty$ and then $\eta\downarrow0$ proves \textup{(i)}.

Finally, by \textup{(i)} and the triangle inequality, we obtain 
\[
d_\Omega(\sigma_i,\lambda)
\leq d_\Omega(\sigma_i,\lambda_i)+d_\Omega(\lambda_i,\lambda)
\xrightarrow{i\to\infty}0.
\]
Another application of \textup{(i)} proves \textup{(iii)}.
\end{proof}

\subsection{Proof of Lemma~\ref{lemma:compactness os statinoary measures}}\label{app:compactness-proof}
\begin{proof}[Proof of Lemma~\ref{lemma:compactness os statinoary measures}]
By Lemma~\ref{lem:metric-component-bound}, for every compact $K\Subset\Omega$ and every pair $\alpha,\beta$,
\[
\sup_i|\mu_{i,\alpha\beta}|(K)
\leq\sup_i\bar\mu_i(K)<\infty.
\]
Choose a compact exhaustion $K_m\subset\operatorname{int}K_{m+1}\Subset\Omega$ and functions $\chi_m\in C_c^\infty(\Omega)$ such that $0\leq\chi_m\leq1$, $\chi_m=1$ on $K_m$, and $\supp\chi_m\subset\operatorname{int}K_{m+1}$. For each $m$ and each component, the measures $\chi_m\mu_{i,\alpha\beta}$ have uniformly bounded total variation and are supported in the compact metric space $K_{m+1}$. Weak-star compactness, together with separability of $C(K_{m+1})$, therefore gives a weakly convergent subsequence. A diagonal extraction over $m$ and the finitely many components yields measures $\sigma_{m,\alpha\beta}$ such that
\[
\chi_m\mu_{i,\alpha\beta}\weakto\sigma_{m,\alpha\beta}
\qquad\text{on }K_{m+1}
\]
for every $m,\alpha,\beta$ along one subsequence.

These local limits agree on the interiors of the exhaustion sets. Indeed, if $\ell\geq m$ and $f\in C_c(\operatorname{int}K_m)$, then $\chi_m=\chi_\ell=1$ on $\supp f$, and hence
\[
\int f\,d\sigma_{m,\alpha\beta}
=\lim_i\int f\,d\mu_{i,\alpha\beta}
=\int f\,d\sigma_{\ell,\alpha\beta}.
\]
Thus the restrictions $\sigma_{m,\alpha\beta}|_{\operatorname{int}K_m}$ define a signed Radon measure $\mu_{\alpha\beta}$ on $\Omega$. Every compact subset of $\Omega$ lies in some $\operatorname{int}K_m$, so $\mu_{i,\alpha\beta}\weakto\mu_{\alpha\beta}$ locally weakly.

Symmetry passes to the limit componentwise. For every $\phi\in C_c(\Omega,\R^n)$, positivity passes to the limit as well:
\[
\sum_{\alpha,\beta=1}^n\int_\Omega\phi^\alpha\phi^\beta\,d\mu_{\alpha\beta}
=\lim_i\sum_{\alpha,\beta=1}^n
\int_\Omega\phi^\alpha\phi^\beta\,d\mu_{i,\alpha\beta}\geq0.
\]
The trace convergence follows by summing the diagonal components, as in \eqref{eq:measure convergence imply trace convergence}.

Suppose now that $\mu_i\in\mathcal S_p(\Omega)$. The symmetry and positivity just proved show that $\mu\in\mathcal U(\Omega)$. For $X\in C_c^1(\Omega,\R^n)$, componentwise convergence and trace convergence give
\[
\begin{aligned}
	0&=\lim_i\left[
	\int_\Omega\operatorname{div}X\,d\bar\mu_i
	-p\int_\Omega\partial_\beta X^\alpha\,d\mu_{i,\alpha\beta}\right]\\
	&=\int_\Omega\operatorname{div}X\,d\bar\mu
	-p\int_\Omega\partial_\beta X^\alpha\,d\mu_{\alpha\beta}.
\end{aligned}
\]
Hence $\mu\in\mathcal S_p(\Omega)$. The assertion for $\A_p(\Omega)$ follows from weak sequential closedness \textup{(A1)}.
\end{proof}

\bigskip 
\textbf{Acknowledgements.} The authors would like to thank Prof.~Chang-Lin Xiang, Gui-Chun Jiang and Gao-Feng Zheng for their interest in this work and for many useful comments on preliminary versions of this manuscript.

\enlargethispage{5\baselineskip}

\end{document}